%% file: main.tex
\documentclass[11pt]{amsart}
\input{macros}

\newcommand{\leanrepo}{\url{https://github.com/RoryStolzenberg/sausage-conjecture-lean}}
\newcommand{\certsrepo}{\url{https://github.com/RoryStolzenberg/sausage-conjecture-certs}}
\newcommand{\supprepo}{\url{https://github.com/RoryStolzenberg/sausage-conjecture-lean/tree/main/supplement}}

\title{The sausage conjecture in dimensions five and higher}
\hypersetup{pdftitle={The sausage conjecture in dimensions five and higher},
  pdfauthor={Rory Stolzenberg}}

\author{Rory Stolzenberg}
\date{December 7, 2026}


\begin{document}

\begin{abstract}
  L.~Fejes T\'oth's sausage conjecture states that for every $d\geq 5$ and
  every packing of $n\geq1$ unit balls in $\R^d$ with center set $\Cset$,
  \[
    \vol(\conv\Cset+\Ball^d)\;\geq\;2(n-1)\kappa_{d-1}+\kappa_d ,
  \]
  with equality if and only if the centers are collinear and consecutive
  centers are at distance~$2$. We prove it in every dimension $d\geq5$. This
  is new for $d\leq39$; for $d\geq40$ it is a proof independent of the
  theorems of Betke and Henk ($d\geq42$) and of Chun and Henk ($d\geq40$).
  Our proof is local. On the Voronoi cell of each center we prove
  one inequality, in which the summand $\kappa_d$ is shared among the cells in
  proportion to the solid angles of their normal cones. These angles sum to
  one, so the cell inequalities add up exactly to the conjecture. The
  proof of the cell inequality combines analytic estimates with finitely many
  inequalities, each on an explicit bounded family in a dimension
  $d\leq129$, that are certified by computer in interval arithmetic; for large
  $d$ the estimates are uniform in $d$. We also formalize this argument in the proof
  assistant Lean~4; Lean's kernel verifies the resulting formal proof of the
  sausage conjecture and of the cell inequality, including all of its
  computations.
\end{abstract}

\maketitle

\input{sec1-intro}
\input{sec2-cell}

\input{sec3-bounds}
\input{sec4-ball}
\input{sec5-far}

\input{sec6-keyprop}
\input{sec7-levy}
\input{sec9-proof}
\input{sec8-computer}
\input{sec-formal}
\input{sec10-discussion}

\section*{Use of AI and status of the proof}\phantomsection\label{sec:ai}
The mathematics of this paper, its computations, the formal proof in Lean
and the text were produced by AI models, Anthropic's Claude, working under
the direction of Rory Stolzenberg, who is not a mathematician and has not
verified the mathematics. The mathematics and the formal proof were produced
between July~23 and October~22, 2026, when the formal proof was completed. The models
were Claude Opus~5 and~5.5 and Claude Fable~5 and~5.1, and to a small extent
other Claude models.

The formal proof has been checked by Lean's kernel; no human mathematician
has checked the arguments written in this paper. \Cref{thm:main,thm:local}
have been proved in Lean~4 (\cref{ssec:formal}). The formal proof derives
the four formal statements of these theorems from the three axioms of
Lean's logic named there. Every inequality of \cref{tab:items} that it uses
is proved by certificates that Lean's kernel checks or, for part of
\cref{lem:phi-cert}, by hand (\cref{ssec:low-dim}), so the formal proof does
not depend on the programs of the Supplement. What the formal proof cannot establish is
that its statements say what \cref{thm:main,thm:local} say. Granted Lean's
kernel and the three axioms, that comparison is the one judgment a person
must still make. The statements, with all the definitions they use, are in
the short file \texttt{Statement/Standalone.lean} (\cref{app:statement}),
which depends only on Mathlib. It is part of the formal
development at \leanrepo; the certificate data are at \certsrepo.
Martin Henk has read the definitions and the four statements in
\texttt{Standalone.lean} and found that they state \cref{thm:main,thm:local}
correctly. Responsibility for the paper rests with Rory Stolzenberg.

\appendix
\input{appB-lemmas}
\input{app-five-from-four}
\input{app-second-small}
\input{app-statement}

\section*{Acknowledgments}
The author is grateful to Martin Henk for reading the formal statements in
\cref{app:statement}, for his encouragement, and for his advice on making this work public.

\bibliographystyle{amsplain}
\bibliography{refs}

\end{document}

%% file: macros.tex
\usepackage[utf8]{inputenc}
\usepackage[T1]{fontenc}
\usepackage{lmodern}
\usepackage{amsmath,amssymb,amsthm}
\usepackage{mathtools}
\usepackage{thmtools}
\usepackage{enumitem}
\usepackage{booktabs}
\usepackage{array}
\usepackage[group-separator={\,},group-minimum-digits=4]{siunitx}
\usepackage{tikz}
\usetikzlibrary{calc,angles,quotes,arrows.meta,positioning,trees}
\usepackage{pgfplots}
\usepackage[section]{placeins}             
\pgfplotsset{compat=1.18}
\usepackage[colorlinks=true,linkcolor=blue!50!black,citecolor=green!40!black,urlcolor=blue!50!black]{hyperref}
\usepackage[capitalise,nameinlink]{cleveref}
\usepackage{xurl}                          
\usepackage{fancyvrb}                      
\usepackage{upquote}                       

\DeclareUnicodeCharacter{00B9}{\textsuperscript{1}}
\DeclareUnicodeCharacter{0393}{\ensuremath{\Gamma}}
\DeclareUnicodeCharacter{03B8}{\ensuremath{\theta}}
\DeclareUnicodeCharacter{03BA}{\ensuremath{\kappa}}
\DeclareUnicodeCharacter{03BC}{\ensuremath{\mu}}
\DeclareUnicodeCharacter{03C0}{\ensuremath{\pi}}
\DeclareUnicodeCharacter{03C9}{\ensuremath{\omega}}
\DeclareUnicodeCharacter{2016}{\ensuremath{\|}}
\DeclareUnicodeCharacter{2022}{\ensuremath{\bullet}}
\DeclareUnicodeCharacter{207B}{\textsuperscript{\ensuremath{-}}}
\DeclareUnicodeCharacter{2115}{\ensuremath{\mathbb{N}}}
\DeclareUnicodeCharacter{211D}{\ensuremath{\mathbb{R}}}
\DeclareUnicodeCharacter{2192}{\ensuremath{\rightarrow}}
\DeclareUnicodeCharacter{2194}{\ensuremath{\leftrightarrow}}
\DeclareUnicodeCharacter{2200}{\ensuremath{\forall}}
\DeclareUnicodeCharacter{2202}{\ensuremath{\partial}}
\DeclareUnicodeCharacter{2203}{\ensuremath{\exists}}
\DeclareUnicodeCharacter{2208}{\ensuremath{\in}}
\DeclareUnicodeCharacter{2209}{\ensuremath{\notin}}
\DeclareUnicodeCharacter{2212}{\ensuremath{-}}
\DeclareUnicodeCharacter{2227}{\ensuremath{\wedge}}
\DeclareUnicodeCharacter{2229}{\ensuremath{\cap}}
\DeclareUnicodeCharacter{2260}{\ensuremath{\neq}}
\DeclareUnicodeCharacter{2264}{\ensuremath{\leq}}
\DeclareUnicodeCharacter{2265}{\ensuremath{\geq}}
\DeclareUnicodeCharacter{27EA}{\ensuremath{\langle\!\langle}}
\DeclareUnicodeCharacter{27EB}{\ensuremath{\rangle\!\rangle}}

\declaretheorem[name=Theorem,numberwithin=section]{theorem}
\declaretheorem[name=Proposition,sibling=theorem]{proposition}
\declaretheorem[name=Lemma,sibling=theorem]{lemma}
\declaretheorem[name=Corollary,sibling=theorem]{corollary}
\declaretheorem[name=Key Proposition,numbered=no]{keyprop}
\declaretheorem[name=Definition,style=definition,sibling=theorem]{definition}
\declaretheorem[name=Example,style=definition,sibling=theorem]{example}
\declaretheorem[name=Remark,style=remark,sibling=theorem]{remark}
\counterwithin*{proposition}{section}
\counterwithin*{lemma}{section}
\counterwithin*{corollary}{section}
\counterwithin*{definition}{section}
\counterwithin*{example}{section}
\counterwithin*{remark}{section}
\numberwithin{equation}{section}

\setlist[enumerate]{label=\textup{(\alph*)},ref=(\alph*)}

\newcommand{\R}{\mathbb{R}}
\newcommand{\N}{\mathbb{N}}
\newcommand{\Z}{\mathbb{Z}}
\newcommand{\Ball}{\mathbb{B}}                 
\newcommand{\Sph}{S^{d-1}}                     
\newcommand{\vol}{V}                           
\newcommand{\om}{\omega}                       
\DeclareMathOperator{\conv}{conv}
\DeclareMathOperator{\aff}{aff}

\newcommand{\ip}[2]{\langle #1, #2\rangle}
\newcommand{\abs}[1]{\lvert #1\rvert}
\newcommand{\norm}[1]{\lvert #1\rvert}
\newcommand{\dd}{\,\mathrm{d}}
\newcommand{\eqdef}{\coloneqq}

\newcommand{\Kd}{K_d}                          
\newcommand{\Td}{T_d}                          
\newcommand{\taud}{\tau_d}                     
\newcommand{\gz}{\gamma_0}                     
\newcommand{\mstar}{m^{*}_d}                   

\newcommand{\Cset}{C}                          
\newcommand{\Sn}{S_n}                          
\newcommand{\Hi}{H_i}                          
\newcommand{\Di}{D_i}                          
\newcommand{\rhoi}{\rho_i}                     
\newcommand{\Ni}{N_i}                          
\newcommand{\thi}{\theta_i}                    
\newcommand{\vi}{v_i}                          
\newcommand{\mui}{\mu_i}                       
\newcommand{\Yi}{\mathcal{Y}_i}                
\newcommand{\Ynear}{\mathcal{Y}_i^{<}}         
\newcommand{\Yfar}{\mathcal{Y}_i^{\geq}}       
\newcommand{\Ei}{E_i}                          
\newcommand{\Lmin}{L_{\min}}                   
\newcommand{\hi}{h_i}                          
\newcommand{\zetai}{\zeta_i}                   
\newcommand{\Mfun}{\mathfrak{M}}               
\newcommand{\wL}{w_L}                          

\newcommand{\EQ}{E_Q}                          
\newcommand{\LQ}{L_Q}                          

%% file: sec1-intro.tex
\section{Introduction}\label{sec:intro}

\subsection{The conjecture}\label{ssec:conjecture}

Let $\Cset=\{c_1,\dots,c_n\}\subset\R^d$ be the center set of a packing of
unit balls, that is, $\norm{c_i-c_j}\geq 2$ for $i\neq j$. Write $\Ball^d$ for
the closed unit ball, $\kappa_m$ for the volume of the unit ball in $\R^m$, and
$\vol$ for volume. A \emph{sausage} is a packing whose centers lie on a line
with consecutive centers at distance~$2$; a single ball is a sausage. For a
sausage $\Sn$ of $n$ balls, $\conv\Sn+\Ball^d$ is a cylinder of length
$2(n-1)$ capped by two half-balls, so
\begin{equation}\label{eq:sausage-volume}
  \vol(\conv\Sn+\Ball^d)=2(n-1)\kappa_{d-1}+\kappa_d .
\end{equation}
In 1975 L.~Fejes T\'oth~\cite{FejesToth1975} conjectured that for $d\geq 5$
the sausage is the densest packing of $n$ balls, when the density of a finite
packing is measured as $n\kappa_d/\vol(\conv\Cset+\Ball^d)$, and that it is the
only densest one. In terms of volume the conjecture is the following
statement.

\begin{theorem}[Main Theorem]\label{thm:main}
  Let $d\geq 5$, and let $\Cset$ be the center set of a packing of $n\geq1$ unit
  balls in $\R^d$. Then
  \begin{equation}\label{eq:SC}
    \vol(\conv\Cset+\Ball^d)\;\geq\;2(n-1)\kappa_{d-1}+\kappa_d ,
  \end{equation}
  with equality if and only if $\Cset$ is a sausage.
\end{theorem}

We prove the Main Theorem in every dimension $d\geq5$. For $d\geq 42$ the
inequality~\eqref{eq:SC} was proved by Betke and Henk~\cite{BH1998}, and for
$d\geq 40$ the conjecture with its equality case by Chun and
Henk~\cite[Theorem~8.12]{Chun2026}. The theorem is therefore new for
$5\leq d\leq 39$; for $d\geq40$ our proof is independent of theirs, though it starts from
the same decomposition into Voronoi cells (\cref{ssec:local}). It
also gives, for $5\leq d\leq41$, the conjecture of Bezdek and
L\'angi~\cite[Conjecture~3]{BezdekLangi2025} on totally separable packings.
That conjecture is stated for $3\leq d\leq41$, and for $d=40,41$ it already
follows from the theorem of Chun and Henk.

The hypothesis $d\geq 5$ cannot be dropped. In the plane three balls whose
centers form a regular triangle of side $2$ beat the sausage
(\cref{ex:triangle}). In dimensions $3$ and $4$ sausages are proved optimal only
for $n\leq4$ (Betke, Gritzmann and Wills~\cite[Theorem~2]{BGW1982}, and
B\"or\"oczky~\cite[Theorem~1.1]{Boroczky1993} for $d=3$, $n=4$;
see~\cite[pp.~88 and~91]{Chun2026} and~\cite{HenkWills2020}). Certain clusters are denser than sausages
when $d=3$ and $n=56$ or $n\geq 58$ (Wills~\cite[Theorem]{Wills1985}, Gandini and
Wills~\cite{GandiniWills1992}, Scholl~\cite{Scholl2000}), and when $d=4$ and
$n=375\,769$ (Gandini and Zucco~\cite[Theorem and p.~277]{GandiniZucco1992}; see also
Gandini~\cite{Gandini1995}), $n=338\,196$ and every $n\geq516\,946$
(Chun~\cite{Chun2023}, \cite[Theorems~12.4 and~12.5]{Chun2026}). Wills
called this abrupt change of the optimal shape the \emph{sausage
catastrophe}~\cite{Wills1983,Wills1985}.

\subsection{Previous work}\label{ssec:previous}

We refer to the surveys of Gritzmann and Wills~\cite{GritzmannWills1993} and
of Henk and Wills~\cite{HenkWills2020}, and to the books of
Zong~\cite[Chapter~13]{Zong1999} and B\"or\"oczky~\cite{Boroczky2004}, for the theory of finite packings. The
partial results on the conjecture fall into two groups.

The first group restricts the configuration. Betke, Gritzmann and
Wills~\cite[Theorem~1]{BGW1982} proved the conjecture, with its equality
clause, for packings whose centers span an affine subspace of dimension at
most $\frac{7}{12}(d-1)$, and Betke and Gritzmann~\cite{BG1984} did the same
for dimension at most $\min\{9,d-1\}$. Kleinschmidt, Pachner and
Wills~\cite[Theorem~3]{KPW1984} showed that the sausage is a local minimum of
$\vol(\conv\Cset+\Ball^d)$. G.~Fejes T\'oth, Gritzmann and
Wills~\cite[Theorem~1 and Corollary]{FTGW1989} showed that a counterexample
must have an inradius small compared with its circumradius, and B\"or\"oczky and
Henk~\cite[Theorem~3.1]{BoroczkyHenk1995} proved the conjecture for packings
whose convex hull has inner $m$-radius at least of order $(\ln d)/m$, for
$\min\{\varphi(d),5\ln d\}\leq m\leq d$ with an explicit integer $\varphi(d)$.
Dekster~\cite[Theorem]{Dekster1996} proved the inequality for moderately bent sausages,
and Gritzmann~\cite[Theorem]{Gritzmann1986} showed that no packing is denser than the
sausage by more than the factor $2+\sqrt2+2/\sqrt{d-1}$, which is bounded
independently of $d$.

The second group proves the conjecture in high dimensions. Betke, Henk and
Wills introduced parametric densities, which treat finite and infinite
packings in one framework, and with them proved the conjecture for
$d\geq 13\,387$~\cite[Theorem~4.2]{BHW1994}; in~\cite[Theorem~1.1]{BHW1995}
they widened the range of the density parameter for which sausages are
optimal in high dimensions to every parameter below $\sqrt2$.
Henk~\cite[p.~56, ``Theorem~45'', proved in \S4.4]{Henk1994} lowered the
dimension to $45$, with the equality clause, Betke and
Henk~\cite{BH1998} to $42$, and Chun and Henk~\cite[Theorem~8.12]{Chun2026}
to $40$; their result is part of Chun's doctoral thesis and has not, to
our knowledge, yet appeared in a journal. For $29\leq d\leq39$ they prove
it for packings of boundedly many points, with a bound that depends on the
configuration~\cite[Corollary~11.3 and Table~11.1]{Chun2026}. The conjecture is stated with its
equality clause by Zong~\cite[pp.~199--200]{Zong1999} and by Chun and
Henk~\cite[Conjecture~2.7]{Chun2026}.

Our proof uses the same decomposition of $\conv\Cset+\Ball^d$ into Voronoi
cells as~\cite{BHW1994,BH1998}, and our weighting of the cells answers the
example of Betke and Henk discussed in \cref{ssec:local}. For cells with many
neighbors we use the isoperimetric inequality on the sphere, due to
L\'evy~\cite{Levy1951} and Schmidt~\cite{Schmidt1948}, in the form given by
Figiel, Lindenstrauss and Milman~\cite[Theorem~2.1]{FLM1977} (see also
Talagrand~\cite{Talagrand1990}). More broadly, the proof belongs to a family
of arguments in discrete geometry that decompose space into cells, reduce
the problem to one inequality on each cell, and establish those inequalities
partly by rigorous computation. The best-known example is Hales's proof of
the Kepler conjecture~\cite{Hales2005}, a difficult part of which is due to
Ferguson~\cite[Theorem~15.1]{Ferguson2006} (see
also~\cite[Theorem~1.10]{Hales2005}); the proof was later formally verified
by Hales and coauthors~\cite{Flyspeck2017}. Rogers' bound for the density of sphere
packings~\cite{Rogers1958} is an early argument on single Voronoi cells.

\subsection{A local inequality}\label{ssec:local}

Let $\Hi=\{x\in\R^d:\norm{x-c_i}\leq\norm{x-c_j}\text{ for all }j\}$ be the
Voronoi cell of $c_i$, and let
\[
  \Di=\Hi\cap(\conv\Cset+\Ball^d)
\]
be its truncation, which we call the \emph{cell} of $c_i$. The cells tile
$\conv\Cset+\Ball^d$ up to sets of measure zero. Betke and
Henk~\cite[(2.2)]{BH1998} use the same cells. For the sausage, the $n-2$
interior cells have volume $2\kappa_{d-1}$ and the two end cells
$\kappa_{d-1}+\kappa_d/2$. Hence~\eqref{eq:SC} follows if
\begin{equation}\label{eq:BH-allocation}
  \begin{aligned}
    \vol(\Di)&\geq 2\kappa_{d-1} &&\text{for $n-2$ indices $i$, and}\\
    \vol(\Di)&\geq \kappa_{d-1}+\tfrac12\kappa_d &&\text{for the other two,}
  \end{aligned}
\end{equation}
which is~\cite[(2.3)]{BH1998}. The summand $\kappa_d$ is thus assigned to two
distinguished cells, the ends. Betke and Henk showed that such an allocation
cannot work in low dimensions~\cite[pp.~205--206]{BH1998}. If $\Cset$ is a
regular triangle of side~$2$, every cell has volume
\begin{equation}\label{eq:triangle-volume}
  \vol(\Di)=\tfrac{1}{\sqrt3}\,\kappa_{d-2}+\kappa_{d-1}+\tfrac13\,\kappa_d ,
\end{equation}
which is less than $2\kappa_{d-1}$ for $d\leq 11$. Since~\eqref{eq:BH-allocation}
needs one cell of volume at least $2\kappa_{d-1}$ when $n=3$, it fails. In
their words: ``Thus to prove the conjecture for $d\leq 11$ a nonlocal method
has to be applied''~\cite[p.~206]{BH1998}.

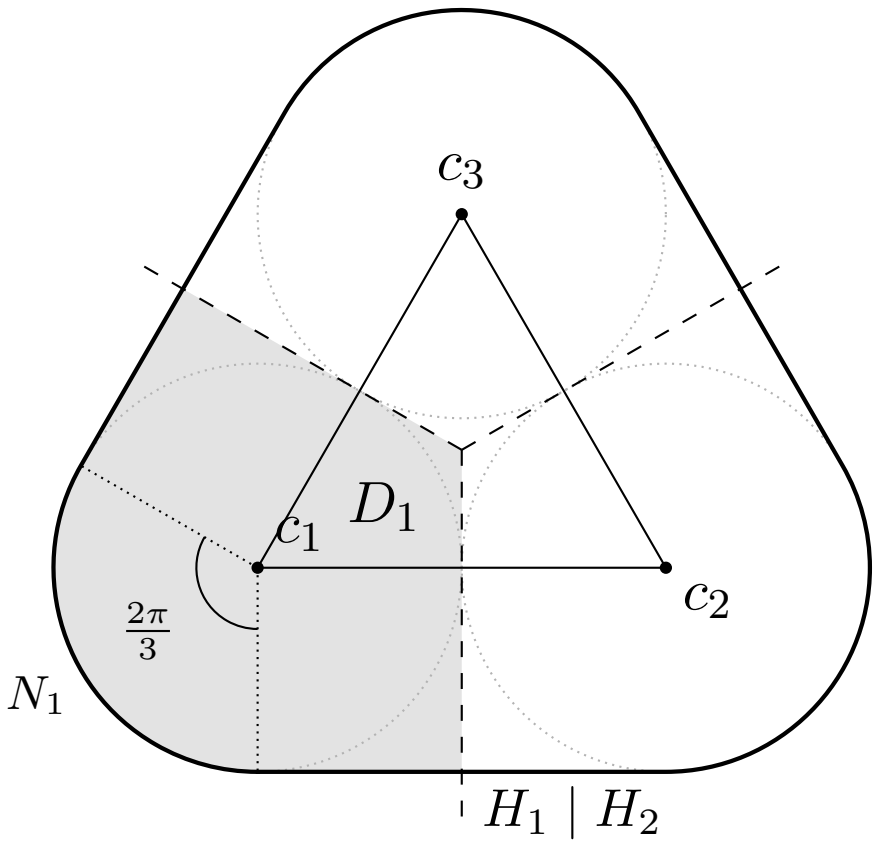
\begin{figure}[ht]
  \centering
  \input{fig-triangle}
  \caption{The regular triangle of side $2$, in the plane of its vertices.
    The thick curve bounds $\conv\Cset+\Ball^2$; the dotted circles are the
    unit balls; the dashed rays bound the Voronoi cells. The cell $D_1$ of
    $c_1$ (shaded) is the union of a kite, two rectangles over the half-edges
    at $c_1$, and a circular sector of angle $2\pi/3$ in the normal cone
    $N_1$. In $\R^d$ these become the kite times a $(d-2)$-ball, two
    half-cylinders, and $N_1\cap\Ball^d$, of volume $\theta_1\kappa_d=\kappa_d/3$.}
  \label{fig:triangle}
\end{figure}

We use a different allocation. Let $\Ni$ be the normal cone of $\conv\Cset$ at
$c_i$, and let $\thi$ be the proportion of the unit sphere that it occupies
(\cref{def:cell}). Then $\thi>0$ exactly when $c_i$ is a vertex of
$\conv\Cset$, and $\sum_{i=1}^n\thi=1$ for every finite set $\Cset$
(\cref{prop:identity}). We assign to the cell of $c_i$ the share
$\thi\kappa_d$ of the summand $\kappa_d$. The proportion $\thi$ is the
external angle of $\conv\Cset$ at $c_i$, and these shares are the vertex
terms of Steiner's formula for $\vol(\conv\Cset+\Ball^d)$; Betke, Gritzmann
and Wills~\cite[pp.~194--195]{BGW1982} and Betke and
Gritzmann~\cite[\S2]{BG1984} localize the conjecture in this way at the
centers of packings of low dimension. New here is the placement of the
shares on the cells $\Di$. With $\Kd=\kappa_d/\kappa_{d-1}$,
the \emph{margin}
\begin{equation}\label{eq:margin-intro}
  \mui\eqdef(2-\Kd)\,\thi+\frac{\vol(\Di)}{\kappa_{d-1}}-2
\end{equation}
is the surplus of $\vol(\Di)$ over this allocation, in units of
$\kappa_{d-1}$, and the margins add up exactly (\cref{prop:identity}):
\begin{equation}\label{eq:identity-intro}
  \vol(\conv\Cset+\Ball^d)-\bigl[2(n-1)\kappa_{d-1}+\kappa_d\bigr]
  =\kappa_{d-1}\sum_{i=1}^n\mui .
\end{equation}
Hence~\eqref{eq:SC} follows from the \emph{local inequality}
\begin{equation}\label{eq:Etheta}
  \mui\geq 0\qquad\text{for every packing $\Cset$ and every $i$.}\tag{E$_\theta$}
\end{equation}
At the sausage both allocations are exact: an interior cell has $\thi=0$, and
an end cell has $\thi=\frac12$, so its share of $\kappa_d$ is again
$\frac12\kappa_d$. Every cell of a sausage has $\mui=0$
(\cref{lem:collinear}). The two allocations differ off the sausage. For the
regular triangle each vertex has $\thi=\frac13$, and
\[
  \mui=\frac{\kappa_{d-2}}{\sqrt3\,\kappa_{d-1}}-\frac13 ,
\]
which is positive for every $d\geq 3$ (\cref{ex:triangle}).
\Cref{tab:triangle} compares the two tests on this configuration, and
\cref{fig:triangle} shows the decomposition behind~\eqref{eq:triangle-volume}.

\begin{table}[ht]
  \centering
  \caption{The regular triangle of side $2$ in $\R^d$: the test
    of~\eqref{eq:BH-allocation} at one vertex,
    $\vol(\Di)/\kappa_{d-1}-2$, against the margin $\mui$
    of~\eqref{eq:margin-intro}. Values rounded to three decimals.}
  \label{tab:triangle}
  \begin{tabular}{@{}lrrrrrr@{}}
    \toprule
    $d$ & $2$ & $5$ & $8$ & $11$ & $12$ & $41$\\
    \midrule
    $\vol(\Di)/\kappa_{d-1}-2$ & $-0.188$ & $-0.154$ & $-0.082$ & $-0.007$ & $0.018$ & $0.596$\\
    $\mui$                     & $-0.045$ & $0.157$ & $0.298$ & $0.413$ & $0.448$ & $1.133$\\
    \bottomrule
  \end{tabular}
\end{table}

The local inequality~\eqref{eq:Etheta} is what we prove.

\begin{theorem}[Local inequality]\label{thm:local}
  Let $d\geq5$, and let $\Cset$ be the center set of a packing of $n$
  unit balls in $\R^d$. Then $\mui\geq 0$ for every $i$. If moreover $c_i$ is
  a vertex of $\conv\Cset$ and its Voronoi cell has at least two facets, then
  $\mui>0$.
\end{theorem}

\Cref{thm:local} implies \cref{thm:main} (\cref{ssec:deduction}), and both
theorems have been formally verified in Lean~4 (\cref{ssec:formal-intro}).

\subsection{Outline of the proof}\label{ssec:shape}

\begin{figure}[ht]
  \centering
  \input{fig-cases}
  \caption{The three cases for the cell $\Di$ of $c_i$, $n\geq 2$. Here
    $\hi$ is the radius of a ball about $c_i$ contained in
    $\conv\Cset+\Ball^d$, $\taud=\Td^{1/d}$, $k_i$ is the
    number of near neighbors of $c_i$, and $\mstar$ is the threshold of
    \cref{tab:mstar}.}
  \label{fig:cases}
\end{figure}
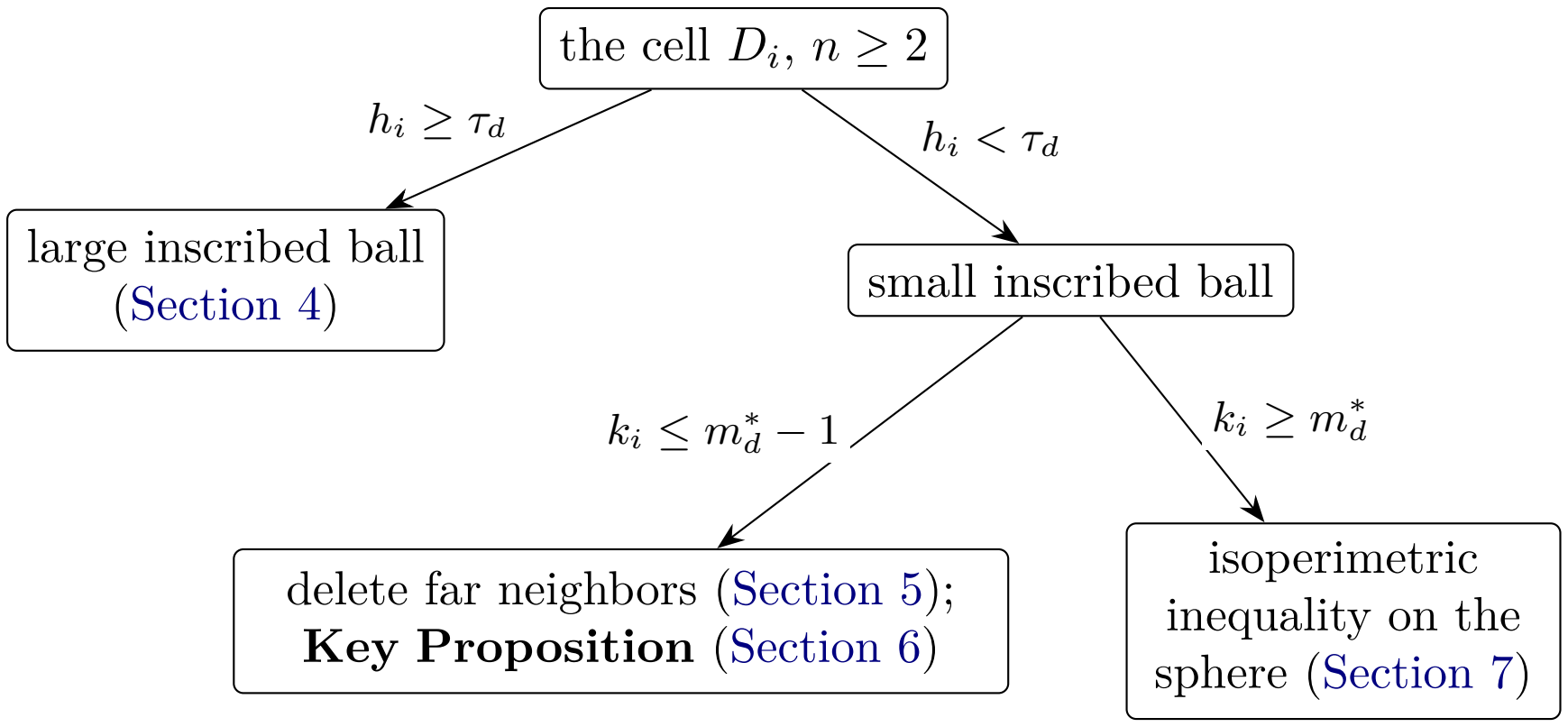

If $n=1$, the margin is $0$. If $n\geq2$ and the centers lie on a line,
\cref{lem:collinear} gives every margin explicitly, and each is
non-negative. Otherwise $n\geq3$; fix $i$. The cell $\Di$ is convex and contains
$c_i+\Ball^d$, and its radial function $\rhoi$ about $c_i$ equals $1$ on the
normal cone. By \cref{prop:radial}, \eqref{eq:Etheta} says that the mean of
$\rhoi^d$ over the directions outside the normal cone is at least
$\Td\eqdef2/\Kd$. \Cref{sec:bounds} gives three lower bounds for $\rhoi$:
from the unit cylinders around the segments from $c_i$ to the other centers,
from a ball about $c_i$ inside $\conv\Cset+\Ball^d$, and from the facets of
$\Hi$. A center is a \emph{facet neighbor} of $c_i$ if its bisector with
$c_i$ carries a facet of $\Hi$, and a \emph{near} one if, in addition, its
distance from $c_i$ is less than $2\sqrt2$. With $\taud=\Td^{1/d}$, every cell
falls into one of three cases (\cref{prop:cases} and \cref{fig:cases}).

\emph{The ball about $c_i$ has radius at least $\taud$.} Then the lower
bound from that ball suffices away from the facets of $\Hi$, and near each
facet an estimate in the manner of Rogers~\cite{Rogers1958} completes the
proof (\cref{sec:ball}).

\emph{Otherwise, with fewer than $\mstar$ near neighbors.} Cells with at
least $\mstar$ near neighbors are treated by the isoperimetric comparison of
\cref{sec:levy}; the threshold $\mstar$ equals $d+1$ for $d\geq23$ and is
given in \cref{tab:mstar} for $d\leq22$. Capping the radial function at
$\sqrt2$, we show that a lower bound for $\mui$ does not increase when the
facet neighbors that are not near are deleted (\cref{sec:far}). What remains is
a lower bound $\Mfun(Q)$ that depends only on the list $Q$ of positions of the
near neighbors relative to $c_i$. These are vectors with norms in
$[2,2\sqrt2)$ and mutual distances at least $2$, and, for the lists that
cells produce, their directions leave an empty spherical cap of radius
slightly less than $\pi/2$. The heart of the proof is the following
statement, made precise in \cref{prop:key}.

\begin{keyprop}\label{kp}
  For $d\geq5$ and every such list $Q$ of fewer than $\mstar$
  vectors, $\Mfun(Q)\geq 0$, with equality only when $Q$ is empty or
  consists of one vector of norm $2$ or of two opposite vectors of norm
  $2$.
\end{keyprop}

\Cref{sec:keyprop} proves it by the number of vectors. Up to three vectors
(two, for $d\geq42$) are handled by explicit functions of the angles
between them. For more, we
bound $\Mfun(Q)$ below by the minimum of an optimization problem over the
distribution of the angle from a point of the sphere to the nearest
direction in $Q$, whose constraints hold for every admissible list; on a
grid it is solved exactly by dynamic programming. The linear
programming method of
Delsarte~\cite{Delsarte1972,Delsarte1973}, in the form for spherical codes
of Delsarte, Goethals and Seidel~\cite[Theorem~4.3]{DGS1977} and of
Kabatiansky and Levenshtein~\cite{KabatianskyLevenshtein1978}, limits the
size of a spherical code, and its analogue due to Cohn and Elkies~\cite{CohnElkies2003}
limits the density of a packing; our minimum instead bounds an integral over
a single code from below.
For $d\geq42$ one constraint suffices: a single explicit integral
bounds the functional for every list of three to $d$ vectors, and for
$d\geq100$ we prove the required inequality for all $d$ at once.
In place of dynamic programming, lists of four vectors for $5\leq d\leq7$,
and of five for $d=5$, are treated by subdividing the six angles of codes of
four points (\cref{app:five-from-four}).

\emph{Otherwise, with at least $\mstar$ near neighbors.} The isoperimetric
inequality on the sphere bounds the distribution of the angle to the nearest
facet neighbor, and gives the local inequality with a strict margin
(\cref{sec:levy}).

The second statement of \cref{thm:local} follows because each step above
states when it can be an equality. The dimension enters through the certified
inequalities, which are established separately for each $d$ in a finite
range and are used only for $d\leq129$, and through estimates that we prove by hand
for all large $d$. For $d\geq130$ no computation in dimension $d$ is needed:
the only certified input is a finite check at $d=100$, which
\cref{lem:fw-large} carries to every larger $d$ by monotonicity
(\cref{ssec:where-d}).

\begin{figure}[p]
  \centering
  \input{fig-roadmap}

  \smallskip
  {\footnotesize\setlength{\tabcolsep}{2.5pt}%
  \def\spanline{{\color{black!45}\leaders
    \hbox{$\vcenter{\hrule width 1pt height 0.15pt depth 0.15pt}$}\hfill}}%
  \def\spanbar{{\color{black!45}$\vcenter{\hbox{\rule{0.3pt}{1.1ex}}}$}}%
  \def\spanned#1{\spanbar\spanline\ #1\ \spanline\spanbar}%
  \begin{tabular*}{\linewidth}{@{\extracolsep{\fill}}lccccc@{}}
    \toprule
    $d$ & Case (I) & \multicolumn{3}{c}{Case (II): $\abs Q$ near neighbors}
        & Case (III)\\
    \cmidrule(lr){3-5}
    & & $\abs Q=2$ & $\abs Q=3$ & $\abs Q\geq4$ &\\
    \midrule
    $5$ & \ref{lem:facet-d5} (S.1)
        & \ref{lem:gamma2-closed}, \ref{lem:gamma2-cert} (S.2)
        & \ref{lem:gamma3-cert} (S.3) & \ref{lem:dp-bounds}--\ref{lem:five-norms} (S.6, S.11, S.12, S.9)
        & \ref{lem:phi-cert} (S.10)\\
    $6,7$ & \ref{lem:facet-d67} & \ref{lem:gamma2-closed}, \ref{lem:gamma2-cert} (S.2)
        & \ref{lem:gamma3-cert} (S.3) & \ref{lem:dp-bounds}, \ref{lem:small} (S.6, S.11)
        & \ref{lem:phi-cert} (S.10)\\
    $8$--$41$ & \ref{lem:facet-d8} & \ref{lem:gamma2-closed} & \ref{lem:gamma3-cert} (S.3)
        & \ref{lem:dp-bounds} (S.6) & \ref{lem:phi-cert} (S.10)\\
    $42$--$99$ & \ref{lem:facet-d8} & \ref{lem:gamma2-closed}
        & \multicolumn{2}{c}{\spanned{\ref{lem:fw-cert} (S.4)}}
        & \ref{lem:phi-left}, \ref{lem:phi-cert} (S.10)\\
    $100$--$129$ & \ref{lem:facet-d8} & \ref{lem:gamma2-closed}
        & \multicolumn{2}{c}{\spanned{\ref{lem:fw-check} (S.5), \ref{lem:fw-large}}}
        & \ref{lem:phi-left}, \ref{lem:phi-cert} (S.10)\\
    ${\geq}130$ & \ref{lem:facet-d8} & \ref{lem:gamma2-closed}
        & \multicolumn{2}{c}{\spanned{\ref{lem:fw-check} (S.5), \ref{lem:fw-large}}}
        & \ref{lem:phi-left}, \ref{lem:phi-right}\\
    \bottomrule
  \end{tabular*}}
  \caption{The structure of the proof. Solid arrows point from a result to
    a result or proof step that uses it; dashed ones, from the formal proof
    to what it proves. The table gives the lemmas of the written proof for each
    case and range of $d$, with the items of \cref{tab:items};
    \cref{lem:k01} covers $\abs Q\leq1$.}
  \label{fig:roadmap}
\end{figure}

\subsection{Formal proof}\label{ssec:formal-intro}

\Cref{thm:main}, with its equality case, and \cref{thm:local} have been
proved in the proof assistant Lean~4~\cite{deMouraUllrich2021}, with the
library Mathlib~\cite{Mathlib2020}. The formal proof is complete: its
statements of the two theorems depend only on Lean's three standard axioms,
and every step is proved. It follows the proof written here
(\cref{ssec:formal}), and it proves every inequality of \cref{tab:items}
used by the written proof via certificates that Lean's kernel checks or,
for part of \cref{lem:phi-cert}, by hand (\cref{ssec:low-dim}); so the
formal proof does not rely on the programs of the Supplement.

Lean statements of the two theorems, with all the definitions they use,
are reproduced in \cref{app:statement} from a short file that depends only
on Mathlib, and each is proved from the corresponding statement of the
formal proof. Granted Lean's kernel and the three axioms, whether these
statements say what \cref{thm:main,thm:local} say is the one judgment left
to a reader. A second kernel, nanoda~\cite{Nanoda}, developed independently
of Lean's, accepted a sample of $180$ of the modules. A Lean proof of the
case $d=24$ of \cref{thm:main}, derived from the formal proof, was built
from source and checked independently in the Palomar
registry~\cite{PalomarD24}. The formal proof is at \leanrepo, and its
certificate data at \certsrepo.

\subsection{Computations in the written proof}\label{ssec:computer-intro}

The proof written in this paper uses ten families of inequalities that are
established by certified computation, items S.1--S.6 and S.9--S.12,
numbered as in the Supplement. Each is established on an explicit bounded
family of parameters, separately for each $d$ in a finite range, and with a
certified positive margin. They are of three kinds. The first are
inequalities for explicit functions of at most three real variables, mostly
integrals over caps of the sphere (S.2--S.5 and S.10). The second are lower
bounds for a minimization over distribution functions, discretized on grids
of up to $9600$ by $38\,400$ points and solved exactly by dynamic
programming (S.6 and S.9). The third are branch-and-bound subdivisions of
boxes of configurations in dimensions five to seven (S.1, S.11 and S.12).
\Cref{sec:computer} states the items with their margins and describes the
methods. Items S.1--S.6, S.9 and S.10 are computed in interval or ball
arithmetic in multiple precision, or in binary64 arithmetic with directed
rounding under hypotheses stated in \cref{ssec:app-dp}. The programs that
compute them and their output are in the Supplement, which is available at
\supprepo; for each of these items a script checks the output files against
their recorded checksums and the programs that wrote them against the hashes
recorded in the output. Items S.11 and S.12 are checked by Lean's kernel, in
dyadic interval arithmetic, on certificate data (\cref{ssec:four-point}), and
a second program, written independently, certifies them again in ball
arithmetic. The Supplement also contains the source files of that program
and the records of its runs, and the items S.7 and S.8, which carry out a
second proof of \cref{lem:small} (\cref{app:second-small}).

\subsection{Organization}\label{ssec:organisation}

\Cref{fig:roadmap} shows the structure of the proof. \Cref{sec:cell} sets up the cells and proves the
identity~\eqref{eq:identity-intro}, the radial form of~\eqref{eq:Etheta}, and
the deduction of \cref{thm:main} from \cref{thm:local}. \Cref{sec:bounds}
proves the lower bounds for $\rhoi$, states the Key Proposition (\cref{prop:key}) and divides the
cells into the three cases; \cref{tab:notation} at its end collects the
notation. \Cref{sec:ball,sec:far,sec:keyprop,sec:levy} treat the cases,
\cref{sec:proof} assembles the proofs of \cref{thm:local,thm:main}, and
\cref{sec:computer} states the certified computations and describes their
methods. \Cref{ssec:formal} describes the formal proof and how it was
checked.
\Cref{sec:discussion} discusses the method, the dimensions three and four,
and the reach of the method.
The section after it, \hyperref[sec:ai]{Use of AI and status of the proof},
states how the paper and the formal proof were produced and what has been
checked.
\Cref{app:lemmas} proves the lemmas on which the certified inequalities of
\cref{sec:keyprop} rest. \Cref{app:five-from-four} proves \cref{lem:small},
the case of the Key Proposition with four vectors for $5\leq d\leq7$ and
with five for $d=5$, by inequalities for codes of four points, and
\cref{app:second-small} gives a second proof of it.
\Cref{app:statement} reproduces the Lean file that states
\cref{thm:main,thm:local}.

%% file: fig-triangle.tex
\begin{tikzpicture}[scale=1.35,line join=round]
  \coordinate (A) at (0,0);
  \coordinate (B) at (2,0);
  \coordinate (C) at (1,1.7320508);
  \coordinate (G) at (1,0.5773503);
  \coordinate (M12) at (1,0);
  \coordinate (M13) at (0.5,0.8660254);
  \coordinate (M23) at (1.5,0.8660254);
  \fill[gray!22] (0,-1) -- (1,-1) -- (M12) -- (G) -- (M13)
    -- ($(M13)+(150:1)$) -- ($(A)+(150:1)$)
    arc[start angle=150,end angle=270,radius=1] -- cycle;
  \foreach \P in {A,B,C} \draw[gray!60,densely dotted] (\P) circle (1);
  \draw[thick] (0,-1) -- (2,-1) arc[start angle=-90,end angle=30,radius=1]
    -- ($(C)+(30:1)$) arc[start angle=30,end angle=150,radius=1]
    -- ($(A)+(150:1)$) arc[start angle=150,end angle=270,radius=1] -- cycle;
  \draw (A) -- (B) -- (C) -- cycle;
  \draw[dashed] (G) -- ($(M12)+(0,-1.25)$);
  \draw[dashed] (G) -- ($(M13)+(150:1.25)$);
  \draw[dashed] (G) -- ($(M23)+(30:1.25)$);
  \draw[densely dotted] (A) -- (0,-1);
  \draw[densely dotted] (A) -- ($(A)+(150:1)$);
  \draw (A) ++(150:0.3) arc[start angle=150,end angle=270,radius=0.3];
  \node[font=\footnotesize] at ($(A)+(210:0.62)$) {$\tfrac{2\pi}{3}$};
  \node[font=\footnotesize] at ($(A)+(210:1.25)$) {$N_1$};
  \foreach \P in {A,B,C} \fill (\P) circle (0.03);
  \node[above right=-1pt] at (A) {$c_1$};
  \node[below right=-1pt] at (B) {$c_2$};
  \node[above=1pt] at (C) {$c_3$};
  \node at (0.62,0.3) {$D_1$};
  \node[right] at ($(M12)+(0,-1.2)$) {\small $H_1\mid H_2$};
\end{tikzpicture}

%% file: fig-cases.tex
\begin{tikzpicture}[
    box/.style={draw,rounded corners=2pt,align=center,font=\small,inner sep=4pt},
    arr/.style={-{Stealth[length=2mm]}},
    lab/.style={font=\footnotesize,inner sep=2pt,fill=white}]
  \node[box] (root) at (0,0) {the cell $\Di$, $n\geq2$};
  \node[box] (large) at (-3.8,-1.7) {large inscribed ball\\ (\cref{sec:ball})};
  \node[box] (small) at (2.4,-1.7) {small inscribed ball};
  \node[box,text width=5.4cm] (kp) at (-0.9,-4.2)
    {delete far neighbors (\cref{sec:far});\\
     \textbf{Key Proposition} (\cref{sec:keyprop})};
  \node[box,text width=2.9cm] (levy) at (4.4,-4.2)
    {isoperimetric inequality on the sphere (\cref{sec:levy})};
  \draw[arr] (root) -- node[lab,above left] {$\hi\geq\taud$} (large);
  \draw[arr] (root) -- node[lab,above right] {$\hi<\taud$} (small);
  \draw[arr] (small) -- node[lab,left=4pt] {$k_i\leq\mstar-1$} (kp);
  \draw[arr] (small) -- node[lab,right=4pt] {$k_i\geq\mstar$} (levy);
\end{tikzpicture}

%% file: fig-roadmap.tex
\begin{tikzpicture}[
    box/.style={draw,rounded corners=2pt,align=center,
      font=\footnotesize\hyphenpenalty 10000\relax,inner sep=3pt},
    case/.style={box,anchor=north,minimum width=3.9cm},
    arr/.style={-{Stealth[length=2mm]}},
    lab/.style={font=\scriptsize,inner sep=1.5pt,align=center}]
  \def\rowgap{0.47cm}\def\armgap{0.655cm}\def\bargap{0.55cm}
  \node[box,anchor=north] (main) at (0,0)
    {\textbf{Main Theorem} (\cref{thm:main}): for $d\geq5$,
     $\vol(\conv\Cset+\Ball^d)\geq2(n-1)\kappa_{d-1}+\kappa_d$,\\
     with equality if and only if $\Cset$ is a sausage};
  \coordinate (rowB) at ($(main.south)+(0,-\rowgap)$);
  \node[box,anchor=north] (sum) at (-3.4,0 |- rowB)
    {\textbf{Inequality: the margins add up}\\ \textbf{exactly to the excess}\\[2pt]
     $\vol(\conv\Cset+\Ball^d)-\bigl[2(n-1)\kappa_{d-1}+\kappa_d\bigr]$\\
     $=\kappa_{d-1}\sum_i\mui$, as $\sum_i\thi=1$\\
     (\cref{prop:identity}); so $\mui\geq0$ for all $i$\\
     gives the inequality};
  \node[box,anchor=north] (eq) at (2.75,0 |- rowB)
    {\textbf{Equality only for the sausage}\\[2pt]
     collinear centers: \cref{lem:collinear};\\
     otherwise, as $\sum_i\thi=1$, some vertex\\
     has at least two facet neighbors\\
     (\cref{lem:neighbours}), so $\mui>0$ there\\
     by \cref{thm:local}; the inequality is strict};
  \path let \p1=(sum.south), \p2=(eq.south), \n1={min(\y1,\y2)} in
    coordinate (rowC) at (0,\n1-\rowgap);
  \node[box,anchor=north] (local) at (-3.05,0 |- rowC)
    {\textbf{Local inequality} (\cref{thm:local})\\[2pt]
     every cell has margin $\mui\geq0$, and $\mui>0$\\
     if $c_i$ is a vertex of $\conv\Cset$ whose Voronoi\\
     cell has at least two facets: there case (I)\\
     cannot occur, and (II) and (III) are strict};
  \node[box,double,double distance=1.2pt,outer sep=1pt,inner ysep=5pt,anchor=north] (formal) at (3.35,0 |- rowC)
    {\textbf{Lean 4: complete formal proof,}\\
     \textbf{certificates checked by the kernel}\\[2pt]
     \cref{thm:main,thm:local} from Lean's\\
     three axioms, independent of the\\
     Supplement; it follows the\\
     written proof (\cref{ssec:formal})};
  \path let \p1=(local.south), \p2=(formal.south), \n1={min(\y1,\y2)} in
    coordinate (rowD) at (0,\n1-\armgap-\bargap);
  \node[case] (II) at (0,0 |- rowD)
    {\textbf{Small inscribed ball,}\\ \textbf{few near neighbors}\\
     (II) $\hi<\taud$, $k_i<\mstar$\\[2pt]
     $\mui\geq\Mfun(Q)\geq0$, $Q$ the near\\ neighbors, far ones removed\\
     (\cref{cor:far}; \cref{lem:admissible})};
  \node[case,anchor=north east] (I) at ($(II.north west)+(-0.3,0)$)
    {\textbf{\vphantom{Small inscribed ball,}Large inscribed ball}\\
     \textbf{\vphantom{few near neighbors}}\\[-1.4pt]
     (I) $\hi\geq\taud$\\[2pt]
     \cref{thm:ball}: $\mui\geq0$,\\ by a facet decomposition;\\
     never at a vertex};
  \node[case,anchor=north west] (III) at ($(II.north east)+(0.3,0)$)
    {\textbf{Small inscribed ball,}\\ \textbf{many near neighbors}\\
     (III) $\hi<\taud$, $k_i\geq\mstar$\\[2pt]
     \cref{thm:many}: $\mui>0$,\\ by an isoperimetric\\ comparison};
  \coordinate (join) at ($(rowD)+(0,\bargap)$);
  \path let \p1=(I.south), \p2=(II.south), \p3=(III.south),
    \n1={min(\y1,\y2,\y3)} in coordinate (kptop) at (0,\n1-\rowgap);
  \node[box,anchor=north,inner sep=4pt,text width=12.25cm,align=flush center]
    (kp) at (kptop)
    {\textbf{Key Proposition: few near neighbors give a non-negative bound}\\[2pt]
     (\cref{prop:key}) $\Mfun(Q)\geq0$ for admissible lists $Q$ of at most
     $\mstar-1$ near neighbors,\\ with equality if and only if
     $Q=\varnothing$, $\{y\}$ or $\{y,-y\}$ with $\norm y=2$, the cells of a
     sausage.\\
     Methods (\cref{sec:keyprop}): explicit functions of the angles; dynamic
     programming over the nearest-angle distribution; branch-and-bound;
     for $d\geq42$, $\abs Q\geq3$, one explicit integral};
  \draw[arr] (sum.north -| -2.0,0) -- (main.south -| -2.0,0);
  \draw[arr] (eq.north -| 2.0,0) -- (main.south -| 2.0,0);
  \draw[arr] (sum.east |- eq.west) -- (eq.west);
  \draw[arr] (local.north -| sum.south) -- (sum.south);
  \draw[arr] ($(local.north east)+(-0.3,0)$) -- ($(eq.south west)+(0.7,0)$);
  \draw[arr,dashed] (formal.west) -- (formal.west -| local.east);
  \draw[arr,dashed] (formal.north -| 5.75,0) -- (main.south -| 5.75,0);
  \draw (I.north) -- (I.north |- join) -- (III.north |- join) -- (III.north);
  \draw (II.north) -- (II.north |- join);
  \draw[arr] (join -| local.south) -- (local.south);
  \node[lab,anchor=south west] at ($(join -| local.south)+(0.06,0.03)$)
    {three cases\\ (\cref{prop:cases})};
  \draw[arr] (kp.north -| II.south) -- (II.south);
\end{tikzpicture}

%% file: sec2-cell.tex
\section{Cells, margins and the reduction to one cell}\label{sec:cell}

\subsection{Definitions}\label{ssec:definitions}

Throughout, $\om$ is the rotation-invariant probability measure on $\Sph$.
For a closed cone $N\subseteq\R^d$ we write $\om(N)$ for
$\om(N\cap\Sph)$. We use
\[
  \Kd=\frac{\kappa_d}{\kappa_{d-1}},\qquad \Td=\frac{2}{\Kd},\qquad
  \taud=\Td^{1/d};
\]
for instance $K_5=\frac{16}{15}$, $T_5=\frac{15}{8}$ and $1.1339<\tau_5<1.1340$.
Since $\Kd<2$ for $d\geq 2$, the coefficient $2-\Kd$ below is positive.

\begin{definition}\label{def:cell}
  Let $\Cset=\{c_1,\dots,c_n\}\subset\R^d$, $n\geq1$, with
  $\norm{c_i-c_j}\geq 2$ for $i\neq j$. Fix $i$.
  \begin{enumerate}
    \item The \emph{Voronoi cell} of $c_i$ is
      $\Hi=\{x\in\R^d:\norm{x-c_i}\leq\norm{x-c_j}\text{ for all } j\}$, and
      its truncation $\Di=\Hi\cap(\conv\Cset+\Ball^d)$ is the \emph{cell}
      of $c_i$. Throughout, ``cell'' means $\Di$, and $\Hi$ is always called
      the Voronoi cell.
    \item For $j\neq i$ put $y_j=c_j-c_i$ and
      $P_j=\{x:\norm{x-c_i}\leq\norm{x-c_j}\}
      =\{x:\ip{x-c_i}{y_j}\leq\frac12\norm{y_j}^2\}$, so that
      $\Hi=\bigcap_{j\neq i}P_j$. The center $c_j$ is a \emph{facet
      neighbor} of $c_i$ if $\Hi\cap\partial P_j$ has dimension $d-1$, that
      is, if the bisector of $c_i$ and $c_j$ carries a facet of $\Hi$. We
      write $\Yi$ for the set of vectors $y_j$ of facet neighbors and
      $m_i=\abs{\Yi}$.
    \item The \emph{normal cone} of $\conv\Cset$ at $c_i$ is
      $\Ni=\{u\in\R^d:\ip{u}{c_j-c_i}\leq0\text{ for all } j\}$, and
      $\thi=\om(\Ni)$.
    \item $\vi=\vol(\Di)/\kappa_{d-1}$, and the \emph{margin} of $c_i$ is
      \[
        \mui=(2-\Kd)\,\thi+\vi-2 .
      \]
  \end{enumerate}
\end{definition}

For $n=1$ we have $H_1=\R^d$, $D_1=c_1+\Ball^d$, $N_1=\R^d$, $\theta_1=1$
and $\mu_1=0$. For $j\neq i$ the ball $c_i+\Ball^d$ lies in $P_j$: if
$\norm{x-c_i}\leq1$ then $\norm{x-c_j}\geq\norm{y_j}-1\geq1$. Hence
$c_i+\Ball^d\subseteq\Hi$.

\begin{lemma}[facet neighbors]\label{lem:neighbours}
  Let $n\geq2$ and fix $i$.
  \begin{enumerate}
    \item\label{it:cl-rep} $\Hi=\bigcap_{y\in\Yi}\{x:\ip{x-c_i}{y}\leq\frac12\norm{y}^2\}$,
      and $m_i\geq1$. Distinct facet neighbors have distinct directions
      $y/\norm{y}$.
    \item\label{it:cl-cone} $\Ni=\{u:\ip{u}{y}\leq0\text{ for all } y\in\Yi\}$.
    \item\label{it:cl-vertex} $\thi>0$ if and only if $c_i$ is a vertex of $\conv\Cset$.
    \item\label{it:cl-half} $\thi\leq\frac12$, with equality if and only if $m_i=1$.
    \item\label{it:cl-ray} If $m_i=1$ and $\Yi=\{y\}$, then $\Cset\subset c_i+\R_{\geq0}\,y$.
  \end{enumerate}
\end{lemma}

\begin{proof}
  Translate so that $c_i=0$. For $u\in\Sph$ let
  $r_j(u)=\norm{y_j}^2/(2\ip{u}{y_j})$ if $\ip{u}{y_j}>0$ and
  $r_j(u)=\infty$ otherwise, so that the radial function of $P_j$ is $r_j$
  and that of $\Hi$ is $r(u)=\min_{j\neq i}r_j(u)$. Each $r_j$ is
  continuous as a map to $(0,\infty]$, and so is $r$.

  \ref{it:cl-rep} Let $Q$ be the intersection of the half-spaces $P_j$ over
  the facet neighbors, so $Q\supseteq\Hi$. For $j\neq l$ the vectors
  $y_j/\norm{y_j}^2$ and $y_l/\norm{y_l}^2$ differ, so the set of $u$ with
  $r_j(u)=r_l(u)<\infty$ lies in a hyperplane. Hence for $\om$-almost
  every $u$ with $r(u)<\infty$ the minimum defining $r(u)$ is attained by
  one index $j(u)$ only. The point $r(u)u$ then lies on $\partial P_{j(u)}$
  and in the interior of every other $P_l$, so a neighborhood of $r(u)u$
  in $\partial P_{j(u)}$ lies in $\Hi$, and $c_{j(u)}$ is a facet neighbor.
  It follows that the radial function of $Q$ equals $r$ almost everywhere.
  If $x\in Q\setminus\Hi$, put $u_0=x/\norm{x}$. Then $Q$ contains
  $\conv(\{x\}\cup\Ball^d)$, so the radial function of $Q$ is at least
  $\norm{x}-\varepsilon$ on a neighborhood of $u_0$ for every $\varepsilon>0$, while
  $r(u_0)<\norm{x}$ and $r$ is continuous, so $r<\norm{x}-\varepsilon$ on a
  neighborhood of $u_0$ for small $\varepsilon$. This contradicts equality almost
  everywhere, so $Q=\Hi$. Since $\Hi\neq\R^d$ (it lies in $P_j$ for any
  $j\neq i$), $m_i\geq1$. If two facet neighbors had the same direction
  $e$, say $y_j=a e$ and $y_l=b e$ with $a<b$, then
  $\Hi\subseteq P_j=\{\ip{x}{e}\leq a/2\}$ would not meet
  $\partial P_l=\{\ip{x}{e}=b/2\}$.

  \ref{it:cl-cone} The inclusion $\subseteq$ is clear. Let $\ip{u}{y}\leq0$ for
  all $y\in\Yi$. By~\ref{it:cl-rep} the ray $\R_{\geq0}u$ lies in $\Hi$, so
  $t\ip{u}{y_j}\leq\frac12\norm{y_j}^2$ for all $t\geq0$ and all $j$, which
  forces $\ip{u}{y_j}\leq0$.

  \ref{it:cl-vertex} If $0$ is a vertex of $\conv\Cset$, some $u$ satisfies
  $\ip{u}{y_j}<0$ for all $j$, and a neighborhood of $u$ lies in $\Ni$.
  Otherwise $0=\sum_{j\neq i}\lambda_jy_j$ with $\lambda_j\geq0$ and
  $\sum\lambda_j=1$. For $u\in\Ni$ the terms $\lambda_j\ip{u}{y_j}$ are
  $\leq0$ and sum to $0$, so $\ip{u}{y_j}=0$ for any $j$ with
  $\lambda_j>0$. Then $\Ni$ lies in a hyperplane and $\thi=0$.

  \ref{it:cl-half} Any $y\in\Yi$ gives $\Ni\subseteq\{\ip{u}{y}\leq0\}$, so
  $\thi\leq\frac12$. If $m_i=1$, \ref{it:cl-cone} gives equality. If
  $y,y'\in\Yi$ are distinct, their directions $e\neq e'$ are distinct by
  \ref{it:cl-rep}, and $u=e'-e$ satisfies $\ip{u}{e}<0<\ip{u}{e'}$. So the
  open set $\{\ip{u}{y}<0<\ip{u}{y'}\}$ is non-empty. It lies in the
  hemisphere $\{\ip{u}{y}\leq0\}$ and is disjoint from $\Ni$, so
  $\thi<\frac12$.

  \ref{it:cl-ray} By~\ref{it:cl-rep}, $\Hi$ is the half-space
  $\{\ip{x}{e}\leq\frac12\norm{y}\}$ with $e=y/\norm{y}$. For every
  $j\neq i$ this half-space lies in $P_j$, a half-space with outward normal
  $y_j/\norm{y_j}$. A half-space contains another half-space only if their
  outward unit normals coincide, so $y_j/\norm{y_j}=e$ for every $j$.
\end{proof}

\subsection{The identity}\label{ssec:identity}

\begin{proposition}[cell identity]\label{prop:identity}
  Let $\Cset$ be as in \cref{def:cell}. Then
  \begin{equation}\label{eq:theta-sum}
    \sum_{i=1}^n\thi=1
    \qquad\text{and}\qquad
    \sum_{i=1}^n\vol(\Di)=\vol(\conv\Cset+\Ball^d),
  \end{equation}
  and therefore
  \begin{equation}\label{eq:identity}
    \vol(\conv\Cset+\Ball^d)-\bigl[2(n-1)\kappa_{d-1}+\kappa_d\bigr]
    =\kappa_{d-1}\sum_{i=1}^n\mui .
  \end{equation}
\end{proposition}

\begin{proof}
  If $u\in\Sph$ is such that the linear functional $\ip{u}{\cdot}$ attains
  its maximum over $\Cset$ at one point $c_i$ only, then $u\in\Ni$ and
  $u\notin N_j$ for $j\neq i$. The remaining $u$ lie in the finitely many
  hyperplanes $(c_j-c_l)^\perp$, $j\neq l$, which have measure zero. So the
  cones $\Ni$ cover $\Sph$ and overlap in a null set, which is the first
  identity. The cells $\Hi$ cover $\R^d$, and two of them meet only in a
  bisector hyperplane; intersecting with $\conv\Cset+\Ball^d$ gives the
  second. Summing the definition of $\mui$ and using both,
  \[
    \kappa_{d-1}\sum_i\mui=(2-\Kd)\kappa_{d-1}+\vol(\conv\Cset+\Ball^d)-2n\kappa_{d-1},
  \]
  and $(2-\Kd)\kappa_{d-1}-2n\kappa_{d-1}=-\bigl[2(n-1)\kappa_{d-1}+\kappa_d\bigr]$.
  The proof uses only that the points of $\Cset$ are distinct.
\end{proof}

\begin{corollary}\label{cor:reduction}
  Let $\Cset$ be the center set of a packing of unit balls in $\R^d$. If
  $\mui\geq0$ for every $i$, then~\eqref{eq:SC} holds for $\Cset$, with
  equality if and only if $\mui=0$ for every $i$.
\end{corollary}

\begin{proof}
  Immediate from~\eqref{eq:identity}.
\end{proof}

Among inequalities of the form $\vi\geq2-b\,\thi$, the weight $b=2-\Kd$ is the
only one that works. Suppose such an
inequality is to imply~\eqref{eq:SC} by
summation and is to hold at the sausage. Summation and~\eqref{eq:theta-sum}
give $\sum_i\vi\geq2n-b$, which is~\eqref{eq:SC} exactly when
$b\leq2-\Kd$. An end cell of a sausage has $\thi=\frac12$ and
$\vi=1+\Kd/2$ (\cref{lem:collinear}), so it satisfies the inequality only
if $b\geq2-\Kd$.

\subsection{The radial form}\label{ssec:radial}

\begin{proposition}[radial form]\label{prop:radial}
  Let $n\geq2$, fix $i$, and translate so that $c_i=0$.
  \begin{enumerate}
    \item\label{it:rad-body} $\Di$ is compact and convex and contains $\Ball^d$. Its radial
      function $\rhoi(u)=\max\{t\geq0:tu\in\Di\}$, $u\in\Sph$, satisfies
      $\rhoi\geq1$, and $\rhoi(u)=1$ for $u\in\Ni$. If $u\notin\Ni$, then
      $\rhoi(u)>1$ unless $u=y_j/2$ for some $j$ with $\norm{y_j}=2$, which
      excludes finitely many directions.
    \item\label{it:rad-vol} $\vi=\Kd\int_{\Sph}\rhoi^d\dd\om$.
    \item\label{it:rad-forms} With $\thi\leq\frac12$ from \cref{lem:neighbours},
      \begin{align}
        \mui&=\Kd\Bigl(\int_{\Sph}\rhoi^d\dd\om-\Td\Bigr)+(2-\Kd)\,\thi
        \label{eq:radial-1}\\
        &=\Kd\int_{\Sph\setminus\Ni}\rhoi^d\dd\om-2(1-\thi)
        \label{eq:radial-2}\\
        &=(1-\thi)\,\Kd\Bigl(\frac{1}{1-\thi}\int_{\Sph\setminus\Ni}\rhoi^d\dd\om-\Td\Bigr).
        \label{eq:radial-3}
      \end{align}
  \end{enumerate}
  In particular $\mui\geq0$ if and only if the mean of $\rhoi^d$ over
  $\Sph\setminus\Ni$ is at least $\Td$.
\end{proposition}

\begin{proof}
  \ref{it:rad-body} $\Di$ is an intersection of convex sets and lies in the
  compact set $\conv\Cset+\Ball^d$. It contains $\Ball^d$, because
  $\Ball^d\subseteq\Hi$ and $0\in\conv\Cset$. The radial function of $\Di$
  is the minimum of those of $\Hi$ and of $\conv\Cset+\Ball^d$, and both are
  at least $1$.

  Let $u\in\Ni\cap\Sph$. Every $x\in\conv\Cset$ satisfies $\ip{u}{x}\leq0$,
  so $\norm{tu-x}\geq\ip{u}{tu-x}\geq t$ for $t\geq0$. Hence $tu\notin\conv\Cset+\Ball^d$ for
  $t>1$, and $\rhoi(u)=1$.

  Let $u\in\Sph\setminus\Ni$, and choose $j$ with $\ip{u}{y_j}>0$. For small
  $s>0$, $\norm{u-sy_j}^2=1-2s\ip{u}{y_j}+s^2\norm{y_j}^2<1$, so $u$ has
  distance less than $1$ from $\conv\Cset$. By continuity $tu\in\conv\Cset+\Ball^d$
  for some $t>1$. The radial function of $\Hi$ at $u$ is
  $\min_l\norm{y_l}^2/(2\ip{u}{y_l})$ over the $l$ with $\ip{u}{y_l}>0$. By
  the Cauchy--Schwarz inequality each term is at least
  $\frac12\norm{y_l}\geq1$, with equality only if $\norm{y_l}=2$ and
  $u=y_l/2$.

  \ref{it:rad-vol} In polar coordinates,
  $\vol(\Di)=\int_{\Sph}\int_0^{\rhoi(u)}r^{d-1}\dd r\dd\sigma(u)$ with
  $\sigma$ the surface measure, $\sigma(\Sph)=d\kappa_d$. So
  $\vol(\Di)=\kappa_d\int\rhoi^d\dd\om$; divide by $\kappa_{d-1}$.

  \ref{it:rad-forms} By~\ref{it:rad-vol} and $2=\Kd\Td$,
  $\mui=(2-\Kd)\thi+\Kd\int\rhoi^d\dd\om-\Kd\Td$, which
  is~\eqref{eq:radial-1}. Since $\rhoi=1$ on $\Ni$,
  $\int\rhoi^d\dd\om=\thi+\int_{\Sph\setminus\Ni}\rhoi^d\dd\om$, and
  substituting gives~\eqref{eq:radial-2}; \eqref{eq:radial-3} is a
  rearrangement, valid since $\thi<1$.
\end{proof}

\subsection{Constants}\label{ssec:constants}

For $d\geq2$ put
\[
  Z_d=\int_0^\pi\sin^{d-2}x\dd x ,
\]
so that $\sin^{d-2}r\dd r/Z_d$ is the distribution of the angle between a
uniformly random point of $\Sph$ and a fixed point. Let $C_d(r)$ be the
$\om$-measure of a closed spherical cap of angular radius $r$ in $\Sph$, with
$C_d(r)=0$ for $r\leq0$ and $C_d(r)=1$ for $r\geq\pi$. It is continuous and
strictly increasing on $[0,\pi]$, $C_d(\pi-r)=1-C_d(r)$, and $C_d$ is
absolutely continuous with
\[
  C_d'(r)=\frac{\sin^{d-2}r}{Z_d}\qquad(0<r<\pi).
\]
With $d-1$ in place of $d$, $C_{d-1}$ is the normalized measure of a cap in $S^{d-2}$.

For a closed set $A\subseteq\Sph$ and $t\geq0$ let
$A_t=\{u:\operatorname{dist}(u,A)\leq t\}$, in the geodesic distance. We use
the isoperimetric inequality on the sphere of L\'evy~\cite{Levy1951} and
Schmidt~\cite[\S1, (5)]{Schmidt1948}, in the form of~\cite[Theorem~2.1]{FLM1977},
whose proof is given in~\cite[Section~8]{FLM1977}: if $A$ is non-empty and
$\om(A)=C_d(r)$, then
\begin{equation}\label{eq:isoperimetric}
  \om(A_t)\geq C_d(r+t)\qquad\text{for every }t\geq0.
\end{equation}

\begin{lemma}\label{lem:constants}
  The following hold for every $d\geq2$, unless stated otherwise.
  \begin{enumerate}
    \item\label{it:const-mono} $K_m=\sqrt\pi\,\Gamma(\frac{m+1}{2})/\Gamma(\frac{m}{2}+1)$
      is strictly decreasing in $m\geq1$, and $K_{m-1}K_m=2\pi/m$ for $m\geq2$.
    \item\label{it:const-Z} $\Kd=Z_{d+2}$, $Z_{d+2}=\frac{d-1}{d}Z_d$, and
      hence $Z_d=\frac{d}{d-1}\Kd$ and $\Td Z_d=\frac{2d}{d-1}$. Moreover
      $Z_{d-1}/Z_d\leq(d-1)/(d-2)$ for $d\geq3$.
    \item\label{it:const-K} $2\pi/(d+1)<\Kd^2<2\pi/d$; in particular
      $\Td^2<2(d+1)/\pi$.
    \item\label{it:const-K4} $(d+2)\Kd>4$, and for $d\geq3$,
      $\Kd\leq2(d-1)/d$.
    \item\label{it:const-tau} For $d\geq5$, $\taud\leq\tau_5<1.134$ and
      $\taud^2<1.2859<\frac43$.
  \end{enumerate}
\end{lemma}

\begin{proof}
  \ref{it:const-mono} The formula is $\kappa_m=\pi^{m/2}/\Gamma(\frac m2+1)$.
  Then
  $K_{m+1}/K_m=\Gamma(\frac{m}{2}+1)^2/\bigl(\Gamma(\frac{m+1}{2})\Gamma(\frac{m+3}{2})\bigr)<1$
  by the strict log-convexity of $\Gamma$, and
  $K_{m-1}K_m=\kappa_m/\kappa_{m-2}=2\pi/m$.
  \ref{it:const-Z} Substituting $s=\cos x$,
  \[
    \kappa_d/\kappa_{d-1}=\int_{-1}^1(1-s^2)^{(d-1)/2}\dd s=\int_0^\pi\sin^dx\dd x .
  \]
  Integration by parts gives $\int_0^\pi\sin^m=\frac{m-1}{m}\int_0^\pi\sin^{m-2}$
  for $m\geq2$. As $Z_d$ decreases in $d$,
  $Z_{d-1}/Z_d\leq Z_{d-1}/Z_{d+1}=(d-1)/(d-2)$.
  \ref{it:const-K} By \ref{it:const-mono},
  $\Kd^2<K_{d-1}\Kd=2\pi/d$ and
  $\Kd^2>\Kd K_{d+1}=2\pi/(d+1)$.
  \ref{it:const-K4} By \ref{it:const-K}, $\Kd\leq2(d-1)/d$ follows from
  $2\pi/d\leq4(d-1)^2/d^2$, that is $\pi d\leq2(d-1)^2$, which holds for
  $d\geq4$. At $d=3$ the inequality $\Kd\leq2(d-1)/d$ holds with equality,
  since $K_3=\frac43$ by \ref{it:const-mono}. The other inequality follows from
  $\Kd^2(d+2)^2>2\pi(d+2)^2/(d+1)\geq8\pi>16$, using $(d+2)^2\geq4(d+1)$.
  \ref{it:const-tau} By \ref{it:const-K}, $\taud<(2(d+1)/\pi)^{1/(2d)}$. The
  logarithm of the right side, $\ln(2(d+1)/\pi)/(2d)$, has derivative of the
  sign of $d/(d+1)-\ln(2(d+1)/\pi)$, which is negative for $d\geq4$. So for
  $d\geq6$, $\taud<(14/\pi)^{1/12}<1.1327<1.1339<\tau_5=(15/8)^{1/5}$,
  and $\tau_5^2<1.2859$.
\end{proof}

\subsection{Two examples}\label{ssec:examples}

\begin{lemma}[collinear centers]\label{lem:collinear}
  Let $n\geq2$ and $c_j=c_1+s_je$ with $e\in\Sph$ and
  $0=s_1<s_2<\dots<s_n$, where $s_{j+1}-s_j\geq2$. Then
  \[
    \vol(\conv\Cset+\Ball^d)=\kappa_d+s_n\kappa_{d-1}
    \;\geq\;2(n-1)\kappa_{d-1}+\kappa_d ,
  \]
  with equality if and only if $s_{j+1}-s_j=2$ for every $j$, that is, if
  and only if $\Cset$ is a sausage. The margins are
  \[
    \mu_1=\tfrac12 s_2-1,\qquad \mu_n=\tfrac12(s_n-s_{n-1})-1,
  \]
  and $\mu_j=\frac12(s_{j+1}-s_{j-1})-2$ for $1<j<n$.
  In particular every $\mu_j\geq0$, and every $\mu_j=0$ if and only if
  $\Cset$ is a sausage.
\end{lemma}

\begin{proof}
  $\conv\Cset+\Ball^d$ is a cylinder of length $s_n$ and cross-section
  $\Ball^{d-1}$ capped by two half-balls, which gives the volume, and
  $s_n=\sum_j(s_{j+1}-s_j)\geq2(n-1)$. For $1<j<n$ the Voronoi cell $H_j$
  is the slab
  $\{x:\frac12(s_{j-1}+s_j)\leq\ip{x-c_1}{e}\leq\frac12(s_j+s_{j+1})\}$, so
  $D_j$ is a cylinder of length $\frac12(s_{j+1}-s_{j-1})$ and
  $\theta_j=0$. The cell $H_1$ is the half-space
  $\{\ip{x-c_1}{e}\leq\frac12s_2\}$, so $D_1$ is a half-ball together with a
  cylinder of length $\frac12s_2$, and $N_1=\{\ip{u}{e}\leq0\}$ has
  $\theta_1=\frac12$. Thus
  $\mu_1=\frac12(2-\Kd)+\frac12\Kd+\frac12s_2-2=\frac12s_2-1$, and $c_n$ is
  symmetric.
\end{proof}

\begin{example}[the regular triangle]\label{ex:triangle}
  Let $d\geq2$ and let $\Cset=\{c_1,c_2,c_3\}$ be the vertices of a regular
  triangle of side $2$ in a $2$-plane $\Pi$ through the origin. With
  $\kappa_0=1$,
  \begin{equation}\label{eq:triangle}
    \vol(D_1)=\frac{1}{\sqrt3}\,\kappa_{d-2}+\kappa_{d-1}+\frac13\,\kappa_d,
    \qquad
    \mu_1=\frac{1}{\sqrt3\,K_{d-1}}-\frac13 ,
  \end{equation}
  and likewise for $c_2,c_3$. Hence $\mu_1>0$ for $d\geq3$ and $\mu_1<0$
  for $d=2$, while $\vol(D_1)<2\kappa_{d-1}$ exactly for $d\leq11$.

  \emph{Proof.} Let $P=\conv\Cset$ and let $p$ be the nearest-point map onto
  $P$. Then $\conv\Cset+\Ball^d=\{x:\norm{x-p(x)}\leq1\}$, and the fiber of
  $p$ over $q\in P$ is $q+N(P,q)$, where $N(P,q)$ is the normal cone of $P$
  at $q$. For $q$ in the relative interior of $P$ the normal cone is
  $\Pi^\perp$. For $q$ in the relative interior of an edge with outward
  normal $\nu\in\Pi$ it is $\Pi^\perp+\R_{\geq0}\nu$. At a vertex it is the
  product of a planar wedge of angle $\pi-\pi/3=2\pi/3$ with $\Pi^\perp$.
  Every bisector of two points of $\Cset$ is invariant under translation
  by $\Pi^\perp$, since its normal lies in $\Pi$, so a
  point belongs to $H_1$ if and only if its orthogonal projection to $\Pi$
  does. A direct check in $\Pi$ shows that, up to sets of measure zero, the
  fiber over $q$ lies in $H_1$ exactly when $q\in H_1$. This is clear for the
  vertex $c_1$, since $\ip{u}{c_j-c_1}\leq0$ implies
  $\norm{c_1+u-c_j}\geq\norm{u}$. For a point $q$ on the half-edge from $c_1$
  to the midpoint of $[c_1,c_2]$, the fiber stays on the side of $c_1$ of
  the bisector of $c_1,c_2$, because that bisector is parallel to $\nu$.
  Along the fiber $x=q+t\nu+z$ ($t\geq0$, $z\in\Pi^\perp$) the difference
  $\norm{x-c_3}^2-\norm{x-c_1}^2=\norm{q-c_3}^2-\norm{q-c_1}^2+2t\ip{\nu}{c_1-c_3}$
  is positive at $t=0$ and increasing in $t$, since $\nu$ points away from $c_3$. Hence $D_1$ is the union of three parts. The
  first lies over the kite $P\cap H_1$, which has area $\frac13\cdot\sqrt3$, and has
  volume $\frac{1}{\sqrt3}\kappa_{d-2}$. The second lies over the two
  half-edges at $c_1$, of length $1$ each, and has volume
  $2\cdot\frac12\kappa_{d-1}$. The third is $c_1+(N(P,c_1)\cap\Ball^d)$, of
  volume $\om(N(P,c_1))\,\kappa_d$. The projection of a uniformly random
  point of $\Sph$ to $\Pi$ has a rotation-invariant direction, so
  $\theta_1=\om(N(P,c_1))=(2\pi/3)/(2\pi)=\frac13$. This
  proves the formula for $\vol(D_1)$. Since
  $\kappa_{d-2}/\kappa_{d-1}=1/K_{d-1}$, it gives
  $\mu_1=\frac13(2-\Kd)+\frac{1}{\sqrt3K_{d-1}}+1+\frac13\Kd-2$, which
  is~\eqref{eq:triangle}.

  For the signs, recall that $K_m$ is strictly decreasing in $m$
  (\cref{lem:constants}\ref{it:const-mono}). Since $K_1=2>\sqrt3>\pi/2=K_2$,
  $\mu_1$ is negative for $d=2$ and positive for $d\geq3$. Next,
  $K_{d-1}\Kd=2\pi/d$, so
  \[
    \frac{\vol(D_1)}{\kappa_{d-1}}-2=\Kd\Bigl(\frac{d}{2\sqrt3\,\pi}+\frac13\Bigr)-1 .
  \]
  Direct evaluation shows that this is negative for $2\leq d\leq11$ and
  positive for $d=12$. For $d\geq13$, monotonicity gives
  $\Kd^2>\Kd K_{d+1}=2\pi/(d+1)$. The function
  $\sqrt{2\pi/(d+1)}\,\bigl(d/(2\sqrt3\,\pi)+\frac13\bigr)$ is increasing for
  $d\geq2$ and exceeds $1$ at $d=13$, so the quantity is positive for
  every $d\geq13$.
  \qed
\end{example}

\subsection{From the local inequality to the Main Theorem}\label{ssec:deduction}

\begin{proof}[Proof of \cref{thm:main}, assuming \cref{thm:local}]
  Let $\Cset$ be the center set of a packing of $n$ unit balls in $\R^d$.
  If $n=1$, $\Cset$ is a sausage and equality holds
  by~\eqref{eq:sausage-volume}. If $n\geq2$ and $\Cset$ lies on a line, then,
  numbered along the line, consecutive centers are at distance at least $2$,
  and \cref{lem:collinear} gives~\eqref{eq:SC}, with equality if and only if
  $\Cset$ is a sausage. Let now $\Cset$ not lie on a line. By
  \cref{thm:local} every $\mui$ is non-negative, so \cref{cor:reduction}
  gives~\eqref{eq:SC}. As $\Cset$ is not a sausage, it remains to show that
  the inequality is strict. By~\eqref{eq:theta-sum} some $\thi$ is positive, so $c_i$ is a
  vertex of $\conv\Cset$ by \cref{lem:neighbours}\ref{it:cl-vertex}. If
  $m_i\leq1$, then $m_i=1$ by \cref{lem:neighbours}\ref{it:cl-rep}, and
  $\Cset$ lies on a ray from $c_i$ by \cref{lem:neighbours}\ref{it:cl-ray},
  which is excluded. So $m_i\geq2$. The facets of $\Hi$ correspond to its
  facet neighbors, so the second statement of \cref{thm:local} gives $\mui>0$,
  and~\eqref{eq:SC} is strict by \cref{cor:reduction}.
\end{proof}

%% file: sec3-bounds.tex
\section{Lower bounds for the radial function, and three cases}\label{sec:bounds}

Throughout \cref{sec:bounds,sec:ball,sec:far,sec:keyprop,sec:levy} we fix
a packing $\Cset$ with $n\geq2$ and an index $i$, and translate so that
$c_i=0$. The other centers are then the vectors $y_j=c_j$. For $y\neq0$ we
write $\hat y=y/\norm{y}$, and for $u\in\Sph$ we write $\alpha_y(u)\in[0,\pi]$
for the angle between $u$ and $y$. We write $\rho_H$ and $\rho_P$ for the
radial functions about $0$ of $\Hi$ and of $\conv\Cset+\Ball^d$, so that
$\rhoi=\min\{\rho_H,\rho_P\}$.

\subsection{Near and far neighbors}\label{ssec:near}

\begin{definition}\label{def:near}
  A facet neighbor $y\in\Yi$ is \emph{near} if $\norm{y}<2\sqrt2$ and
  \emph{far} otherwise. We write $\Ynear$ and $\Yfar$ for the sets of near and
  far facet neighbors, $k_i=\abs{\Ynear}$, and
  $\Ei=\{\hat y:y\in\Ynear\}$. We put
  \[
    \Lmin=\min_{y\in\Yi}\norm{y},\qquad
    \zetai=\min_{u\in\Sph}\max_{y\in\Yi}\ip{u}{\hat y},\qquad
    \hi=1+\Lmin\,\zetai .
  \]
\end{definition}

If $k_i\geq1$ then $\Lmin<2\sqrt2$, and $\Lmin$ is attained at a near
neighbor. We write $\gz=\arccos\frac34=41.4096\ldots^\circ$.

\begin{lemma}\label{lem:near}
  \begin{enumerate}
    \item\label{it:near-facet} Every center $y$ with $\norm{y}<2\sqrt2$ is a
      facet neighbor of $0$.
    \item\label{it:near-sep} If $y\neq y'$ are vectors with
      $\norm{y-y'}\geq2$ and norms in $[2,2\sqrt2]$, for instance two
      centers, then
      \[
        \cos\angle(y,y')\leq\frac{\norm{y}^2+\norm{y'}^2-4}{2\norm{y}\norm{y'}}\leq\frac34 ,
      \]
      and the second inequality is strict unless $\norm{y}=\norm{y'}=2\sqrt2$.
      In particular the points of $\Ei$ are pairwise at angle greater than
      $\gz$.
  \end{enumerate}
\end{lemma}

\begin{proof}
  \ref{it:near-facet} Let $z\neq y$ be another center. Since
  $\norm{z-y}^2\geq4$, $\norm{z}^2\geq4$ and $\norm{y}^2<8$,
  \[
    2\bigl(\norm{z}^2-\ip{y}{z}\bigr)=\norm{z-y}^2+\norm{z}^2-\norm{y}^2\geq8-\norm{y}^2>0 ,
  \]
  so $\ip{y/2}{z}\leq\frac12\norm{z}^2-\frac14(8-\norm{y}^2)<\frac12\norm{z}^2$:
  the point $y/2$ lies in the interior of $P_z$. There are finitely many
  such $z$, so a neighborhood of $y/2$ in the bisector
  $\partial P_y=\{x:\ip{x}{y}=\frac12\norm{y}^2\}$ lies in every $P_z$, hence
  in $\Hi$. So $\Hi\cap\partial P_y$ has dimension $d-1$, and $y$ is a facet
  neighbor.

  \ref{it:near-sep} The first inequality is $\norm{y-y'}^2\geq4$. Put
  $f(a,b)=(a^2+b^2-4)/(2ab)$ on $[2,2\sqrt2]^2$. Then
  $\partial f/\partial a=(a^2-b^2+4)/(2a^2b)$, which is positive except at
  the single point $(a,b)=(2,2\sqrt2)$, since $b^2\leq8\leq a^2+4$. By
  symmetry $f$ is strictly increasing in each variable, so
  $f(a,b)\leq f(2\sqrt2,2\sqrt2)=\frac34$, with equality only at that corner.
\end{proof}

\subsection{Three lower bounds}\label{ssec:bounds}

\begin{lemma}\label{lem:bounds}
  Let $u\in\Sph$.
  \begin{enumerate}
    \item\label{it:b-wall} \emph{Walls.}
      $\rho_H(u)=\min\{\norm{y}/(2\cos\alpha_y(u)):y\in\Yi,\ \alpha_y(u)<\pi/2\}$,
      with $\min\varnothing=\infty$. The same expression with $\Yi$
      replaced by any set of centers is an upper bound for $\rho_H(u)$.
    \item\label{it:b-capsule} \emph{Capsules.} For every center $y\neq0$ with
      $\alpha_y(u)<\pi/2$,
      $\rhoi(u)\geq\min\{\rho_H(u),\csc\alpha_y(u)\}$.
    \item\label{it:b-ball} \emph{Inscribed ball.} If $\zetai\geq0$, then
      $\hi\Ball^d\subseteq\conv\Cset+\Ball^d$, and so
      $\rhoi(u)\geq\min\{\rho_H(u),\hi\}$.
  \end{enumerate}
\end{lemma}

\begin{proof}
  \ref{it:b-wall} The radial function of the half-space
  $P_y=\{x:\ip{x}{y}\leq\frac12\norm{y}^2\}$ at $u$ is
  $\norm{y}/(2\cos\alpha_y(u))$ if $\alpha_y(u)<\pi/2$ and $\infty$
  otherwise. Apply \cref{lem:neighbours}\ref{it:cl-rep}, and note that
  $\Hi\subseteq P_y$ for every center $y\neq0$.

  \ref{it:b-capsule} Write $\alpha=\alpha_y(u)$ and let
  $0\leq t\leq\min\{\rho_H(u),\csc\alpha\}$. Then $tu\in\Hi$. By
  \ref{it:b-wall}, $t\leq\norm{y}/(2\cos\alpha)$, so the orthogonal
  projection $t\cos\alpha\,\hat y$ of $tu$ to the line through $y$ lies on the
  segment $[0,y]\subseteq\conv\Cset$, at distance $t\sin\alpha\leq1$ from
  $tu$. Hence $tu\in\conv\Cset+\Ball^d$.

  \ref{it:b-ball} For $u\in\Sph$ choose $y\in\Yi$ with
  $\ip{u}{\hat y}\geq\zetai\geq0$. Then $\ip{u}{y}\geq\Lmin\zetai$, so the
  support function of $\conv\Cset$ is at least $\Lmin\zetai$ in every
  direction. A convex body containing $0$ whose support function is at least
  $r$ everywhere contains $r\Ball^d$. Hence
  $\conv\Cset\supseteq\Lmin\zetai\Ball^d$ and
  $\conv\Cset+\Ball^d\supseteq\hi\Ball^d$.
\end{proof}

The three bounds are tight for the sausage: its cells are cut out of the
capsules of the neighbors by the walls.

\subsection{The near-neighbor functional}\label{ssec:functional}

For a finite set $E\subset\Sph$ and $u\in\Sph$ let $\alpha_E(u)$ be the angle
from $u$ to the nearest point of $E$, with $\alpha_\varnothing\equiv\pi$. Put
\[
  \theta(E)=\om\{u:\alpha_E(u)\geq\pi/2\},\qquad
  \zeta(E)=\min_{u\in\Sph}\max_{\eta\in E}\ip{u}{\eta},
\]
with $\zeta(\varnothing)=-1$. Thus $\arccos\zeta(E)$ is the largest radius of
an open spherical cap that contains no point of $E$, and $\zeta(E)\leq t$
holds if and only if some $u$ has $\alpha_E(u)\geq\arccos t$. For $L\geq2$
and $x\in[0,\pi]$ let
\[
  \wL(x)=
  \begin{cases}
    \min\bigl\{\tfrac L2\sec x,\ \csc x,\ \sqrt2\bigr\}^d, & 0\leq x<\pi/2,\\[2pt]
    1, & \pi/2\leq x\leq\pi,
  \end{cases}
\]
with $\csc0=\infty$, and
\begin{equation}\label{eq:Mfun}
  \Mfun(E,L)=\Kd\int_{\Sph}\wL\bigl(\alpha_E(u)\bigr)\dd\om(u)+(2-\Kd)\,\theta(E)-2 .
\end{equation}
Since $\frac L2\sec x\geq\sqrt2$ for $L\geq2\sqrt2$, $\wL=w_{2\sqrt2}$ for
$L\geq2\sqrt2$. For $E=\varnothing$, $\theta(E)=1$ and $\Mfun(\varnothing,L)=0$.

The functional $\Mfun(E,L)$ sees only the directions $E$ and one norm $L$.
For a list of vectors we also use the version in which every wall sits at
its own distance. Let $Q\subset\R^d$ be a finite set of vectors of norm at
least $2$, and write $\EQ=\{\hat y:y\in Q\}$ and $\LQ=\min_{y\in Q}\norm{y}$.
For $u\in\Sph$ put
\[
  W_Q(u)=\min\Bigl\{\frac{\norm{y}}{2\cos\alpha_y(u)}:y\in Q,\ \alpha_y(u)<\frac\pi2\Bigr\},
\]
with $\min\varnothing=\infty$, and let
\[
  w_Q(u)=
  \begin{cases}
    \min\bigl\{W_Q(u),\ \csc\alpha_{\EQ}(u),\ \sqrt2\bigr\}^d, & \alpha_{\EQ}(u)<\pi/2,\\
    1, & \alpha_{\EQ}(u)\geq\pi/2,
  \end{cases}
\]
and
\[
  \Mfun(Q)=\Kd\int_{\Sph}w_Q\dd\om+(2-\Kd)\,\theta(\EQ)-2 .
\]
For $Q=\varnothing$ this gives $\Mfun(\varnothing)=0$. If
$\alpha_{\EQ}(u)<\pi/2$, every $y\in Q$ with $\alpha_y(u)<\pi/2$ has
$\norm{y}\geq\LQ$ and $\alpha_y(u)\geq\alpha_{\EQ}(u)$, so
$W_Q(u)\geq\frac{\LQ}2\sec\alpha_{\EQ}(u)$. Hence
$w_Q\geq w_L(\alpha_{\EQ})$ pointwise for $2\leq L\leq\LQ$, and
\begin{equation}\label{eq:M-compare}
  \Mfun(Q)\geq\Mfun(\EQ,L)\qquad\text{for }2\leq L\leq\LQ .
\end{equation}

\begin{lemma}\label{lem:near-bound}
  For every $u\in\Sph$, $\rhoi(u)^d\geq w_{\Ynear}(u)$.
  If every facet neighbor of $0$ is near, then $\thi=\theta(\Ei)$ and
  $\mui\geq\Mfun(\Ynear)$.
\end{lemma}

\begin{proof}
  If $\alpha=\alpha_{\Ei}(u)\geq\pi/2$, use $\rhoi\geq1$
  (\cref{prop:radial}). Otherwise let $y\in\Ynear$ have $\alpha_y(u)=\alpha$.
  The wall of a near facet neighbor $y'$ with $\alpha_{y'}(u)<\pi/2$ is at
  distance $\norm{y'}/(2\cos\alpha_{y'}(u))$ along $u$, and the wall of a far
  one is at distance at least $\norm{y'}/2\geq\sqrt2$. By
  \cref{lem:bounds}\ref{it:b-wall},
  $\rho_H(u)\geq\min\{W_{\Ynear}(u),\sqrt2\}$, and by
  \cref{lem:bounds}\ref{it:b-capsule} applied to $y$,
  $\rhoi(u)\geq\min\{W_{\Ynear}(u),\sqrt2,\csc\alpha\}$.

  If every facet neighbor is near, \cref{lem:neighbours}\ref{it:cl-cone} gives
  $\Ni\cap\Sph=\{u:\alpha_{\Ei}(u)\geq\pi/2\}$, so $\thi=\theta(\Ei)$, and the
  claim follows from \eqref{eq:radial-1} and the first part.
\end{proof}

When some facet neighbor is far, $\thi$ can be smaller than
$\theta(\Ei)$, and the first part of \cref{lem:near-bound} no longer gives
$\mui\geq\Mfun(\Ynear)$. \Cref{sec:far} shows that the inequality still
holds.

Let
\[
  t(L)=\frac{2/\sqrt3-1}{L}.
\]

\begin{definition}\label{def:admissible}
  A finite set $Q\subset\R^d$ is an \emph{admissible list} if
  $2\leq\norm{y}<2\sqrt2$ for every $y\in Q$, $\norm{y-y'}\geq2$ for distinct
  $y,y'\in Q$, and either $Q=\varnothing$ or $\zeta(\EQ)\leq t(\LQ)$.
\end{definition}

By \cref{lem:near}\ref{it:near-sep} the directions of an admissible list are
pairwise at angle greater than $\gz$. The last condition says that $\EQ$
misses an open cap of radius $\arccos t(\LQ)$, which lies between
$85.56^\circ$ and $86.87^\circ$. It holds whenever $\theta(\EQ)>0$, because then
$\zeta(\EQ)\leq0$.

A cell with $\hi<\taud$ is treated by the Key Proposition if it has at most
$\mstar-1$ near neighbors, and by the isoperimetric comparison of
\cref{sec:levy} if it has at least $\mstar$. That comparison needs the
condition $\Phi_d>0$ on $[R_*,R_{\max}(\mstar,\gz)]$, with the function $\Phi_d$ and
the angles $R_*$ and $R_{\max}(m,\gz)$ of \cref{sec:levy}. Since
$R_{\max}(m,\gz)$ decreases in $m$, if this condition holds with $m$ in place
of $\mstar$, then it holds for every larger $m$. For $d\leq22$, \cref{tab:mstar} gives
the least $m$ for which it holds, up to the rounding and, at $d=5$, the
evaluation in floating point described in \cref{ssec:threshold}. For
$d\geq23$ we take $\mstar=d+1$, so that the Key Proposition concerns lists
of at most $d$ vectors; \cref{prop:phi} shows that this choice satisfies the
condition.

\begin{proposition}[Key Proposition]\label{prop:key}
  Let $d\geq5$, let $\mstar$ be the threshold of \cref{tab:mstar}, and let
  $Q$ be an admissible list with $\abs{Q}\leq\mstar-1$. Then
  \[
    \Mfun(Q)\geq0 ,
  \]
  with equality if and only if $Q=\varnothing$, $Q=\{y\}$ or $Q=\{y,-y\}$,
  where $\norm{y}=2$.
\end{proposition}

\Cref{sec:keyprop} proves the Key Proposition. The equality cases are the cells of
a sausage: by \cref{lem:collinear}, an end cell ($Q=\{y\}$) and an interior
cell ($Q=\{y,-y\}$), with $\norm y=2$, have margin $0$, and in both cases the
cell is exactly the body whose radial function is $w_Q^{1/d}$.

\begin{lemma}\label{lem:admissible}
  Let $d\geq2$. If $\hi<\taud$, then $\Ynear$ is an admissible list.
\end{lemma}

\begin{proof}
  The norm and distance conditions hold by definition and by the packing
  condition. If $k_i=0$, the empty list is admissible by definition. Let
  $k_i\geq1$, so that $L_{\Ynear}=\Lmin$. Since $\Ei$ is a subset
  of the directions of $\Yi$, $\zeta(\Ei)\leq\zetai$. From $\hi<\taud$,
  $\zetai<(\taud-1)/\Lmin$, and it suffices that $\taud<2/\sqrt3$. For
  $d\geq5$, $\taud<1.134<2/\sqrt3=1.1547\ldots$ by
  \cref{lem:constants}\ref{it:const-tau}. For $d\leq4$ the condition is
  $\Td<(\frac43)^{d/2}$, and \cref{lem:constants}\ref{it:const-mono} gives
  $T_2=\frac4\pi<\frac43$, $T_3=\frac32<(\frac43)^{3/2}$ (square both sides: $243<256$) and
  $T_4=\frac{16}{3\pi}<\frac{16}9$. So $\zeta(\Ei)<t(\Lmin)$.
\end{proof}

\subsection{Three cases}\label{ssec:cases}

\begin{proposition}\label{prop:cases}
  Let $d\geq5$. Every cell $\Di$ with $n\geq2$ satisfies exactly one
  of the following.
  \begin{enumerate}[label=\textup{(\Roman*)},ref=(\Roman*)]
    \item\label{it:case-ball} $\hi\geq\taud$. Then $\thi=0$ and $\Hi$ is
      bounded.
    \item\label{it:case-few} $\hi<\taud$ and $k_i\leq\mstar-1$.
    \item\label{it:case-many} $\hi<\taud$ and $k_i\geq\mstar$.
  \end{enumerate}
  If $c_i$ is a vertex of $\conv\Cset$, then $\zetai\leq0$, so case
  \ref{it:case-ball} does not occur.
\end{proposition}

\begin{proof}
  The three conditions are exclusive and exhaustive. In case
  \ref{it:case-ball}, $\zetai>0$, so every $u\in\Sph$ has $\ip{u}{y}>0$ for
  some $y\in\Yi$. By \cref{lem:neighbours}\ref{it:cl-cone}, $\Ni=\{0\}$ and
  $\thi=0$, and by \cref{lem:bounds}\ref{it:b-wall} $\rho_H$ is finite and
  continuous on $\Sph$, so $\Hi$ is bounded. If $c_i$ is a vertex, then
  $\thi>0$ by \cref{lem:neighbours}\ref{it:cl-vertex}, so some $u\in\Ni$ has
  $\ip{u}{\hat y}\leq0$ for all $y\in\Yi$, and $\zetai\leq0$; then
  $\hi=1+\Lmin\zetai\leq1<\taud$, as $\Td=2/\Kd>1$.
\end{proof}

\Cref{sec:ball} proves $\mui\geq0$ in case \ref{it:case-ball}.
\Cref{sec:far} shows $\mui\geq\Mfun(\Ynear)$ in case \ref{it:case-few}, which
is non-negative by \cref{lem:admissible} and the Key Proposition. \Cref{sec:levy} proves
$\mui>0$ in case \ref{it:case-many}.

\subsection{Notation}\label{ssec:notation}

\Cref{tab:notation} collects the notation of
\cref{sec:cell,sec:bounds}.

\begin{table}[p]
  \centering
  \small
  \caption{Notation.}
  \label{tab:notation}
  \begin{tabular}{@{}>{$}l<{$}>{\raggedright\arraybackslash}p{0.5\linewidth}l@{}}
    \toprule
    \text{symbol} & meaning & defined in\\
    \midrule
    \Ball^d,\ \Sph,\ \kappa_m & closed unit ball, unit sphere, volume of the unit $m$-ball ($\kappa_0=1$) & \S\ref{ssec:conjecture}\\
    \om & rotation-invariant probability measure on $\Sph$; $\om(N)=\om(N\cap\Sph)$ for a cone $N$ & \S\ref{ssec:definitions}\\
    \Kd,\ \Td,\ \taud & $\kappa_d/\kappa_{d-1}$,\ $2/\Kd$,\ $\Td^{1/d}$ & \S\ref{ssec:definitions}\\
    Z_d,\ C_d(r) & $\int_0^\pi\sin^{d-2}x\dd x$; the $\om$-measure of a closed cap of radius $r$ & \S\ref{ssec:constants}\\
    \Cset,\ n,\ c_i,\ \Sn & center set of the packing, its size, a center, the sausage & \S\ref{ssec:conjecture}\\
    \Hi,\ \Di & Voronoi cell of $c_i$; the cell $\Hi\cap(\conv\Cset+\Ball^d)$ & \cref{def:cell}\\
    y_j,\ P_j & $c_j-c_i$; the half-space of points at least as close to $c_i$ as to $c_j$ & \cref{def:cell}\\
    \Yi,\ m_i & the facet neighbors of $c_i$ (as vectors $y_j$); their number & \cref{def:cell}\\
    \Ni,\ \thi & normal cone of $\conv\Cset$ at $c_i$; $\om(\Ni)$ & \cref{def:cell}\\
    \vi,\ \mui & $\vol(\Di)/\kappa_{d-1}$; the margin $(2-\Kd)\thi+\vi-2$ & \cref{def:cell}\\
    \rhoi,\ \rho_H,\ \rho_P & radial functions of $\Di$, $\Hi$, $\conv\Cset+\Ball^d$ about $c_i$ & \cref{prop:radial}, \S\ref{sec:bounds}\\
    \hat y,\ \alpha_y(u) & $y/\norm{y}$; the angle between $u$ and $y$ & \S\ref{sec:bounds}\\
    \Ynear,\ \Yfar,\ k_i & near ($\norm{y}<2\sqrt2$) and far facet neighbors; the number of near ones & \cref{def:near}\\
    \Ei,\ \Lmin & directions of the near facet neighbors; least norm of a facet neighbor & \cref{def:near}\\
    \zetai,\ \hi & $\min_u\max_{y\in\Yi}\ip{u}{\hat y}$; $1+\Lmin\zetai$ & \cref{def:near}\\
    \gz & $\arccos\frac34$ & \S\ref{ssec:near}\\
    \alpha_E,\ \theta(E),\ \zeta(E) & angle to the nearest point of $E$; $\om\{\alpha_E\geq\pi/2\}$; $\min_u\max_{\eta\in E}\ip{u}{\eta}$ & \S\ref{ssec:functional}\\
    \wL,\ \Mfun(E,L) & the capped kernel; the near-neighbor functional~\eqref{eq:Mfun} & \S\ref{ssec:functional}\\
    \EQ,\ \LQ & directions and least norm of a list $Q$ & \S\ref{ssec:functional}\\
    W_Q,\ w_Q,\ \Mfun(Q) & nearest wall of $Q$; the kernel with every wall at its own distance; the functional with that kernel & \S\ref{ssec:functional}\\
    t(L) & $(2/\sqrt3-1)/L$ & \S\ref{ssec:functional}\\
    \mstar & the threshold; $\mstar=d+1$ for $d\geq23$ & \cref{tab:mstar}\\
    \bottomrule
  \end{tabular}
\end{table}

%% file: sec4-ball.tex
\section{Cells with a large inscribed ball}\label{sec:ball}

In this section $\hi\geq\taud$. As $\taud>1$, $\zetai>0$, so $\thi=0$ and
$\Hi$ is a bounded polytope, by the proof of case~\ref{it:case-ball} of
\cref{prop:cases}, which holds for every $d\geq2$. By \eqref{eq:radial-1}, $\mui=\Kd(\int\rhoi^d\dd\om-\Td)$,
and we show that this is non-negative.

\begin{theorem}\label{thm:ball}
  Let $d\geq5$. If $\hi\geq\taud$, then $\int_{\Sph}\rhoi^d\dd\om\geq\Td$,
  and so $\mui\geq0$.
\end{theorem}

\subsection{The facet decomposition}\label{ssec:facets}

For a facet neighbor $y\in\Yi$ write $\ell_y=\frac12\norm{y}\geq1$ for the
distance from $0$ to its bisector $W_y=\{x:\ip{x}{\hat y}=\ell_y\}$, $F_y=\Hi\cap W_y$
for its facet, and $f_y=\ell_y\hat y$ for the foot of the perpendicular from
$0$ to $W_y$. For $x\in W_y$ put $s(x)=\norm{x-f_y}$, so that
$\norm{x}^2=\ell_y^2+s(x)^2$. Let
\[
  I_y=\int_{F_y\cap\{s\leq1\}}\Bigl(1-\Td\,(\ell_y^2+s^2)^{-d/2}\Bigr)\dd A ,
\]
where $\dd A$ is $(d-1)$-dimensional Lebesgue measure on $W_y$.

\begin{proposition}\label{prop:facet-decomp}
  Let $d\geq2$. If $\hi\geq\taud$, then
  \[
    \kappa_d\Bigl(\int_{\Sph}\rhoi^d\dd\om-\Td\Bigr)\geq\frac1d\sum_{y\in\Yi}\ell_y\,I_y .
  \]
\end{proposition}

\begin{proof}
  The pyramids $\conv(\{0\}\cup F_y)$, $y\in\Yi$, tile $\Hi$ with disjoint
  interiors. Since $\Ball^d\subseteq\Hi$ and $\Di\subseteq\Hi$, it suffices to
  show for each $y$ that the cone $\R_{\geq0}F_y$ satisfies
  \begin{equation}\label{eq:pyramid}
    \vol(\Di\cap\R_{\geq0}F_y)-\Td\vol(\Ball^d\cap\R_{\geq0}F_y)\geq\tfrac1d\,\ell_y I_y ,
  \end{equation}
  and to sum, using $\vol(\Di)=\kappa_d\int\rhoi^d\dd\om$ and
  $\vol(\Ball^d)=\kappa_d$. For $x\in F_y$ in direction $u$ we have
  $\rho_H(u)=\norm{x}$ and $\cos\alpha_y(u)=\ell_y/\norm{x}$, and the cone over
  an element $\dd A$ at $x$, truncated at radius $r$, has volume
  $r^d\ell_y\norm{x}^{-d}\dd A/d$.

  If $s(x)\leq1$, then $\csc\alpha_y(u)=\norm{x}/s(x)\geq\norm{x}=\rho_H(u)$,
  so $\rhoi(u)=\rho_H(u)$ by \cref{lem:bounds}\ref{it:b-capsule}. Over these
  directions the left side of~\eqref{eq:pyramid} is therefore exactly
  $\frac1d\ell_y\int(1-\Td\norm{x}^{-d})\dd A=\frac1d\ell_yI_y$.

  If $s(x)>1$, then $\rho_H(u)=\norm{x}>\sqrt2$, and by
  \cref{lem:bounds}\ref{it:b-ball}
  $\rhoi(u)\geq\min\{\sqrt2,\hi\}\geq\taud$, since $\taud<\sqrt2$: by
  \cref{lem:constants}\ref{it:const-K}, $\Td^2<2(d+1)/\pi<2^d$. So
  over these directions $\rhoi^d-\Td\geq0$, and their contribution to the
  left side of~\eqref{eq:pyramid}, which is $\frac1d\int(\rhoi^d-\Td)$ against
  the unnormalized surface measure, is non-negative.
\end{proof}

It remains to show $I_y\geq0$ for every facet. If $\ell_y\geq\taud$ the
integrand is non-negative. For $\ell=\ell_y<\taud$ write
\[
  N_d(R;\ell)=\int_0^R\Bigl(1-\Td(\ell^2+t^2)^{-d/2}\Bigr)t^{d-2}\dd t .
\]
The integrand is negative for $t<\delta_\ell\eqdef(\taud^2-\ell^2)^{1/2}$ and
positive for $t>\delta_\ell$, so $N_d(\cdot;\ell)$ decreases on $[0,\delta_\ell]$
and increases afterward.

\subsection{Two distance bounds}\label{ssec:circum}

\begin{lemma}\label{lem:circum}
  Let $x\in\R^d$ be equidistant, at distance $r$, from $k+1$ centers. Then
  $r^2\geq2k/(k+1)$. In particular a point on two bisectors $W_y,W_{y'}$ has
  $\norm{x}^2\geq\frac43$, and a point on three bisectors has
  $\norm{x}^2\geq\frac32$.
\end{lemma}

\begin{proof}
  For points $x_0,\dots,x_k$ at distance $r$ from $x$,
  $\sum_{j<l}\norm{x_j-x_l}^2=(k+1)\sum_j\norm{x_j-x}^2-\norm{\sum_j(x_j-x)}^2\leq(k+1)^2r^2$,
  while the left side is at least $4\binom{k+1}{2}$. A point on $W_y$ and
  $W_{y'}$ is equidistant from $0,y,y'$, and similarly for three bisectors.
\end{proof}

Put $\rho_2(\ell)=(\frac43-\ell^2)^{1/2}$ and
$\rho_3(\ell)=(\frac32-\ell^2)^{1/2}$ for $1\leq\ell<\taud$. By
\cref{lem:circum}, a point $x\in W_y$ on a second bisector has
$s(x)\geq\rho_2(\ell_y)$, and on a third, $s(x)\geq\rho_3(\ell_y)$. Since
$\taud^2<\frac43$ for $d\geq5$ (\cref{lem:constants}\ref{it:const-tau}), $\delta_\ell<\rho_2(\ell)$.

We use one elementary integral bound repeatedly. For $\ell,R>0$ and
$d\geq3$,
\begin{equation}\label{eq:HB}
  \int_0^Rt^{d-2}(\ell^2+t^2)^{-d/2}\dd t\leq\frac{R^{d-1}}{(d-1)\,\ell^2\,(\ell^2+R^2)^{(d-2)/2}} .
\end{equation}
Indeed
$\frac{\dd}{\dd t}\bigl[t^{d-1}(\ell^2+t^2)^{-(d-1)/2}\bigr]=(d-1)\ell^2t^{d-2}(\ell^2+t^2)^{-(d+1)/2}$,
so $t^{d-2}(\ell^2+t^2)^{-d/2}\leq\frac{(\ell^2+R^2)^{1/2}}{(d-1)\ell^2}\frac{\dd}{\dd t}\bigl[t^{d-1}(\ell^2+t^2)^{-(d-1)/2}\bigr]$
on $[0,R]$; integrate. Consequently
\begin{equation}\label{eq:N-lower}
  N_d(R;\ell)\geq\frac{R^{d-1}}{d-1}\Bigl(1-\frac{\Td}{\ell^2(\ell^2+R^2)^{(d-2)/2}}\Bigr).
\end{equation}

\subsection{Dimensions \texorpdfstring{$d\geq8$}{d >= 8}}\label{ssec:d8}

\begin{lemma}\label{lem:T-growth}
  $(\frac43)^{(d-2)/2}\geq\Td$ for every $d\geq8$.
\end{lemma}

\begin{proof}
  $K_8=\kappa_8/\kappa_7=105\pi/384$, so $T_8=768/(105\pi)<\frac{64}{27}$,
  which is $\pi>3.0857\ldots$. By \cref{lem:constants}\ref{it:const-K},
  $\Kd^2<2\pi/d$, and
  $T_{d+1}/\Td=\Kd/K_{d+1}=\Kd^2(d+1)/(2\pi)<(d+1)/d\leq\frac98<\frac{2}{\sqrt3}$
  for $d\geq8$. Induct.
\end{proof}

\begin{lemma}\label{lem:facet-d8}
  Let $d\geq8$, let $\Hi$ be bounded, and let $y\in\Yi$ with
  $\ell=\ell_y<\taud$. Then $I_y\geq0$.
\end{lemma}

\begin{proof}
  If $f_y\notin F_y$, some half-space $P_{y'}$ excludes $f_y$. For
  $x\in F_y$ the segment $[f_y,x]\subset W_y$ then crosses $W_{y'}$ at a
  point $z$, and $s(x)\geq s(z)\geq\rho_2(\ell)$. So
  $\norm{x}^2\geq\frac43>\taud^2$ on $F_y$, and the integrand of $I_y$ is
  positive.

  If $f_y\in F_y$, every point of the relative boundary of the convex set
  $F_y$ lies on a second bisector, so has $s\geq\rho_2(\ell)$. In polar
  coordinates $(s,\vartheta)$ about $f_y$ in $W_y$, each ray leaves
  $F_y\cap\{s\leq1\}$ at a radius $R(\vartheta)\in[\rho_2(\ell),1]$, and
  $I_y=\int_{S^{d-2}}N_d(R(\vartheta);\ell)\dd\vartheta$. As
  $\rho_2(\ell)>\delta_\ell$, $N_d(R(\vartheta);\ell)\geq N_d(\rho_2(\ell);\ell)$.
  By~\eqref{eq:N-lower} with $\ell^2+\rho_2(\ell)^2=\frac43$ and $\ell\geq1$,
  $N_d(\rho_2(\ell);\ell)\geq0$ when $(\frac43)^{(d-2)/2}\geq\Td$, which is
  \cref{lem:T-growth}.
\end{proof}

\subsection{Rogers simplices}\label{ssec:rogers}

For $d\leq7$ the disc bound of \cref{lem:facet-d8} is too weak, and we
decompose each facet further, following Rogers~\cite{Rogers1958}. Fix
$y\in\Yi$ with $\ell=\ell_y<\taud$, and write $f=f_y$, $F=F_y$. A
\emph{flag} of $F$ is a chain of faces $F=G_{d-1}\supset G_{d-2}\supset\dots\supset G_0$
of $\Hi$ with $\dim G_j=j$. For a flag let $b_k$ be the point of $G_{d-k}$
nearest to $0$, $k=1,\dots,d$; since $\norm{x}^2=\ell^2+s(x)^2$ on $W_y$, it is
also the point of $G_{d-k}$ nearest to $f$. Put $\Delta=\conv\{b_1,\dots,b_d\}$.
For any convex polytope $G$ and $p\in G$, $G$ is the union of the sets
$\conv(\{p\}\cup G')$ over the facets $G'$ of $G$, with disjoint relative
interiors; applying this recursively shows that the sets $\Delta$, over all
flags of $F$, cover $F$ with disjoint relative interiors (degenerate ones
have measure zero). Hence $I_y=\sum_\Delta I_\Delta$ with
\[
  I_\Delta=\int_{\Delta\cap\{s\leq1\}}\Bigl(1-\Td(\ell^2+s^2)^{-d/2}\Bigr)\dd A .
\]
Two facts hold for every flag. Since $b_k$ is the nearest point of the
convex set $G_{d-k}$ to $0$,
\begin{equation}\tag{VI}\label{eq:VI}
  \ip{x-b_k}{b_k}\geq0\qquad\text{for } x\in G_{d-k},\ \text{in particular for } x=b_j,\ j>k ;
\end{equation}
and since $G_{d-k}$ lies on $k$ bisectors, \cref{lem:circum} gives
\begin{equation}\tag{R}\label{eq:R}
  \norm{b_k}^2\geq r_k^2\eqdef\frac{2k}{k+1} .
\end{equation}
If $b_1\neq f$, then $f\notin F$, and as in the proof of
\cref{lem:facet-d8} the integrand of $I_\Delta$ is positive. So assume
$b_1=f$, and write $p_k=b_k-f$ (a vector in the hyperplane parallel to
$W_y$), $q=\norm{p_2}$, $\Sigma=\conv\{p_2,\dots,p_d\}$ and
$\Sigma'=\conv\{p_3,\dots,p_d\}$. As $\ip{p_j-p_k}{f}=0$,
\eqref{eq:VI} reads $\ip{p_j-p_k}{p_k}\geq0$ for $j>k\geq2$; being linear
in $p_j$ it holds on $\conv\{p_k,\dots,p_d\}$, so
\begin{equation}\label{eq:Sigma-far}
  \norm{p}\geq q\ \text{on }\Sigma,\qquad
  \norm{p}\geq\norm{p_3}\geq\rho_3(\ell)\ \text{on }\Sigma',
\end{equation}
using~\eqref{eq:R} at $k=3$. Also $q\geq\rho_2(\ell)$ by~\eqref{eq:R} at
$k=2$. In polar coordinates about $f$, each direction $\vartheta$ of the
cone $\Delta-f=\R_{\geq0}\Sigma$ leaves $\Delta-f$ at the radius
$R_\Sigma(\vartheta)$ where it meets $\Sigma$, so
\begin{equation}\label{eq:I-Delta}
  I_\Delta=\int_{\Omega}N_d\bigl(\min\{1,R_\Sigma(\vartheta)\};\ell\bigr)\dd\vartheta ,
\end{equation}
with $\Omega\subset S^{d-2}$ the set of directions of $\Sigma$.

\subsection{Dimensions \texorpdfstring{$6$ and $7$}{6 and 7}}\label{ssec:d67}

\begin{lemma}\label{lem:facet-d67}
  Let $d\in\{6,7\}$, let $\Hi$ be bounded, and let $y\in\Yi$ with
  $\ell=\ell_y<\taud$. Then $I_\Delta\geq0$ for every flag of $F_y$, and so
  $I_y\geq0$.
\end{lemma}

\begin{proof}
  By~\eqref{eq:N-lower}, $N_d(\rho_3(\ell);\ell)\geq0$, because
  $\ell^2(\ell^2+\rho_3^2)^{(d-2)/2}\geq(\frac32)^{(d-2)/2}$, which is
  $\frac94>T_6=\frac{32}{5\pi}$ and $(\frac32)^{5/2}>T_7=\frac{35}{16}$. Hence
  $N_d(R;\ell)\geq0$ for $R\geq\rho_3(\ell)$, as $\rho_3(\ell)>\delta_\ell$.

  If $q\geq\rho_3(\ell)$, every exit radius in~\eqref{eq:I-Delta} is at least
  $\rho_3(\ell)$ by~\eqref{eq:Sigma-far}, and $I_\Delta\geq0$. Otherwise
  $q<\rho_3(\ell)$, so $b_2$ lies on no third bisector and hence in the
  relative interior of $G_{d-2}$. Then $0-b_2$ is orthogonal to
  $\aff G_{d-2}$, so $\Sigma$ lies in the hyperplane $\{p:\ip{p}{\hat p_2}=q\}$
  of the space parallel to $W_y$, and $R_\Sigma(\vartheta)=q\sec a$, where $a$ is
  the angle from $\vartheta$ to $\hat p_2$. Use polar coordinates on $S^{d-2}$
  about $\hat p_2$: $\vartheta=(a,\phi)$ with $\phi\in S^{d-3}$ and
  $\dd\vartheta=\sin^{d-3}a\,\dd a\,\dd\phi$. The spherical simplex $\Omega$
  has $\hat p_2$ as a vertex, so for each $\phi$ the geodesic from $\hat p_2$
  meets $\Omega$ in an interval $[0,a_{\max}(\phi)]$ and leaves it through
  the face opposite $\hat p_2$, which is the set of directions of $\Sigma'$.
  At the exit point $\norm{p}=q\sec a_{\max}\geq\rho_3(\ell)$
  by~\eqref{eq:Sigma-far}, so $a_{\max}(\phi)\geq A\eqdef\arccos(q/\rho_3(\ell))$.
  For $a\geq A$ the integrand $N_d(\min\{1,q\sec a\};\ell)$ is
  non-negative, so
  \[
    I_\Delta\geq\abs{\Omega'}\int_0^AN_d(q\sec a;\ell)\sin^{d-3}a\dd a ,
  \]
  with $\Omega'\subseteq S^{d-3}$ the set of $\phi$ that occur. (For $a\leq A$,
  $q\sec a\leq\rho_3<1$, so the cap at $1$ is inactive.) Bound $N_d$
  by~\eqref{eq:N-lower} and substitute $u=\tan a$, so that
  $(q\sec a)^{d-1}\sin^{d-3}a\dd a=q^{d-1}u^{d-3}\dd u$. With
  $m^2=\ell^2+q^2\in[\frac43,\frac32)$ and $U=\tan A=(\frac32-m^2)^{1/2}/q$,
  the integral is at least
  \begin{equation}\label{eq:J}
    J=\frac{q^{d-1}}{d-1}\int_0^Uu^{d-3}\Bigl(1-\frac{\Td}{\ell^2(m^2+q^2u^2)^{(d-2)/2}}\Bigr)\dd u .
  \end{equation}

  \emph{$d=7$.} Put $M=m/q$. Since
  $\frac{\dd}{\dd u}\bigl[u^{d-2}(M^2+u^2)^{-(d-2)/2}\bigr]=(d-2)M^2u^{d-3}(M^2+u^2)^{-d/2}\geq0$,
  \begin{align*}
    u^{d-3}(M^2+u^2)^{-(d-2)/2}
    &=\frac{M^2+u^2}{(d-2)M^2}\,\frac{\dd}{\dd u}\bigl[u^{d-2}(M^2+u^2)^{-(d-2)/2}\bigr]\\
    &\leq\frac{M^2+U^2}{(d-2)M^2}\,\frac{\dd}{\dd u}\bigl[u^{d-2}(M^2+u^2)^{-(d-2)/2}\bigr]
  \end{align*}
  on $[0,U]$. Integrating, and using $M^2+U^2=3/(2q^2)$,
  \[
    J\geq\frac{q^{d-1}U^{d-2}}{(d-1)(d-2)}\Bigl(1-\frac{\Td}{\ell^2m^2(\frac32)^{(d-4)/2}}\Bigr).
  \]
  With $\ell\geq1$ and $m^2\geq\frac43$ the bracket is non-negative at $d=7$,
  since $\frac43(\frac32)^{3/2}=\sqrt6>\frac{35}{16}=T_7$.

  \emph{$d=6$.} With $v=q^2u^2$ and $\sigma=(\frac32-m^2)/m^2\in(0,\frac18]$,
  \[
    \int_0^Uu^3(m^2+q^2u^2)^{-2}\dd u=\frac{g(\sigma)}{2q^4},\qquad
    g(\sigma)=\ln(1+\sigma)-\frac{\sigma}{1+\sigma},
  \]
  and $U^4=\sigma^2m^4/q^4$, so $J=\frac{q\sigma^2}{20}\bigl(m^4-2T_6\,g(\sigma)/(\ell^2\sigma^2)\bigr)$.
  The function $\frac{\sigma^2}2-\frac{2\sigma^3}3+\frac{3\sigma^4}4-g(\sigma)$ vanishes
  at $0$ and has derivative $\sigma(4\sigma^3+3\sigma^4)/(1+\sigma)^2\geq0$, so
  $J\geq0$ whenever $m^4\ell^2\geq T_6(1-\frac43\sigma+\frac32\sigma^2)$. In
  terms of $x=m^2$ this reads
  $F(x)\eqdef x^2\ell^2-T_6\bigl(\frac{23}6-\frac{13}{2x}+\frac{27}{8x^2}\bigr)\geq0$.
  On $[\frac43,\frac32]$ the function $\frac{13}{2x^2}-\frac{27}{4x^3}$ is
  increasing and at most $\frac89$, so
  $F'(x)\geq\frac83-\frac89T_6>0$; and $F$ increases with $\ell$. Hence
  $F\geq F(\frac43)|_{\ell=1}=\frac{16}9-\frac{329}{384}T_6>0$, which is
  $\pi>3.0844\ldots$.
\end{proof}

\subsection{Dimension \texorpdfstring{$5$}{5}}\label{ssec:d5}

At $d=5$ the hand bounds fail. We compare each simplex of Rogers'
dissection with a smaller simplex, determined by $\ell$, six Gram entries
and four caps, on which the inequality $I_\Delta\geq0$ is certified by
computer. Keep the
notation of \cref{ssec:rogers} with $d=5$ and $b_1=f$, and write
$p_k=t_ku_k$ with $t_k>0$ and $u_k$ unit vectors, $k=2,\dots,5$, in the
$4$-dimensional space parallel to $W_y$. Let $g_{jk}=\ip{u_j}{u_k}$. By
\eqref{eq:VI} and \eqref{eq:R},
\begin{equation}\label{eq:d5-class}
  t_k\,g_{jk}\geq t_j\quad(2\leq j<k\leq5),\qquad
  t_k\geq a_k\quad(2\leq k\leq5),
\end{equation}
where $a_k=(r_k^2-\ell^2)^{1/2}$ and $r_k^2=\frac43,\frac32,\frac85,\frac53$. In particular every
$g_{jk}>0$. For $\ell<\tau_5$ and any unit vectors $u_2,\dots,u_5$ with
positive Gram entries $g_{jk}$, define the
\emph{innermost radii} by $t_2^\circ=a_2$ and
$t_k^\circ=\max\{a_k,\max_{j<k}t_j^\circ/g_{jk}\}$. Under~\eqref{eq:d5-class},
induction on $k$ gives
\begin{equation}\label{eq:innermost}
  t_k\geq t_k^\circ\qquad(2\leq k\leq5).
\end{equation}
The innermost radii are unbounded as some $g_{jk}\to0$. \Cref{lem:d5-cert}
below caps them: it uses $t'_k=\min\{t^\circ_k,\hat t_k\}$ in place of
$t^\circ_k$, for suitable $\hat t_k\in(0,\infty]$.

\begin{lemma}\label{lem:shrink}
  Let $d=5$ and $\ell=\ell_y<\tau_5$. Let $p_2,\dots,p_5$ be vectors in the
  space parallel to $W_y$, let $0<\lambda_k\leq1$ for $k=2,\dots,5$, and let
  $\Delta$ and $\Delta'$ be the simplices with vertices
  $f,f+p_2,\dots,f+p_5$ and $f,f+\lambda_2p_2,\dots,f+\lambda_5p_5$. If every
  point $p$ of the face of $\Delta'$ opposite $f$ has
  $\norm{p-f}\geq\delta_\ell$, then $I_\Delta\geq I_{\Delta'}$.
\end{lemma}

\begin{proof}
  If $p_2,\dots,p_5$ are linearly dependent, both simplices lie in a
  hyperplane of $W_y$, and $I_\Delta=I_{\Delta'}=0$. Otherwise each point of
  the cone $\{f+\sum_k\mu_kp_k:\mu_k\geq0\}$ has unique coefficients $\mu_k$;
  it lies in $\Delta$ if and only if $\sum_k\mu_k\leq1$, and in $\Delta'$ if
  and only if $\sum_k\mu_k/\lambda_k\leq1$. Let $\Omega\subset S^3$ be the set
  of directions of the cone. Along the ray from $f$ in a direction
  $\vartheta\in\Omega$ the coefficients are proportional to the distance
  from $f$, so the ray leaves $\Delta$ at a radius $R(\vartheta)$ and
  $\Delta'$ at a radius $R'(\vartheta)\leq R(\vartheta)$, as
  $\lambda_k\leq1$. At radius $R'(\vartheta)$ it meets the face of $\Delta'$
  opposite $f$, where $\sum_k\mu_k/\lambda_k=1$, so
  $R'(\vartheta)\geq\delta_\ell$. In polar coordinates about $f$, as
  in~\eqref{eq:I-Delta},
  \[
    I_\Delta-I_{\Delta'}=\int_\Omega\Bigl(N_5\bigl(\min\{1,R(\vartheta)\};\ell\bigr)
      -N_5\bigl(\min\{1,R'(\vartheta)\};\ell\bigr)\Bigr)\dd\vartheta .
  \]
  Since $\delta_\ell<\rho_2(\ell)<1$ (\cref{ssec:circum}) and $N_5(\cdot;\ell)$ is non-decreasing on
  $[\delta_\ell,\infty)$ (\cref{ssec:facets}), the integrand is
  non-negative.
\end{proof}

\begin{lemma}[certified by computer; Supplement, item S.1]\label{lem:d5-cert}
  Let $T_5=\frac{15}8$ and $1\leq\ell<\tau_5$, and let $u_2,\dots,u_5$ be
  unit vectors in $\R^4$ with $g_{jk}=\ip{u_j}{u_k}>0$ for $j\neq k$. There
  are $\hat t_2,\dots,\hat t_5\in(0,\infty]$ such that the simplex $\Delta'$
  with vertices $0$ and $t'_ku_k$, where $t'_k=\min\{t^\circ_k,\hat t_k\}$,
  has the following two properties.
  \begin{enumerate}
    \item\label{it:d5-clear} Every point $p$ of the face of $\Delta'$
      opposite $0$ has $\norm p\geq\delta_\ell$.
    \item\label{it:d5-int}
      $\displaystyle\int_{\Delta'\cap\Ball^4}\Bigl(1-T_5\bigl(\ell^2+\norm p^2\bigr)^{-5/2}\Bigr)\dd p\geq0$.
  \end{enumerate}
\end{lemma}

\Cref{ssec:bnb} describes the computation, an interval branch-and-bound over
$\ell$ and the six off-diagonal entries of $(g_{jk})$.

\begin{lemma}\label{lem:facet-d5}
  Let $d=5$, let $\Hi$ be bounded, and let $y\in\Yi$ with
  $\ell=\ell_y<\tau_5$. Then $I_\Delta\geq0$ for every flag of $F_y$, and so
  $I_y\geq0$.
\end{lemma}

\begin{proof}
  If $b_1\neq f$, the integrand of $I_\Delta$ is positive
  (\cref{ssec:rogers}). Let $b_1=f$, with $t_k$, $u_k$ and $g_{jk}$ as above.
  Identify the space parallel to $W_y$ with $\R^4$, and $f$ with $0$, and let
  $\hat t_k$ and $\Delta'$ be given by \cref{lem:d5-cert} for $\ell$ and the
  vectors $u_k$, whose Gram entries are positive by~\eqref{eq:d5-class}. Then
  the integral in \cref{lem:d5-cert}\ref{it:d5-int} is $I_{\Delta'}$. Since
  $t^\circ_k\geq a_k>0$ and $\hat t_k>0$, \eqref{eq:innermost} gives
  $0<t'_k\leq t^\circ_k\leq t_k$, so \cref{lem:shrink} applies to $\Delta$
  and $\Delta'$ with $p_k=t_ku_k$ and $\lambda_k=t'_k/t_k$, and its
  hypothesis is \cref{lem:d5-cert}\ref{it:d5-clear}. Hence
  $I_\Delta\geq I_{\Delta'}\geq0$.
\end{proof}

\begin{proof}[Proof of \cref{thm:ball}]
  By \cref{prop:facet-decomp} it suffices that $I_y\geq0$ for every facet.
  If $\ell_y\geq\taud$ this is clear. Otherwise it is
  \cref{lem:facet-d8} for $d\geq8$, \cref{lem:facet-d67} for $d=6,7$, and
  \cref{lem:facet-d5} for $d=5$.
\end{proof}

\begin{remark}\label{rem:rogers-cell}
  If $\Hi\subseteq\conv\Cset+\Ball^d$, then $\Di=\Hi$ and $\thi=0$, and
  Rogers' bound for the density of a packing~\cite{Rogers1958}, applied to
  the single cell, gives $\mui\geq\Kd/\sigma_d-2$. Here $\sigma_d$ is the
  proportion of a regular simplex of edge~$2$ covered by the unit balls
  about its vertices. So $\mui>0$ for such cells whenever
  $\sigma_d<\Kd/2$. This fails at $d=4$, where $\sigma_4\approx0.648$ exceeds $K_4/2=3\pi/16\approx0.589$.
\end{remark}

%% file: sec5-far.tex
\section{Removing far neighbors}\label{sec:far}

In this section we show that the far facet neighbors of $c_i$ can be
discarded: $\mui\geq\Mfun(\Ynear)$ for every cell. We keep $c_i=0$.

\subsection{A lower bound from a list of neighbors}\label{ssec:capped}

Let $Q$ be a finite set of vectors of norm at least $2$, with $W_Q$, $w_Q$
and $\Mfun(Q)$ as in \cref{ssec:functional}. For $u\in\Sph$ put
$A_Q(u)=\max_{y\in Q}\ip{u}{\hat y}$ (with $A_\varnothing\equiv-1$) and
$\phi_Q=\alpha_{\EQ}$. Then $\{A_Q>0\}=\{\phi_Q<\pi/2\}$, on which
$W_Q<\infty$ and $w_Q=\min\{W_Q,\csc\phi_Q,\sqrt2\}^d$, and
$\om\{A_Q\leq0\}=\theta(\EQ)$. Since $w_Q=1$ elsewhere and $\Kd+(2-\Kd)=2$,
\begin{equation}\label{eq:M-route}
  \Mfun(Q)=\int_{\{A_Q>0\}}\Bigl(\Kd\min\bigl\{W_Q,\ \csc\phi_Q,\ \sqrt2\bigr\}^d-2\Bigr)\dd\om .
\end{equation}
Since every $y\in Q$ has $\norm{y}\geq2$, $W_Q\geq\sec\phi_Q$.

\begin{lemma}\label{lem:route}
  $\mui\geq\Mfun(\Yi)$.
\end{lemma}

\begin{proof}
  By \cref{lem:neighbours}\ref{it:cl-cone}, $\Sph\setminus\Ni=\{A_{\Yi}>0\}$,
  and by \cref{lem:bounds}\ref{it:b-wall}, $\rho_H=W_{\Yi}$ there. Applying
  \cref{lem:bounds}\ref{it:b-capsule} to the facet neighbor nearest to $u$
  gives $\rhoi\geq\min\{W_{\Yi},\csc\phi_{\Yi}\}$ on $\{A_{\Yi}>0\}$, and the
  claim follows from~\eqref{eq:radial-2}, which reads
  $\mui=\int_{\Sph\setminus\Ni}(\Kd\rhoi^d-2)\dd\om$, and~\eqref{eq:M-route}.
\end{proof}

\subsection{The one-variable function \texorpdfstring{$\Psi_d$}{Psi\_d}}\label{ssec:psi}

Let $\sigma(x)=\sin^{d-2}x$, and for $0\leq x<\pi/2$ and $x\leq p\leq\pi/2$ let
\begin{align*}
  f(x)&=\Kd\min\{\csc x,\sqrt2\}^d-2,\\
  g(x,p)&=\Kd\bigl(\min\{\sec p,\csc x,\sqrt2\}^d-\min\{\sec p,\csc p\}^d\bigr).
\end{align*}
If $p\leq\pi/4$ then $g(x,p)=0$, since $\sec p\leq\sqrt2<\csc x$. If $p\geq\pi/4$ then
$g(x,p)=\Kd(\min\{\csc x,\sqrt2\}^d-\csc^dp)\geq0$, which is non-decreasing in $p$.
The function $f$ is positive on $[0,x_0)$ and negative on $(x_0,\pi/2)$, where
$x_0=\arcsin(1/\taud)\in(\pi/4,\pi/2)$, as $1<\taud<\sqrt2$: $\Kd<2$, and
$\Td^2<2(d+1)/\pi$ (\cref{lem:constants}\ref{it:const-K}), which is less than $2^d$. Define, for $0\leq x_1\leq\pi/2$,
\[
  \Psi_d(x_1)=\int_0^{x_1}g\bigl(x,\tfrac\pi2-x_1+x\bigr)\sigma(x)\dd x
  +\int_{x_1}^{\pi/2}f(x)\sigma(x)\dd x .
\]
Then $\Psi_d(\pi/2)=\int_0^{\pi/2}g(x,x)\sigma(x)\dd x=0$, because
$\min\{\sec x,\csc x\}\leq\sqrt2$. Differentiating, and using
$g(x_1,\pi/2)-f(x_1)=2-\Kd$,
\begin{equation}\label{eq:psi-prime}
  \begin{gathered}
  \Psi_d'(x_1)=(2-\Kd)\sigma(x_1)-I_d(x_1),\\
  I_d(x_1)=\Kd d\int_{\max\{\pi/4,\,\pi/2-x_1\}}^{\pi/2}\frac{\sin^{d-2}(y-\frac\pi2+x_1)\cos y}{\sin^{d+1}y}\dd y ,
  \end{gathered}
\end{equation}
where $I_d$ is the integral of $\partial_pg(x,\frac\pi2-x_1+x)\,\sigma(x)$ over
$x\in[0,x_1]$, written with $y=\frac\pi2-x_1+x$.

\begin{lemma}\label{lem:psi}
  Let $d\geq3$. Then $\Psi_d(x_1)>0$ for $0\leq x_1<\pi/2$, and
  $\Psi_d(0)\geq(\sqrt2-1)\Kd/(d-1)$.
\end{lemma}

\begin{proof}
  Put $\delta=\frac\pi2-x_1$ and $t=\tan\delta$. In~\eqref{eq:psi-prime}
  substitute $v=\cot y$. Since $\sin(y-\delta)=\sin y\,(\cos\delta-v\sin\delta)$
  and $\cos y\,\sin^{-3}y\dd y=-v\dd v$,
  \begin{equation}\label{eq:I-closed}
    I_d(x_1)=\Kd\,d\cos^{d-2}\delta\int_0^{\min\{1,1/t\}}v(1-t v)^{d-2}\dd v .
  \end{equation}
  Also $\sigma(x_1)=\cos^{d-2}\delta$.

  Let $0<x_1\leq\pi/4$, so $t\geq1$. With $z=t v$ the integral
  in~\eqref{eq:I-closed} is
  $t^{-2}\int_0^1z(1-z)^{d-2}\dd z=1/(d(d-1)t^2)$, and
  $t=\cot x_1$, so
  \[
    \Psi_d'(x_1)=\sigma(x_1)\Bigl(2-\Kd-\frac{\Kd\tan^2x_1}{d-1}\Bigr)
    \geq \sigma(x_1)\Bigl(2-\frac{d}{d-1}\Kd\Bigr)\geq0
  \]
  by \cref{lem:constants}\ref{it:const-K4}. Hence $\Psi_d$ is non-decreasing
  on $[0,\pi/4]$, so $\Psi_d\geq\Psi_d(0)$ there. At $x_1=0$, $\Psi_d(0)=\int_0^{\pi/2}f(x)\sigma(x)\dd x$. Here
  $\int_{\pi/4}^{\pi/2}\csc^dx\,\sigma(x)\dd x=\int_{\pi/4}^{\pi/2}\csc^2x\dd x=1$,
  $2\int_0^{\pi/2}\sigma=Z_d=\frac{d}{d-1}\Kd$ by
  \cref{lem:constants}\ref{it:const-Z}, and
  \[
    \int_0^{\pi/4}\sin^{d-2}x\dd x\geq\int_0^{\pi/4}\sin^{d-2}x\cos x\dd x=\frac{2^{-(d-1)/2}}{d-1}.
  \]
  So
  \[
    \Psi_d(0)\geq\Kd\Bigl(\frac{\sqrt2}{d-1}+1-\frac{d}{d-1}\Bigr)=\frac{(\sqrt2-1)\Kd}{d-1}>0 .
  \]

  Let $\pi/4\leq x_1<\pi/2$, so $0<t\leq1$. Then~\eqref{eq:I-closed}
  reads $I_d(x_1)=\Kd\cos^{d-2}\delta\cdot q(t)$ with
  $q(t)=d\int_0^1v(1-t v)^{d-2}\dd v$. Hence
  \[
    \Psi_d'(x_1)=-\cos^{d-2}\delta\cdot\lambda(x_1),\qquad
    \lambda(x_1)=\Kd\,q(\cot x_1)-(2-\Kd),
  \]
  where $\lambda$ is non-decreasing on $[\pi/4,\pi/2)$, as $q$ is
  non-increasing on $[0,1]$ and $\cot$ decreases.
  If $\lambda(x_1)>0$, then $\lambda>0$, hence $\Psi_d'<0$, on $[x_1,\pi/2)$, so
  $\Psi_d(x_1)>\Psi_d(\pi/2)=0$, as $\Psi_d$ is continuous on $[0,\pi/2]$ ($f$
  is bounded, and $g$ is bounded and continuous on $0\leq x\leq p\leq\pi/2$).
  If $\lambda(x_1)\leq0$, then $\Psi_d'\geq0$
  on $[\pi/4,x_1]$, so $\Psi_d(x_1)\geq\Psi_d(\pi/4)\geq\Psi_d(0)>0$.
\end{proof}

\subsection{Adding a far neighbor}\label{ssec:monotone}

\begin{theorem}\label{thm:far}
  Let $d\geq3$, let $Q$ be a finite set of vectors of norm at least
  $2$, and let $\norm{z}\geq2\sqrt2$. Then $\Mfun(Q\cup\{z\})\geq\Mfun(Q)$.
  If moreover $P_Q=\{u:A_Q(u)\leq0\}$ has $\om(P_Q)>0$ and $\hat z$ does not
  lie in the cone generated by $Q$, then the inequality is strict.
\end{theorem}

\begin{proof}
  Write $Q'=Q\cup\{z\}$ and compare the integrands of $\Mfun(Q')$ and
  $\Mfun(Q)$ point by point. The wall of $z$ satisfies
  $\norm{z}/(2\cos\alpha_z)\geq\sqrt2$, so it never lowers
  $\min\{W,\csc\phi,\sqrt2\}$; the point $z$ matters only through
  $\alpha_z$.
  \begin{itemize}[leftmargin=*]
    \item On $P_Q\cap\{\alpha_z<\pi/2\}$ (the \emph{cut}) the old integrand is
      absent and the new one is $f(\alpha_z)$.
    \item On $\{A_Q>0,\ \alpha_z<\phi_Q\}$ the new integrand exceeds the
      old by
      \[
        \Kd\bigl(\min\{W_Q,c_1\}^d-\min\{W_Q,c_2\}^d\bigr),
      \]
      where
      $c_1=\min\{\csc\alpha_z,\sqrt2\}$ and $c_2=\min\{\csc\phi_Q,\sqrt2\}$,
      so $c_1\geq c_2$. This
      is non-decreasing in $W_Q$, and $W_Q\geq\sec\phi_Q$, so the excess is at
      least $g(\alpha_z,\phi_Q)\geq0$.
    \item Elsewhere the integrands agree, or both are absent.
  \end{itemize}
  Use polar coordinates about $\hat z$: $u=\cos x\,\hat z+\sin x\,v$ with
  $v\in S^{d-2}\perp\hat z$, so that $\dd\om=Z_d^{-1}\sigma(x)\dd x\dd v$
  (\cref{ssec:constants}), with $\dd v$ the normalized measure on $S^{d-2}$. For fixed $v$ the arc
  $r_v=\{u(x):0\leq x<\pi/2\}$ meets the closed convex cone $P_Q$ in an
  interval with end points $x_1\leq x_2\leq\pi/2$, possibly empty. Along $r_v$ the function $\phi_Q$ is
  $1$-Lipschitz in $x$. If the interval is non-empty, then $\phi_Q(u(x_1))\geq\pi/2$,
  so for $0\leq x<x_1$ we have $\phi_Q(u(x))\geq\frac\pi2-x_1+x>x=\alpha_z$, and
  $u(x)\notin P_Q$. By the three cases above and the monotonicity of $g$ in
  its second argument, the contribution of $r_v$ to
  $\Mfun(Q')-\Mfun(Q)$, multiplied by $Z_d$, is at least
  \[
    N(v)=\int_0^{x_1}g\bigl(x,\tfrac\pi2-x_1+x\bigr)\sigma(x)\dd x+\int_{x_1}^{x_2}f(x)\sigma(x)\dd x ,
  \]
  and it is non-negative if $r_v$ misses $P_Q$. If $x_2\leq x_0$, then $f\geq0$
  on $[x_1,x_2]$ and $N(v)\geq0$. If $x_2>x_0$, then $f<0$ on $(x_2,\pi/2)$,
  so $N(v)\geq\Psi_d(x_1)\geq0$ by \cref{lem:psi}. Integrating over $v$ gives
  the inequality.

  For strictness, the cut has measure
  $\om(P_Q)-\om(P_{Q'})$. If $\om(P_Q)>0$, then $P_Q$ has interior, and the cut
  is a relatively open subset of $P_Q\cap\Sph$. A convex cone with
  interior is the closure of its interior, so the cut has positive measure
  unless it is empty. It is empty exactly when $\ip{u}{\hat z}\leq0$ on $P_Q$,
  that is, when $\hat z$ lies in the dual cone of $P_Q$, which is the cone
  generated by $Q$. So under the hypothesis the cut has positive measure, and by
  Fubini the set $V^+$ of $v$ with $x_1(v)<x_2(v)$ has positive measure. For
  $v\in V^+$, $N(v)>0$: if $x_2\leq x_0$ because $f>0$ on $(x_1,x_2)$, and
  otherwise because $N(v)\geq\Psi_d(x_1)$ with $x_1<\pi/2$
  (\cref{lem:psi}).
\end{proof}

\subsection{Consequences}\label{ssec:far-cons}

\begin{corollary}\label{cor:far}
  Let $d\geq3$ and $n\geq2$.
  \begin{enumerate}
    \item\label{it:far-main} $\mui\geq\Mfun(\Yi)\geq\Mfun(\Ynear)$.
    \item\label{it:far-k0} If $k_i=0$, then
      $\mui\geq\Psi_d(0)/Z_d>0$.
    \item\label{it:far-k1} If $k_i=1$ and $c_i$ has a far facet neighbor,
      then $\mui>\Mfun(\Ynear)$.
  \end{enumerate}
\end{corollary}

\begin{proof}
  \ref{it:far-main} Delete the far facet neighbors one at a time, using
  \cref{thm:far} at each step, and apply \cref{lem:route}.

  \ref{it:far-k0} Delete all far facet neighbors but one, $z$. Then
  $\mui\geq\Mfun(\{z\})=\int_{\{\alpha_z<\pi/2\}}f(\alpha_z)\dd\om=\Psi_d(0)/Z_d$,
  which is positive by \cref{lem:psi}.

  \ref{it:far-k1} Let $\Ynear=\{y\}$ and let $z$ be a far facet neighbor.
  By \ref{it:far-main}'s argument $\mui\geq\Mfun(\{y,z\})$. Here
  $\om(P_{\{y\}})=\frac12$, and $\hat z\neq\hat y$ by
  \cref{lem:neighbours}\ref{it:cl-rep}, so $\hat z$ is not in the ray
  $\R_{\geq0}\hat y$. By \cref{thm:far},
  $\Mfun(\{y,z\})>\Mfun(\{y\})=\Mfun(\Ynear)$.
\end{proof}

In case~\ref{it:case-few} of \cref{prop:cases}, \cref{cor:far} and
\cref{lem:admissible} reduce $\mui\geq0$ to the Key Proposition
(\cref{prop:key}).

%% file: sec6-keyprop.tex
\section{Proof of the Key Proposition}\label{sec:keyprop}

In this section $d\geq5$ unless a statement gives another range, $Q$ is an admissible list
(\cref{def:admissible}) with $k=\abs{Q}\leq\mstar-1$ vectors, $E=\EQ$ and
$L=\LQ$. By \cref{lem:near}\ref{it:near-sep} the points of $E$ are pairwise at
angle greater than $\gz$, and $\zeta(E)\leq t(L)\leq t(2)$ because $t$ is
decreasing. We treat each value of $k$ directly. For $k\leq2$, and for
$k=3$ when $d\leq41$, the functional is controlled by explicit functions of
the angles between the points of $E$ (\cref{ssec:k01,ssec:k2,ssec:k3}). For
larger $k$ we bound it below through the distribution of the angle from a
point of the sphere to the nearest point of $E$
(\cref{ssec:distribution,ssec:fw-only,ssec:dp-bounds}). \Cref{ssec:keyprop-proof}
assembles the proof.

By~\eqref{eq:M-compare} it is enough, except for \cref{lem:five-norms} and
for the equality cases with $k\leq2$, to bound $\Mfun(E,L_0)$ for a suitable
$L_0\leq L$, and this depends only on the directions. Those exceptions also
use the norms of the vectors of $Q$. We write
\[
  \Mfun(E,L_0)=\Kd\int_{\Sph}w_{L_0}(\alpha_E)\dd\om+(2-\Kd)\,\theta(E)-2 ,
\]
and recall that $w_{L_0}=1$ on $[\pi/2,\pi]$, so that
$\Kd\int_{\{\alpha_E\geq\pi/2\}}w_{L_0}(\alpha_E)\dd\om=\Kd\,\theta(E)$.

\subsection{At most one vector}\label{ssec:k01}

\begin{lemma}\label{lem:k01}
  Let $d\geq2$.
  \begin{enumerate}
    \item\label{it:k01-cap} For every $e\in\Sph$,
      $\Kd\int_{\{\alpha_e<\pi/2\}}w_2(\alpha_e)\dd\om=1$, that is,
      $\Mfun(\{e\},2)=0$.
    \item\label{it:k01-one} If $\norm{y}\geq2$, then $\Mfun(\{y\})\geq0$, with
      equality if and only if $\norm{y}=2$.
  \end{enumerate}
\end{lemma}

\begin{proof}
  \ref{it:k01-cap} Let $\Cset=\{0,2e\}$, a sausage of two balls, and let
  $D_1$ be the cell of $0$. Its Voronoi cell is $\{x:\ip{x}{e}\leq1\}$ and
  $N_1=\{u:\ip ue\leq0\}$, so $\theta_1=\frac12=\theta(\{e\})$. Let
  $\alpha=\alpha_e(u)<\pi/2$. The wall is at distance $\sec\alpha$ along $u$,
  and \cref{lem:bounds}\ref{it:b-capsule} gives
  $\rho_1(u)\geq\min\{\sec\alpha,\csc\alpha\}$. Conversely, if
  $\csc\alpha<\sec\alpha$ then $\cot\alpha<1$, and a point $tu$ with
  $\csc\alpha<t\leq\sec\alpha$ projects to $[0,2e]$ at distance $t\sin\alpha>1$,
  so it lies outside $\conv\Cset+\Ball^d$. Hence
  $\rho_1(u)=\min\{\sec\alpha,\csc\alpha\}=w_2(\alpha)^{1/d}$, since
  $\min\{\sec\alpha,\csc\alpha\}\leq\sqrt2$. With $\rho_1=1$ on $N_1$,
  \eqref{eq:radial-1} gives $\mu_1=\Mfun(\{e\},2)$, and $\mu_1=0$ by
  \cref{lem:collinear}.

  \ref{it:k01-one} Let $e=\hat y$ and $\lambda=\norm y/2\geq1$. On the set
  $\{\alpha_e<\pi/2\}$ we have
  $w_{\{y\}}=\min\{\lambda\sec\alpha_e,\csc\alpha_e,\sqrt2\}^d\geq w_2(\alpha_e)$,
  so $\Mfun(\{y\})\geq\Mfun(\{e\},2)=0$. If $\lambda>1$, then for small
  $\alpha_e$ the left side is $\min\{\lambda\sec\alpha_e,\sqrt2\}^d>\sec^d\alpha_e$, which is the
  right side; the inequality is strict on a set of positive measure. If
  $\lambda=1$ the two kernels agree.
\end{proof}

\subsection{Two vectors}\label{ssec:k2}

For $0<\gamma\leq\pi$ let $\Gamma_2(\gamma)=\Mfun(\{e_1,e_2\},2)$, where
$e_1,e_2\in\Sph$ are at angle $\gamma$; by rotation invariance it depends
only on $\gamma$. The normal cone $\{u:\ip u{e_1}\leq0,\ \ip u{e_2}\leq0\}$
is the product of a planar wedge of angle $\pi-\gamma$ with the orthogonal
complement of the plane of $e_1,e_2$, so
$\theta(\{e_1,e_2\})=(\pi-\gamma)/(2\pi)$ (as in \cref{ex:triangle}).

\begin{lemma}\label{lem:gamma2-closed}
  Let $d\geq3$. For $0<\gamma\leq\pi$,
  \[
    \Gamma_2(\gamma)\geq\frac{(\pi-\gamma)-\Kd\cot(\gamma/2)}{\pi} ,
  \]
  with equality for $\pi/2\leq\gamma\leq\pi$. In particular
  $\Gamma_2>0$ on $[\pi/2,\pi)$ and $\Gamma_2(\pi)=0$, and if $d\geq8$, then
  $\Gamma_2>0$ on $[\gz,\pi)$.
\end{lemma}

\begin{proof}
  Let $\Pi$ be the plane of $e_1,e_2$. For $u\in\Sph$ write the orthogonal
  projection of $u$ to $\Pi$ in polar coordinates $(r,\varphi)$, with
  $\varphi$ measured from $e_1$ toward $e_2$. The image of $\om$ is the
  product of the uniform measure $\dd\varphi/(2\pi)$ on the circle and the
  measure $\nu(\dd r)=(d-2)\,r(1-r^2)^{(d-4)/2}\dd r$ on $[0,1]$, and
  $\cos\alpha_{e_1}(u)=r\cos\varphi$. For $0\leq\varphi\leq\pi/2$ let
  \[
    j(\varphi)=\int_0^1w_2\bigl(\arccos(r\cos\varphi)\bigr)\,\nu(\dd r).
  \]
  With $c=r\cos\varphi$ we have $w_2(\arccos c)\leq(1-c^2)^{-d/2}$, with
  equality if $c\leq1/\sqrt2$, in particular if $\pi/4\leq\varphi\leq\pi/2$.
  With $s=r^2$, $a=\cos^2\varphi$ and $m=(d-2)/2$,
  \begin{align*}
    \int_0^1(1-r^2\cos^2\varphi)^{-d/2}\,\nu(\dd r)
    &=m\int_0^1(1-s)^{m-1}(1-as)^{-m-1}\dd s\\
    &=\frac{1}{1-a}=\csc^2\varphi
  \end{align*}
  for $0<\varphi\leq\pi/2$, because $m>0$ (as $d\geq3$) and the integrand,
  without the factor $m$, is
  $-\frac{1}{m(1-a)}\frac{\dd}{\dd s}\bigl(\frac{1-s}{1-as}\bigr)^m$. Hence
  $j(\varphi)\leq\csc^2\varphi$, with equality for $\pi/4\leq\varphi\leq\pi/2$. By
  \cref{lem:k01}\ref{it:k01-cap},
  \[
    1=\Kd\int_{\{\alpha_{e_1}<\pi/2\}}w_2(\alpha_{e_1})\dd\om=\frac{\Kd}{2\pi}\int_{-\pi/2}^{\pi/2}j(\abs\varphi)\dd\varphi ,
  \]
  so $\int_0^{\pi/2}j=\pi/\Kd$, and
  \[
    \int_0^xj(\varphi)\dd\varphi=\frac{\pi}{\Kd}-\int_x^{\pi/2}j(\varphi)\dd\varphi\geq\frac{\pi}{\Kd}-\cot x\qquad\text{for }0<x\leq\frac\pi2 ,
  \]
  with equality for $x\geq\pi/4$. Let $E=\{e_1,e_2\}$. Up to a null set, the
  points with $\alpha_E<\pi/2$ that are nearer to $e_1$ are those with
  $-\pi/2<\varphi<\gamma/2$, and there $\alpha_E=\alpha_{e_1}$; symmetrically for
  $e_2$. Hence
  \[
    \Kd\int_{\{\alpha_E<\pi/2\}}w_2(\alpha_E)\dd\om
    =2\cdot\frac{\Kd}{2\pi}\Bigl(\frac{\pi}{\Kd}+\int_0^{\gamma/2}j\Bigr)
    \geq2-\frac{\Kd}{\pi}\cot\frac\gamma2 ,
  \]
  with equality for $\gamma\geq\pi/2$. Adding
  $\Kd\theta(E)+(2-\Kd)\theta(E)-2=(\pi-\gamma)/\pi-2$ gives the formula.

  For the sign put $x=\pi-\gamma\in[0,\pi/2]$. Then
  $\pi\Gamma_2(\gamma)=x-\Kd\tan(x/2)=\tan(x/2)\bigl(x\cot(x/2)-\Kd\bigr)$. The
  function $x\cot(x/2)$ decreases on $(0,\pi)$, its derivative being
  $(\sin x-x)/(2\sin^2(x/2))<0$, so on $(0,\pi/2]$ it is at least
  $\frac\pi2\cot\frac\pi4=\frac\pi2$. Since $\Kd\leq K_3=\frac43<\frac\pi2$
  (\cref{lem:constants}\ref{it:const-mono}), $\Gamma_2(\gamma)>0$ for $\pi/2\leq\gamma<\pi$.

  For $d\geq8$ and $\gz\leq\gamma<\pi$ write the bound as
  $\cot(\gamma/2)\bigl(\xi(\gamma)-\Kd\bigr)/\pi$ with
  $\xi(\gamma)=(\pi-\gamma)\tan(\gamma/2)$. Since
  $\xi'(\gamma)=\bigl((\pi-\gamma)-\sin\gamma\bigr)/(2\cos^2(\gamma/2))>0$ on
  $(0,\pi)$, and $\tan(\gz/2)=1/\sqrt7$ because $\cos\gz=\frac34$,
  \[
    \xi(\gamma)\geq\xi(\gz)=\frac{\pi-\gz}{\sqrt7}>0.9142>0.8591>K_8=\frac{105\pi}{384}\geq\Kd .
  \]
  So $\Gamma_2(\gamma)>0$.
\end{proof}

\begin{lemma}[certified by computer; Supplement, item S.2]\label{lem:gamma2-cert}
  Let $5\leq d\leq7$. Then $\Gamma_2(\gamma)>0$ for every $\gamma\in[\gz,\pi/2]$.
\end{lemma}

For $d\leq7$ the lower bound of \cref{lem:gamma2-closed} is negative at
$\gz$, at $d=7$ only barely: $K_7=\frac{32}{35}$ exceeds $\xi(\gz)$ by
$4.3\cdot10^{-5}$. The computation S.2 gives more on the interval
$[\gz,\pi/2]$ of \cref{lem:gamma2-cert}: $\Gamma_2\geq0.0671$ if $d=5$,
$\Gamma_2\geq0.1015$ if $d=6$, and $\Gamma_2\geq0.1199$ if $d=7$.

\begin{corollary}\label{cor:k2}
  If $k=2$, then $\Mfun(Q)\geq0$, with equality if and only if
  $Q=\{y,-y\}$ with $\norm{y}=2$.
\end{corollary}

\begin{proof}
  Let $\gamma\in(\gz,\pi]$ be the angle between the two directions. By
  \eqref{eq:M-compare}, $\Mfun(Q)\geq\Mfun(E,2)=\Gamma_2(\gamma)$, which is
  positive for $\pi/2\leq\gamma<\pi$ by \cref{lem:gamma2-closed}, for
  $d\geq8$ and $\gamma<\pi/2$ by the same lemma, and for $d\leq7$ and
  $\gamma\leq\pi/2$ by \cref{lem:gamma2-cert}. If
  $\gamma=\pi$, then $Q=\{ae,-be\}$ with $a,b\in[2,2\sqrt2)$. If $a>2$, then
  near $e$ the kernel $w_Q=\min\{\frac a2\sec\alpha_e,\csc\alpha_e,\sqrt2\}^d$
  exceeds $w_2(\alpha_E)=\sec^d\alpha_e$ on a set of positive measure, as in
  the proof of \cref{lem:k01}, and $\Mfun(Q)>\Gamma_2(\pi)=0$; likewise if
  $b>2$. If $a=b=2$, then $w_Q=w_2(\alpha_E)$ and $\Mfun(Q)=\Gamma_2(\pi)=0$.
\end{proof}

\subsection{Three vectors}\label{ssec:k3}

For $0<\gamma\leq\pi$ put $\psi_d(\gamma)=\Gamma_2(\gamma)+\gamma/(2\pi)$.

\begin{lemma}\label{lem:gamma3-exact}
  Let $d\geq2$ and let $E=\{e_1,e_2,e_3\}\subset\Sph$ have pairwise angles
  $\gamma_{12},\gamma_{13},\gamma_{23}\in(0,\pi]$, and put
  $R(E)=\int_{\{\max_j\alpha_{e_j}<\pi/2\}}w_2\bigl(\max_j\alpha_{e_j}\bigr)\dd\om$.
  Then
  \[
    \Mfun(E,2)=\psi_d(\gamma_{12})+\psi_d(\gamma_{13})+\psi_d(\gamma_{23})-1+\Kd\,R(E),
  \]
  and $R(E)\geq\theta(E)$, with $R(E)>0$ if and only if $\theta(E)>0$.
\end{lemma}

\begin{proof}
  For a random point $u$ of $\Sph$ and $x<\pi/2$, inclusion and exclusion give
  \[
    \mathbf 1\{\alpha_E\leq x\}=\sum_{i<j}\mathbf 1\{\alpha_{\{e_i,e_j\}}\leq x\}
    -\sum_j\mathbf 1\{\alpha_{e_j}\leq x\}+\mathbf 1\Bigl\{\max_j\alpha_{e_j}\leq x\Bigr\}.
  \]
  Taking expectations, each term is a distribution function on $[0,\pi/2)$,
  and integrating $w_2$ against the identity gives
  \[
    \int_{\{\alpha_E<\pi/2\}}w_2(\alpha_E)\dd\om
    =\sum_{i<j}\int_{\{\alpha_{\{e_i,e_j\}}<\pi/2\}}w_2(\alpha_{\{e_i,e_j\}})\dd\om-\frac{3}{\Kd}+R(E),
  \]
  using \cref{lem:k01}\ref{it:k01-cap}. By the definition of $\Gamma_2$ and
  the value of $\theta$ for two points, the pair integral is
  $\bigl(\Gamma_2(\gamma_{ij})+1+\gamma_{ij}/\pi\bigr)/\Kd$. Hence
  \[
    \Mfun(E,2)=\sum_{i<j}\Bigl(\Gamma_2(\gamma_{ij})+\frac{\gamma_{ij}}{\pi}\Bigr)+\Kd R(E)+2\theta(E)-2 .
  \]
  It remains to show $2\theta(E)=1-(\gamma_{12}+\gamma_{13}+\gamma_{23})/(2\pi)$.
  As for two points, $\theta(E)$ is the normalized measure of the polar cone
  of $E$ within the sphere of the span $V$ of $E$. If $\dim V=3$, this cone is
  a spherical triangle with angles $\pi-\gamma_{ij}$, and by Girard's formula
  its area is $2\pi-\sum\gamma_{ij}$, out of $4\pi$. If $\dim V=2$ and $E$ lies
  in an open half-plane, the cone is a wedge of angle $\pi-\max\gamma_{ij}$
  and $\sum\gamma_{ij}=2\max\gamma_{ij}$. Otherwise $0\in\conv E$, so
  $\theta(E)=0$, and the three directions cut the circle of $V$ into arcs
  $\gamma_{ij}$ with $\sum\gamma_{ij}=2\pi$.

  Finally $w_2\geq1$, so $R(E)\geq\om\{u:\ip u{e_j}>0\text{ for all }j\}$,
  which equals $\theta(E)$ by the symmetry $u\mapsto-u$. If $\theta(E)=0$,
  then $0\in\conv E$ and no $u$ has all $\ip u{e_j}>0$, so $R(E)=0$.
\end{proof}

\begin{lemma}[certified by computer; Supplement, item S.3]\label{lem:gamma3-cert}
  Let $d\in[5,41]$ be an integer, and let $E\subset\Sph$ have three points
  with pairwise angles in $[\gz,\pi]$. Then $\Mfun(E,2)>0$.
\end{lemma}

The computation S.3 gives more. Let $E$ be as in \cref{lem:gamma3-cert}.
\begin{enumerate}
  \item\label{it:g3-all} If $d\geq12$, then
    $\psi_d(\gamma_{12})+\psi_d(\gamma_{13})+\psi_d(\gamma_{23})\geq1.0029$ for
    every triple $\gamma_{12},\gamma_{13},\gamma_{23}\in[\gz,\pi]$, the
    triangle inequalities among them not required. With the angles of $E$,
    \cref{lem:gamma3-exact} gives $\Mfun(E,2)\geq0.0029+\Kd R(E)$.
  \item\label{it:g3-low} If $d\leq11$, then $\Mfun(E,2)\geq0.00024$.
\end{enumerate}

\begin{corollary}\label{cor:k3}
  If $5\leq d\leq41$ and $k=3$, then $\Mfun(Q)>0$.
\end{corollary}

\begin{proof}
  By \eqref{eq:M-compare}, $\Mfun(Q)\geq\Mfun(E,2)$, and the angles of $E$ lie
  in $(\gz,\pi]$, so \cref{lem:gamma3-cert} gives $\Mfun(E,2)>0$.
\end{proof}

\subsection{The distribution of the nearest angle}\label{ssec:distribution}

For a finite set $E\subset\Sph$ let
\[
  G_E(x)=\om\{u\in\Sph:\alpha_E(u)\leq x\},\qquad 0\leq x\leq\pi .
\]
It is non-decreasing and right-continuous, $G_E(\pi)=1$, and
$\int_{\Sph}w(\alpha_E)\dd\om=\int_{[0,\pi]}w\dd G_E$ for every bounded Borel
function $w$ on $[0,\pi]$. The set $\{\alpha_E\leq x\}$ is the union of the
closed caps of radius $x$ about the points of $E$, each of measure $C_d(x)$
(\cref{ssec:constants}). A \emph{$k$-code at
separation $\gamma$} is a set of exactly $k$ points of $\Sph$ whose
pairwise angles are at least $\gamma$.

\begin{lemma}\label{lem:constraints}
  Let $d\geq3$ and $k\geq1$, let $E$ be a $k$-code at separation $\gamma\in(0,\pi/2]$, and let $G=G_E$.
  \begin{enumerate}[label=\textup{(\roman*)},ref=(\roman*)]
    \item\label{it:c-ex} $G(x)=k\,C_d(x)$ for $0\leq x\leq\gamma/2$.
    \item\label{it:c-ub} $G(x)\leq\min\{1,k\,C_d(x)\}$ for $0\leq x\leq\pi$.
    \item\label{it:c-lv} For $0\leq x<y\leq\pi$,
      $G(y)\geq C_d\bigl(C_d^{-1}(G(x))+y-x\bigr)$, with $C_d(r)=1$ for
      $r\geq\pi$. Equivalently, $U(x)=C_d^{-1}(G(x))-x$ is non-decreasing
      on the set where $G<1$.
    \item\label{it:c-hl} If $\zeta(E)\leq t$ with $t\in[0,1)$, and
      $r=\arccos t$, then $G(x)\leq1-C_d(r-x)$ for $0\leq x\leq r$.
    \item\label{it:c-fw} $G$ is absolutely continuous, and for almost
      every $x\in(\gamma/2,\pi/2)$,
      \[
        G'(x)\geq k\,C_d'(x)\Bigl[1-(k-1)\,C_{d-1}\bigl(\beta(x)\bigr)\Bigr]_+,
        \qquad \beta(x)=\arccos\frac{\tan(\gamma/2)}{\tan x}.
      \]
    \item\label{it:c-sub} If $\gamma=\gz$ and $k\leq d$, then $G\geq G_{\mathcal S_k}$,
      where $\mathcal S_k$ is a $k$-code all of whose pairwise inner products are
      $\frac34$.
  \end{enumerate}
\end{lemma}

The constraints \ref{it:c-ex}--\ref{it:c-lv} hold for every $k$-code at
separation $\gamma$, \ref{it:c-hl} encodes the empty cap of an admissible
list, \ref{it:c-fw} uses that $E$ has exactly $k$ points, and \ref{it:c-sub}
compares $E$ with the most clustered code.

\begin{proof}
  \ref{it:c-ex} and \ref{it:c-ub}: the caps of radius $x\leq\gamma/2$ about
  distinct points of $E$ meet only in null sets, and the measure of a union is
  at most the sum.

  \ref{it:c-lv} The function $\alpha_E$ is $1$-Lipschitz for the geodesic
  distance, so the $(y-x)$-neighborhood of $A=\{\alpha_E\leq x\}$ lies in
  $\{\alpha_E\leq y\}$. The closed set $A$ is non-empty, as $k\geq1$. By the
  isoperimetric inequality~\eqref{eq:isoperimetric}, the neighborhood has
  measure at least
  $C_d(C_d^{-1}(\om(A))+y-x)$. Applying
  the increasing function $C_d^{-1}$ gives the second form when $G(y)<1$.

  \ref{it:c-hl} Some $u^*$ has $\max_{\eta\in E}\ip{u^*}{\eta}\leq t$, that is,
  $\alpha_E(u^*)\geq r$. If $\angle(u,u^*)<r-x$ then
  $\alpha_E(u)\geq r-\angle(u,u^*)>x$. So $\{\alpha_E\leq x\}$ misses an open
  cap of radius $r-x$.

  \ref{it:c-fw} Let $V_\eta=\{u:\angle(u,\eta)\leq\angle(u,\eta')\text{ for all }\eta'\in E\}$
  for $\eta\in E$. These sets cover $\Sph$ and meet only in null sets, and
  $\alpha_E=\angle(\cdot,\eta)$ on $V_\eta$. In geodesic polar coordinates
  $u=\cos s\,\eta+\sin s\,v$ about $\eta$, with $v$ in the unit sphere
  $S_\eta$ of $\eta^\perp$ and $\dd\om=C_d'(s)\dd s\,\dd\sigma_\eta(v)$ for the
  normalized measure $\sigma_\eta$ on $S_\eta$,
  \[
    G(x)=\sum_{\eta\in E}\int_0^xC_d'(s)\,\Omega_\eta(s)\dd s,\qquad
    \Omega_\eta(s)=\sigma_\eta\{v:\cos s\,\eta+\sin s\,v\in V_\eta\}.
  \]
  So $G$ is absolutely continuous with $G'=C_d'\sum_\eta\Omega_\eta$. Fix
  $\eta'\neq\eta$ in $E$ at angle $\gamma'\geq\gamma$, and let
  $q=\cos s\,\eta+\sin s\,v$ with $0<s<\pi/2$. If $\gamma'=\pi$, then
  $\ip q{\eta'}=-\cos s<\ip q\eta$, so $q$ is not nearer to $\eta'$ than to $\eta$. Otherwise
  write $\eta'=\cos\gamma'\,\eta+\sin\gamma'\,v'$ with $v'\in S_\eta$; then
  $\ip q{\eta'}>\ip q\eta$ holds if and only if
  $\ip v{v'}>\tan(\gamma'/2)/\tan s$, using
  $(1-\cos\gamma')/\sin\gamma'=\tan(\gamma'/2)$. This is an open cap in $S_\eta$
  of radius $\arccos(\tan(\gamma'/2)/\tan s)\leq\beta(s)$, empty when
  $s\leq\gamma'/2$. Since $q\notin V_\eta$ only if $q$ is strictly nearer to
  some $\eta'$, $\Omega_\eta(s)\geq1-(k-1)C_{d-1}(\beta(s))$, and also
  $\Omega_\eta\geq0$. Sum over the $k$ points.

  \ref{it:c-sub} This is \cref{lem:sub} with $p=k$.
\end{proof}

Integrating \ref{it:c-fw} from $\gamma/2$ and using \ref{it:c-ex} gives the
pointwise lower bound
\begin{equation}\label{eq:fw-pointwise}
  G(x)\geq k\,C_d(\gamma/2)+\int_{\gamma/2}^{x}k\,C_d'(s)\Bigl[1-(k-1)\,C_{d-1}\bigl(\beta(s)\bigr)\Bigr]_+\dd s
\end{equation}
for $\gamma/2\leq x<\pi/2$. The bound is exact as long as the caps removed
in the proof are disjoint, and it is weak once many neighbors of a point
are within $2x$; the constraint~\ref{it:c-lv} takes over there.

For a bounded Borel function $w$ on $[0,\pi]$ and a class $\mathcal E$ of
codes, let $\mathcal Z(w,\mathcal E)$ be the infimum of $\int w\dd G$ over all
non-decreasing right-continuous functions $G$ on $[0,\pi]$ with $G(\pi)=1$
that satisfy those of the constraints of \cref{lem:constraints} that hold on
$\mathcal E$. Then
\[
  \int_{\Sph}w(\alpha_E)\dd\om\geq\mathcal Z(w,\mathcal E)\qquad\text{for every }E\in\mathcal E .
\]
\Cref{sec:computer} explains how a certified lower bound for $\mathcal Z$ is
computed: on a grid, the constraint~\ref{it:c-lv} becomes monotonicity of a
grid path, and the minimization is a shortest-path problem
(\cref{lem:dp-sound}).

\subsection{A bound from the Voronoi regions alone}\label{ssec:fw-only}

In high dimensions the constraint \cref{lem:constraints}\ref{it:c-fw}, which
comes from the Voronoi regions of the points of $E$ on the sphere, suffices by
itself, and then no minimization is needed. For integers $k\geq1$ and $0\leq x<\pi/2$ let
\[
  \phi_{d,k}(x)=
  \begin{cases}
    k\,C_d'(x), & 0\leq x\leq\gz/2,\\
    k\,C_d'(x)\bigl[1-(k-1)\,C_{d-1}\bigl(\beta(x)\bigr)\bigr]_+, & \gz/2<x<\pi/2,
  \end{cases}
\]
with $\beta(x)=\arccos(\tan(\gz/2)/\tan x)$ as in
\cref{lem:constraints}\ref{it:c-fw} at $\gamma=\gz$, and put
\[
  B(d,k)=1+\int_0^{\pi/2}\bigl(w_2(x)-1\bigr)\,\phi_{d,k}(x)\dd x .
\]

\begin{lemma}\label{lem:fw-only}
  Let $d\geq3$ and $k\geq1$, and let $E$ be a $k$-code at separation
  $\gz$. Then $\int_{\Sph}w_2(\alpha_E)\dd\om\geq B(d,k)$ and
  \[
    \Mfun(E,2)\geq\Kd\bigl(B(d,k)-\Td\bigr)+(2-\Kd)\,\theta(E).
  \]
  If $B(d,k)>\Td$, then every list $Q$ of $k$ vectors of norm at least $2$
  whose directions form a $k$-code at separation $\gz$ has $\Mfun(Q)>0$.
\end{lemma}

\begin{proof}
  Since $w_2=1$ on $[\pi/2,\pi]$ and $G_E(\pi)=1$,
  $\int w_2(\alpha_E)\dd\om=1+\int_{[0,\pi/2)}(w_2-1)\dd G_E$. By
  \cref{lem:constraints}\ref{it:c-ex},\ref{it:c-fw}, $G_E$ is absolutely
  continuous with $G_E'\geq\phi_{d,k}$ almost everywhere on $[0,\pi/2)$, and
  $w_2-1\geq0$ there. This gives the first claim, and the second follows
  from~\eqref{eq:Mfun} and $\Kd\Td=2$. The last claim follows
  by~\eqref{eq:M-compare}, since $\Kd<2$.
\end{proof}

\begin{lemma}[certified by computer; Supplement, item S.4]\label{lem:fw-cert}
  For every integer $d\in[42,99]$ and every integer $k\in[3,d]$,
  $B(d,k)\geq1.1421\,\Td$.
\end{lemma}

For larger $d$ the bound is proved for all $d$ at once. Put
\[
  \hat s_d(t)=\frac{\sqrt7\,(1-t^2/7)^{(d-2)/2}}{(d-2)\,t\,Z_{d-1}}\qquad(0<t\leq1),
\]
and, for $M=400$, $a_i=i/M$, $3\leq k\leq d$, $0<a<1$ and $K_0\geq3$,
\begin{align*}
  S_k(d)&=\frac kM\sum_{i=1}^{M-1}\Bigl(1-(1+a_i^2)^{-d/2}\Bigr)\bigl[1-(k-1)\,\hat s_d(a_i)\bigr]_+ ,\\
  \Lambda(d)&=K_0(1-a)\Bigl(1-(1+a^2)^{-d/2}\Bigr)\bigl(1-(d-1)\,\hat s_d(a)\bigr).
\end{align*}

\begin{lemma}[certified by computer at $d=100$; Supplement, item S.5]\label{lem:fw-check}
  With $a=\frac34$ and $K_0=11$: $S_k(100)>1.0364\cdot\frac{200}{99}$ for
  $3\leq k\leq10$, $\Lambda(100)>1.0460\cdot\frac{200}{99}$, and
  $1-99\,\hat s_{100}(\frac34)>0.768$.
\end{lemma}

\begin{lemma}\label{lem:fw-large}
  For every $d\geq100$ and every integer $k\in[3,d]$, $B(d,k)>\Td$.
\end{lemma}

\begin{proof}
  By \cref{lem:constants}\ref{it:const-Z}, $B(d,k)>\Td$ if and only if
  $Z_dB(d,k)>2d/(d-1)$. On $[\pi/4,\pi/2)$, $w_2(x)=\csc^dx$ and
  $C_d'(x)=\sin^{d-2}x/Z_d$. Substituting $t=\cot x$,
  \[
    Z_d\bigl(w_2(x)-1\bigr)C_d'(x)\dd x=(\csc^2x-\sin^{d-2}x)\dd x
    =-\Bigl(1-(1+t^2)^{-d/2}\Bigr)\dd t ,
  \]
  and, as $\tan(\gz/2)=1/\sqrt7$, $\beta(x)=\arccos(t/\sqrt7)$. Since
  \[
    \int_0^\beta\sin^{d-3}u\dd u\leq\frac{1}{\cos\beta}\int_0^\beta\sin^{d-3}u\cos u\dd u=\frac{\sin^{d-2}\beta}{(d-2)\cos\beta},
  \]
  we have $C_{d-1}(\beta(x))\leq\hat s_d(t)$, and $C_{d-1}(\beta(x))$
  decreases in $t$. The integrand of $B(d,k)-1$ is non-negative. Drop it on
  $[0,\pi/4]$ and for $t<1/M$, drop the constant $1$, and on each
  $t$-interval $[a_i,a_{i+1}]$ bound $1-(1+t^2)^{-d/2}$ below by its value at
  $a_i$ and $C_{d-1}(\beta)$ above by $\hat s_d(a_i)$. This gives
  $Z_dB(d,k)\geq S_k(d)$. The same argument on the single interval $[a,1]$,
  with $k\geq K_0$ and $k-1\leq d-1$, gives $Z_dB(d,k)\geq\Lambda(d)$ for
  $K_0\leq k\leq d$, provided $1-(d-1)\hat s_d(a)\geq0$.

  Now let $d$ grow. By \cref{lem:constants}\ref{it:const-Z},
  \[
    \frac{\hat s_{d+1}(t)}{\hat s_d(t)}=\Bigl(1-\frac{t^2}{7}\Bigr)^{1/2}\frac{(d-2)\,Z_{d-1}}{(d-1)\,Z_d}\leq\Bigl(1-\frac{t^2}{7}\Bigr)^{1/2}<1 ,
  \]
  and $1-(1+a_i^2)^{-d/2}$ increases with $d$, so for fixed $k$, $S_k(d)$ is
  non-decreasing in $d$, while $2d/(d-1)$ decreases. Also
  $d\,\hat s_{d+1}(a)/((d-1)\hat s_d(a))\leq\frac{d}{d-1}(1-a^2/7)^{1/2}$,
  which decreases in $d$ and equals $0.9686\ldots<1$ at $d=100$ and
  $a=\frac34$; so $(d-1)\hat s_d(a)$ is non-increasing and $\Lambda(d)$
  non-decreasing for $d\geq100$. By \cref{lem:fw-check}, for every
  $d\geq100$ we get $S_k(d)>2d/(d-1)$ for $3\leq k\leq10$, and
  $1-(d-1)\hat s_d(\frac34)>0$ and $\Lambda(d)>2d/(d-1)$, which covers
  $11\leq k\leq d$.
\end{proof}

\begin{corollary}\label{cor:fw-high}
  Let $d\geq42$ and $3\leq k\leq d$. Then $\Mfun(Q)>0$.
\end{corollary}

\begin{proof}
  The directions of $Q$ form a $k$-code at separation $\gz$
  (\cref{lem:near}\ref{it:near-sep}), and $B(d,k)>\Td$ by
  \cref{lem:fw-cert,lem:fw-large}. So \eqref{eq:M-compare} and
  \cref{lem:fw-only} give
  $\Mfun(Q)\geq\Kd\bigl(B(d,k)-\Td\bigr)+(2-\Kd)\,\theta(\EQ)>0$.
\end{proof}

\subsection{The certified bounds for four or more vectors}\label{ssec:dp-bounds}

Let $\mathcal P$ be the set of pairs $(d,k)$ with $5\leq d\leq41$ and
$4\leq k\leq\mstar-1$ (so $k\leq d$ for $d\geq23$), excluding $(5,4)$, $(5,5)$, $(6,4)$, $(7,4)$ and the
pairs $(5,k)$ with $6\leq k\leq11$.

\begin{lemma}[certified by computer; Supplement, item S.6]\label{lem:dp-bounds}
  The following bounds hold.
  \begin{enumerate}
    \item\label{it:dp-main} For every $(d,k)\in\mathcal P$ and every
      $k$-code $E\subset\Sph$ at separation $\gz$ with
      $\zeta(E)\leq t(2)$,
      \[
        \int_{\Sph}w_2(\alpha_E)\dd\om\geq(1+2.6\cdot10^{-4})\,\Td .
      \]
    \item\label{it:dp-five} For $d=5$, $6\leq k\leq11$, and
      $L_0=2.04$ if $k\in\{10,11\}$, $L_0=2.10$ if $7\leq k\leq9$, $L_0=2.2$ if
      $k=6$: for every $k$-code $E\subset S^4$ at separation $\gz$ with
      $\zeta(E)\leq t(L_0)$,
      \[
        \int_{S^4}w_{L_0}(\alpha_E)\dd\om\geq(1+2.6\cdot10^{-4})\,T_5 .
      \]
  \end{enumerate}
\end{lemma}

The next two lemmas cover the remaining pairs.

\begin{lemma}[certified by computer; Supplement, items S.11 and S.12; proved in \cref{app:five-from-four}]\label{lem:small}
  Let $(d,k)\in\{(5,4),(5,5),(6,4),(7,4)\}$ and let $Q$ be an admissible list
  in $\R^d$ with $k$ vectors. Then $\Mfun(Q)>0$.
\end{lemma}

\begin{lemma}[certified by computer; Supplement, item S.9]\label{lem:five-norms}
  Let $d=5$, let $6\leq k\leq11$, and let $Q$ be an admissible list in $\R^5$
  with $k$ vectors and $\LQ<L_0$, where $L_0$ is as in
  \cref{lem:dp-bounds}\ref{it:dp-five}. Then $\Mfun(Q)\geq1.0\cdot10^{-4}$.
\end{lemma}

The proof of \cref{lem:small} starts from
$\Mfun(Q)\geq\Mfun(\EQ,2)$, which holds by~\eqref{eq:M-compare}. For four
vectors, \cref{lem:box-ineq} bounds the decrease of $\Mfun(\cdot,2)$ from a
code $F$ to a code $E$ whose angles are at least those of $F$ by integrals
over the intervals between their angles, and S.11 subdivides the six angles
into boxes so that this bound gives $\Mfun(E,2)>0$ for every $4$-code $E$ at
separation $\gz$. For five vectors, $4\Mfun(E,2)$ is bounded below by the sum
of a functional $\mathfrak N$ over the five subcodes of four points
(\cref{thm:subcode-B}), and S.12 bounds $\mathfrak N$ below on boxes by the
analogue of \cref{lem:box-ineq} (\cref{lem:layer-box}), applied either to
$\mathfrak N$ itself or, through \cref{lem:region3}, to the triples of the
code. A second proof, by the computations S.7
and S.8, is given in \cref{app:second-small}.

\Cref{lem:five-norms} subdivides the lists by the number of their vectors
whose norms lie in each of three ranges; within each class the mutual
distances give a separation that depends on the two norms, and the
constraints of \cref{lem:constraints} are supplemented by those of
\cref{ssec:app-five}. \Cref{sec:computer} describes the computations for
\cref{lem:dp-bounds,lem:small,lem:five-norms}.

\subsection{Proof of the Key Proposition}\label{ssec:keyprop-proof}

\begin{proof}[Proof of \cref{prop:key}]
  If $k=0$, $\Mfun(Q)=0$. If $k=1$ or $k=2$, use \cref{lem:k01} or
  \cref{cor:k2}. If $d\geq42$, then $\mstar-1=d$, and for $3\leq k\leq d$
  \cref{cor:fw-high} gives $\Mfun(Q)>0$. Let $d\leq41$. If $k=3$, use
  \cref{cor:k3}. Let $4\leq k\leq\mstar-1$; we show $\Mfun(Q)>0$.

  Suppose first that $(d,k)\in\mathcal P$. By \cref{lem:near} and
  \cref{def:admissible}, $E$ is a $k$-code at separation $\gz$ with
  $\zeta(E)\leq t(L)\leq t(2)$. By~\eqref{eq:M-compare} and
  \cref{lem:dp-bounds}\ref{it:dp-main},
  \begin{align*}
    \Mfun(Q)\geq\Mfun(E,2)
    &=\Kd\int_{\Sph}w_2(\alpha_E)\dd\om+(2-\Kd)\theta(E)-2\\
    &\geq5.2\cdot10^{-4}+(2-\Kd)\theta(E)>0 ,
  \end{align*}
  using $\Kd\Td=2$.

  Suppose next that $d=5$ and $6\leq k\leq11$. If $L\geq L_0$, then
  $\zeta(E)\leq t(L)\leq t(L_0)$, and the same computation with
  \cref{lem:dp-bounds}\ref{it:dp-five} and $\Mfun(Q)\geq\Mfun(E,L_0)$ gives
  $\Mfun(Q)\geq5.2\cdot10^{-4}$. If $L<L_0$, use \cref{lem:five-norms}.

  The remaining four pairs are \cref{lem:small}.

  Collecting the cases, $\Mfun(Q)\geq0$ always, and $\Mfun(Q)=0$ only for
  $k\leq2$, where \cref{lem:k01,cor:k2} identify the equality cases as $Q$
  empty, $Q=\{y\}$ or $Q=\{y,-y\}$ with $\norm y=2$.
\end{proof}

For $4\leq k\leq\mstar-1$ the proof gives more: if $(d,k)\in\mathcal P$ then
$\Mfun(Q)\geq5.2\cdot10^{-4}+(2-\Kd)\theta(\EQ)$, and if $d\geq42$ then
$\Mfun(Q)\geq\Kd(B(d,k)-\Td)+(2-\Kd)\theta(\EQ)$; so the margin is bounded
below uniformly over the lists of $k$ vectors, and it grows with the angle of
the normal cone.

%% file: sec7-levy.tex
\section{Cells with many near neighbors}\label{sec:levy}

In this section $\hi<\taud$ and $k_i\geq\mstar$, where $\mstar$ is given in
\cref{tab:mstar}; in particular $\mstar=d+1$ for $d\geq23$. The cell may be
unbounded, and $c_i$ may be a vertex of
$\conv\Cset$. We keep $c_i=0$, write $X=\{\hat y:y\in\Yi\}$ for the
directions of all facet neighbors, so that $\alpha_X(u)$ is the angle
from $u$ to the nearest of them.

\subsection{The facet decomposition for an arbitrary cell}\label{ssec:facet-general}

Let
\[
  \chi_d(x)=
  \begin{cases}
    \max\{\csc x,1\}^d-\Td, & x>\pi/4,\\
    0, & x\leq\pi/4,
  \end{cases}
\]
with $\csc x$ read as $1$ for $x\geq\pi/2$.

\begin{proposition}\label{prop:facet-general}
  For every cell with $n\geq2$ and $d\geq5$,
  \[
    \int_{\Sph}\rhoi^d\dd\om-\Td\geq\int_{\Sph}\chi_d\bigl(\alpha_X(u)\bigr)\dd\om(u).
  \]
\end{proposition}

\begin{proof}
  Choose $R\geq2$ so large that the cube $Q_R=[-R,R]^d$ contains
  $\conv\Cset+\Ball^d$ and its interior meets the relative interior of every facet of
  $\Hi$, and put $H'=\Hi\cap Q_R$. Then $H'$ is a polytope,
  $\Ball^d\subseteq H'$, $\Di\subseteq H'$, and the facets of $H'$ are the sets
  $F_y'=F_y\cap Q_R$, $y\in\Yi$, together with facets of $Q_R$, every point of
  which has norm at least $R$. Tile $H'$ by the pyramids over its facets and
  argue on each as in the proof of \cref{prop:facet-decomp}.

  On a facet $F'_y$, directions through points with $s\leq1$ satisfy
  $\alpha_y\leq\pi/4$, hence $\alpha_X\leq\pi/4$ and $\chi_d(\alpha_X)=0$; and there
  $\rhoi=\rho_{H'}$, since $\rho_{H'}\leq\rho_H$ and the capsule bound applies as
  before. They contribute $\frac1d\ell_yI'_y$, where $I'_y$ is the integral
  $I_y$ of \cref{ssec:facets} taken over $F'_y$. Every other direction $u$
  exits $H'$ at a point of norm at least $\min\{\sqrt2,R\}=\sqrt2$, so
  $\rho_H(u)\geq\sqrt2$. If $\alpha_X(u)<\pi/2$, applying
  \cref{lem:bounds}\ref{it:b-capsule} to the facet neighbor nearest to $u$
  gives $\rhoi(u)\geq\min\{\sqrt2,\csc\alpha_X(u)\}$, and in any case
  $\rhoi\geq1$. Hence
  $\rhoi(u)^d-\Td\geq\min\{\sqrt2,\max\{\csc\alpha_X(u),1\}\}^d-\Td\geq\chi_d(\alpha_X(u))$,
  using $2^{d/2}>\Td$ when $\alpha_X(u)\leq\pi/4$. Summing as in
  \cref{prop:facet-decomp},
  \[
    \kappa_d\Bigl(\int\rhoi^d\dd\om-\Td\Bigr)\geq\frac1d\sum_{y\in\Yi}\ell_yI'_y+\kappa_d\int\chi_d(\alpha_X)\dd\om .
  \]
  It remains to see $I'_y\geq0$. If $\ell_y\geq\taud$ this is clear.
  Otherwise the proofs of
  \cref{lem:facet-d8,lem:facet-d67,lem:facet-d5} apply verbatim to $F'_y$. They use only three facts:
  points of $W_y$ on a second bounding hyperplane of $H'$, in particular the
  points on the relative boundary of $F'_y$, have $s\geq\rho_2(\ell_y)$; the
  vertices of a flag satisfy~\eqref{eq:VI} and~\eqref{eq:R}; and points on
  faces of codimension two in $F'_y$ have $s\geq\rho_3(\ell_y)$. All three hold
  for points on facets of $Q_R$, which have norm at least
  $R\geq2>\sqrt{2k/(k+1)}$ for every $k$, as well as for points on bisectors.
\end{proof}

\subsection{The isoperimetric comparison}\label{ssec:levy-comparison}

Recall the cap measure $C_d$ and the isoperimetric
inequality~\eqref{eq:isoperimetric} of \cref{ssec:constants}, with the
notation $A_t$ used there.

For finite $X\subset\Sph$ put $p_X(t)=\om\{u:\alpha_X(u)>t\}$. If
$0<p_X(\pi/4)<1$, define
\[
  R(X)=\frac\pi4+C_d^{-1}\bigl(p_X(\tfrac\pi4)\bigr),
\]
and let
\[
  \Phi_d(R)=\bigl(2^{d/2}-\Td\bigr)\,C_d\bigl(R-\tfrac\pi4\bigr)
    -\int_{\pi/4}^{\pi/2}w_d(t)\,C_d(R-t)\dd t,
\]
where $w_d(t)=d\csc^dt\cot t$.

\begin{theorem}\label{thm:levy}
  For every finite $X\subset\Sph$ with $0<p_X(\pi/4)<1$,
  \[
    \int_{\Sph}\chi_d(\alpha_X)\dd\om\geq\Phi_d\bigl(R(X)\bigr).
  \]
\end{theorem}

\begin{proof}
  For $x>\pi/4$, $\chi_d(x)=(2^{d/2}-\Td)-\int_{\pi/4}^{\min\{x,\pi/2\}}w_d(t)\dd t$,
  since $\int_{\pi/4}^{b}w_d=2^{d/2}-\csc^db$. As $w_d\geq0$ on
  $[\pi/4,\pi/2]$, Tonelli's theorem gives
  \[
    \int\chi_d(\alpha_X)\dd\om=\bigl(2^{d/2}-\Td\bigr)p_X(\tfrac\pi4)-\int_{\pi/4}^{\pi/2}w_d(t)\,p_X(t)\dd t .
  \]
  Let $A=X_{\pi/4}$, a non-empty finite union of closed caps, with
  $\om(A)=1-p_X(\frac\pi4)=C_d(r_A)$. For $t\geq\pi/4$,
  $X_t=A_{t-\pi/4}$: a point within $t$ of $X$ is within $t-\frac\pi4$ of the
  point at distance $\frac\pi4$ from $X$ on a shortest arc, and conversely by
  the triangle inequality. The isoperimetric inequality~\eqref{eq:isoperimetric} gives
  $1-p_X(t)\geq C_d(r_A+t-\frac\pi4)$, that is,
  $p_X(t)\leq C_d(R(X)-t)$. Substituting this, and
  $p_X(\frac\pi4)=C_d(R(X)-\frac\pi4)$, proves the claim.
\end{proof}

Equality holds when every $X_t$ is a cap. The bound $\Phi_d(R)$ is the value
of $\int\chi_d$ for the angle function $\max\{0,R-\operatorname{dist}(u,e)\}$
of a dense configuration filling the complement of a cap of radius $R$.

\begin{lemma}\label{lem:R-bounds}
  Let $X\subset\Sph$ be finite.
  \begin{enumerate}
    \item\label{it:R-cap} If $\max_u\alpha_X(u)=R_h>\pi/4$, then
      $p_X(\pi/4)\geq C_d(R_h-\pi/4)>0$, and $R(X)\geq R_h$ if $R(X)$ is
      defined.
    \item\label{it:R-sub} If $X'\subseteq X$ and $R(X)$ and $R(X')$ are
      defined, then $R(X)\leq R(X')$.
    \item\label{it:R-count} If $X'$ has $m\geq1$ points with pairwise angles
      at least $\gamma\leq\pi/2$, and $R(X')$ is defined (so that
      $R(X')>\pi/4$), then
      \[
        R(X')\leq R_{\max}(m,\gamma)\eqdef\pi+\frac\gamma2-C_d^{-1}\Bigl(m\,C_d\bigl(\tfrac\gamma2\bigr)\Bigr).
      \]
  \end{enumerate}
\end{lemma}

\begin{proof}
  \ref{it:R-cap} If $\alpha_X(e)=R_h$, then $\alpha_X>\frac\pi4$ on the open
  cap of radius $R_h-\frac\pi4$ about $e$, so
  $p_X(\frac\pi4)\geq C_d(R_h-\frac\pi4)$. \ref{it:R-sub} A larger set has
  smaller $\alpha_X$, hence smaller $p_X(\frac\pi4)$. \ref{it:R-count} The open
  caps of radius $\gamma/2$ about the points of $X'$ are disjoint, so
  $\om(X'_{\gamma/2})\geq mC_d(\gamma/2)=C_d(r')$. As in the proof of
  \cref{thm:levy}, $X'_{\pi/4}=(X'_{\gamma/2})_{\pi/4-\gamma/2}$, and the
  isoperimetric inequality gives
  $1-p_{X'}(\frac\pi4)\geq C_d(r'+\frac\pi4-\frac\gamma2)$, that is,
  $p_{X'}(\frac\pi4)\leq C_d(\frac{3\pi}4-r'+\frac\gamma2)$. As
  $p_{X'}(\frac\pi4)>0$, applying $C_d^{-1}$ gives the claim.
\end{proof}

\subsection{The threshold}\label{ssec:threshold}

Put $R_*=\arccos t(2)=\arccos\bigl(\frac1{\sqrt3}-\frac12\bigr)=85.5637\ldots^\circ$.

\begin{table}[ht]
  \centering
  \caption{The threshold $\mstar$ used in \cref{prop:cases,prop:key,prop:phi,thm:many}. For
    $d\geq23$, $\mstar=d+1$.}
  \label{tab:mstar}
  \begin{tabular}{@{}l*{9}{c}@{}}
    \toprule
    $d$ & 5 & 6 & 7 & 8 & 9 & 10 & 11 & 12 & 13\\
    $\mstar$ & 36 & 39 & 39 & 37 & 35 & 34 & 32 & 31 & 29\\
    \midrule
    $d$ & 14 & 15 & 16 & 17 & 18 & 19 & 20 & 21 & 22\\
    $\mstar$ & 28 & 28 & 27 & 26 & 26 & 26 & 25 & 25 & 25\\
    \bottomrule
  \end{tabular}
\end{table}

For $d\leq22$, $\mstar$ is given by \cref{tab:mstar}, and \cref{lem:phi-cert}
below holds with these values. For $6\leq d\leq22$, $\mstar$ is the least
$m$ with $\Phi_d>0$ on $[R_*,R_{\max}(m,\gz)]$, with $R_{\max}(m,\gz)$
rounded up to $10^{-4}$ degrees: the programs of the Supplement for item
S.10 also certify that $\Phi_d$ is negative at $R_{\max}(\mstar-1,\gz)$,
rounded up in the same way. At $d=5$ an evaluation in floating point places
the zero of $\Phi_5$ beyond $R_*$ at $146.72^\circ$, between
$R_{\max}(36,\gz)$ and $R_{\max}(35,\gz)$. For $d\geq23$ we take
$\mstar=d+1$. The Key Proposition then concerns lists of at most $d$
vectors, and \cref{sec:keyprop} treats these at every $d\geq23$; for
$d\geq42$, lists of three or more vectors are treated by \cref{cor:fw-high},
which is stated for $3\leq k\leq d$. \Cref{prop:phi} below
gives $\Phi_d>0$ on $[R_*,R_{\max}(d+1,\gz)]$.

\begin{lemma}\label{lem:phi-closed}
  For $\pi/4<R<\pi$,
  \begin{multline*}
    \Phi_d(R)=C_d\bigl(R-\tfrac\pi2\bigr)-\Td\,C_d\bigl(R-\tfrac\pi4\bigr)\\
    +\frac{(\sin R-\cos R)^{d-1}-\max\{0,-\cos R\}^{d-1}}{(d-1)\,Z_d\sin R} .
  \end{multline*}
\end{lemma}

\begin{proof}
  Recall that $C_d'(r)=\sin^{d-2}r/Z_d$ on $(0,\pi)$ and $C_d'=0$ on
  $(-\infty,0)$. Since $w_d(t)=-\frac{\dd}{\dd t}\csc^dt$,
  integration by parts gives
  \[
    \int_{\pi/4}^{\pi/2}w_d(t)\,C_d(R-t)\dd t
    =2^{d/2}C_d\bigl(R-\tfrac\pi4\bigr)-C_d\bigl(R-\tfrac\pi2\bigr)
    -\int_{\pi/4}^{\pi/2}\csc^dt\,C_d'(R-t)\dd t ,
  \]
  and the last integrand vanishes for $t>R$. With $v=\cot t$,
  $\sin(R-t)=\sin t\,(v\sin R-\cos R)$ and $\csc^2t\dd t=-\dd v$, so
  \[
    Z_d\int_{\pi/4}^{\min\{R,\pi/2\}}\csc^dt\,C_d'(R-t)\dd t
    =\int_{\max\{0,\cot R\}}^1(v\sin R-\cos R)^{d-2}\dd v ,
  \]
  which equals the last term of the claim, because $v\sin R-\cos R$ is $0$
  at $v=\cot R$ and $-\cos R$ at $v=0$.
\end{proof}

\begin{lemma}\label{lem:phi-left}
  For every $d\geq4$, $\Phi_d>0$ on $(\pi/4,\pi/2]$.
\end{lemma}

\begin{proof}
  For $\pi/4<R\leq\pi/2$, in \cref{lem:phi-closed} the term
  $C_d(R-\frac\pi2)$ and the term $\max\{0,-\cos R\}^{d-1}$ vanish. Put $x=R-\pi/4\in(0,\pi/4]$, so that
  $\sin R-\cos R=\sqrt2\sin x$. Since
  $Z_dC_d(x)=\int_0^x\sin^{d-2}\leq\sin^{d-1}x/((d-1)\cos x)\leq\sqrt2\sin^{d-1}x/(d-1)$
  and $\sin R\leq1$,
  \[
    (d-1)Z_d\,\Phi_d(R)\geq\sin^{d-1}x\,\bigl(2^{(d-1)/2}-\sqrt2\,\Td\bigr),
  \]
  which is positive if $2^{d-2}>\Td^2$. By
  \cref{lem:constants}\ref{it:const-K}, $\Td^2<2(d+1)/\pi$, and
  $2^{d-2}>2(d+1)/\pi$ for $d\geq4$: at $d=4$ this is $4>10/\pi$, and the left
  side doubles at each step while the right side grows by $2/\pi$.
\end{proof}

\begin{lemma}[certified by computer; Supplement, item S.10]\label{lem:phi-cert}
  The following hold.
  \begin{enumerate}
    \item\label{it:phi-cert-low} For every integer $d\in[5,41]$ and every
      $R\in[R_*,R_{\max}(\mstar,\gz)]$, $\Phi_d(R)>0$.
    \item\label{it:phi-cert-high} For every integer $d\in[42,129]$ and
      every $R\in[\pi/2,R_{\max}(d+1,\gz)]$, $\Phi_d(R)>0$.
  \end{enumerate}
\end{lemma}

The computation S.10 gives more on these intervals: $\Phi_d\geq0.00024$
in~\ref{it:phi-cert-low} (\cref{tab:margins}), and $\Phi_d\geq0.0115$
in~\ref{it:phi-cert-high}, the least of the bounds for $42\leq d\leq129$
being at $d=129$ (\cref{ssec:low-dim}).

\begin{lemma}\label{lem:phi-right}
  For every $d\geq130$, $\Phi_d(R)>0$ for all $R\in[\pi/2,R_{\max}(d+1,\gz)]$.
\end{lemma}

\begin{proof}
  We use \cref{lem:phi-closed}, $(d-1)Z_d\Td=2d$
  (\cref{lem:constants}\ref{it:const-Z}), $C_d(R-\frac\pi2)\geq0$ and
  $C_d\leq1$. Put $x_0=1.335$.

  \emph{(i) $\pi/2\leq R\leq2\pi/3$.} Put $\vartheta=R-\pi/2$, $c=\cos\vartheta$
  and $s=\sin\vartheta$, so that $\sin R=c$, $-\cos R=s$, and
  $x=R-\pi/4<\pi/2$ has $\sin x=(c+s)/\sqrt2$ and $\cos x=(c-s)/\sqrt2$.
  Bounding $Z_dC_d(x)$ as in \cref{lem:phi-left},
  \[
    \frac{(d-1)Z_d\,c\,\Phi_d(R)}{(c+s)^{d-1}}
    \geq1-\frac{X_d}{1-\tan\vartheta}-\Bigl(\frac{\tan\vartheta}{1+\tan\vartheta}\Bigr)^{d-1},
    \qquad X_d=\Td\,2^{-(d-2)/2}.
  \]
  The right side decreases in $\vartheta$, and it increases in $d$: the
  last term decreases, and $X_{d+1}/X_d=T_{d+1}/(\sqrt2\,\Td)<1$ because
  $T_{d+1}/\Td<(d+1)/d$, as in the proof of \cref{lem:T-growth}. At $\vartheta=\pi/6$ and $d=130$ it exceeds
  $1-3X_{130}-0.37^{129}>0.99$, since $X_{130}<5\cdot10^{-19}$.

  \emph{(ii) $2\pi/3\leq R\leq\pi-\frac14$.} Put $\delta=\pi-R\in[\frac14,\frac\pi3]$,
  $s=\sin\delta$ and $c=\cos\delta$, so that $\sin R=s$, $-\cos R=c$ and
  $\sin R-\cos R=s+c$. Dropping $C_d(R-\frac\pi2)$ and using $C_d\leq1$,
  $c\leq1$ and $s\leq1$,
  \[
    (d-1)Z_d\,s\,\Phi_d(R)\geq(s+c)^{d-1}-1-2d .
  \]
  The function $s+c=\sqrt2\sin(\delta+\pi/4)$ is concave on $[\frac14,\frac\pi3]$,
  so it is at least the smaller of its endpoint values,
  $q=\cos\frac14+\sin\frac14=1.2163\ldots$ (the other is $1.3660\ldots$). Now
  $q^{d-1}-1-2d$ increases with $d$ once $q^{d-1}\ln q>2$, and at $d=130$ it
  exceeds $9\cdot10^{10}$.

  \emph{(iii) $\pi-\frac14\leq R\leq\pi-x_0/d$.} With the notation of (ii),
  now $\delta\in[x_0/d,\frac14]$, $s\leq\delta$, and
  $s+c\geq1+\delta-\frac{\delta^2}2-\frac{\delta^3}6\geq1+\delta-\delta^2$, so
  \[
    (d-1)Z_d\,s\,\Phi_d(R)\geq(1+\delta-\delta^2)^{d-1}-1-2d\delta ,
  \]
  which is positive if
  $G(\delta)=(d-1)\ln(1+\delta-\delta^2)-\ln(1+2d\delta)>0$. Now $G'(\delta)>0$
  if and only if $(d-1)(1-2\delta)(1+2d\delta)>2d(1+\delta-\delta^2)$. On
  $[0,\frac14]$ the right side is at most $2.375\,d$, and the left side is
  concave in $\delta$, so it suffices that
  $(d-1)(1-2x_0/d)(1+2x_0)>2.375\,d$ and $(d-1)(1+d/2)/2>2.375\,d$. Both
  differences increase with $d$, and at $d=130$ they are $154.9\ldots$ and
  $3948.25$. Hence $G$ increases on $[x_0/d,\frac14]$, and, by
  $\ln(1+u)\geq u-u^2/2$ for $u\geq0$,
  \[
    G(\delta)\geq G(x_0/d)\geq x_0\Bigl(1-\frac1d\Bigr)\Bigl(1-\frac{1.5\,x_0}{d}\Bigr)-\ln(1+2x_0),
  \]
  which increases with $d$ and equals $0.0041\ldots$ at $d=130$.

  \emph{(iv) $R_{\max}(d+1,\gz)\leq\pi-x_0/d$.} Let $a=\gz/2$, so that
  $\sin a=1/(2\sqrt2)$ and $\cot a=\sqrt7$. By the definition of $R_{\max}$
  it suffices that $C_d(a+x_0/d)\leq(d+1)C_d(a)$. For $0<\delta<\pi/2-a$,
  $Z_d\bigl(C_d(a+\delta)-C_d(a)\bigr)\leq\delta\sin^{d-2}(a+\delta)$ and
  $Z_dC_d(a)\geq\int_0^a\sin^{d-2}x\cos x\dd x=\sin^{d-1}a/(d-1)$; and
  $\sin(a+\delta)/\sin a=\cos\delta+\sqrt7\sin\delta\leq e^{\sqrt7\delta}$. So
  \[
    \frac{C_d(a+x_0/d)}{C_d(a)}\leq1+\frac{(d-1)x_0}{d\sin a}\,e^{\sqrt7x_0}
    \leq1+2\sqrt2\,x_0\,e^{\sqrt7x_0}=130.11\ldots\leq d+1 .
  \]

  By (iv), the intervals of (i)--(iii) cover $[\pi/2,R_{\max}(d+1,\gz)]$.
\end{proof}

\begin{proposition}\label{prop:phi}
  Let $d\geq5$. Then $\Phi_d(R)>0$ for every $R$ with
  $R_*\leq R\leq R_{\max}(\mstar,\gz)$.
\end{proposition}

\begin{proof}
  For $d\leq41$ the claim is \cref{lem:phi-cert}\ref{it:phi-cert-low}. For $d\geq42$, $\mstar=d+1$; on
  $[R_*,\pi/2]$ use \cref{lem:phi-left}, as $R_*>\pi/4$, and on
  $[\pi/2,R_{\max}(d+1,\gz)]$ use
  \cref{lem:phi-cert}\ref{it:phi-cert-high} for $d\leq129$ and
  \cref{lem:phi-right} for $d\geq130$.
\end{proof}

\subsection{The theorem}\label{ssec:levy-theorem}

\begin{theorem}\label{thm:many}
  Let $d\geq5$. If $\hi<\taud$ and $k_i\geq\mstar$, then
  \[
    \int_{\Sph}\rhoi^d\dd\om-\Td\geq\Phi_d\bigl(R(X)\bigr)>0 ,
  \]
  and $\mui>0$.
\end{theorem}

\begin{proof}
  Let $R_h=\max_u\alpha_X(u)=\arccos\zetai$. If $\zetai\leq0$ then
  $R_h\geq\pi/2$. Otherwise $\zetai<(\taud-1)/\Lmin\leq(\tau_5-1)/2<0.067$
  by \cref{lem:constants}\ref{it:const-tau}, so $R_h>86.1^\circ>R_*$. In
  either case $p_X(\pi/4)>0$ by \cref{lem:R-bounds}\ref{it:R-cap}, and $p_X(\pi/4)<1$ since $X\neq\varnothing$;
  so $R(X)$ is defined and $R(X)\geq R_h>R_*$. Let $X'=\Ei\subseteq X$.
  Since $\alpha_{X'}\geq\alpha_X$ and $X'\neq\varnothing$,
  $0<p_X(\pi/4)\leq p_{X'}(\pi/4)<1$, so $R(X')$ is defined. The
  $k_i\geq\mstar$ points of $X'$ are pairwise at angle greater than $\gz$
  (\cref{lem:near}), so by \cref{lem:R-bounds}\ref{it:R-sub},\ref{it:R-count}
  and since $R_{\max}(m,\gz)$ decreases in $m$,
  $R(X)\leq R_{\max}(k_i,\gz)\leq R_{\max}(\mstar,\gz)$. Now
  \cref{prop:facet-general,thm:levy,prop:phi} give the first claim, and
  \eqref{eq:radial-1} gives $\mui\geq\Kd\,\Phi_d(R(X))+(2-\Kd)\thi>0$.
\end{proof}

%% file: sec9-proof.tex
\section{Proof of the main results}\label{sec:proof}

\subsection{The local inequality}\label{ssec:proof-local}

\begin{proof}[Proof of \cref{thm:local}]
  Let $d\geq5$ and fix $i$. If $n=1$, then $\mui=0$
  (\cref{ssec:definitions}). If $n\geq2$ and the centers lie on a line, then,
  numbered along the line, consecutive centers are at distance at least $2$,
  and \cref{lem:collinear} gives every margin explicitly; each is
  non-negative. Otherwise, by \cref{prop:cases},
  the cell of $c_i$ is in exactly one of the cases \ref{it:case-ball},
  \ref{it:case-few} and \ref{it:case-many}.

  In case \ref{it:case-ball}, $\mui\geq0$ by \cref{thm:ball}. In case
  \ref{it:case-few}, $\mui\geq\Mfun(\Ynear)$ by
  \cref{cor:far}\ref{it:far-main}, the list $\Ynear$ is admissible by
  \cref{lem:admissible}, and it has $k_i\leq\mstar-1$ vectors, so
  $\Mfun(\Ynear)\geq0$ by the Key Proposition (\cref{prop:key}). In case \ref{it:case-many},
  $\mui>0$ by \cref{thm:many}. This proves the first statement.

  For the second statement, let $c_i$ be a vertex of $\conv\Cset$ whose
  Voronoi cell has at least two facets, that is, $m_i\geq2$; then $n\geq3$.
  By \cref{prop:cases}, case
  \ref{it:case-ball} does not occur, and in case \ref{it:case-many} the
  inequality is strict. Consider case \ref{it:case-few}, where
  $\mui\geq\Mfun(\Ynear)$ by \cref{cor:far}\ref{it:far-main}, and let
  $Q=\Ynear$ and $E=\Ei$.
  \begin{itemize}[leftmargin=*]
    \item $k_i\geq2$. By \cref{lem:neighbours}\ref{it:cl-cone}, $\Ni$ lies in
      the polar cone $\{u:\ip u\eta\leq0\text{ for all }\eta\in E\}$, so
      $\theta(E)\geq\thi>0$ by \cref{lem:neighbours}\ref{it:cl-vertex}. Two
      opposite vectors have $\theta=0$, so $Q$ is not an equality case of
      the Key Proposition, and $\mui\geq\Mfun(Q)>0$.
    \item $k_i=1$. Since $m_i\geq2$, $c_i$ has a far facet neighbor, and
      \cref{cor:far}\ref{it:far-k1} and \cref{lem:k01}\ref{it:k01-one} give
      $\mui>\Mfun(Q)\geq0$.
    \item $k_i=0$. Then $\mui\geq\Psi_d(0)/Z_d>0$ by
      \cref{cor:far}\ref{it:far-k0}.\qedhere
  \end{itemize}
\end{proof}

With \cref{thm:local} proved, \cref{ssec:deduction} proves \cref{thm:main}
for every $d\geq5$.

\subsection{Where the dimension enters}\label{ssec:where-d}

The dimension enters the proof of \cref{thm:local} in four ways.
\begin{enumerate}[label=\textup{(\arabic*)},ref=(\arabic*)]
  \item\label{it:dim-facets} The facet integrals of \cref{sec:ball} are bounded by hand for
    $d\geq6$, using $(\frac43)^{(d-2)/2}\geq\Td$ for $d\geq8$
    (\cref{lem:T-growth}) and two explicit estimates for $d=6,7$; at $d=5$
    they need a certified inequality (\cref{lem:d5-cert}).
  \item\label{it:dim-side} The numerical side conditions $\taud\leq\tau_5<1.134$ and
    $\taud^2<\frac43$, used in \cref{sec:ball} and in \cref{thm:many}
    (and in \cref{lem:admissible} for $d\geq5$), hold for every $d\geq5$
    (\cref{lem:constants}).
  \item\label{it:dim-functions} The functions of one, two or three angles: $\Psi_d>0$ on
    $[0,\pi/2)$ for every $d\geq3$ (\cref{lem:psi}); $\Gamma_2>0$ on
    $[\gz,\pi)$ by hand for $d\geq8$, and for $d\leq7$ by
    \cref{lem:gamma2-cert} on $[\gz,\pi/2]$ and \cref{lem:gamma2-closed}
    on $[\pi/2,\pi)$; $\Mfun(E,2)>0$ for three-point codes with pairwise
    angles in $[\gz,\pi]$, by \cref{lem:gamma3-cert} for $d\leq41$; and $\Phi_d>0$ on the interval of \cref{prop:phi}, by
    \cref{lem:phi-cert} for $d\leq41$, and for $d\geq42$ by
    \cref{lem:phi-left} on $(\pi/4,\pi/2]$, with \cref{lem:phi-cert} for
    $d\leq129$ and \cref{lem:phi-right} for $d\geq130$ on the rest.
  \item\label{it:dim-codes} The codes of four or more points (three or more for $d\geq42$):
    \cref{lem:dp-bounds,lem:small,lem:five-norms}, established separately for each
    $d\leq41$; \cref{lem:fw-cert} for $42\leq d\leq99$; and \cref{lem:fw-large}
    for $d\geq100$, with the finite check \cref{lem:fw-check} at $d=100$.
\end{enumerate}
Thus every certified inequality used concerns a dimension $d\leq129$, and
for $d\geq130$ the only one the proof uses is \cref{lem:fw-check}, at $d=100$.

At $d=4$ the proof as written lacks three things: a bound for the facet
integrals of item~\ref{it:dim-facets}; the side condition $\taud\leq\tau_5<1.134$ of
item~\ref{it:dim-side}, which is false there, as $\tau_4>1.14$; and the certified
inequalities of items~\ref{it:dim-functions} and~\ref{it:dim-codes}, together with the threshold $\mstar$,
which is defined only for $d\geq5$. The hypothesis $d\geq5$ cannot be
removed from \cref{thm:local}: by the theorem of Gandini and
Zucco~\cite{GandiniZucco1992} the sausage is not optimal in $\R^4$ for
$n=375\,769$, so in dimension $4$ some cell of some packing has $\mui<0$.
Rogers' bound for cells inside $\conv\Cset+\Ball^d$ already fails at $d=4$
(\cref{rem:rogers-cell}).

%% file: sec8-computer.tex
\section{The certified computations}\label{sec:computer}

This section states what the lemmas labeled ``certified by computer''
assert, with their certified bounds, and describes the computations that
establish them.
Each such lemma concerns an explicit bounded family of parameters and is
established separately for each integer $d$ in its range. The items are
numbered as in the Supplement, which indexes the programs and their output
by these numbers. The proof written in this paper uses S.1--S.6, S.11, S.12,
S.9 and S.10, in this order; S.7 and S.8 carry out the second proof of
\cref{lem:small} and are described with it, in
\cref{ssec:second-computations}. For S.1--S.10 the Supplement lists every
output file with its SHA-256 checksum, and a script for each item checks
that the files are those listed and that the hash of the program's source,
which its records print, is that of the program listed. S.11 and S.12 are
checked in the formal proof, described in \cref{ssec:formal}, on certificate
data (\cref{ssec:four-point}). A second program, written independently of
the programs that generated the certificate data and of the formal proof,
certifies S.11 and S.12 again in ball arithmetic, on the subdivisions,
tuples and step function of the certificate data. The Supplement contains
its source files and the records of its runs, and these are checked in the
same way as the files of S.1--S.10. \Cref{ssec:dp,ssec:four-point} use the
notation of \cref{app:lemmas,app:five-from-four} and can be read after those
appendices.

\subsection{The certified statements}\label{ssec:items}

\Cref{tab:items} lists the twelve items, the lemma that each one establishes,
its family, and a certified lower bound over the whole family. Its last
column says what the formal proof, which does not rely
on the programs of the Supplement, establishes for each item: the same bound
on the same family (same), the positivity that the lemma states, without the
certified bound (${>}0$), or,
for the items of the second proof of \cref{lem:small}, nothing (none).

\begin{table}[!tp]
  \centering
  \small
  \caption{The certified computations, listed in the order of the proof and
    numbered as in the Supplement; S.7 and S.8, below the line, carry out the
    second proof of \cref{lem:small} (\cref{app:second-small}). The column ``second'' says whether the item was also
    computed by a second, independently written program, on the whole
    family or on part of it.}
  \label{tab:items}
  \setlength{\tabcolsep}{3pt}
  \begin{tabular}{@{}l>{\raggedright\arraybackslash}p{0.19\linewidth}>{\raggedright\arraybackslash}p{0.26\linewidth}>{\raggedright\arraybackslash}p{0.25\linewidth}ll@{}}
    \toprule
    item & statement & family & certified bound & second & formal\\
    \midrule
    S.1 & \cref{lem:d5-cert} & the simplices $\Delta'$ for $d=5$, $\ell\in[1,\tau_5)$, Gram entries in $(0,1]$ & positive on every box (\cref{ssec:bnb}) & no & same\\
    S.2 & \cref{lem:gamma2-cert} & two directions at angle $\gamma\in[\gz,\pi/2]$, $5\leq d\leq7$ & $\Gamma_2\geq0.0671$ & no & ${>}0$\\
    S.3 & \cref{lem:gamma3-cert} & three directions with angles in $[\gz,\pi]$, $5\leq d\leq41$ & $\Mfun(E,2)\geq0.00024$ ($d\leq11$); $\sum\psi_d-1\geq0.0029$ ($d\geq12$) & part & ${>}0$\\
    S.4 & \cref{lem:fw-cert} & $B(d,k)$, $42\leq d\leq99$, $3\leq k\leq d$ & $B(d,k)/\Td\geq1.1421$ & part & same\\
    S.5 & \cref{lem:fw-check} & the sums $S_k(100)$, $3\leq k\leq10$, $\Lambda(100)$, and $1-99\,\hat s_{100}(\frac34)$ & as stated in the lemma & no & same\\
    S.6 & \cref{lem:dp-bounds} & $k$-codes at separation $\gz$, $(d,k)\in\mathcal P$, and $d=5$, $6\leq k\leq11$ & $\int w_{L_0}(\alpha_E)\dd\om\geq(1+2.6\cdot10^{-4})\Td$ & yes & same\\
    S.11 & \cref{lem:small}, $k=4$ (\cref{rem:box-ineq}) & $4$-tuples in $\Sph$, $5\leq d\leq7$, angles in $[a_0,b_0]$ (\cref{ssec:four-point}) & $\Mfun(E,2)\geq2^{-48}$ & yes & same\\
    S.12 & \cref{lem:small}, $(5,5)$ (\cref{cor:five-from-four}) & $4$-tuples in $S^4$, angles in $[a_0,b_0]$ & $\mathfrak N(E)\geq2^{-48}$ & yes & same\\
    S.9 & \cref{lem:five-norms} & lists of $6$ to $11$ vectors in $\R^5$ with small least norm & $\Mfun(Q)\geq1.0\cdot10^{-4}$ & part & same\\
    S.10 & \cref{lem:phi-cert} & $\Phi_d$ on $[R_*,R_{\max}(\mstar,\gz)]$, $5\leq d\leq41$, and on $[\pi/2,R_{\max}(d+1,\gz)]$, $42\leq d\leq129$ & $\Phi_d\geq0.00024$ ($d\leq41$); $\Phi_d\geq0.0115$ ($d\geq42$) & yes & ${>}0$\\
    \midrule
    S.7 & case~\ref{it:small-flat} of \cref{app:second-small}; \cref{lem:R1-verified} & the lists of \cref{lem:small} with $\EQ$ not pointed & $\Mfun(Q)\geq0.0022$ & part & none\\
    S.8 & case~\ref{it:small-pointed} of \cref{app:second-small} & the lists of \cref{lem:small} with $\EQ$ pointed & positive on every box (\cref{ssec:second-computations}) & no & none\\
    \bottomrule
  \end{tabular}
\end{table}

The bounds for each $d\leq41$ are in \cref{tab:dp-bounds,tab:margins}, and
those for sample dimensions $d\geq42$ in \cref{tab:high}.

\subsection{Arithmetic}\label{ssec:arithmetic}

Three kinds of rigorous arithmetic are used in the programs of the Supplement.
\begin{enumerate}[label=\textup{(\roman*)},ref=(\roman*)]
  \item Interval arithmetic with outward rounding in multiple precision:
    the interval type of mpmath~\cite{mpmath} (version~1.3.0), at $30$ to
    $40$ decimal digits or $113$ to $600$ bits, and the ball arithmetic of
    Arb~\cite{Arb2017}, part of FLINT~\cite{FLINT}, through
    python-flint~\cite{pythonflint} (version~0.9.0), at $96$ to $456$ bits,
    including its rigorous numerical integration.
  \item Binary64 floating-point arithmetic with directed rounding: after
    each operation the result is moved to its floating-point predecessor or
    successor, so that the exact result is enclosed, under the hypotheses
    (A1)--(A4) stated in \cref{ssec:app-dp}. Transcendental constants are
    taken from a multiple-precision evaluation and rounded outward. Array
    operations use NumPy~\cite{NumPy2020}; in S.1 the bound on each box is
    computed by code compiled with Numba~\cite{Numba2015}, with the
    optimizations that may change a rounded result disabled. In S.1 and S.9
    no elementary function of the C library is used. In S.1, where a block
    of operations is evaluated with rounding to nearest, an a priori bound
    for its rounding error is subtracted. In S.9 the elementary functions
    enter only through enclosures computed in multiple precision or in ball
    arithmetic, rounded outward to integer multiples of $2^{-40}$ (the
    multiple-precision values after an outward margin, as in hypothesis
    (A3)), and the minimization is carried out in integer arithmetic.
  \item Exact rational arithmetic, for constants such as $T_5=\frac{15}8$.
\end{enumerate}
No inequality in S.1--S.12 rests on the value returned by a numerical
optimizer or by a linear programming solver. Except in S.8
(\cref{ssec:second-computations}), floating-point evaluations, including
quadrature routines of SciPy~\cite{SciPy2020}, are used only to choose
subdivisions and as independent checks. The programs are written in
Python. The output of several items also records runs of their tests on
deliberately falsified versions of the inequality, which the tests report
as violated.

\subsection{Functions of one, two or three variables}\label{ssec:low-dim}

\emph{S.2} (\cref{lem:gamma2-cert}). $\Gamma_2$ is enclosed on intervals of $\gamma$ of width $2^\circ$
($1^\circ$ for $d=6$) by interval Riemann sums for a one-dimensional
integral, obtained from the integral in the proof of
\cref{lem:gamma2-closed} by conditioning on the inner product with the
nearer of the two directions. The sums are computed in interval arithmetic
at $30$ decimal digits, with the incomplete beta function evaluated at
$40$. The intervals cover $[41.4096^\circ,90^\circ]$, and $41.4096^\circ<\gz$.

\emph{S.3} (\cref{lem:gamma3-cert}). The function $\psi_d$ is enclosed on intervals of width $2^\circ$
that cover the interval from $41.4096^\circ$ to $\pi$, and the bound
\ref{it:g3-all} stated after \cref{lem:gamma3-cert} is checked on every
triple of intervals; the triangle inequalities among the three angles are
not imposed, which only enlarges the family. For $d\leq11$, the bound
\ref{it:g3-low} is obtained from a second estimate: on each box of angles,
$\Mfun(E,2)$ is bounded below by the enclosure of $\sum\psi_d-1$ plus $\Kd$
times a lower bound for $R(E)$ on the box, either
$\theta(E)=(2\pi-\sum\gamma_{ij})/(4\pi)$ (\cref{lem:gamma3-exact}) or a
direct enclosure of $R$.

\emph{S.4} (\cref{lem:fw-cert}). $B(d,k)$ is enclosed in the ball arithmetic of Arb at $256+d$
bits, with a subdivision into $32\,001$ intervals with end points rational
in $\tan x$ and $\cot x$. The factor by which $\phi_{d,k}$ differs from
$k\,C_d'$, which is $1$ up to $\gz/2$ and $[1-(k-1)C_{d-1}(\beta(x))]_+$
beyond, is non-increasing in $x$ and is bounded below on each interval by
its value at the right end point, so $\gz/2$ need not be an end point.
The functions $C_{d-1}$ and $C_d$ are enclosed twice, by a recursion and by the incomplete beta function, and the two enclosures are
required to overlap. A second program, which does not share code with the first, reproduces the
enclosures for $45\leq d\leq99$.

\emph{S.5} (\cref{lem:fw-check}). The nine sums and $1-99\,\hat s_{100}(\frac34)$
are enclosed in the interval arithmetic of mpmath at $256$ bits, with $Z_{99}$
and $Z_{100}$ from the recursion of \cref{lem:constants}\ref{it:const-Z}, and
each bound of the lemma is read from its own enclosure. The least of the
lower ends for the sums $S_k(100)$ is $S_3(100)\geq2.09377$; for the other
two quantities they are $\Lambda(100)\geq2.11322$ and
$1-99\,\hat s_{100}(\frac34)\geq0.76844$.
The proof of \cref{lem:fw-large} uses the last bound only through
$1-99\,\hat s_{100}(\frac34)>0$; the bound for $\Lambda(100)$ does not follow
from the constant $0.768$, as $\frac{11}4\cdot0.768<1.0460\cdot\frac{200}{99}$.

\emph{S.10} (\cref{lem:phi-cert}). For $d\leq41$ the function $\Phi_d$ is enclosed on $[85.5637^\circ,\allowbreak\lceil
R_{\max}(\mstar,\gz)\rceil]$, where $85.5637^\circ\leq R_*$ and the right end
is rounded up to $10^{-4}$ degrees (for $23\leq d\leq41$ the enclosures cover
the longer interval with $\mstar$ replaced by $24$ for $d\leq30$ and by $23$
for $d\geq31$), by two programs: one with Taylor models in the interval
arithmetic of mpmath at $113$ bits, and one with the rigorous integration of
Arb at $128$ bits. For $d=5$ the second program does not use quadrature in
its bounds: it encloses an elementary closed form of $\Phi_5$ by Taylor forms in
the ball arithmetic of Arb at $256$ bits, and uses the rigorous integration
of Arb only to check that closed form at $14$ points.
Both cover the whole interval at
every $d$. The bound for $\Phi_d$ in \cref{tab:margins} is, at each $d$, the
larger of the two programs' least lower bounds over the boxes of their
subdivisions, and neither program's least bounds alone give
$\Phi_d\geq0.00024$ at every $d\leq41$: that of the first is
$3.6\cdot10^{-5}$, at $d=13$, and that of the second $1.9\cdot10^{-4}$, at
$d=37$. For $42\leq d\leq199$ (the proof uses $d\leq129$), $\Phi_d$ is enclosed on
$[\underline R_d,R_{\max}(d+1,\gz)]$, where $\underline R_d\leq\pi/2$ is
$\arccos((\taud-1)/2)$ rounded down to $10^{-6}$ degrees and the right end
is rounded up, again by two programs of different kinds: one evaluates the
closed form of \cref{lem:phi-closed} in the interval arithmetic of mpmath at
$200+2d$ bits, without quadrature; the other evaluates the expression for
$\Phi_d$ in the proof of \cref{lem:phi-closed}, before the substitution
$v=\cot t$, with the rigorous integration of Arb at $128$ bits. The two agree
on the minimum and its location at every $d$; the minimum is at the left
end. Over $42\leq d\leq129$ the least of these lower bounds is at $d=129$,
where $\Phi_{129}\geq0.0115$.

In the formal proof, the statements of
\cref{lem:gamma2-cert,lem:gamma3-cert,lem:phi-cert} are proved by
certificates organized differently from these computations. For
$10\leq d\leq129$ the formal proof obtains $\Phi_d>0$ on $[\pi/2,2\pi/3]$ by
the argument of case~(i) of the proof of \cref{lem:phi-right}, with weaker
estimates. There $X_d=\Td\,2^{-(d-2)/2}<\frac16$, since
$X_{10}^2<\frac{22}{\pi}\cdot2^{-8}$ by
\cref{lem:constants}\ref{it:const-K} and $X_d$ decreases in $d$. At
$\vartheta=\pi/6$ the estimates of that proof give a lower bound of at least
$1-\frac16(1-3^{-1/2})^{-1}-0.37^9>0.6$; the formal proof instead bounds the
two subtracted terms of case~(i) by $3X_d$ and $\frac12$, which gives the
lower bound $\frac12-3X_d>0$. For $10\leq d\leq41$ it obtains
$\Phi_d>0$ on $[R_*,\pi/2]$ by \cref{lem:phi-left}. Its certificates for
\cref{lem:phi-cert} cover the whole interval for $d\leq9$, and the part from
$2\pi/3$ on for $d\geq10$.

\subsection{The shortest-path minimization}\label{ssec:dp}

Items S.6 and S.9 bound $\mathcal Z(w,\mathcal E)$ below by
\cref{lem:dp-sound}.

\emph{S.6} (\cref{lem:dp-bounds}). The class $\mathcal E$ of \cref{lem:dp-sound} is the set of
$k$-codes at separation $\gz$ with $\zeta(E)\leq t(L_0)$ (or with no condition on
$\zeta$), and $\varphi=w_{L_0}$. The lower bounds $f_i$ of
\cref{lem:dp-sound} are taken from \eqref{eq:fw-pointwise} and, at some
pairs, from \cref{lem:sub}; at three pairs with $k\in\{d+1,d+2\}$, from
\cref{lem:sub} applied to a subset of $d$ points. At the nodes
$x_i\geq\pi/2$, where \eqref{eq:fw-pointwise} is not stated, its value at
the last node below $\pi/2$ is used, as $G_E$ is non-decreasing.
\Cref{tab:dp-bounds} lists,
for each group of pairs $(d,k)$, which lower bounds were used, whether the
condition $\zeta(E)\leq t(L_0)$ was imposed, and the least value of
$\varepsilon_{d,k}=(\mathcal Z-\Delta)/\Td-1$, computed as in
\cref{lem:dp-sound}; so $\int w_{L_0}(\alpha_E)\dd\om\geq(1+\varepsilon_{d,k})\Td$
on the class. The grids have $1200$ to $9600$ nodes $x_i$ and
$2400$ to $38\,400$ values $U_j$. Two independently written implementations
of \cref{lem:dp-sound} were run at every pair of \cref{tab:dp-bounds}; the
second used $\gamma=41.4096^\circ$ or $\gamma/2$ equal to the largest binary64
number not exceeding $\gz/2$, and the table lists, rounded down, values at
most those it obtained.

Both choices of $\gamma$ are less than $\gz$, and
\cref{lem:dp-sound} is applied with this $\gamma$ to the class of codes at
separation $\gz$, which are codes at separation $\gamma$; so lower bounds
valid on that class may serve as $f_i$. Those of
\cref{lem:sub} are bounds for the class at $\gz$ itself, and are lower ends
of two-sided enclosures of
$1-F_d^p(\bar\rho,\bar t)$, a lower bound for $G_{\mathcal S_p}(x_i)$ by
\cref{lem:simplex-rec}\ref{it:sr-mono}, computed by
\cref{lem:simplex-rec} at an upper bound $\bar t$ for $\cos x_i$, with
$\bar\rho=\frac34$ or, at the three pairs with
$k\in\{d+1,d+2\}$, with a binary64 number
$\bar\rho\in[\frac34,\frac34+3\cdot10^{-7}]$. The table at level $j$ carries
both bounds at $2\,000\,001$ equally spaced points from a lower bound for
$-((1+(p-j-1)\rho_j)/(p-j))^{1/2}$, below which the function tabulated
vanishes, to $1$. It is computed in binary64
interval arithmetic rounded outward after every operation, with the
cosines of the nodes enclosed in multiple precision.

For $d\geq42$ we use the single integral of \cref{lem:fw-only} instead of
\cref{lem:dp-sound}: the correction $\Delta$ is proportional to the total
variation of the coefficients $b_i$ (\cref{rem:dp-remarks}), which grows like
the maximum $2^{d/2}$ of $w_2$, and for large $d$ it exceeds the margin.

\begin{table}[ht]
  \centering
  \small
  \caption{The certified bounds of \cref{lem:dp-bounds}, grouped. ``Lower
    bounds'': those used as $f_i$ in \cref{lem:dp-sound}, namely
    \eqref{eq:fw-pointwise} and \cref{lem:sub} with $p=k$, where
    L.\,\ref{lem:sub}$'$ is \cref{lem:sub} with $p=d$ and ``---'' means
    none. ``$\zeta$'': whether $\zeta(E)\leq t(L_0)$ was imposed. The last
    column gives the least value of $\varepsilon_{d,k}$ in the group,
    rounded down, and where it occurs. For $8\leq d\leq18$ the boundary
    $f_d$ between the last two groups is $15,16,17,19,22$ for $d=8,\dots,12$
    and $d+5$ for $13\leq d\leq18$.}
  \label{tab:dp-bounds}
  \begin{tabular}{@{}lllcll@{}}
    \toprule
    $d$ & $k$ & $L_0$ & $\zeta$ & lower bounds & least $\varepsilon_{d,k}$\\
    \midrule
    $30$--$41$ & $4$--$d$ & $2$ & no & \eqref{eq:fw-pointwise} & $0.2042$ at $(30,4)$\\
    $24$--$29$ & $24$--$d$ & $2$ & no & \eqref{eq:fw-pointwise} & $0.9749$ at $(24,24)$\\
    $23$--$29$ & $4$--$23$ & $2$ & no & \eqref{eq:fw-pointwise} & $0.1340$ at $(23,4)$\\
    $19$--$22$ & $(d+1)$--$(\mstar-1)$ & $2$ & yes & \eqref{eq:fw-pointwise} & $0.6421$ at $(19,20)$\\
    $14$--$22$ & $4$--$d$ & $2$ & no & \eqref{eq:fw-pointwise} & $0.0138$ at $(14,4)$\\
    $11$--$13$ & $4$ & $2$ & no & \eqref{eq:fw-pointwise}, L.\,\ref{lem:sub} & $0.0692$ at $(11,4)$\\
    $11$--$13$ & $5$--$d$ & $2$ & no & \eqref{eq:fw-pointwise} & $0.0048$ at $(11,5)$\\
    $10$ & $4$, $5$ & $2$ & no & \eqref{eq:fw-pointwise}, L.\,\ref{lem:sub} & $0.0495$ at $(10,4)$\\
    $10$ & $6$--$10$ & $2$ & no & \eqref{eq:fw-pointwise} & $0.0190$ at $(10,6)$\\
    $8$, $9$ & $4$--$6$ & $2$ & no & \eqref{eq:fw-pointwise}, L.\,\ref{lem:sub} & $0.0064$ at $(8,4)$\\
    $8$, $9$ & $7$--$d$ & $2$ & no & \eqref{eq:fw-pointwise} & $0.0036$ at $(8,7)$\\
    $8$--$18$ & $(d+1)$--$f_d$ & $2$ & yes & \eqref{eq:fw-pointwise} & $0.0418$ at $(8,9)$\\
    $8$--$18$ & $(f_d+1)$--$(\mstar-1)$ & $2$ & yes & --- & $0.00097$ at $(18,24)$\\
    $7$ & $5$--$7$ & $2$ & no & \eqref{eq:fw-pointwise}, L.\,\ref{lem:sub} & $0.0278$ at $(7,5)$\\
    $7$ & $8$ & $2$ & yes & \eqref{eq:fw-pointwise}, L.\,\ref{lem:sub}$'$ & $0.0876$\\
    $7$ & $9$--$16$ & $2$ & yes & \eqref{eq:fw-pointwise} & $0.0124$ at $(7,9)$\\
    $7$ & $17$--$38$ & $2$ & yes & --- & $0.0202$ at $(7,17)$\\
    $6$ & $5$, $6$ & $2$ & no & \eqref{eq:fw-pointwise}, L.\,\ref{lem:sub} & $0.00041$ at $(6,5)$\\
    $6$ & $7$, $8$ & $2$ & yes & \eqref{eq:fw-pointwise}, L.\,\ref{lem:sub}$'$ & $0.0154$ at $(6,8)$\\
    $6$ & $9$ & $2$ & yes & \eqref{eq:fw-pointwise} & $0.00026$\\
    $6$ & $10$--$15$ & $2$ & yes & \eqref{eq:fw-pointwise} & $0.0040$ at $(6,10)$\\
    $6$ & $16$--$38$ & $2$ & yes & --- & $0.0098$ at $(6,16)$\\
    $5$ & $12$ & $2$ & yes & \eqref{eq:fw-pointwise} & $0.0024$\\
    $5$ & $13$--$15$ & $2$ & yes & \eqref{eq:fw-pointwise} & $0.0058$ at $(5,13)$\\
    $5$ & $16$--$35$ & $2$ & yes & --- & $0.00082$ at $(5,16)$\\
    $5$ & $10$, $11$ & $2.04$ & yes & \eqref{eq:fw-pointwise} & $0.0067$ at $(5,10)$\\
    $5$ & $7$--$9$ & $2.10$ & yes & \eqref{eq:fw-pointwise} & $0.0027$ at $(5,7)$\\
    $5$ & $6$ & $2.2$ & yes & \eqref{eq:fw-pointwise} & $0.0335$\\
    \bottomrule
  \end{tabular}
\end{table}

\emph{S.9} (\cref{lem:five-norms}). A list $Q$ with $\LQ<L_0$ has at least one vector of norm in
$[2,2.04)$, $[2.04,2.10)$ or $[2.10,2.20)$, according to the block. By
\cref{lem:norm-classes}, the lists of each block are classified by the
numbers of vectors with norms in three ranges; there are $402$ classes
(\cref{rem:class-count}). In each class, the
mutual distances give for each pair of ranges a lower bound $g_{ij}$ on the
angle (\cref{lem:ds}\ref{it:ds-norms}), and $\gamma$ is the least of them
over the pairs of ranges that occur in the class.
Every class is treated by one method: \cref{lem:dp-sound}, with the first
node and $s$ as in \cref{rem:dp-x0} and $\theta_0=\arccos t(L_1)$, is applied
to the kernel of \cref{prop:norm-kernel}\ref{it:nk-tau} (which is
$w_{L_1}(\alpha_E)$ when $\mu=0$), with band infima as in
\cref{rem:kern-bands}. There $L_1$ is the lower end of the block, the
threshold $L_0$ of \cref{prop:norm-kernel}, which is not the $L_0$ of
\cref{lem:dp-bounds}, is $L_2$ or $L_3$, and $R\leq2$, or else $\mu=0$;
every choice gives a valid bound. Each lower bound $f_i$ is the largest of
\eqref{eq:fw-pointwise} at $\gamma$ and the bounds of
\cref{lem:contraction-bound}, each taken at that node if $x_i<\pi/2$, or at
an earlier node, as $G_E$ is non-decreasing.
The tables of $C_5$, $C_4$, the trigonometric functions and $\ell_5$ (by
the closed form in the proof of \cref{lem:app-lens}) are rounded outward to
integer multiples of $2^{-40}$, and each enters on the side that lowers
the bound ($\ell_5$ and $C_4$ from above, $C_5$ from below); the lower
bounds $f_i$ are rounded down to such multiples, and the minimization is carried out in integer arithmetic; a
second pass in integer arithmetic of unbounded size rechecks each bound. For $345$ classes the subset $A$ of
\cref{lem:contraction-bound} is empty (two of them were also certified with
a non-empty $A$, and both computations are recorded). For $9$ classes $A$ has five points,
and $(f_i)$ is the regular simplex $\mathcal S_5(\gamma_A)$, $\gamma_A$ the
least $g_{ij}$ with $i,j\in A$, whose value $G_{\mathcal S_5(\gamma_A)}$ is
bounded below by the tables of \cref{lem:simplex-rec}. For the remaining $48$
classes $A$ has six or seven points, and $(f_i)$ is a configuration of
rational directions chosen for each node, whose value is bounded below by
slicing (\cref{rem:union-general}). In every class the computed bound for
$\Mfun(Q)$ is positive. The least is $2\varepsilon$ with
$\varepsilon=7.5\cdot10^{-5}$, at $k=8$ in the class with $4$, $0$ and $4$
vectors in the three ranges and $\LQ\in[2,2.04)$, with seven points in $A$,
on the grid with $n=232$ and $600$ values $U_j$; over the $345$ classes with
$A$ empty the least is $\varepsilon=7.8\cdot10^{-5}$. The grids have $600$
to $38\,400$ values $U_j$.

\subsection{Branch-and-bound}\label{ssec:bnb}

Items S.1, S.11 and S.12 cover a compact set of configurations by boxes and
certify inequalities on each box in interval arithmetic. S.1 is described
here, and S.11 and S.12 in \cref{ssec:four-point}.

\emph{S.1} (\cref{lem:d5-cert}). The branch-and-bound runs over
$(\ell,g_{23},\dots,g_{45})\in[1,\hat\ell]\times[0,1]^6$, where $\hat\ell$ is
the binary64 value of $1.134$, below $1.134$ by less than $1.1\cdot10^{-16}$.
As $\hat\ell^5\geq\frac{15}8$, checked in exact arithmetic, $\hat\ell\geq\tau_5$,
so this box contains every $(\ell,(g_{jk}))$ of \cref{lem:d5-cert}. There are
$545\,027$ boxes. On $7\,764$ of them no matrix is positive semidefinite (some
$3\times3$ principal minor is negative throughout the box), so they contain no
Gram matrix of unit vectors. On each of the others the run takes
$\hat t_2=\infty$ and, for $k\geq3$, a cap $\hat t_k\leq3$ that is constant
on the box, equal to $3$ on most boxes and smaller on some, and certifies
both properties of \cref{lem:d5-cert} at every point of the box. For the
second, a validated quadrature over the simplex shows that the integral is
at least $4\vol_4(\Delta')$ times a positive number that is the same on the
whole box; the least of these numbers is $1.8\cdot10^{-8}$.

For the first, write a point of the face
of $\Delta'$ opposite $0$ as $p=\sum_k\beta_kt'_ku_k$ with $\beta$ in the
standard simplex, so that $\norm p^2=\sum_{j,k}\beta_j\beta_kt'_jt'_kg_{jk}$.
Let $U$ be the set of indices with $t'_k=t^\circ_k$, and $C$ the set of the
others. For $j\leq k$ in $U$, $t'_jt'_kg_{jk}\geq(t^\circ_j)^2\geq a_2^2$, by
the definition of the innermost radii and $a_j\geq a_2$; for $k\in C$,
$(t'_k)^2=\hat t_k^2$; and every term is non-negative. Hence, and by the
Cauchy--Schwarz inequality with $\sum_{k\in U}\beta_k+\sum_{k\in C}\beta_k=1$,
\begin{equation}\label{eq:clearance}
  \norm p^2\geq a_2^2\Bigl(\sum_{k\in U}\beta_k\Bigr)^2+\sum_{k\in C}\hat t_k^2\beta_k^2
  \geq\Bigl(a_2^{-2}+\sum_{k\in C}\hat t_k^{-2}\Bigr)^{-1} .
\end{equation}
If $C$ is empty, then $\norm p^2\geq a_2^2=\frac43-\ell^2>\delta_\ell^2$. On
every box on which some cap may be active, the run certifies the first
property by one of two tests: a lower bound for $\norm p^2$ on the
quadrature pieces of the face, compared with
$1.2859-\ell^2\geq\tau_5^2-\ell^2$; or the right side
of~\eqref{eq:clearance}, with $C$ replaced by the set of indices that may be
capped on the box, which can only lower it. Where every cap is $3$, the first
property also holds by hand: then $\abs C\leq3$, and the right side
of~\eqref{eq:clearance} is at least $(a_2^{-2}+\frac13)^{-1}\geq\delta_\ell^2$
for every $\ell\in[1,\tau_5)$: at $\ell=1$ this reads
$3+\frac13\leq3.497\ldots$, and
$\delta_\ell^{-2}-a_2^{-2}=(\frac43-\tau_5^2)/(a_2^2\delta_\ell^2)$ increases
with $\ell$.

At $\ell=1$ and
$t_k=a_k$ with $t_kg_{jk}=t_j$ for $j<k$, which is the simplex of Rogers'
regular configuration, the integral divided by $4\vol_4(\Delta')$ lies in
$[0.003567,0.003577]$: the program encloses it in an interval whose ends,
rounded to nearest, are $3.567033\cdot10^{-3}$ and $3.576090\cdot10^{-3}$.
No configuration with a smaller value is known.

\subsection{The four-point box trees}\label{ssec:four-point}

Items S.11 and S.12 carry out the proof of \cref{lem:small} given in
\cref{app:five-from-four}: S.11 that of \cref{rem:box-ineq} at the pairs
$(5,4)$, $(6,4)$ and $(7,4)$, and S.12 that of \cref{cor:five-from-four} at
$(5,5)$. Both subdivide the box $[a_0,b_0]^6$ of the six angles
$\gamma_{ij}=\angle(\eta_i,\eta_j)$, $1\leq i<j\leq4$, of a $4$-tuple of
points of $\Sph$, where
\[
  a_0=203\,431\,605\,571\,274\cdot2^{-48},\qquad
  b_0=884\,279\,719\,003\,556\cdot2^{-48} .
\]
As $0<\gz-a_0<2.3\cdot10^{-15}$ and $0<b_0-\pi<3.5\cdot10^{-15}$, this box
contains the angles of every $4$-code at separation $\gz$, antipodal pairs
included. Every box of the subdivisions is a product
$\prod_{i<j}[\gamma^{\mathrm{lo}}_{ij},\gamma^{\mathrm{hi}}_{ij}]$ whose
ends are integer multiples of $2^{-48}$. An angle of a tuple is at most
$\pi$, so on a box with $\gamma^{\mathrm{hi}}_{ij}>\pi$,
\cref{lem:box-ineq}\ref{it:box-box} and \cref{lem:layer-box} are applied
with $\pi$ in place of $\gamma^{\mathrm{hi}}_{ij}$. The checks on the boxes are made in the formal proof
(\cref{ssec:formal}), in integer arithmetic: angles, cosines and the other
quantities compared are integer multiples of $2^{-48}$, the points of the
tuples $F$ below are the directions of vectors with dyadic coordinates, and
the functions that occur are enclosed in dyadic interval arithmetic rounded
outward. The values of $\Mfun(F,2)$ and of the functionals of the
layers~\eqref{eq:layers} at a tuple of $k\leq4$ points are computed, by
\cref{lem:R1-lift}, as integrals over the unit sphere of a subspace of
dimension $k$ that contains its points. The subdivisions and the tuples $F$ were chosen by other programs;
only the data they produced enter the checks.

Two kinds of box do not need a bound. A box is \emph{empty} if for some
$v\in\Z^4$ the form $\sum_iv_i^2+2\sum_{i<j}v_iv_j\cos\gamma_{ij}$ is
negative at every point of the box; then no $4$-tuple has its angles in it,
since the Gram matrix of a $4$-tuple is positive semidefinite. A box is \emph{symmetric} if it
does not meet the region where $\gamma_{12}$ is the least of the six angles
and $\gamma_{13}\leq\min\{\gamma_{14},\gamma_{23},\gamma_{24}\}$. Every
$4$-tuple can be relabeled so that its angles lie in that region, and the
quantities bounded below do not depend on the labeling.

\emph{S.11} (\cref{rem:box-ineq}). On every other box a $4$-tuple $F$ of
distinct points with $\ip{f_i}{f_j}\geq\cos\gamma^{\mathrm{lo}}_{ij}$ and lower bounds $a_{ij}$
for its angles are given, and the check is that a lower bound for
$\Mfun(F,2)$, less upper bounds for the integrals of $\hat q_d$ over
$[a_{ij},\gamma^{\mathrm{hi}}_{ij}]$, is at least $2^{-48}$. As
$\hat q_d\geq0$, \cref{lem:box-ineq}\ref{it:box-box} then gives
$\Mfun(E,2)\geq2^{-48}$ for every $4$-tuple $E$ with its angles in the box.
One subdivision serves $d=5$, $6$ and $7$, and the check on each box is made
in each of the three dimensions. It has $27\,605$ boxes of this kind,
$13\,174$ empty boxes and $11\,861$ symmetric ones. So
$\Mfun(E,2)\geq2^{-48}$ for every $4$-code $E$ at separation $\gz$ in $\Sph$,
$5\leq d\leq7$, and, as in \cref{rem:box-ineq}, $\Mfun(Q)\geq2^{-48}$ for
every admissible list $Q$ in $\R^d$ with four vectors.

\emph{S.12} (\cref{cor:five-from-four}). Here $d=5$, and on every other box
one of two checks gives $\mathfrak N\geq2^{-48}$.
\begin{enumerate}[label=\textup{(\alph*)},ref=(\alph*)]
  \item \Cref{lem:layer-box}\ref{it:lb-table} with $\Phi=\mathfrak N$, at a
    $4$-tuple $F$ as for S.11 whose triples are linearly independent and
    whose Gram entries are at most $\frac34+2^{-22}$: a lower bound for
    $\mathfrak N(F)$, less upper bounds for the integrals of
    $\max\{0,-c\}$ over $[a_{ij},\gamma^{\mathrm{hi}}_{ij}]$, is at least
    $2^{-48}$. Here $c$ is a step function with $22$ steps, and that it
    satisfies the hypothesis of \cref{lem:layer-box}\ref{it:lb-table} with
    $\gamma_{\min}=\arccos(\frac34+2^{-22})$ is itself certified, on
    $3\,952$ boxes.
  \item \Cref{lem:region3}: for each of the four triples $T$, a lower bound
    for $\Xi(T)$ from \cref{lem:layer-box}\ref{it:lb-box} with $\Phi=\Xi$, at
    a triple of points as for $F$ and with certified lower
    bounds $r_{ii'}$ for the rates; and, as $\lambda$ is non-increasing, an
    upper bound for $\lambda(\gamma^{\mathrm{lo}}_{ij})$ from a certified
    table. The check is that the resulting lower bound for $\mathfrak N$ is
    at least $2^{-48}$.
\end{enumerate}
The subdivision has $203\,857$ boxes of the first kind, $43\,335$ of the
second, $271\,211$ empty boxes and $127\,288$ symmetric ones. So
$\mathfrak N(E')\geq2^{-48}$ for every $4$-code $E'$ at separation $\gz$ in
$S^4$, and \cref{cor:five-from-four} with $\tau=2^{-48}$ gives
$\Mfun(Q)\geq\frac54\cdot2^{-48}>0$ for every admissible list $Q$ in $\R^5$
with five vectors.

On a box with $\gamma^{\mathrm{hi}}_{ij}>\pi$ the checks of S.11 and S.12
still take the interval $[a_{ij},\gamma^{\mathrm{hi}}_{ij}]$. They integrate
$\hat q_d$, continued beyond $\pi$ by its value at $\pi$, and
$\max\{0,-c\}$, the last step of $c$ extending beyond $\pi$; in the
checks~(b) they multiply $\max\{0,-r_{ii'}\}$ by the length of the interval.
As $\hat q_d$, $\max\{0,-c\}$ and $\max\{0,-r_{ii'}\}$ are non-negative,
this only increases what is subtracted.

The second program of S.11 and S.12 works in the ball arithmetic of Arb at
$96$ bits and has its own evaluation of $\Mfun(\cdot,2)$, of the layer
functionals, of the rates and of $\lambda$. It derives again that the
subdivisions cover the box $[a_0,b_0]^6$, checks the empty and symmetric
boxes, and certifies every other box. It also certifies the hypothesis on
$c$, on the same $3\,952$ boxes. Its least margins over $2^{-48}$ are
$0.0068$ for S.11 (at $d=5$) and, for S.12, $0.0217$ in the checks~(a) and
$4.6\cdot10^{-6}$ in the checks~(b). In the hypothesis on $c$, its lower
bounds for the rates exceed $c$ by at least $4.9\cdot10^{-5}$.

\begin{table}[ht]
  \centering
  \small
  \caption{Certified lower bounds, rounded down, for $d\leq41$: for
    $\Gamma_2$ on $[\gz,\pi/2]$ (\cref{lem:gamma2-cert}, $d\leq7$); for
    $\Mfun(E,2)$ over the three-point codes of
    \cref{lem:gamma3-cert}, written $\eta_d$ (bound~\ref{it:g3-low} after
    that lemma, $d\leq11$); for $\sum\psi_d-1$ over all triples of angles in
    $[\gz,\pi]$ (bound~\ref{it:g3-all} after \cref{lem:gamma3-cert},
    $d\geq12$); and for $\Phi_d$ on
    $[R_*,R_{\max}(\mstar,\gz)]$ (\cref{lem:phi-cert}\ref{it:phi-cert-low};
    for $23\leq d\leq41$ the minimum is taken over the longer interval of
    S.10).}
  \label{tab:margins}
  \setlength{\tabcolsep}{4pt}
  \begin{tabular}{@{}rllll@{\hspace{1.5em}}rll@{}}
    \toprule
    $d$ & $\Gamma_2$ & $\eta_d$ & $\sum\psi_d-1$ & $\Phi_d$ & $d$ & $\sum\psi_d-1$ & $\Phi_d$\\
    \midrule
    5 & 0.0671 & 0.00220 & --- & 0.00033 & 24 & 0.3807 & 0.00672\\
    6 & 0.1015 & 0.00024 & --- & 0.00230 & 25 & 0.4024 & 0.00414\\
    7 & 0.1199 & 0.01437 & --- & 0.00474 & 26 & 0.4231 & 0.00605\\
    8 & --- & 0.06366 & --- & 0.00055 & 27 & 0.4429 & 0.00502\\
    9 & --- & 0.1094 & --- & 0.00075 & 28 & 0.4619 & 0.00409\\
    10 & --- & 0.1520 & --- & 0.00840 & 29 & 0.4800 & 0.00327\\
    11 & --- & 0.1918 & --- & 0.00248 & 30 & 0.4940 & 0.00252\\
    12 & --- & --- & 0.00292 & 0.00348 & 31 & 0.4942 & 0.00065\\
    13 & --- & --- & 0.04637 & 0.00075 & 32 & 0.4943 & 0.00126\\
    14 & --- & --- & 0.08684 & 0.00078 & 33 & 0.4945 & 0.00072\\
    15 & --- & --- & 0.1246 & 0.01012 & 34 & 0.4946 & 0.00024\\
    16 & --- & --- & 0.1600 & 0.00442 & 35 & 0.4947 & 0.00225\\
    17 & --- & --- & 0.1933 & 0.00192 & 36 & 0.4949 & 0.00170\\
    18 & --- & --- & 0.2247 & 0.00105 & 37 & 0.4950 & 0.00162\\
    19 & --- & --- & 0.2543 & 0.00909 & 38 & 0.4951 & 0.00244\\
    20 & --- & --- & 0.2823 & 0.00398 & 39 & 0.4952 & 0.00218\\
    21 & --- & --- & 0.3088 & 0.00383 & 40 & 0.4953 & 0.00195\\
    22 & --- & --- & 0.3340 & 0.01149 & 41 & 0.4954 & 0.00173\\
    23 & --- & --- & 0.3579 & 0.00113 &  &  & \\
    \bottomrule
  \end{tabular}
\end{table}

\begin{table}[ht]
  \centering
  \small
  \caption{Certified lower bounds for $d\geq42$ at sample dimensions,
    rounded down: for $\min_kB(d,k)/\Td$ over $3\leq k\leq d$
    (\cref{lem:fw-cert}; the least enclosure is at $k=3$), and for $\Phi_d$
    on $[\underline R_d,R_{\max}(d+1,\gz)]\supseteq[\pi/2,R_{\max}(d+1,\gz)]$
    (\cref{lem:phi-cert}\ref{it:phi-cert-high}), attained near
    $\underline R_d$. The proof uses the first column for $d\leq99$ and the
    second for $d\leq129$; beyond, \cref{lem:fw-large,lem:phi-right} apply.}
  \label{tab:high}
  \begin{tabular}{@{}rll@{\hspace{2em}}rll@{}}
    \toprule
    $d$ & $\min_kB/\Td$ & $\Phi_d$ & $d$ & $\min_kB/\Td$ & $\Phi_d$\\
    \midrule
    42 & 1.14212 & 0.02677 & 90 & 1.25342 & 0.01511\\
    45 & 1.15366 & 0.02542 & 99 & 1.26483 & 0.01407\\
    50 & 1.17074 & 0.02348 & 100 & 1.26600 & 0.01396\\
    60 & 1.19872 & 0.02047 & 120 & 1.28629 & 0.01218\\
    70 & 1.22073 & 0.01824 & 150 & 1.30877 & 0.01031\\
    80 & 1.23858 & 0.01650 & 199 & 1.33390 & 0.00835\\
    \bottomrule
  \end{tabular}
\end{table}

%% file: sec-formal.tex
\section{The formal proof}\label{ssec:formal}

\Cref{thm:main}, with its equality case, and \cref{thm:local}
have been proved in the proof assistant Lean~4~\cite{deMouraUllrich2021},
with the library Mathlib~\cite{Mathlib2020}; the formal proof is available
at \leanrepo, and its certificate data at \certsrepo. It states \cref{thm:main} for every $d\geq5$ and
every packing of $n\geq1$ unit balls, and \cref{thm:local} for every
$d\geq5$, every packing and every center. The second statement of
\cref{thm:local} is proved with the hypothesis $\thi>0$ and then, by
\cref{lem:neighbours}\ref{it:cl-vertex}, which the formal proof also proves, with
the hypothesis that $c_i$ is a vertex of $\conv\Cset$.

The formal proof follows the proof written in this paper. The written
proof uses every item of \cref{tab:items} except S.7 and S.8, which belong
to the second proof of \cref{lem:small} (\cref{app:second-small}). The
formal proof proves the items that the written proof uses: S.1, S.4,
S.5, S.6, S.9, S.11 and S.12 with the bounds of \cref{tab:items}, and S.2,
S.3 and S.10 in the form that their lemmas state. It proves them by
certificates or, for part of \cref{lem:phi-cert}, by hand; for each
$d\geq10$ it obtains $\Phi_d>0$ by hand on the interval of
\cref{lem:phi-cert} from its left end to $2\pi/3$ (\cref{ssec:low-dim}). \Cref{lem:d5-cert} is proved in a stronger
form, stated in terms of the entries $g_{jk}$ (\cref{ssec:bnb}), and
\cref{lem:small} as two theorems according to whether $\theta(\EQ)>0$. Of the equality clauses of
\cref{lem:k01}\ref{it:k01-one}, \cref{cor:k2} and \cref{prop:key}, the
formal proof proves the part that the proof of \cref{thm:local} uses:
$\Mfun(Q)>0$ for every admissible list $Q$ with $4\leq\abs Q\leq\mstar-1$,
$\Mfun(E,2)>0$ for every $3$-code $E$ at separation $\gz$, and
$\Mfun(E,L)>0$ for every $L\geq2$ and every $2$-code $E$ at separation
$\gz$ with $\theta(E)>0$; by~\eqref{eq:M-compare} the last two give
$\Mfun(Q)>0$ for the lists whose directions form such codes. In a few proofs the arguments differ in detail; for
example, the formal proof evaluates the integral of
\cref{lem:k01}\ref{it:k01-cap} directly.

\emph{Kernel and axioms.} Lean's kernel checks every proof against its
statement. The toolchain is Lean v4.35.0-rc3, the version on which the formalization
was begun, kept throughout because a change of toolchain requires every
module to be compiled again. Its source
contains the fixes of every kernel and runtime soundness bug named in the
Lean developers' two postmortems of
2026~\cite{deMoura2026bug14576,deMoura2026bughunt} and in the release notes
of versions v4.32.1 to v4.36.0-rc1, among them the fix for issue
\#14576.
Beyond the kernel, the formal proof rests on three axioms of Lean's
logic~\cite{LeanRefValidating}, \texttt{propext}, \texttt{Classical.choice}
and \texttt{Quot.sound}. The four formal statements of
\cref{thm:main,thm:local} (two for each, the second of \cref{thm:local}
in the form with $\thi>0$) depend only on these three axioms; in particular, they do not depend on any unproved step. Lean's
\texttt{\#print axioms} reports this for each of the four, and a module
compiled with the formal proof enforces it: it traverses every constant on
which the four statements depend, and fails unless the axioms it meets are
exactly these three and agree with \texttt{\#print axioms}; both tests are
first run on planted inputs, which they reject. For the form of the second
statement of \cref{thm:local} with the hypothesis that $c_i$ is a vertex,
\texttt{\#print axioms} reports the same three axioms, and the module above
checks this as well. In this version of Lean, an
evaluation by compiled code (\texttt{decide +native}) introduces an axiom
of its own~\cite{LeanRefValidating}, so no step of the formal proof is
evaluated in that way.

\emph{The statements.} What a reader must compare with
\cref{thm:main,thm:local} is therefore the four statements and the
definitions they use. The four statements were also written out again in a
separate file that depends only on Mathlib and on the three modules
containing the definitions they use, and the compiled types of the four
theorems of the formal proof were found identical to them, as expressions,
with the same universe parameters; the same test flagged three
deliberately altered statements and passed the unaltered fourth. On small
exports of these files, Lean's own tool for this comparison
(\texttt{lake comparator}) agreed with that test in all eight cases. That
tool cannot be run on the formal proof itself on one workstation, since it
checks the entire proof again in a single kernel process (estimated at
$6\,000$ to $10\,000$ core-hours); its other two checks, of the axioms and
of acceptance by the kernel, correspond to the guard above and to the build
together with the checks~(b) and~(c) below. A short self-contained Lean
file (\cref{app:statement}), which depends only on Mathlib, contains the four
statements, with all the definitions they use, and leaves their proofs open
(\texttt{sorry}); in it the second statement of \cref{thm:local} has the
hypothesis that $c_i$ is a vertex of $\conv\Cset$. A further module proves each of them from the
corresponding statement of the formal proof, by a machine-checked proof that
the two are the same proposition; these four proofs, too, depend on the three
axioms only. A scan of the source files of the formal proof shows that they contain no
unproved step (\texttt{sorry}); in the modules of these statements the only
ones are the four open proofs of that file, which the formal proof does not
use.

\emph{Certificates.} The inequalities of \cref{tab:items} that the formal
proof uses are proved by certificates or, for part of \cref{lem:phi-cert},
by hand (\cref{ssec:low-dim}). A certificate consists of integer data; of theorems stating
that a checking function returns \texttt{true} on the data, each proved by
evaluation in the kernel (\texttt{decide +kernel}); and of short proofs, of
a fixed set of shapes, that assemble these. Each checking function carries
a theorem that its returning \texttt{true} implies the inequality for which
it is used, and the kernel checks these theorems too, so the
data need not be trusted. A mechanical check of the $150\,745$ files in the directories of the
generated certificate trees found that they contain only certificates of this form; a few short
certificate modules in the main library, among them those of S.2 and S.5,
are outside the scope of that check. The formal proof has
$149\,978$ modules, almost all of them certificates, with $21.5$ GB of Lean
source; compiling it, which includes the kernel's check of every
declaration, took more than $5\,800$ core-hours.

\emph{Further checks.} Three checks were made after the build.
\begin{enumerate}[label=\textup{(\alph*)},ref=(\alph*)]
  \item \emph{Regeneration.} Of the $149\,671$ generated files, $142\,979$
    were generated again, each by the version of its generator that its
    header records, and agreed byte for byte with the files used
    ($9\,877$ of them after a recorded editing step that changes only
    comments or headers). The other $6\,692$ do not record a generator
    version: $6\,691$ of them, the certificate modules of S.1 written in a
    single run of their generator, agreed with an archived list of SHA-256
    checksums, and the remaining one is a generated file of axiom checks
    that contains no declarations.
  \item \emph{Replay.} The tool \texttt{leanchecker} (formerly
    \texttt{lean4checker})~\cite{LeanChecker} reads the declarations of a
    module from its compiled file and checks them again with Lean's
    kernel~\cite{LeanRefValidating}. It was run on the $723$ modules at the
    top of the formal proof, among them every module written by hand and
    the roots of the certificate trees; each module's own declarations were checked
    again, with its imports read from their compiled files. All $723$ were
    accepted, on the compiled files of the released build. This check guards against declarations that entered the
    compiled files without passing the kernel; it uses the same kernel and
    does not examine axioms, which are checked as described above.
  \item \emph{A second kernel.} A stratified sample of $180$ of the other
    $149\,255$ modules was checked again by \texttt{leanchecker} and by
    nanoda~\cite{Nanoda}, an external type checker for Lean~4, written in
    Rust and developed independently of Lean's
    kernel~\cite{LeanRefValidating}; each nanoda run checks the sampled
    module together with the declarations it depends on. All $180$ were
    accepted by both. A sample of this size is evidence against a
    systematic error, for instance in the kernel's arithmetic; it cannot rule out an error in a few modules.
\end{enumerate}
Each of the three checks was also run on deliberately corrupted inputs (for
the regeneration, a changed byte in a generated file; for the two kernels, a
module to which a false value of a checking function had been added without
passing the kernel), and caught each of them.

The case $d=24$ of \cref{thm:main} has also been
checked outside this project: a Lean proof of it, with its equality
case, derived from the formal proof and published at commit
\texttt{a3aa81ac} of a separate public repository, is registered in the
Palomar registry as PALOMAR-2026-12-03-000076~\cite{PalomarD24}, whose
verification pipeline built it from source and checked it with Lean's kernel
and with the independent kernels nanoda~\cite{Nanoda} and
con-ron~\cite{deMoura2026kernels}.

%% file: sec10-discussion.tex
\section{Discussion}\label{sec:discussion}

\subsection{The method}\label{ssec:disc-method}

The proof rests on an identity and an inequality. The identity,
\cref{prop:identity}, writes the excess of $\vol(\conv\Cset+\Ball^d)$ over the
volume of the sausage as $\kappa_{d-1}\sum_i\mui$, where the margin $\mui$ of
the cell $\Di=\Hi\cap(\conv\Cset+\Ball^d)$ charges that cell with the share
$\thi\kappa_d$ of the summand $\kappa_d$, $\thi$ being the external angle of
$\conv\Cset$ at $c_i$. The shares are the vertex terms of Steiner's formula
and add up to $\kappa_d$. The local inequality~\eqref{eq:Etheta} is exact at
the sausage: every cell of a sausage has margin zero (\cref{lem:collinear}),
and $2-\Kd$ is the only weight for which an inequality $\vi\geq2-b\,\thi$ can
hold at the sausage and sum to~\eqref{eq:SC} (\cref{ssec:identity}).
Localizing the conjecture at the centers through Steiner's formula is the
method by which Betke, Gritzmann and Wills~\cite[pp.~194--195]{BGW1982} and
Betke and Gritzmann~\cite[\S2]{BG1984} proved the conjecture for packings
of low dimension (\cref{ssec:local}); what is new is to place the shares on
the Voronoi truncations $\Di$ and to prove the resulting inequality on every
cell.

Betke, Henk and Wills~\cite{BHW1994} and Betke and Henk~\cite{BH1998}, and
after them Chun and Henk~\cite{Chun2026}, decompose $\conv\Cset+\Ball^d$
into the same cells, and Betke and Henk assign $\kappa_d$ to two
distinguished cells, so that $n-2$ cells must have volume at least
$2\kappa_{d-1}$~\cite[(2.3)]{BH1998}; on the regular triangle this fails for
$d\leq11$, while the margin is positive there for every $d\geq3$
(\cref{ssec:local}). The price of the exact share is that~\eqref{eq:Etheta}
must be proved on every cell, including the cells at vertices of
$\conv\Cset$ with small external angle, whose Voronoi cell is unbounded.
This is what the three cases of \cref{prop:cases} and the certified
inequalities of \cref{sec:computer} do. \Cref{thm:main,thm:local} have
been proved in the proof assistant Lean~4; \cref{ssec:formal} says what was
checked and how.

\subsection{Dimensions three and four}\label{ssec:disc-low}

In dimensions $3$ and $4$ the inequality~\eqref{eq:SC} fails for some
packings (\cref{ssec:conjecture}), so by \cref{prop:identity} some cell of
some packing has $\mui<0$ there. The simplest such cells are the interior
cells of a lattice. Let $\Lambda\subset\R^d$ be a lattice of minimum
distance $2$, let $\Cset$ be the set of points of $\Lambda$ in a large ball,
and let $c_i$ be a point of $\Cset$ far enough from the boundary of that
ball. Then $\Hi$ is the Voronoi cell of $\Lambda$, it lies inside
$\conv\Cset+\Ball^d$, and $c_i$ is not a vertex of $\conv\Cset$, so $\thi=0$
and
\begin{equation}\label{eq:lattice-margin}
  \mui=\frac{\det\Lambda}{\kappa_{d-1}}-2=\frac{\Kd}{\delta(\Lambda)}-2 ,
\end{equation}
where $\delta(\Lambda)=\kappa_d/\det\Lambda$ is the density of the lattice
packing. Thus $\mui<0$ exactly when $\delta(\Lambda)>\Kd/2$. This is, on a
single cell, the comparison of $\kappa_d/(2\kappa_{d-1})$ with the packing
density from which Fejes T\'oth conjectured the threshold
$d=5$~\cite[p.~198]{FejesToth1975}. For the lattice $\sqrt2\,D_d$, where
$D_d=\{x\in\Z^d:\sum_jx_j\text{ even}\}$, the determinant is $2^{d/2+1}$,
and~\eqref{eq:lattice-margin} gives
\[
  \mui=\frac{4\sqrt2}{\pi}-2,\qquad
  \frac{6}{\pi}-2,\qquad
  \frac{16\sqrt2}{\pi^2}-2
  \qquad\text{for $d=3,4,5$,}
\]
approximately $-0.199$, $-0.090$ and $0.293$, the first two lattices being
the densest lattice packings of $\R^3$ and $\R^4$, of densities
$\pi/\sqrt{18}\approx0.740$ and
$\pi^2/16\approx0.617$~\cite[p.~198]{FejesToth1975}.

The failure needs few balls. Let $\Cset$ consist of $0$ and the $24$
minimal vectors of $\sqrt2\,D_4$, a packing of $25$ balls. Then $H_0$ is
the Voronoi cell of the lattice, a $24$-cell of circumradius $\sqrt2$, and
$\conv\Cset$ is a $24$-cell of inradius $\sqrt2$, so
$H_0\subseteq\sqrt2\,\Ball^4\subseteq\conv\Cset$. Hence
$D_0=H_0$, $\theta_0=0$ and $\mu_0=6/\pi-2$. This packing
satisfies~\eqref{eq:SC}: Steiner's formula gives
$\vol(\conv\Cset+\Ball^4)\approx250$ against $206$ for the sausage. One
ball fewer suffices for the failure. If one minimal vector $y$ is omitted,
$H_0$ becomes the union of the $24$-cell and the pyramid with apex $y$ over
the facet in the bisector of $0$ and $y$, of volume $8+\frac13$, since $y$
lies on the bisectors of $0$ and the $8$ minimal vectors at angle $\pi/3$
from $y$; this pyramid lies in $\conv\Cset+\Ball^4$, so again $D_0=H_0$
and $\theta_0=0$, and $\mu_0=25/(4\pi)-2\approx-0.011$. Further balls far
enough from $0$ change neither $H_0$ nor $D_0$. So in $\R^4$ the local
inequality fails for some packing of $n$ balls for every $n\geq24$. In
$\R^3$, with $0$ and $11$ of the $12$ minimal vectors of the face-centered
cubic lattice, the same construction gives $\vol(H_0)=4\sqrt2+\sqrt2/3$ and
$\mu_0=13\sqrt2/(3\pi)-2\approx-0.049$, so there it fails for every
$n\geq12$. The local inequality is therefore strictly stronger
than~\eqref{eq:SC} in dimensions $3$ and $4$, and the method with exact
shares cannot prove the sausage optimal there for $n\geq12$ or $n\geq24$
balls. The identity describes the mechanism of the
catastrophe: a cluster beats the sausage as soon as the deficit of its
interior cells exceeds the total margin of its other cells. The clusters of
Gandini and Zucco are pieces of the densest lattice packing of
$\R^4$~\cite[p.~274]{GandiniZucco1992}.

The same cell shows which part of the proof fails first at $d=4$. The
facet neighbors of $0$ are the $24$
minimal vectors, so $\Lmin=2$ and $\zeta_0=1/\sqrt2$ in \cref{def:near},
and $h_0=1+\sqrt2>\tau_4$. The cell is thus in case \ref{it:case-ball} of
\cref{prop:cases}, and the statement of \cref{thm:ball} is false at $d=4$.
The failure is located exactly: on the $24$-cell the facet decomposition of
\cref{prop:facet-decomp} is an equality, and each of the $24$ facet
integrals is $I_y=\frac43-\frac{4\pi}9<0$, so no facet bound of the kind
used in \cref{sec:ball} exists in $\R^4$; Rogers' bound for such cells
is negative at $d=4$, as it must be (\cref{rem:rogers-cell}). The
cells at the boundary of a cluster behave the other way. For the points of
$\sqrt2\,D_4$ on one side of a lattice hyperplane, the cell of each point
is a polytope, whose volume, and hence whose margin, we computed exactly
from its vertices; these computations are not included in the
Supplement. For a boundary point the margin is
$(4+4\sqrt2)/\kappa_3-2\approx0.305$ when the hyperplane is parallel to a
facet of the clusters of Gandini and Zucco, and larger for the three other
orientations computed. Each of these cells with $\Di\neq\Hi$ has positive
margin. On the clusters of Gandini and Zucco, the points of the
lattice in a $24$-cell of circumradius $2m$, which number
$4m^4+8m^3+8m^2+4m+1$~\cite{GandiniZucco1992}, \cite[(1.5)]{Chun2023}, the
identity and the Steiner formula for the volume~\cite[(1.6)]{Chun2023}
split the excess over the sausage into a deficit of $6/\pi-2$ per interior
cell and an average surplus per boundary cell that decreases from about
$0.44$ at $m=1$ to about $0.33$ at $m=17$. The deficit wins first at $m=17$, that is, at
$n=375\,769$, which is their threshold~\cite[p.~277]{GandiniZucco1992}. The
late onset reflects the size of the deficit: the boundary cells are a
fraction of order $4/m$ of the cluster, and $0.09$ per interior cell
overtakes $0.33$ per boundary cell only when $m$ is about $17$.

The identity, the
radial form, the removal of far neighbors (\cref{sec:far}) and the explicit
bounds of \cref{sec:keyprop} for one, two and three vectors are stated for
all $d\geq3$, some for $d\geq2$. Besides the facet bounds, the proof as
written lacks at $d=4$ the side condition $\taud<1.134$, which is false
there, and the certified inequalities and the threshold $\mstar$, which are
established only for $d\geq5$ (\cref{ssec:where-d}). Computed in floating point, without
certification, the threshold exists at $d=4$: $\Phi_4>0$ on
$[R_*,R_{\max}(28,\gz)]$, with $\Phi_4(R_{\max}(28,\gz))\approx0.0011$, so
that $m^*_4=28$ would serve. The proof of \cref{thm:many} nevertheless
fails at $d=4$ as well, since \cref{prop:facet-general} uses the facet
bounds of \cref{sec:ball}, which do not exist there. Nor is the Key
Proposition certified in $\R^4$. In floating point, $\Gamma_2(\gz)\approx0.047$
at $d=4$, and Monte Carlo estimates of $\Mfun(Q)$ on the lists of $15$ and
$18$ vectors that the boundary cells above produce are positive, about $0.35$
and $0.2$.

We end with two questions. (i)~In $\R^4$ the sausage is optimal for
$n\leq4$, and is beaten for some $n$ from $338\,196$ on and for every
$n\geq516\,946$; for each $n$ with $5\leq n\leq338\,195$ it is not known
whether the sausage is optimal~\cite[p.~91]{Chun2026}, and Gandini and Zucco
expect the least $n$ for which a packing of full dimension is denser than
the sausage to exceed $300\,000$~\cite[p.~277]{GandiniZucco1992}. In $\R^3$
the sausage is proved optimal only for $n\leq4$ and is conjectured to be
optimal for $n\leq55$ and $n=57$~\cite[p.~5]{HenkWills2020},
\cite[pp.~20--21]{GandiniWills1992}. The local inequality fails for $n\geq24$
in $\R^4$ and for $n\geq12$ in $\R^3$, by the packings above. What is the
largest $n$ such that $\mui\geq0$ for every packing of at most $n$ balls in
$\R^4$, and in $\R^3$? If it exceeds $4$, the range $n\leq4$ is extended.
(ii)~Is $\mui\geq0$ for every packing in $\R^4$ and every $i$ with $\thi>0$?
In $\R^2$ the answer is no, since the vertices of the regular triangle have
$\mui<0$ (\cref{ex:triangle}), and for $d\geq5$ it is yes, by
\cref{thm:local}. If it is yes in $\R^4$, then by \cref{prop:identity} the
inequality~\eqref{eq:SC} holds in $\R^4$ for every packing whose centers are
in convex position.

\subsection{Reach of the method}\label{ssec:disc-reach}

The identity of \cref{prop:identity} is not specific to the parameter
$\rho=1$ of the parallel body. For $\rho>0$ the parametric density of Betke,
Henk and Wills~\cite{BHW1994}, \cite[Definition~3.1]{HenkWills2020} is
$\delta_\rho(\Ball^d,\Cset)=n\kappa_d/\vol(\conv\Cset+\rho\Ball^d)$, and
Steiner's formula gives $\vol(\conv\Cset+\rho\Ball^d)$ the vertex term
$\rho^d\kappa_d\sum_i\thi$. With the cells $\Hi\cap(\conv\Cset+\rho\Ball^d)$
and the margin
\[
  \mui(\rho)=(2-\rho\Kd)\,\thi+\frac{\vol\bigl(\Hi\cap(\conv\Cset+\rho\Ball^d)\bigr)}{\rho^{d-1}\kappa_{d-1}}-2 ,
\]
the same proof gives
\[
  \vol(\conv\Cset+\rho\Ball^d)-\bigl[2(n-1)\rho^{d-1}\kappa_{d-1}+\rho^d\kappa_d\bigr]
  =\rho^{d-1}\kappa_{d-1}\sum_{i=1}^n\mui(\rho) ,
\]
so that $\mui(\rho)\geq0$ on every cell gives the sausage inequality at
parameter $\rho$. For which $\rho$ and $d$ is $\mui(\rho)\geq0$ for every
packing and every $i$? The present proof answers this for $\rho=1$ and
$d\geq5$. For $\rho=1$ and $d=3,4$ the answer is no, by the packings of
\cref{ssec:disc-low}, and for $d=3$ it is no for every $\rho$ between the
critical parameter $\rho_c(\Ball^3)$~\cite[Definition~3.2]{HenkWills2020}
and $1$, since for such $\rho$ clusters beat the sausage for some
$n$~\cite[p.~11]{HenkWills2020}. For $d=5$ it is no for
$\rho>(8\sqrt2/\pi^2)^{1/4}\approx1.035$, by the interior cells of
$\sqrt2\,D_5$, for which $\mui(\rho)=8\sqrt2/(\rho^4\kappa_4)-2$. In high
dimensions sausages are optimal for every
$\rho<\sqrt2$~\cite[Theorem~1.1]{BHW1995}; whether $\mui(\rho)\geq0$
there, and for $\rho<1$ when $d\geq5$, is open.

For a convex body $K$ other than the ball, the parametric density is
defined in the same way, as $n\vol(K)/\vol(\conv\Cset+\rho K)$, for every
$\rho>0$~\cite[Definition~3.1]{HenkWills2020}. Sausages are optimal for
every $n$ when $\rho<1/(32d)$, by a theorem of B\"or\"oczky
Jr.~\cite[Theorem~5.5]{HenkWills2020}, and whether the sausage parameter
$\rho_s(K)$ of~\cite[Definition~3.3]{HenkWills2020}, below which infinite
sausages are optimal, is bounded below by an absolute constant is
open~\cite[p.~10]{HenkWills2020}. Both the Voronoi cells and the normal-cone
pieces of $\conv\Cset+\Ball^d$ are defined by Euclidean distance, and for a
general $K$ it is not clear what should replace them.

The sausage property of Kleinschmidt, Pachner and Wills~\cite{KPW1984},
studied by B\"or\"oczky and Henk~\cite[\S4]{BoroczkyHenk1995}, asks for
which $i$ and which bound $k$ on $\dim\conv\Cset$ the inequality
$V_i(\Sn+\Ball^d)\leq V_i(\conv\Cset+\Ball^d)$ holds for the intrinsic
volumes $V_i$ and every packing with $\dim\conv\Cset\leq k$; the sausage
conjecture is the case $i=k=d$. Without a bound on the dimension the
inequality fails for every $1\leq i<d$ and large $n$, since $V_i(\Sn+\Ball^d)$
grows linearly in $n$, while $n$ unit balls can be packed in a ball of
radius $O(n^{1/d})$, whose $V_i$ is $O(n^{i/d})$; for the surface area the bodies of least surface area
containing $n$ unit balls are even nearly balls for large
$n$~\cite[Theorem~13.1]{Zong1999}. For $d\geq4$ and $2\leq i\leq d/2$ the
inequality fails for some packing with
$\dim\conv\Cset=i$~\cite[Theorem~4.2]{BoroczkyHenk1995}. A local inequality
for $V_i$ summed over the cells would therefore have to use the bound on
$\dim\conv\Cset$, which a single cell does not see, and neighboring cells
share a facet of positive $V_i$, so that their contributions combine by
inclusion--exclusion rather than by addition. Whether such a localization
exists we do not know.

%% file: appB-lemmas.tex
\section{Lemmas used by the certified computations}\label{app:lemmas}

This appendix proves the lemmas, beyond the constraints of
\cref{lem:constraints}, on which the certified computations of
\cref{sec:keyprop,sec:computer} rest. \Cref{ssec:app-conventions} fixes the
conventions and reduces the measure of a set built by unions and
intersections from caps about points of a subspace to the sphere of that
subspace (\cref{lem:R1-lift}). Five parts follow: the soundness of the
discretized minimization
(\cref{ssec:app-dp}); the first variation of the measure of a Boolean
combination of caps (\cref{ssec:app-variation}); contraction inequalities for
unions and intersections of caps (\cref{ssec:app-contraction}); the evaluation of the measure of a union
of caps (\cref{ssec:app-union,rem:union-general}); and the lemmas used for
lists with six to eleven points in dimension five (\cref{ssec:app-five}).
The lemmas used only by the second proof of \cref{lem:small} are in
\cref{app:second-small}.

\subsection{Conventions}\label{ssec:app-conventions}

Throughout, $d\geq3$. A \emph{code} is a finite set $E\subset\Sph$, and
$k$-codes at separation $\gamma$ are as in \cref{ssec:distribution}. For $\eta\in\Sph$ and $x\in[0,\pi]$ let
$\operatorname{cap}(\eta,x)=\{u\in\Sph:\angle(u,\eta)\leq x\}$, so that
$\om(\operatorname{cap}(\eta,x))=C_d(x)$ with $C_d$ as in
\cref{ssec:constants}. For a code $E$,
\begin{gather*}
  G_E(x)=\om\{u:\alpha_E(u)\leq x\}=\om\Bigl(\bigcup_{\eta\in E}\operatorname{cap}(\eta,x)\Bigr),\\
  W_E(x)=\abs{E}\,C_d(x)-G_E(x)=\int_{\Sph}\bigl(N_{E,x}-1\bigr)_+\dd\om ,
\end{gather*}
where $N_{E,x}(u)$ is the number of $\eta\in E$ with $u\in\operatorname{cap}(\eta,x)$.
For a tuple $E$ of pairwise distinct points of $\Sph$, $G_E$ and $W_E$ are
those of the code formed by its points.
The quantity $W_E(x)$ is non-decreasing in $x$, and it does not decrease if
every cap is replaced by a cap containing it. For two points at angle
$\gamma$ we write $\ell_d(x,\gamma)=\om(\operatorname{cap}(\eta,x)\cap\operatorname{cap}(\eta',x))$.

For $p\geq1$ and $-1/(p-1)\leq\cos\gamma<1$ (any $\gamma$ if $p=1$) we let
$\mathcal S_p(\gamma)$ denote a $p$-code whose pairwise inner products all equal
$\cos\gamma$. Its Gram matrix $(1-\cos\gamma)I+\cos\gamma\,\mathbf 1\mathbf 1^{\mathsf T}$
is positive semidefinite of rank at most $p$, so $\mathcal S_p(\gamma)$ exists in
$\Sph$ for $p\leq d$, and any two choices are congruent; $G_{\mathcal S_p(\gamma)}$ is
therefore well defined. We write $\mathcal S_p=\mathcal S_p(\gz)$, whose pairwise inner
products are $\frac34$.

For a finite set $Q$ of vectors of norm at least $2$ we use the kernel $w_Q$
and the functional $\Mfun(Q)$ of \cref{ssec:functional}, in which every wall
sits at its own distance.

\begin{lemma}\label{lem:app-layer}
  Let $Q$ be a finite set of vectors of norm at least $2$, $\abs Q=k\geq1$,
  $E=\EQ$ and $\theta=\theta(E)$. For $1<v<\sqrt2$ put $b(v)=\arcsin(1/v)$
  and $a_y(v)=\arccos\min\{1,\norm y/(2v)\}$ for $y\in Q$.
  \begin{enumerate}
    \item\label{it:layer-dom} $w_Q(u)\geq w_L(\alpha_E(u))$ for every $u\in\Sph$
      and every $L\in[2,\LQ]$.
    \item\label{it:layer-id} $\int w_Q\dd\om=1+I(Q)$, where
      \begin{gather*}
        I(Q)=\int_1^{\sqrt2}d\,v^{d-1}\Bigl(\om\bigl(U^{\mathrm b}(v)\bigr)-\om\bigl(U^{\mathrm s}(v)\bigr)\Bigr)\dd v,\\
        U^{\mathrm b}(v)=\bigcup_{y\in Q}\operatorname{cap}(\hat y,b(v)),
        \qquad
        U^{\mathrm s}(v)=\bigcup_{y\in Q}\operatorname{cap}(\hat y,a_y(v)).
      \end{gather*}
    \item\label{it:layer-M} $\Mfun(Q)=\Kd\bigl(I(Q)-(\Td-1)(1-\theta)\bigr)$.
  \end{enumerate}
\end{lemma}

\begin{proof}
  \ref{it:layer-dom} On $\{\alpha_E\geq\pi/2\}$ both sides equal $1$.
  Otherwise every $y\in Q$ with $\ip u{\hat y}>0$ has
  $\ip u{\hat y}\leq\cos\alpha_E(u)$ and $\norm y\geq\LQ\geq L$, so its wall
  term is at least $\frac L2\sec\alpha_E(u)$.

  \ref{it:layer-id} Write $K=w_Q^{1/d}$ on $A=\{\alpha_E<\pi/2\}$. Every wall
  term is at least $\norm y/2\geq1$, so $1\leq K\leq\sqrt2$ on $A$, and
  $\om(A)=1-\theta$. By the layer-cake formula with the substitution
  $t=v^d$,
  \[
    \int_A K^d\dd\om=(1-\theta)+\int_1^{\sqrt2}d\,v^{d-1}\om\{u\in A:K(u)>v\}\dd v .
  \]
  Fix $v\in(1,\sqrt2)$. For $u\in A$, $\csc\alpha_E(u)>v$ holds if and only if
  $\alpha_E(u)<b(v)$; and the wall term of $y$ exceeds $v$, or is absent,
  if and only if $\angle(u,\hat y)>a_y(v)$, because $a_y(v)<\pi/2$. As
  $b(v)<\pi/2$, the set $\{u\in A:K(u)>v\}$ is the union of the open caps of
  radius $b(v)$ about the points of $E$ minus $U^{\mathrm s}(v)$. Since
  $\norm y\geq2$ and $v\leq\sqrt2$, $\norm y/(2v)\geq1/v\geq\sqrt{1-1/v^2}=\cos b(v)$,
  so $a_y(v)\leq b(v)$ and the small cap of $y$ lies in the closed big cap
  of $\hat y$. Cap boundaries are null, so
  $\om\{u\in A:K>v\}=\om(U^{\mathrm b}(v))-\om(U^{\mathrm s}(v))$. Adding
  $\int_{\Sph\setminus A}w_Q\dd\om=\theta$ gives the claim.

  \ref{it:layer-M} By \ref{it:layer-id},
  $\Mfun(Q)=\Kd(1+I)+(2-\Kd)\theta-2=\Kd I-(2-\Kd)(1-\theta)$, and
  $(2-\Kd)/\Kd=\Td-1$.
\end{proof}

\begin{lemma}\label{lem:app-lens}
  For $0\leq x\leq\pi/2$, $\gamma\mapsto\ell_d(x,\gamma)$ is non-increasing on
  $[0,\pi]$ and vanishes for $\gamma\geq2x$.
\end{lemma}

\begin{proof}
  Let $V$ be a plane containing the two centers $\eta,\eta'$, and let $P$ be the
  orthogonal projection onto $V$. The law of $Pu$ under $\om$ is invariant under
  the rotations of $V$, so, conditionally on $\abs{Pu}=\rho>0$, the direction of
  $Pu$ is uniform on the unit circle of $V$. With $c=\cos x\geq0$, $u$ lies in
  $\operatorname{cap}(\eta,x)$ if and only if $\ip{Pu}{\eta}\geq c$, that is, if
  $\rho\geq c$ and the direction of $Pu$ lies in the arc of half-width
  $\beta(\rho)=\arccos(c/\rho)\in[0,\pi/2]$ about $\eta$; for $\rho<c$ put
  $\beta(\rho)=0$. Two such arcs about
  directions at angle $\gamma\in[0,\pi]$ meet in an arc of length
  $(2\beta(\rho)-\gamma)_+$, up to a null set. Hence
  $\ell_d(x,\gamma)=\mathbb E\bigl[(2\beta(\abs{Pu})-\gamma)_+\bigr]/(2\pi)$,
  which is non-increasing in $\gamma$ and vanishes for
  $\gamma\geq2\beta(1)=2x$.

  This expectation has a closed form. Write $u=g/\abs g$ for a standard
  Gaussian vector $g$; then $\abs{Pu}^2=X/(X+Y)$ with $X$ and $Y$ independent
  and chi-squared with $2$ and $d-2$ degrees of freedom, so for $0\leq r<1$
  \[
    \Pr\bigl(\abs{Pu}^2>r\bigr)=\mathbb E\,e^{-rY/(2(1-r))}=(1-r)^{(d-2)/2}.
  \]
  For $\psi<\pi/2$, $\beta(\rho)>\psi$ holds if and only if
  $\rho>c\sec\psi$. Writing
  $(2\beta-\gamma)_+=2\int_{\gamma/2}^{\pi/2}\mathbf 1[\psi<\beta]\dd\psi$ and
  applying Tonelli's theorem, we get for $0\leq\gamma<2x$
  \[
    \ell_d(x,\gamma)=\frac1\pi\int_{\gamma/2}^{x}\bigl(1-c^2\sec^2\psi\bigr)^{(d-2)/2}\dd\psi .
  \]
  For $d=5$ let $0<x\leq\pi/2$, $s=\sin x$, $t_0=\tan(\gamma/2)$ and
  $R=(s^2-c^2t_0^2)^{1/2}$, which is positive as $\gamma<2x$. With $t=\tan\psi$
  the integrand becomes
  $(s^2-c^2t^2)^{1/2}\bigl((1+t^2)^{-1}-c^2\bigr)\dd t$, an antiderivative of
  which is
  $\arctan\bigl(t(s^2-c^2t^2)^{-1/2}\bigr)-c\bigl(1+\frac{s^2}2\bigr)\arcsin\frac{ct}s-\frac{c^2t}2(s^2-c^2t^2)^{1/2}$
  on $[t_0,s/c)$; its limit at $t=s/c$ is $\frac\pi2-\frac{c\pi}2(1+\frac{s^2}2)$
  (at $c=0$, the limit $t\to\infty$ of $\arctan t$). Hence
  \[
    \ell_5(x,\gamma)=\frac{1-c}2-\frac{cs^2}4
    +\frac1\pi\Bigl(\frac{c^2t_0R}2+c\Bigl(1+\frac{s^2}2\Bigr)\arcsin\frac{ct_0}s-\arctan\frac{t_0}R\Bigr).
  \]
  At $\gamma=0$ this is $C_5(x)=\frac14(2-3c+c^3)$, and at $x=\pi/2$ it is
  $(\pi-\gamma)/(2\pi)$, the measure of a lune.
\end{proof}

\begin{lemma}\label{lem:R1-lift}
  Let $V\subseteq\R^d$ be a subspace of dimension $k$, $1\leq k<d$, and let $u$ be
  $\om$-distributed. Then $Pu=R\,v$, where $P$ is the orthogonal projection
  onto $V$, $v$ is uniform on the unit sphere $S_V$ of $V$, $R=\abs{Pu}$, $R$
  and $v$ are independent, and $R^2$ has the beta distribution with parameters
  $(k/2,(d-k)/2)$. Consequently, if $A$ is built by unions and intersections
  from caps of a common radius $x\in[0,\pi/2]$ about points of $V\cap\Sph$,
  and $A_V(y)$ denotes the set built in the same way in $S_V$ from the caps
  $\operatorname{cap}_V(f,y)=\operatorname{cap}(f,y)\cap S_V$ about the same points,
  then
  \[
    \om(A)=\mathbb E\bigl[\om_V\bigl(A_V(\arccos(\cos x/R))\bigr);\ R\geq\cos x\bigr],
  \]
  with $\om_V$ the normalized measure on $S_V$, and $\arccos(\cos x/R)\leq x$.
\end{lemma}

\begin{proof}
  Realize $u=g/\abs g$ with $g$ a standard Gaussian vector. Then $Pg$ and
  $g-Pg$ are independent, $v=Pg/\abs{Pg}$ is uniform on $S_V$ and independent
  of $(\abs{Pg},\abs{g-Pg})$, and $R=\abs{Pg}/\abs g$ is a function of the latter,
  with $R^2=\chi^2_k/(\chi^2_k+\chi^2_{d-k})$. For a center $f\in V$,
  $\ip uf=R\ip vf$, so $u\in\operatorname{cap}(f,x)$ if and only if
  $R\ip vf\geq\cos x$. For $R\geq\cos x$ this says $v\in\operatorname{cap}_V(f,\arccos(\cos x/R))$;
  for $R<\cos x$ it fails for every $f$, and so does membership in $A$.
  As $v$ is uniform on $S_V$ and independent of $R$, taking the expectation
  over $v$ for fixed $R$ gives the formula; and $\arccos(\cos x/R)\leq x$
  because $R\leq1$.
\end{proof}

\subsection{Soundness of the discretized minimization}\label{ssec:app-dp}

The certified computations S.6 and S.9, and parts of S.7 and S.8
(\cref{app:second-small}), bound
$\int\varphi(\alpha_E)\dd\om$ from below,
uniformly over a class of codes, by the value of a finite minimization. The
class enters only through the constraints of \cref{sec:keyprop} and through
pointwise lower bounds on $G_E$. We fix the data first.

\medskip\noindent\textbf{Data.} Fix $k\geq1$, $\gamma\in(0,\pi)$ with
$k\,C_d(\gamma/2)<1$, and $\theta_0\in[0,\pi]$. Let $\mathcal E$ be a set of
$k$-codes at separation $\gamma$, each of which has a point $u^*$ with
$\alpha_E(u^*)\geq\theta_0$ (for $\theta_0=0$ the condition is vacuous; for
$\theta_0=\arccos t$ it is $\zeta(E)\leq t$). Let $\varphi:[0,\pi]\to\R$ be
bounded and Borel. Put $C_d^{-1}(1)=\pi$.
\begin{enumerate}[label=\textup{(D\arabic*)},ref=(D\arabic*)]
  \item\label{it:D-grid} Nodes $\gamma/2=x_0<x_1<\dots<x_n=\pi$; a step
    $h=\pi/J$ with $J\in\N$, and $U_j=jh$ for $0\leq j\leq J$.
  \item\label{it:D-coef} Numbers $b_i\leq\inf_{[x_i,x_{i+1}]}\varphi$ for
    $0\leq i<n$, and $s\leq k\int_{[0,\gamma/2]}\varphi\dd C_d$.
  \item\label{it:D-table} A function $\tilde C:[0,\pi]\to[0,1]$ with
    $\tilde C(\pi)=1$ and $\abs{\tilde C-C_d}\leq\varepsilon$, and
    $\hat G_i(j)=\tilde C(\min\{U_j+x_i,\pi\})$.
  \item\label{it:D-ceil} For each $i$, a number $\hat c_i$ at least
    \[
      \min\Bigl\{\pi-x_i,\ \ C_d^{-1}\bigl(k\,C_d(x_i)\bigr)-x_i\ \text{if }k\,C_d(x_i)<1,\ \ \pi-\theta_0\ \text{if }x_i<\theta_0\Bigr\},
    \]
    and $c_i=\min\{J,\lceil\hat c_i/h\rceil\}$; the set $\mathcal D$ of indices
    $i\geq1$ with $k\,C_d(x_i)\geq1$ and $x_i\geq\theta_0$, or any larger set.
  \item\label{it:D-lower} For each $i$, a number $f_i\in[0,1]$ with
    $f_i\leq G_E(x_i)$ for every $E\in\mathcal E$, and
    $a_i=\max\{0,\lfloor(C_d^{-1}(f_i)-x_i)/h\rfloor\}$.
  \item\label{it:D-start} With $u_0=C_d^{-1}(k\,C_d(\gamma/2))-\gamma/2$, an
    integer $j_{\mathrm s}$ with $a_0\leq j_{\mathrm s}\leq u_0/h$, and a number
    $\bar u_0\geq u_0$.
\end{enumerate}

A \emph{path} is an index $q\in\{0,\dots,n-1\}$ with $q+1\in\mathcal D$ together
with integers $j_{\mathrm s}=j_0\leq j_1\leq\dots\leq j_q$ such that
$a_i\leq j_i\leq c_i$ for $1\leq i\leq q$. Its cost is
\[
  \sum_{i=0}^{q-1}b_i\bigl(\hat G_{i+1}(j_{i+1})-\hat G_i(j_i)\bigr)+b_q\bigl(1-\hat G_q(j_q)\bigr),
\]
and $\mathcal Z$ is $s$ plus the least cost of a path. It is computed by the backward
recursion
$V_i(j)=\min\bigl\{b_i(1-\hat G_i(j)),\ \min_{j'}\bigl(b_i(\hat G_{i+1}(j')-\hat G_i(j))+V_{i+1}(j')\bigr)\bigr\}$,
where the first term is present only if $i+1\in\mathcal D$, the inner minimum
is over $j\leq j'$ with $a_{i+1}\leq j'\leq c_{i+1}$, and $V_n=+\infty$; then
$\mathcal Z=s+V_0(j_{\mathrm s})$. Finally put
\begin{gather*}
  g_0=\varepsilon+(\bar u_0-U_{j_{\mathrm s}})\sup_{[x_0,\,x_0+\bar u_0]}C_d',\\
  g_i=\varepsilon+h\sup_{[x_i,\,\min\{\pi,\,x_i+\hat c_i\}]}C_d'\qquad(1\leq i<n),
\end{gather*}
\[
  \Delta=\abs{b_0}\,g_0+\sum_{i=1}^{n-1}\abs{b_{i-1}-b_i}\,g_i .
\]

\begin{lemma}\label{lem:dp-sound}
  For every $E\in\mathcal E$,
  \[
    \int_{\Sph}\varphi\bigl(\alpha_E(u)\bigr)\dd\om(u)\geq\mathcal Z-\Delta .
  \]
\end{lemma}

\begin{proof}
  Write $G=G_E$, a non-decreasing right-continuous function with $G(\pi)=1$,
  so that the integral equals $\int_{[0,\pi]}\varphi\dd G$. By \cref{lem:constraints}\ref{it:c-ex}, $G=k\,C_d$
  on $[0,\gamma/2]$; in particular $G(x_0)<1$. (\Cref{lem:constraints} is
  stated for $\gamma\leq\pi/2$ and $t\geq0$; the proofs of its parts
  \ref{it:c-ex}--\ref{it:c-hl} do not use either restriction, so they hold for the
  $\gamma$ and $\theta_0$ allowed here.) Let $i^*\geq1$ be the least index
  with $G(x_{i^*})=1$, and $q=i^*-1$. For $i\leq q$ put
  $u_i=C_d^{-1}(G(x_i))-x_i$, which agrees with $u_0$ of \ref{it:D-start} at
  $i=0$, and $\jmath_i=\lfloor u_i/h\rfloor$.

  \emph{The shadow of $E$ is a path.} By \cref{lem:constraints}\ref{it:c-lv}, $u_i$ is non-decreasing for
  $i\leq q$, hence so is $\jmath_i$, and $j_{\mathrm s}\leq\lfloor u_0/h\rfloor=\jmath_0\leq\jmath_1$.
  For $1\leq i\leq q$: $u_i\leq\pi-x_i$; if $k\,C_d(x_i)<1$ then \cref{lem:constraints}\ref{it:c-ub} gives
  $u_i\leq C_d^{-1}(k\,C_d(x_i))-x_i$; if $x_i<\theta_0$ then \cref{lem:constraints}\ref{it:c-hl} gives
  $G(x_i)\leq1-C_d(\theta_0-x_i)=C_d(\pi-\theta_0+x_i)$, that is
  $u_i\leq\pi-\theta_0$. So $u_i\leq\hat c_i$ and $\jmath_i\leq c_i$; and
  $f_i\leq G(x_i)$ gives $\jmath_i\geq a_i$. Finally $G(x_{i^*})=1$ forces
  $k\,C_d(x_{i^*})\geq1$ by \ref{it:c-ub}, and $x_{i^*}\geq\theta_0$ by \ref{it:c-hl}, since
  $G(x)<1$ for $x<\theta_0$. Hence $q+1\in\mathcal D$, and
  $(j_{\mathrm s},\jmath_1,\dots,\jmath_q)$ is a path; its cost is at least
  $\mathcal Z-s$.

  \emph{Comparison.} Since $b_i\leq\varphi$ on $(x_i,x_{i+1}]$ and $G$ is
  constant after $x_{q+1}$,
  \[
    \int_{[0,\pi]}\varphi\dd G\geq k\int_{[0,\gamma/2]}\varphi\dd C_d+\sum_{i=0}^{q}b_i\bigl(G(x_{i+1})-G(x_i)\bigr).
  \]
  Put $\hat G_0=\hat G_0(j_{\mathrm s})$, $\hat G_i=\hat G_i(\jmath_i)$ for
  $1\leq i\leq q$ and $\hat G_{q+1}=1$, and $\delta_i=\hat G_i-G(x_i)$, so that
  $\delta_{q+1}=0$. The cost of the shadow path is
  $\sum_{i=0}^qb_i(\hat G_{i+1}-\hat G_i)$, and by summation by parts it
  exceeds $\sum_{i=0}^qb_i(G(x_{i+1})-G(x_i))$ by
  \[
    \sum_{i=0}^qb_i(\delta_{i+1}-\delta_i)=-b_0\delta_0+\sum_{i=1}^q(b_{i-1}-b_i)\,\delta_i .
  \]
  For $1\leq i\leq q$ let $a=U_{\jmath_i}+x_i$ and $b=u_i+x_i=C_d^{-1}(G(x_i))$.
  Then $x_i\leq a\leq b<a+h$ and $b\leq\min\{\pi,x_i+\hat c_i\}$, so
  $\abs{\delta_i}\leq\abs{\tilde C(a)-C_d(a)}+C_d(b)-C_d(a)\leq g_i$. For
  $i=0$ the same estimate with $a=U_{j_{\mathrm s}}+x_0$, $b=u_0+x_0$ and
  $b-a\leq\bar u_0-U_{j_{\mathrm s}}$ gives $\abs{\delta_0}\leq g_0$. Hence the
  excess is at most $\Delta$, and
  $\int\varphi\dd G\geq s+(\mathcal Z-s)-\Delta$.
\end{proof}

\begin{remark}\label{rem:dp-remarks}
  (a) Any lower bound on $G_E(x_i)$ valid on $\mathcal E$ may serve as $f_i$:
  the bound~\eqref{eq:fw-pointwise}, those of \cref{lem:sub,lem:ds,lem:contraction-bound},
  that of \cref{lem:R1} in the second proof of \cref{lem:small},
  or the largest of several. The value $\mathcal Z$ can only rise when a lower bound
  is added, and $\Delta$ does not depend on the $f_i$.
  (b) Replacing each $g_i$ by
  $\varepsilon+h\sup C_d'=\varepsilon+h/Z_d$ gives
  $\Delta\leq(\varepsilon+h\sup C_d')\bigl(\sum_i\abs{b_{i-1}-b_i}+\abs{b_0}\bigr)$,
  provided $\bar u_0-U_{j_{\mathrm s}}\leq h$; the form with $g_i$ above is
  never larger, since a supremum of
  $C_d'(\theta)=\sin^{d-2}\theta/Z_d$ over a subinterval does
  not exceed its maximum, attained at $\pi/2$.
  (c) For $\varphi=w_L$ the infimum over a band is the smaller endpoint value
  on $[0,\pi/2)$, where $w_L$ is unimodal, and equals $1$ on a band that meets
  $[\pi/2,\pi]$, since $\csc x\to1$ as $x\to\pi/2$.
  (d) A lower bound on $\int\varphi(\alpha_E)\dd\om$ that holds for every
  $k$-code at separation $\gamma$ holds for every $k$-code at separation
  $\gamma'\geq\gamma$, and a bound under the condition $\alpha_E(u^*)\geq\theta_0$
  holds under $\alpha_E(u^*)\geq\theta_0'$ for $\theta_0'\geq\theta_0$.
\end{remark}

\begin{remark}\label{rem:dp-x0}
  \Cref{lem:dp-sound} remains true if the first node is any
  $x_0\in(0,\gamma/2]$ instead of $\gamma/2$, with $\gamma/2$ replaced by
  $x_0$ in \ref{it:D-coef} and \ref{it:D-start}: then
  $s\leq k\int_{[0,x_0]}\varphi\dd C_d$ and
  $u_0=C_d^{-1}(k\,C_d(x_0))-x_0$. The proof uses only that $G=k\,C_d$ on
  $[0,x_0]$, which holds by \cref{lem:constraints}\ref{it:c-ex}. So all
  nodes may be taken on the grid of the values $U_j$. The number $s$ may be
  any lower sum of $k\int_{[0,x_0]}\varphi\dd C_d$ over a partition of
  $[0,x_0]$, for instance with the left endpoint values on intervals where
  $\varphi$ is non-decreasing.
\end{remark}

\medskip\noindent\textbf{The arithmetic.} In the computations $\mathcal Z$ is replaced
by a number that is at most $\mathcal Z$, and the quantities $s$, $\varepsilon$,
$\sup C_d'$ and $\Delta$ by bounds in the safe direction. This rests on four
hypotheses on the arithmetic, which are part of the method:
(A1) the floating-point operations $+,-,\times,\div,\sqrt{\ }$ are those of
IEEE~754 binary64 with rounding to nearest, and the predecessor and
successor maps on floating-point numbers are correct, so that the exact
result of each operation lies between the predecessor and the successor of
the computed one; (A2) the array operations of the numerical library, and in S.1 the
compiled code that bounds the integral on a box, perform exactly these
operations, without a fused multiply--add that changes a rounded
result and without extended precision; (A3) the multiple-precision evaluations of
the trigonometric functions and of $C_d$ have relative error smaller than the
outward margin applied to them before conversion to binary64; (A4) the nodes,
the step $h$, the table $\tilde C$ and the coefficients $b_i$ are part of the
definition of the discrete program, and only the inequalities stated in
\ref{it:D-coef}--\ref{it:D-start} are used of them. In the computations $h$
and $x_n$ are binary64 numbers, so \ref{it:D-grid} holds only approximately;
of \ref{it:D-grid} the proof of \cref{lem:dp-sound} uses only that
$\jmath_i\leq J$, which holds when $(J+1)h>\pi-x_0$, and that $G(x_n)=1$,
which holds when $x_n\geq\pi-\gamma/2$ and $k\geq2$, since then no point
$u$ has $\alpha_E(u)>\pi-\gamma/2$: two points of $E$ would lie within
$\gamma/2$ of $-u$. In every application $k\geq4$, and $x_n$ and $h$ are
within rounding of $\pi$ and $\pi/J$, so both inequalities hold. Under
(A1)--(A4) every operation of the recursion is rounded toward $-\infty$,
every ceiling up and every lower bound down, and the computed value is at
most $\mathcal Z-\Delta$; rounding the products $b_i(\cdot)$ down in this way
is safe because $b_i\geq0$ wherever binary64 is used, as there
$\varphi=w_{L_0}\geq1$.

\subsection{First variation of Boolean combinations of caps}\label{ssec:app-variation}

For $n\geq1$ let $\omega_n$ be the rotation-invariant probability measure on
$S^{n-1}$, so that $\omega_d=\om$; on $S^0=\{\pm1\}$ it gives mass
$\frac12$ to each point. In the rest of this subsection $n\geq3$, and caps of
$S^{n-1}$ are written as those of $\Sph$:
$\operatorname{cap}(y,x)=\{u\in S^{n-1}:\ip uy\geq\cos x\}$. With $Z_n$ as in
\cref{ssec:constants}, the area of $S^{n-1}$ is
$n\kappa_n=(n-1)\kappa_{n-1}Z_n$, since $\kappa_n/\kappa_{n-1}=K_n=Z_{n+2}=\frac{n-1}nZ_n$
(\cref{lem:constants}\ref{it:const-Z}).

For $a\in S^{n-1}$ let $S_a=S^{n-1}\cap a^\perp$, a sphere of dimension
$n-2\geq1$ with the measure $\omega_{n-1}$, and for $\xi\in a^\perp$ and
$\psi\in[0,\pi]$ put $u_a(\xi,\psi)=\cos\psi\,a+\sin\psi\,\xi$. By
\cref{lem:slice}\ref{it:slice-int} below, with $e=a$ and $s=\cos\psi$, and by
linearity and monotone convergence, for every bounded Borel function $f$ on
$S^{n-1}$
\begin{equation}\label{eq:fv-polar}
  \int f\dd\omega_n=\frac1{Z_n}\int_{S_a}\int_0^\pi f\bigl(u_a(\xi,\psi)\bigr)\sin^{n-2}\psi\dd\psi\dd\omega_{n-1}(\xi).
\end{equation}
Let $p,q\in S^{n-1}$ and $0\leq x\leq\pi$. Every point of
$\operatorname{cap}(p,x)\triangle\operatorname{cap}(q,x)$ is at an angle in
$[x-\delta,x+\delta]$ from $p$, where $\delta=\angle(p,q)$, and the angle from
$p$ has density $\sin^{n-2}/Z_n\leq1/Z_n$; so
\begin{equation}\label{eq:fv-shell}
  \omega_n\bigl(\operatorname{cap}(p,x)\triangle\operatorname{cap}(q,x)\bigr)\leq\frac{2\angle(p,q)}{Z_n}.
\end{equation}

\emph{Boolean combinations.} Let $0<x<\pi$. For $y\in S^{n-1}$ and
$v\in\R^n$ put $\chi_y(v)=1$ if $\ip vy\geq\cos x$ and $\chi_y(v)=0$
otherwise. Let $k\geq1$ and $\Lambda:\{0,1\}^k\to\{0,1\}$. For a $k$-tuple
$Y=(y_1,\dots,y_k)$ of points of $S^{n-1}$ put
\[
  \Lambda_Y(v)=\Lambda\bigl(\chi_{y_1}(v),\dots,\chi_{y_k}(v)\bigr),\qquad
  S_\Lambda(Y)=\{u\in S^{n-1}:\Lambda_Y(u)=1\}.
\]
For instance, $S_\Lambda(Y)$ is $\bigcup_m\operatorname{cap}(y_m,x)$ if
$\Lambda$ is the maximum of its arguments, and $\bigcap_m\operatorname{cap}(y_m,x)$
if it is the minimum. As
$S_\Lambda(Y)\triangle S_\Lambda(Y')\subseteq\bigcup_m\operatorname{cap}(y_m,x)\triangle\operatorname{cap}(y'_m,x)$,
\eqref{eq:fv-shell} gives
\begin{equation}\label{eq:fv-lip}
  \bigl|\omega_n\bigl(S_\Lambda(Y)\bigr)-\omega_n\bigl(S_\Lambda(Y')\bigr)\bigr|\leq\frac2{Z_n}\sum_{m=1}^k\angle(y_m,y'_m).
\end{equation}
For $m\leq k$ and $\epsilon\in\{0,1\}$ let $\Lambda|_{m\leftarrow\epsilon}$ be
$\Lambda$ with its $m$-th argument set to $\epsilon$, and for $i\neq j$ let
\[
  \Delta_{ij}\Lambda=\Lambda|_{i\leftarrow1,j\leftarrow1}-\Lambda|_{i\leftarrow1,j\leftarrow0}
  -\Lambda|_{i\leftarrow0,j\leftarrow1}+\Lambda|_{i\leftarrow0,j\leftarrow0} .
\]
These are functions of the remaining arguments, and at a point $v\in\R^n$ we
evaluate them, as $\Lambda_Y$, at the numbers $\chi_{y_m}(v)$.

\emph{Walls.} For points $p\neq\pm q$ of $S^{n-1}$ let
\[
  W(p,q)=\{v\in\Ball^n:\ \ip vp=\ip vq=\cos x\},\qquad
  \nu(p,q)=\frac{q-\ip qp\,p}{\abs{q-\ip qp\,p}} ,
\]
where $\Ball^n$ is the closed unit ball of $\R^n$. The wall $W(p,q)$ lies in
an affine plane of dimension $n-2$, and $V_{n-2}$ denotes the Lebesgue
measure of that plane. The vector $\nu(p,q)$ is the unit tangent vector of
$S^{n-1}$ at $p$ pointing toward $q$.

\emph{Flux.} For a Borel set $A\subseteq S^{n-1}$, $a\in S^{n-1}$ and
$w\in\R^n$ put
\[
  \mathcal F(A;a,w)=\frac{\sin^{n-2}x}{Z_n}\int_{S_a}\mathbf 1_A\bigl(u_a(\xi,x)\bigr)\ip\xi w\dd\omega_{n-1}(\xi),
\]
and call $A$ \emph{admissible at $a$} if the set of $\xi\in S_a$ for which
$u_a(\xi,x)$ lies in the boundary of $A$ in $S^{n-1}$ is
$\omega_{n-1}$-null.

\begin{lemma}\label{lem:first-variation}
  Let $0<x<\pi$, $a\in S^{n-1}$ and $A\subseteq S^{n-1}$ a Borel set.
  \begin{enumerate}
    \item\label{it:fv-flux} Let $A$ be admissible at $a$, and let $c$ be a
      curve in $S^{n-1}$, defined on an open interval and differentiable at
      $t_0$, with $c(t_0)=a$. Then the function
      \[
        t\mapsto\omega_n\bigl(A\cap\operatorname{cap}(c(t),x)\bigr)
      \]
      is differentiable at $t_0$, with derivative $\mathcal F(A;a,c'(t_0))$.
    \item\label{it:fv-null} Let $A=S_\Lambda(Y)$, where $y_m\neq a$ for every
      $m$, and $y_m\neq-a$ for every $m$ if $x=\pi/2$. Then $A$ is
      admissible at $a$.
    \item\label{it:fv-wall} Let $A=S_\Lambda(Y)$, where the $y_m$ are
      pairwise distinct and $y_m\neq\pm a$ for every $m$, and if $x=\pi/2$
      suppose that $a,y_m,y_{m'}$ are linearly independent for all $m\neq m'$.
      Then for every $w\in\R^n$
      \[
        \mathcal F(A;a,w)=\frac1{n\kappa_n}\sum_{m=1}^k\ip w{\nu(a,y_m)}
        \int_{W(a,y_m)}\bigl(\Lambda|_{m\leftarrow1}-\Lambda|_{m\leftarrow0}\bigr)\dd V_{n-2} .
      \]
  \end{enumerate}
\end{lemma}

\begin{proof}
  For $\xi\in a^\perp$ and $y\in\R^n$,
  \begin{equation}\label{eq:fv-chart}
    \ip{u_a(\xi,x)}y=\cos x\,\ip ay+\sin x\,\ip\xi y .
  \end{equation}

  \ref{it:fv-null} Off the set $\bigcup_m\{u:\ip u{y_m}=\cos x\}$ every
  $\chi_{y_m}$ is locally constant on $S^{n-1}$, so this set contains the
  boundary of $A$. If $y_m\neq\pm a$, let $\hat y_m\in S_a$ be the direction
  of $y_m-\ip{y_m}a\,a\neq0$. By~\eqref{eq:fv-chart}, $\ip{u_a(\xi,x)}{y_m}=\cos x$
  holds for $\xi\in S_a$ exactly when $\ip\xi{\hat y_m}$ takes one fixed
  value, and the law of $\ip\xi{\hat y_m}$ under $\omega_{n-1}$ is
  $\lambda_{n-1}$, which has no atoms (\cref{ssec:app-union}). If $y_m=-a$,
  then $\ip{u_a(\xi,x)}{y_m}=-\cos x\neq\cos x$, as $x\neq\pi/2$.

  \ref{it:fv-flux} First let $t_0=0$ and $c(t)=\cos t\,a+\sin t\,b$ with
  $b\in S_a$. Fix $\xi\in S_a$, put $\lambda=\ip\xi b$ and
  $t_x=\frac12\min\{x,\pi-x\}$, and let $\abs t<t_x$. Then
  \[
    \ip{u_a(\xi,\psi)}{c(t)}=\cos t\cos\psi+\lambda\sin t\sin\psi=R\cos(\psi-\theta),
  \]
  with $R=(\cos^2t+\lambda^2\sin^2t)^{1/2}$ and $\theta=\arctan(\lambda\tan t)$, so
  that $R\cos\theta=\cos t$ and $\abs\theta\leq\abs t$. As
  $\cos^2t_x=\frac12(1+\abs{\cos x})\geq\abs{\cos x}$, we have
  $R\geq\cos t\geq\cos^2t>\abs{\cos x}$, so $\beta=\arccos(\cos x/R)\in(0,\pi)$ is
  defined; and $\abs\theta<\beta<\pi-\abs\theta$, as these say
  $R\cos\theta>\cos x$ and $-R\cos\theta<\cos x$. Since
  $\psi-\theta\in[-\abs\theta,\pi+\abs\theta]\subset(-\beta,2\pi-\beta)$ for
  $\psi\in[0,\pi]$, the point $u_a(\xi,\psi)$ lies in
  $\operatorname{cap}(c(t),x)$ if and only if $\psi\leq\psi_t(\lambda)=\theta+\beta$.
  By~\eqref{eq:fv-polar},
  \begin{gather*}
    \omega_n\bigl(A\cap\operatorname{cap}(c(t),x)\bigr)=\frac1{Z_n}\int_{S_a}F_\xi\bigl(\psi_t(\ip\xi b)\bigr)\dd\omega_{n-1}(\xi),\\
    F_\xi(\psi)=\int_0^\psi\mathbf 1_A\bigl(u_a(\xi,\tau)\bigr)\sin^{n-2}\tau\dd\tau .
  \end{gather*}
  Here $\psi_0(\lambda)=x$, and $\partial_t\psi_t(\lambda)=\lambda$ at $t=0$,
  because $\theta'(0)=\lambda$ and $\partial_t(R^2)=(\lambda^2-1)\sin2t$
  vanishes at $0$. For $\abs t\leq t_x/2$, $R\geq\cos(t_x/2)>\abs{\cos x}$, so
  $\abs{\cos x}/R$ is bounded away from $1$, and $\partial_t\psi_t(\lambda)$ is
  bounded by a constant $L$ that depends only on $x$. Each $F_\xi$ is
  $1$-Lipschitz. If $u_a(\xi,x)$ is not in the boundary of $A$, then
  $\tau\mapsto\mathbf 1_A(u_a(\xi,\tau))$ is constant near $x$, and $F_\xi$ is
  differentiable at $x$ with derivative $\mathbf 1_A(u_a(\xi,x))\sin^{n-2}x$;
  as $A$ is admissible at $a$, this holds for $\omega_{n-1}$-almost every
  $\xi$. So the difference quotients of $t\mapsto F_\xi(\psi_t(\ip\xi b))$ at
  $0$ are bounded by $L$ and converge almost everywhere to
  $\mathbf 1_A(u_a(\xi,x))\sin^{n-2}x\,\ip\xi b$, and dominated convergence
  gives the derivative $\mathcal F(A;a,b)$.

  For a general curve let $w=c'(t_0)$; then $\ip wa=0$, as $\abs c=1$. Let
  $\bar a(t)=a$ if $w=0$, and otherwise
  $\bar a(t)=\cos(\abs w(t-t_0))\,a+\sin(\abs w(t-t_0))\,w/\abs w$. The curves
  $c$ and $\bar a$ have the same value and derivative at $t_0$, so
  $\angle(c(t),\bar a(t))=o(t-t_0)$, and by~\eqref{eq:fv-shell} the measures
  along them differ by $o(t-t_0)$. The case just treated, with time scaled by
  $\abs w$, gives the derivative $\abs w\,\mathcal F(A;a,w/\abs w)=\mathcal F(A;a,w)$
  along $\bar a$.

  \ref{it:fv-wall} Let $U=a^\perp$, of dimension $n-1\geq2$. As
  $\ip\xi a=0$ for $\xi\in S_a$, and as each $\nu(a,y_m)$ lies in $U$, both
  sides depend on $w$ only through its projection on $U$; so let $w\in U$, and
  by linearity $\abs w=1$. Write $g_m=\ip a{y_m}$, $\gamma_m=\angle(a,y_m)\in(0,\pi)$
  and $\nu_m=\nu(a,y_m)$, so that $y_m=g_ma+\sin\gamma_m\,\nu_m$.
  By~\eqref{eq:fv-chart}, for every $\xi\in U$,
  \begin{equation}\label{eq:fv-half}
    \chi_{y_m}\bigl(u_a(\xi,x)\bigr)=1\iff\ip\xi{\nu_m}\geq h_m=\frac{\cos x\,(1-g_m)}{\sin x\sin\gamma_m}=\cot x\tan\frac{\gamma_m}2 .
  \end{equation}
  Let $\hat\Lambda(\xi)=\Lambda_Y(u_a(\xi,x))$ for $\xi\in U$; so
  $\hat\Lambda(\xi)=\mathbf 1_A(u_a(\xi,x))$ on $S_a$, and $\hat\Lambda$ is
  the Boolean combination $\Lambda$ of the half-spaces
  $\{\xi\in U:\ip\xi{\nu_m}\geq h_m\}$. Their boundary hyperplanes
  $P_m=\{\xi\in U:\ip\xi{\nu_m}=h_m\}$ are pairwise distinct. Indeed,
  $P_m=P_{m'}$ forces $(\nu_m,h_m)=\pm(\nu_{m'},h_{m'})$. If $x\neq\pi/2$, then
  $h_m$ and $h_{m'}$ are non-zero and of the same sign, so $\nu_m=\nu_{m'}$ and
  $\gamma_m=\gamma_{m'}$, whence $y_m=y_{m'}$; if $x=\pi/2$, then
  $\nu_m=\pm\nu_{m'}$ makes $a,y_m,y_{m'}$ linearly dependent.

  \emph{Chords.} Let $L=U\cap w^\perp$, of dimension $n-2\geq1$, and
  $\sigma(z)=(1-\abs z^2)^{1/2}$ for $z\in L$ with $\abs z<1$. For every
  bounded Borel function $g$ on $U$,
  \begin{multline}\label{eq:fv-hemi}
    \int_{S_a}g(\xi)\ip\xi w\dd\omega_{n-1}(\xi)\\
    =\frac1{(n-1)\kappa_{n-1}}\int_{z\in L,\ \abs z<1}\Bigl(g\bigl(z+\sigma(z)w\bigr)-g\bigl(z-\sigma(z)w\bigr)\Bigr)\dd z .
  \end{multline}
  To see this, apply \cref{lem:slice}\ref{it:slice-int} in $U$ with $e=w$,
  extended from sets to bounded Borel functions: $\xi=s\,w+\sqrt{1-s^2}\,\zeta$
  with $\zeta$ in the unit sphere of $L$, which carries $\omega_{n-2}$, and $s$
  of law $\lambda_{n-1}$, of density $(1-s^2)^{(n-4)/2}/Z_{n-1}$. Substituting
  $\rho=\sqrt{1-s^2}$ on $s>0$ and on $s<0$, where $s\dd s=-\rho\dd\rho$, the
  left side becomes
  $Z_{n-1}^{-1}\int_0^1\rho^{n-3}\int\bigl(g(\sigma w+\rho\zeta)-g(-\sigma w+\rho\zeta)\bigr)\dd\omega_{n-2}(\zeta)\dd\rho$
  with $\sigma=\sqrt{1-\rho^2}$, and polar coordinates in $L$ and
  $(n-2)\kappa_{n-2}Z_{n-1}=(n-1)\kappa_{n-1}$ give the right side.

  Apply~\eqref{eq:fv-hemi} to $g=\hat\Lambda$. Let $\beta_m=\ip w{\nu_m}$ and fix
  $z\in L$ with $\abs z<1$. Along the chord $\tau\mapsto z+\tau w$,
  $\abs\tau\leq\sigma(z)$, the $m$-th argument of $\hat\Lambda$ is constant if
  $\beta_m=0$; otherwise it changes only at
  $\tau_m(z)=(h_m-\ip z{\nu_m})/\beta_m$, from $0$ to $1$ if $\beta_m>0$ and
  from $1$ to $0$ if $\beta_m<0$. Let $N$ be the set of $z$ for which
  $\tau_m(z)=\tau_{m'}(z)$ for some $m\neq m'$ with $\beta_m\beta_{m'}\neq0$, or
  $\abs{\tau_m(z)}=\sigma(z)$ for some $m$ with $\beta_m\neq0$. For $z\notin N$,
  no two arguments change at the same point, and summing the changes in the
  order of $\tau$ gives
  \[
    \hat\Lambda\bigl(z+\sigma(z)w\bigr)-\hat\Lambda\bigl(z-\sigma(z)w\bigr)
    =\sum_{m:\ \beta_m\neq0,\ \abs{\tau_m(z)}<\sigma(z)}\operatorname{sgn}(\beta_m)\,J_m\bigl(z+\tau_m(z)w\bigr),
  \]
  where $J_m(\xi)$ is $\Lambda|_{m\leftarrow1}-\Lambda|_{m\leftarrow0}$ at the
  arguments $\mathbf 1[\ip\xi{\nu_{m'}}\geq h_{m'}]$, $m'\neq m$. The set $N$ is
  null in $L$. The equation $\tau_m=\tau_{m'}$ reads
  $\ip z{\nu_m/\beta_m-\nu_{m'}/\beta_{m'}}=h_m/\beta_m-h_{m'}/\beta_{m'}$. If
  its linear part vanished on $L$, then $\nu_m/\beta_m-\nu_{m'}/\beta_{m'}$
  would be a multiple of $w$, and its inner product with $w$, which is $0$,
  shows that it is $0$, so $\nu_m=\pm\nu_{m'}$; a solution would then give
  $h_m/\beta_m=h_{m'}/\beta_{m'}$, hence $(\nu_m,h_m)=\pm(\nu_{m'},h_{m'})$ and
  $P_m=P_{m'}$. So its solutions form an affine hyperplane of $L$ or the empty
  set. The equation $\abs z^2+\tau_m(z)^2=1$ is the zero set
  of a polynomial on $L$ whose quadratic part
  $\abs z^2+\ip z{\nu_m}^2/\beta_m^2$ is positive definite, so it is null.

  \emph{Facets.} Let $\beta_m\neq0$. The map $z\mapsto z+\tau_m(z)w$ is an
  affine bijection of $L$ onto $P_m$, whose inverse is the orthogonal
  projection onto $L$; and $\abs{z+\tau_m(z)w}^2=\abs z^2+\tau_m(z)^2$, so
  $\abs{\tau_m(z)}<\sigma(z)$ exactly when the image lies in the open unit ball.
  The projection multiplies $(n-2)$-dimensional volume by $\abs{\beta_m}$: it
  fixes $\nu_m^\perp\cap L$, and if $w\neq\pm\nu_m$ the unit vector
  $e=(w-\beta_m\nu_m)/(1-\beta_m^2)^{1/2}$, which is orthogonal to
  $\nu_m^\perp\cap L$ in the direction space $\nu_m^\perp\cap U$ of $P_m$, is
  mapped to $e-\ip ew\,w$, which is orthogonal to $\nu_m^\perp\cap L$ and has
  norm $(1-\ip ew^2)^{1/2}=\abs{\beta_m}$; if $w=\pm\nu_m$ the projection is
  an isometry. Integrating the chord identity over $z$, and noting that the
  unit sphere meets $P_m$ in a null set,
  \[
    \int_{S_a}\hat\Lambda(\xi)\ip\xi w\dd\omega_{n-1}(\xi)=\frac1{(n-1)\kappa_{n-1}}\sum_m\beta_m\int_{P_m\cap\Ball^n}J_m\dd V_{n-2}.
  \]

  \emph{Walls.} The map $\xi\mapsto u_a(\xi,x)$ carries $P_m\cap\Ball^n$
  onto $W(a,y_m)$: by~\eqref{eq:fv-half}, a point $u_a(\xi,x)$ with $\xi\in U$
  has $\ip{u_a(\xi,x)}a=\ip{u_a(\xi,x)}{y_m}=\cos x$ exactly when
  $\xi\in P_m$; $\abs{u_a(\xi,x)}^2=\cos^2x+\sin^2x\,\abs\xi^2$; and every
  $v$ with $\ip va=\cos x$ is $u_a(\xi,x)$ with $\xi=(v-\cos x\,a)/\sin x$. It
  multiplies $(n-2)$-dimensional volume by $\sin^{n-2}x$, and
  by~\eqref{eq:fv-half} it carries $J_m$ to
  $\Lambda|_{m\leftarrow1}-\Lambda|_{m\leftarrow0}$ evaluated as above. As
  $(n-1)\kappa_{n-1}Z_n=n\kappa_n$, this proves~\ref{it:fv-wall}.
\end{proof}

\begin{corollary}\label{cor:first-variation}
  Let $0<x<\pi$, $k\geq1$ and $\Lambda:\{0,1\}^k\to\{0,1\}$. Let
  $y_1,\dots,y_k$ be continuously differentiable curves in $S^{n-1}$ on an
  open interval $I$, put $Y(t)=(y_1(t),\dots,y_k(t))$, $g_{ij}=\ip{y_i}{y_j}$
  and $\gamma_{ij}=\angle(y_i,y_j)$, and let $t_0\in I$. Suppose that the points
  $y_i(t_0)$ are pairwise distinct and, if $x=\pi/2$, that no two of them are
  antipodal.
  \begin{enumerate}
    \item\label{it:fvc-diff} The function $t\mapsto\omega_n\bigl(S_\Lambda(Y(t))\bigr)$
      is differentiable at $t_0$.
    \item\label{it:fvc-wall} If $x\neq\pi/2$, or if every three of the points
      $y_i(t_0)$ are linearly independent, its derivative at $t_0$ is
      \[
        \frac1{n\kappa_n}\sum_{i<j}\frac{g_{ij}'(t_0)}{\sin\gamma_{ij}(t_0)}\int_{W(y_i(t_0),y_j(t_0))}\Delta_{ij}\Lambda\dd V_{n-2},
      \]
      the sum running over the pairs with $y_i(t_0)\neq-y_j(t_0)$, and the
      integrands being evaluated at $Y(t_0)$.
    \item\label{it:fvc-table} For $v\in W(y_i,y_j)$ let $r(v)$ be the number of
      $m\notin\{i,j\}$ with $\chi_{y_m}(v)=1$. For the union of the caps
      $\operatorname{cap}(y_m,x)$, $\Delta_{ij}\Lambda=-\mathbf 1[r(v)=0]$; for
      their intersection, $\Delta_{ij}\Lambda=\mathbf 1[r(v)=k-2]$; and for the
      set of points lying in at least $q$ of them, $1\leq q\leq k$,
      $\Delta_{ij}\Lambda=\mathbf 1[r(v)=q-2]-\mathbf 1[r(v)=q-1]$.
  \end{enumerate}
\end{corollary}

\begin{proof}
  Let $\mathcal U$ be the set of $k$-tuples of pairwise distinct points of
  $S^{n-1}$ that, if $x=\pi/2$, contain no two antipodal points; it is open.
  For $i\leq k$ and $\epsilon\in\{0,1\}$ write $\Lambda^i_\epsilon=\Lambda|_{i\leftarrow\epsilon}$,
  and for a tuple $Y$ let $A_i(Y)$ and $B_i(Y)$ be the sets of $u\in S^{n-1}$ at
  which $(\Lambda^i_1,\Lambda^i_0)$, evaluated at $Y$, is $(1,0)$ and $(0,1)$.
  They do not depend on $y_i$, and on $S^{n-1}$
  \[
    \mathbf 1_{S_\Lambda(Y)}=\bigl(\Lambda^i_0\bigr)_Y+\chi_{y_i}\bigl(\mathbf 1_{A_i(Y)}-\mathbf 1_{B_i(Y)}\bigr).
  \]
  Let $Y\in\mathcal U$. By \cref{lem:first-variation}\ref{it:fv-null},
  $A_i(Y)$ and $B_i(Y)$ are admissible at $y_i$ (for $k=1$ each of them is
  $\varnothing$ or $S^{n-1}$), so by
  \cref{lem:first-variation}\ref{it:fv-flux}, if $y_i$ moves along a curve
  differentiable at $t_1$ while the other points are fixed and $Y$ is the
  tuple at $t_1$, then $\omega_n(S_\Lambda(Y))$ is differentiable at $t_1$,
  with derivative $Q_i(Y,y_i'(t_1))$, where
  \[
    Q_i(Y,w)=\mathcal F\bigl(A_i(Y);y_i,w\bigr)-\mathcal F\bigl(B_i(Y);y_i,w\bigr).
  \]

  \emph{Continuity.} We show that $Q_i$ is continuous at every $(Y^0,w^0)$
  with $Y^0\in\mathcal U$. Let $a^0=y^0_i$, and for $a\in S^{n-1}$ with
  $a\neq-a^0$ let $R_a$ be the reflection in $(a^0)^\perp$ followed by the
  reflection in $(a^0+a)^\perp$:
  \[
    R_au=u-\frac{\ip u{a^0+a}}{1+\ip{a^0}a}\,(a^0+a)+2\ip u{a^0}\,a .
  \]
  It is orthogonal, depends continuously on $a$, and satisfies $R_{a^0}=I$ and
  $R_aa^0=a$; so it maps $S_{a^0}$ onto $S_a$, carrying $\omega_{n-1}$ to
  $\omega_{n-1}$, and $R_au_{a^0}(\xi,x)=u_a(R_a\xi,x)$. Hence, for $Y$ near
  $Y^0$ and $a=y_i$,
  \[
    Q_i(Y,w)=\frac{\sin^{n-2}x}{Z_n}\int_{S_{a^0}}\bigl(\mathbf 1_{A_i(Y)}-\mathbf 1_{B_i(Y)}\bigr)\bigl(R_au_{a^0}(\xi,x)\bigr)\,\ip{R_a\xi}w\dd\omega_{n-1}(\xi),
  \]
  and $\chi_{y_m}(R_au)=\chi_{R_a^{-1}y_m}(u)$. As $(Y,w)\to(Y^0,w^0)$,
  $R_a^{-1}y_m\to y^0_m$; so the integrand converges at every $\xi$ with
  $\ip{u_{a^0}(\xi,x)}{y^0_m}\neq\cos x$ for all $m\neq i$, and the other
  $\xi$ form a null set by the proof of
  \cref{lem:first-variation}\ref{it:fv-null}. The integrand is bounded by
  $\abs w$, and dominated convergence gives the continuity.

  \emph{Telescoping.} For $0\leq i\leq k$ let
  \[
    Y^{(i)}(t)=\bigl(y_1(t),\dots,y_i(t),y_{i+1}(t_0),\dots,y_k(t_0)\bigr),
  \]
  and for $t,\sigma\in I$
  let $Y_{t,\sigma}$ be $Y^{(i)}(t)$ with its $i$-th point replaced by
  $y_i(\sigma)$. Then
  $\omega_n(S_\Lambda(Y(t)))-\omega_n(S_\Lambda(Y(t_0)))=\sum_iT_i(t)$ with
  $T_i(t)=\omega_n(S_\Lambda(Y^{(i)}(t)))-\omega_n(S_\Lambda(Y^{(i-1)}(t)))$. As
  $\mathcal U$ is open and $Y_{t_0,t_0}=Y(t_0)\in\mathcal U$, there is
  $\delta>0$ with $Y_{t,\sigma}\in\mathcal U$ for $\abs{t-t_0},\abs{\sigma-t_0}<\delta$.
  For such $t$, $\sigma\mapsto\omega_n(S_\Lambda(Y_{t,\sigma}))$ is
  differentiable on $(t_0-\delta,t_0+\delta)$ with derivative
  $Q_i(Y_{t,\sigma},y_i'(\sigma))$, so by the mean value theorem
  $T_i(t)=(t-t_0)\,Q_i(Y_{t,\sigma_t},y_i'(\sigma_t))$ for some $\sigma_t$
  between $t_0$ and $t$. As $t\to t_0$, $Y_{t,\sigma_t}\to Y(t_0)$ and
  $y_i'(\sigma_t)\to y_i'(t_0)$, so $T_i(t)/(t-t_0)\to Q_i(Y(t_0),y_i'(t_0))$.
  This proves~\ref{it:fvc-diff}, with derivative $\sum_iQ_i(Y(t_0),y_i'(t_0))$.

  \emph{Walls.} Assume the hypothesis of~\ref{it:fvc-wall}, and write $Y=Y(t_0)$,
  $a=y_i$ and $w=y_i'(t_0)$. If $y_m=-a$, then $x\neq\pi/2$, and $\chi_{y_m}$
  is constant, equal to $\mathbf 1[x>\pi/2]$, at the points $u_a(\xi,x)$ and on
  every wall $W(a,y_{m'})$, where $\ip va=\cos x$; replacing the $m$-th
  argument by this constant changes neither $Q_i(Y,w)$ nor the integrands
  below. So \cref{lem:first-variation}\ref{it:fv-wall} applies to $A_i(Y)$ and
  $B_i(Y)$ at $a$, and, as
  $\Lambda^i_1(1-\Lambda^i_0)-(1-\Lambda^i_1)\Lambda^i_0=\Lambda^i_1-\Lambda^i_0$
  and $(\Lambda^i_1-\Lambda^i_0)|_{m\leftarrow1}-(\Lambda^i_1-\Lambda^i_0)|_{m\leftarrow0}=\Delta_{im}\Lambda$,
  \[
    Q_i(Y,w)=\frac1{n\kappa_n}\sum_{m\neq i,\ y_m\neq-y_i}\ip w{\nu(y_i,y_m)}\int_{W(y_i,y_m)}\Delta_{im}\Lambda\dd V_{n-2}.
  \]
  In the sum over $i$, the terms of $(i,m)$ and $(m,i)$ have the same wall and
  the same integrand, and
  \[
    \ip{y_i'}{\nu(y_i,y_m)}+\ip{y_m'}{\nu(y_m,y_i)}
    =\frac{\ip{y_i'}{y_m}+\ip{y_m'}{y_i}}{\sin\gamma_{im}}=\frac{g_{im}'}{\sin\gamma_{im}},
  \]
  as $\ip{y_i'}{y_i}=0$ and $\abs{y_m-g_{im}y_i}=\sin\gamma_{im}$. This
  proves~\ref{it:fvc-wall}.

  \ref{it:fvc-table} With $r=r(v)$, the values of $\Lambda$ with the $i$-th and
  $j$-th arguments set to $(1,1)$, $(1,0)$, $(0,1)$ and $(0,0)$ are $1,1,1$ and
  $\mathbf 1[r\geq1]$ for the union; $\mathbf 1[r=k-2]$, $0$, $0$ and $0$ for the
  intersection; and $\mathbf 1[r\geq q-2]$, $\mathbf 1[r\geq q-1]$ twice, and
  $\mathbf 1[r\geq q]$ for at least $q$ caps.
\end{proof}

Formulas of this kind, for the sets built from balls by unions and
intersections in spaces of constant curvature, are due to Csik\'os
\cite[Theorems~3.3 and~5.1]{Csikos2001}, under a general position
hypothesis; his proofs use the divergence theorem. The proof above replaces
it by differentiation under the integral sign and the fundamental theorem of
calculus along lines. Moving one point at a time and integrating along lines
up to the faces is Kneser's method in his proof of the Schl\"afli formula, as
presented by Su\'arez-Peir\'o \cite[\S1.3]{SuarezPeiro2000}.

The corollary is applied along paths of the following kind.

\begin{lemma}\label{lem:gram-path}
  Let $1\leq p\leq n$, let $Y^0$ and $Y^1$ be $p$-tuples of points of
  $S^{n-1}$ with Gram matrices $H_0$ and $H_1$, and put
  $A(s)=(1-s)H_0+sH_1$ for $s\in[0,1]$. There are continuous curves
  $x_1,\dots,x_p:[0,1]\to S^{n-1}$, smooth on $(0,1)$, with
  $\ip{x_i(s)}{x_j(s)}=A(s)_{ij}$ for all $i,j$ and $s$, such that
  $(x_i(0))_i$ is congruent to $Y^0$ and $(x_i(1))_i$ to $Y^1$. If
  $y^0_i\neq y^0_j$ and $y^1_i\neq y^1_j$, then $x_i(s)\neq x_j(s)$ for
  $0\leq s\leq1$; if $y^0_i\neq-y^0_j$ or $y^1_i\neq-y^1_j$, then
  $x_i(s)\neq-x_j(s)$ for $0<s<1$.
\end{lemma}

\begin{proof}
  Each $A(s)$ is positive semidefinite with unit diagonal. Let $x_i(s)$ be the
  $i$-th row of its positive semidefinite square root, a vector of
  $\R^p\subseteq\R^n$. Then $\ip{x_i(s)}{x_j(s)}=A(s)_{ij}$, and the $x_i$ are
  continuous on $[0,1]$, as the square root is continuous on positive
  semidefinite matrices. Tuples with the same Gram matrix are congruent, which
  gives the end points. For $0<s<1$ and $v\in\R^p$,
  $v^{\mathsf T}A(s)v=(1-s)v^{\mathsf T}H_0v+s\,v^{\mathsf T}H_1v$ vanishes only
  if $H_0v=H_1v=0$, so the kernel $K$ of $A(s)$ does not depend on $s$. In an
  orthonormal basis adapted to $K^\perp\oplus K$, $A(s)=B(s)\oplus0$ with
  $B(s)$ positive definite and affine in $s$, and its square root is
  $B(s)^{1/2}\oplus0$. The map $S\mapsto S^2$ of symmetric matrices maps the
  positive definite ones bijectively onto themselves, and its derivative
  $H\mapsto SH+HS$ is injective at a positive definite $S$, since in an
  eigenbasis of $S$ it multiplies $H_{ab}$ by the sum of two eigenvalues. By
  the inverse function theorem the square root is smooth on positive definite
  matrices, so the $x_i$ are smooth on $(0,1)$. Finally, $A(s)_{ij}$ lies
  between $(H_0)_{ij}$ and $(H_1)_{ij}$; it is less than $1$ if both are, and
  for $0<s<1$ it exceeds $-1$ if one of them does.
\end{proof}

\subsection{Contraction of codes}\label{ssec:app-contraction}

\begin{lemma}\label{lem:Cprime}
  Let $1\leq p\leq d$, and let $E=(\eta_1,\dots,\eta_p)$ and
  $F=(f_1,\dots,f_p)$ be $p$-tuples of pairwise distinct points of $\Sph$ with
  $\ip{f_i}{f_j}\geq\ip{\eta_i}{\eta_j}$ for all $i<j$. Then for every
  $x\in[0,\pi]$,
  \begin{gather*}
    \om\Bigl(\bigcup_i\operatorname{cap}(\eta_i,x)\Bigr)\geq\om\Bigl(\bigcup_i\operatorname{cap}(f_i,x)\Bigr)
    \quad\text{and}\\
    \om\Bigl(\bigcap_i\operatorname{cap}(f_i,x)\Bigr)\geq\om\Bigl(\bigcap_i\operatorname{cap}(\eta_i,x)\Bigr).
  \end{gather*}
\end{lemma}

\begin{proof}
  For $x\in\{0,\pi\}$ or $p=1$ there is nothing to prove. Both sides of each
  inequality change by at most $p\abs{C_d(x)-C_d(x')}$ between $x$ and $x'$,
  so the case $x=\pi/2$ follows from the others, and we let $x\neq\pi/2$. Let $H_0$ and $H_1$ be the Gram matrices
  of $E$ and $F$, and let $x_1(s),\dots,x_p(s)$ be the curves of
  \cref{lem:gram-path} with $n=d$. The measures in the statement are invariant
  under congruence, so their values for $E$ and $F$ are those for $(x_i(0))_i$
  and $(x_i(1))_i$. Let $\Gamma_\cup(s)$ and $\Gamma_\cap(s)$ be the measures of
  the union and of the intersection of the caps $\operatorname{cap}(x_i(s),x)$;
  they are continuous on $[0,1]$ by~\eqref{eq:fv-lip}. For $0<s<1$ the points
  $x_i(s)$ are pairwise distinct, and
  $\frac{\dd}{\dd s}\ip{x_i(s)}{x_j(s)}=(H_1)_{ij}-(H_0)_{ij}\geq0$. As
  $x\neq\pi/2$, \cref{cor:first-variation} applies, and by its
  part~\ref{it:fvc-table} the integrands are $-\mathbf 1[r=0]\leq0$ for the
  union and $\mathbf 1[r=p-2]\geq0$ for the intersection. So
  $\Gamma_\cup'\leq0$ and $\Gamma_\cap'\geq0$ on $(0,1)$, and by the mean value
  theorem $\Gamma_\cup(1)\leq\Gamma_\cup(0)$ and
  $\Gamma_\cap(1)\geq\Gamma_\cap(0)$, which are the two inequalities.
\end{proof}

\Cref{lem:Cprime} also follows from \cite[Theorem~6.4]{Csikos2001},
applied along the path of \cref{lem:gram-path}.

\begin{lemma}\label{lem:sub}
  Let $m\geq1$, let $E$ be an $m$-code at separation $\gamma\in(0,\pi]$, and let
  $p=\min\{m,d\}$ with $\cos\gamma\geq-1/(p-1)$ if $p\geq2$. Then
  \[
    G_E(x)\geq G_{\mathcal S_p(\gamma)}(x)\qquad\text{for every }x\in[0,\pi].
  \]
  In particular every $m$-code at separation $\gz$ has $G_E\geq G_{\mathcal S_{\min\{m,d\}}}$.
\end{lemma}

\begin{proof}
  Let $S\subseteq E$ have $p$ points. Then $G_E\geq G_S$, since a union of
  caps does not shrink when caps are added. The points of $\mathcal S_p(\gamma)$ have
  pairwise inner products $\cos\gamma\geq\ip\eta{\eta'}$ for distinct
  $\eta,\eta'\in S$, so \cref{lem:Cprime} gives $G_S\geq G_{\mathcal S_p(\gamma)}$.
\end{proof}

For $m\leq d$ no point is deleted, and the bound is attained by
$E=\mathcal S_m(\gamma)$; for $m>d$ the deletion loses the contribution of the
remaining $m-d$ caps.

For unions the comparison extends to $d+2$ points, by moving the points in
a sphere of two more dimensions.

\begin{theorem}\label{thm:csikos-union}
  Let $1\leq p\leq d+2$, and let $E=(\eta_1,\dots,\eta_p)$ and
  $F=(f_1,\dots,f_p)$ be $p$-tuples of pairwise distinct points of $\Sph$ with
  $\ip{f_i}{f_j}\geq\ip{\eta_i}{\eta_j}$ for all $i<j$. Then
  $G_E(x)\geq G_F(x)$ for every $x\in[0,\pi]$.
\end{theorem}

\begin{proof}
  We may assume $p\geq2$. Regard $\R^d$ as $\R^d\oplus0\subset\R^{d+2}$, so
  that $\Sph\subset S^{d+1}$. For a tuple $Y$ of points of $\Sph$ let
  $G^\cap_Y(x)=\om\bigl(\bigcap_i\operatorname{cap}(y_i,x)\bigr)$, and for a
  tuple $Y$ of points of $S^{d+1}$ and $0<t<1$ let $\Omega_Y(t)$ and
  $\Omega^\cap_Y(t)$ be the $\omega_{d+2}$-measures of the union and of the
  intersection of the caps $\operatorname{cap}(y_i,\arccos t)$ of $S^{d+1}$.

  \emph{Two more dimensions.} For a tuple $Y$ of points of $\Sph$ and $0<t<1$,
  \begin{equation}\label{eq:cu-lift}
    \Omega_Y(t)=d\,t^d\int_t^1G_Y(\arccos u)\,u^{-d-1}\dd u ,
  \end{equation}
  and likewise for $\Omega^\cap_Y$ and $G^\cap_Y$. Indeed, let $z$ have law
  $\omega_{d+2}$ and let $z'$ be its orthogonal projection on $\R^d$. Write
  $z=g/\abs g$ for a standard Gaussian vector $g=(g',g'')$ of
  $\R^d\times\R^2$. Then $\abs{z'}^2=X/(X+X')$ with $X=\abs{g'}^2$ and
  $X'=\abs{g''}^2$ independent and chi-squared with $d$ and $2$ degrees of
  freedom, so for $0<r<1$
  \[
    \Pr\bigl(\abs{z'}^2\leq r\bigr)=\Pr\Bigl(X'\geq\frac{(1-r)X}r\Bigr)=\mathbb E\,e^{-(1-r)X/(2r)}=r^{d/2};
  \]
  and $v=z'/\abs{z'}=g'/\abs{g'}$ has law $\om$ and is independent of
  $\abs{z'}$. For $y\in\Sph$, $\ip zy=\abs{z'}\ip vy$, so
  $z\in\operatorname{cap}(y,\arccos t)$ if and only if $\ip vy\geq t/\abs{z'}$,
  which is impossible if $\abs{z'}<t$. Hence
  $\Omega_Y(t)=\int_t^1d\rho^{d-1}G_Y(\arccos(t/\rho))\dd\rho$, and the
  substitution $u=t/\rho$ gives~\eqref{eq:cu-lift}.

  \emph{Walls.} Let $y_i\neq\pm y_j$ be points of a tuple $Y$ in $S^{d+1}$,
  $g=\ip{y_i}{y_j}$, $L=\{y_i,y_j\}^\perp$, of dimension $d$, and
  $c=(y_i+y_j)/(1+g)$. Then $\ip c{y_i}=\ip c{y_j}=1$, $c\perp L$ and
  $\abs c^2=2/(1+g)$, so the plane
  $\{v:\ip v{y_i}=\ip v{y_j}=t\}$ is $t(c+L)$. For $w\in L$,
  $\abs{t(c+w)}\leq1$ if and only if $\abs w^2\leq t^{-2}-2/(1+g)$, and for
  $m\neq i,j$, $\ip{t(c+w)}{y_m}\geq t$ if and only if $\ip{c+w}{y_m}\geq1$,
  which does not involve $t$. So the $d$-dimensional volume of the set of
  points of the wall of $y_i$ and $y_j$ for the radius $\arccos t$ that lie in
  none of the half-spaces $\{v:\ip v{y_m}\geq t\}$, $m\neq i,j$, is
  $t^d\mathcal V_{ij}(t^{-2}-2/(1+g))$, where $\mathcal V_{ij}(\rho)$ is the
  volume of $\{w\in L:\abs w^2\leq\rho,\ \ip{c+w}{y_m}<1\text{ for }m\neq i,j\}$
  (empty if $\rho<0$). Likewise the part lying in all of these half-spaces has
  volume $t^d\mathcal V^\cap_{ij}(t^{-2}-2/(1+g))$, with $\geq$ in place of
  $<$. Both $\mathcal V_{ij}$ and $\mathcal V^\cap_{ij}$ are non-decreasing.

  \emph{The path.} Let $H_0$ and $H_1$ be the Gram matrices of $E$ and $F$, and
  let $X(s)=(x_1(s),\dots,x_p(s))$ be the curves of \cref{lem:gram-path} with
  $n=d+2$, which applies as $p\leq d+2$. For $0<t_1<t_2<1$ let
  \[
    \Delta(s)=t_1^{-d}\,\Omega_{X(s)}(t_1)-t_2^{-d}\,\Omega_{X(s)}(t_2),
  \]
  which is continuous on $[0,1]$ by~\eqref{eq:fv-lip}. For $0<s<1$ the points
  $x_i(s)$ are pairwise distinct, $g_{ij}'=(H_1)_{ij}-(H_0)_{ij}\geq0$, and
  $\arccos t\neq\pi/2$. By \cref{cor:first-variation}, with $n=d+2$, the union,
  and the walls just described,
  \[
    \Delta'(s)=-\frac1{(d+2)\kappa_{d+2}}\sum_{i<j}\frac{g_{ij}'}{\sin\gamma_{ij}}
    \Bigl(\mathcal V_{ij}\bigl(t_1^{-2}-\tfrac2{1+g_{ij}}\bigr)-\mathcal V_{ij}\bigl(t_2^{-2}-\tfrac2{1+g_{ij}}\bigr)\Bigr)\leq0 ,
  \]
  the sum running over the pairs with $x_i(s)\neq-x_j(s)$, at $X(s)$. So
  $\Delta(1)\leq\Delta(0)$.

  \emph{Inversion.} The tuples $X(0)$ and $X(1)$ are congruent to $E$ and $F$,
  and $\Omega$ is invariant under congruence, so by~\eqref{eq:cu-lift}
  \[
    0\leq\Delta(0)-\Delta(1)=d\int_{t_1}^{t_2}\bigl(G_E-G_F\bigr)(\arccos u)\,u^{-d-1}\dd u .
  \]
  The functions $G_E$ and $G_F$ are continuous. If
  $G_E(\arccos u_0)<G_F(\arccos u_0)$ for some $u_0\in(0,1)$, the integrand is
  negative on an interval about $u_0$, and $t_1<t_2$ in that interval give a
  contradiction. So $G_E\geq G_F$ on $(0,\pi/2)$, and by continuity on
  $[0,\pi/2]$.

  \emph{Radii beyond $\pi/2$.} For the intersection the integrand in
  \cref{cor:first-variation}\ref{it:fvc-table} is $\mathbf 1[r=p-2]\geq0$, so
  the same argument with $\Omega^\cap$ and $\mathcal V^\cap_{ij}$ gives
  $G^\cap_F\geq G^\cap_E$ on $[0,\pi/2]$. For $\pi/2<x\leq\pi$, a point $u$ lies
  outside $\operatorname{cap}(\eta,x)$ if and only if $\ip{-u}\eta>\cos(\pi-x)$.
  As cap boundaries are null and $\om$ is invariant under $u\mapsto-u$, this
  gives $G_E(x)=1-G^\cap_E(\pi-x)$, and likewise for $F$. Hence
  $G_E(x)\geq G_F(x)$.
\end{proof}

For unions, \cref{thm:csikos-union} is due to Csik\'os
\cite[Theorem~6]{Csikos2006}, whose proof, through
\cite[Theorem~4 and Corollary~4]{Csikos2006}, gives the direction stated
here; the relation printed in \cite[Theorem~6]{Csikos2006} is the reverse.
In the form used here it is \cite[Theorem~4]{BezdekConnelly2004}. The passage to two more dimensions follows the argument by which Bezdek and
Connelly pass from $\R^n$ to $\R^{n+2}$ in their proof of the
Kneser--Poulsen conjecture in the plane \cite[Lemmas~2, 6 and~7]{BezdekConnelly2002}. The
bound $p\leq d+2$ is where the argument stops: the path of
\cref{lem:gram-path} needs dimension $p$, and~\eqref{eq:cu-lift} holds only
for a sphere of exactly two more dimensions.

\subsection{The measure of a union of caps}\label{ssec:app-union}

The lower bounds of \cref{lem:sub,lem:contraction-bound} are values
$G_F(x)$ for explicit configurations $F$. This subsection gives the identity
on which their evaluation rests, and, for the regular simplex
$\mathcal S_p(\gamma)$, a recursion in the dimension with the certified
lower bound it yields.

Let $\omega_n$ ($n\geq1$) be as in \cref{ssec:app-variation}. For $n\geq2$ and a unit vector $e\in\R^n$ let
$\lambda_n$ be the law of $\ip ue$ when $u$ has law $\omega_n$. By
\cref{ssec:constants}, the angle $\arccos\ip ue$ has density
$\sin^{n-2}r/Z_n$, so for $-1\leq a\leq b\leq1$
\[
  \lambda_n\bigl([a,b]\bigr)=C_n(\arccos a)-C_n(\arccos b)
  =\frac1{Z_n}\int_a^b(1-s^2)^{(n-3)/2}\dd s ;
\]
in particular $\lambda_n$ has no atoms.

\begin{lemma}\label{lem:slice}
  Let $n\geq2$, let $e\in S^{n-1}$, and let $S_e=S^{n-1}\cap e^\perp$, a
  sphere of dimension $n-2$, with the measure $\omega_{n-1}$.
  \begin{enumerate}
    \item\label{it:slice-int} For every Borel set $A\subseteq S^{n-1}$,
      \[
        \omega_n(A)=\int_{(-1,1)}\omega_{n-1}(A_s)\dd\lambda_n(s),\qquad
        A_s=\bigl\{v\in S_e:\ s\,e+\sqrt{1-s^2}\,v\in A\bigr\}.
      \]
    \item\label{it:slice-cap} Let $x\in[0,\pi]$ and $-1<s<1$. Let
      $\eta\in S^{n-1}\setminus\{\pm e\}$, and write
      $\eta=\ip\eta e\,e+r\hat\eta$ with $r=(1-\ip\eta e^2)^{1/2}>0$ and
      $\hat\eta\in S_e$. Then
      \[
        \operatorname{cap}(\eta,x)_s=\{v\in S_e:\ \ip v{\hat\eta}\geq\tau\},\qquad
        \tau=\frac{\cos x-s\ip\eta e}{r\sqrt{1-s^2}},
      \]
      which is the closed cap of $S_e$ about $\hat\eta$ of angular radius
      $\arccos\tau$ if $\abs\tau\leq1$, is empty if $\tau>1$, and is $S_e$ if
      $\tau<-1$. For $\eta=\pm e$, $\operatorname{cap}(\eta,x)_s$ is $S_e$ if
      $\pm s\geq\cos x$ and is empty otherwise.
  \end{enumerate}
\end{lemma}

\begin{proof}
  \ref{it:slice-int} Let $g$ be a standard Gaussian vector in $\R^n$. Its law
  is rotation invariant, so $u=g/\abs g$ has law $\omega_n$. Write
  $g=g_1e+g'$ with $g'\in e^\perp$; almost surely $g'\neq0$, and then
  $s=g_1/\abs g\in(-1,1)$ and $v=g'/\abs{g'}\in S_e$ satisfy
  $u=s\,e+\sqrt{1-s^2}\,v$, since $\sqrt{1-s^2}=\abs{g'}/\abs g$. The vector
  $g'$ is a standard Gaussian vector of $e^\perp$, independent of $g_1$; so
  $v$ has law $\omega_{n-1}$ and is independent of $(g_1,\abs{g'})$, hence of
  $s$, whose law is $\lambda_n$. The set
  $\{(s,v):s\,e+\sqrt{1-s^2}\,v\in A\}$ is Borel, and Fubini's theorem gives
  the formula.

  \ref{it:slice-cap} For $u=s\,e+\sqrt{1-s^2}\,v$ with $v\in S_e$,
  $\ip u\eta=s\ip\eta e+r\sqrt{1-s^2}\,\ip v{\hat\eta}$, and
  $u\in\operatorname{cap}(\eta,x)$ if and only if $\ip u\eta\geq\cos x$.
  Divide by $r\sqrt{1-s^2}>0$. For $\eta=\pm e$, $\ip u\eta=\pm s$.
\end{proof}

In the variable $r=\arccos s$, \ref{it:slice-int} is the decomposition
$\dd\om=C_d'(r)\dd r\dd\sigma_\eta$ in geodesic polar coordinates used in the
proof of \cref{lem:constraints}\ref{it:c-fw}.

For the regular simplex the slices are again regular simplices, one
dimension lower. For $n\geq1$, $1\leq k\leq n$ and $-1/(k-1)\leq\rho<1$ (any
real $\rho$ if $k=1$, on which $F_n^1$ does not depend), let $\xi_1,\dots,\xi_k\in S^{n-1}$ have all
pairwise inner products equal to $\rho$, and put
\[
  F_n^k(\rho,t)=\omega_n\bigl\{v\in S^{n-1}:\ \ip v{\xi_i}\leq t\text{ for }1\leq i\leq k\bigr\}
  \qquad(t\in\R).
\]
As for $\mathcal S_p(\gamma)$ in \cref{ssec:app-conventions}, such points
exist and any two choices are congruent, so $F_n^k$ is well defined. It is
non-decreasing in $t$, it equals $1$ for $t\geq1$, and it vanishes for
$t<-\bigl((1+(k-1)\rho)/k\bigr)^{1/2}$: the centroid $\bar\xi$ of the points
has $\abs{\bar\xi}^2=(1+(k-1)\rho)/k$, and
$\max_i\ip v{\xi_i}\geq\ip v{\bar\xi}\geq-\abs{\bar\xi}$. For $k=1$ it does
not depend on $\rho$: $F_n^1(t)=1-C_n(\arccos t)$ for $n\geq2$ and
$-1\leq t\leq1$, and $F_1^1(t)=\frac12$ for $-1\leq t<1$.

\begin{lemma}\label{lem:simplex-rec}
  Let $n\geq2$, $2\leq k\leq n$ and $-1/(k-1)<\rho<1$, and put
  \begin{gather*}
    \rho'=\frac\rho{1+\rho},\qquad c=\Bigl(\frac{1-\rho}{1+\rho}\Bigr)^{1/2},\\
    \sigma(s)=\frac{c\,s}{\sqrt{1-s^2}}\quad(-1<s<1),\qquad\sigma(1)=\infty .
  \end{gather*}
  \begin{enumerate}
    \item\label{it:sr-step} If $k\geq3$ then $-1/(k-2)<\rho'<1$. For
      $-1\leq t\leq1$,
      \[
        F_n^k(\rho,t)=1-k\int_{(t,1)}F_{n-1}^{k-1}\bigl(\rho',\sigma(s)\bigr)\dd\lambda_n(s),
      \]
      and the integrand is non-decreasing in $s$.
    \item\label{it:sr-G} Let $1\leq p\leq d$ and
      $-1/(p-1)<\cos\gamma<1$ (any $\gamma\in(0,\pi]$ if $p=1$). Then
      $G_{\mathcal S_p(\gamma)}(x)=1-F_d^p(\cos\gamma,\cos x)$ for $0\leq x\leq\pi$.
      With $\rho_0=\cos\gamma$ and $\rho_j=\rho_0/(1+j\rho_0)$, the function
      $F^{(j)}=F_{d-j}^{p-j}(\rho_j,\cdot)$ is given by \ref{it:sr-step}
      in terms of $F^{(j+1)}$ for $0\leq j\leq p-2$, and
      $F^{(p-1)}=F_{d-p+1}^1$ is the single cap.
    \item\label{it:sr-mono} If $p$ and $\gamma$ are as in \ref{it:sr-G},
      $\cos\gamma\leq\bar\rho<1$ and $\bar t\geq\cos x$, then
      $G_{\mathcal S_p(\gamma)}(x)\geq1-F_d^p(\bar\rho,\bar t)$.
    \item\label{it:sr-encl} Let $-1\leq t<1$, let
      $t=s_0<s_1<\dots<s_M=1$, and let $\alpha_m\geq0$, $\beta_m$,
      $\lambda_m^-$ and $\lambda_m^+$ $(0\leq m<M)$ satisfy
      \begin{gather*}
        \alpha_m\leq F_{n-1}^{k-1}\bigl(\rho',\sigma(s_m)\bigr),\qquad
        \beta_m\geq F_{n-1}^{k-1}\bigl(\rho',\sigma(s_{m+1})\bigr),\\
        \lambda_m^-\leq\lambda_n\bigl([s_m,s_{m+1}]\bigr)\leq\lambda_m^+,
      \end{gather*}
      with $F_{n-1}^{k-1}(\rho',\infty)=1$. Then
      \[
        1-k\sum_{m=0}^{M-1}\beta_m\lambda_m^+\ \leq\ F_n^k(\rho,t)\ \leq\ 1-k\sum_{m=0}^{M-1}\alpha_m\lambda_m^- .
      \]
  \end{enumerate}
\end{lemma}

\begin{proof}
  \ref{it:sr-step} The map $\rho\mapsto\rho/(1+\rho)$ is increasing on
  $(-1,\infty)$ and takes $-1/(k-1)$ to $-1/(k-2)$ and $1$ to $\frac12$; and
  $\rho>-1/(k-1)\geq-1$. Let $V_i=\{v:\ip v{\xi_i}\geq\ip v{\xi_j}\text{ for
  all }j\}$ be the Voronoi regions of the points on $S^{n-1}$. They cover
  $S^{n-1}$, and two of them meet inside a great sphere
  $\{\ip v{\xi_i-\xi_j}=0\}$, which is $\omega_n$-null. For a permutation
  $\pi$ the points $\xi_{\pi(i)}$ have the same Gram matrix as the $\xi_i$,
  so an orthogonal map of $\R^n$ takes each $\xi_i$ to $\xi_{\pi(i)}$; it
  preserves $U=\{v:\max_i\ip v{\xi_i}>t\}$ and takes $V_i$ to $V_{\pi(i)}$.
  On $V_1$, $\max_i\ip v{\xi_i}=\ip v{\xi_1}$. Hence
  \[
    1-F_n^k(\rho,t)=\omega_n(U)=k\,\omega_n\bigl(V_1\cap\{\ip v{\xi_1}>t\}\bigr).
  \]
  Apply \cref{lem:slice}\ref{it:slice-int} with $e=\xi_1$. For $j\geq2$ write
  $\xi_j=\rho\,\xi_1+\sqrt{1-\rho^2}\,\zeta_j$ with $\zeta_j\in S_e$; then
  $\ip{\zeta_i}{\zeta_j}=(\rho-\rho^2)/(1-\rho^2)=\rho'$ for $i\neq j$. For
  $v=s\,\xi_1+\sqrt{1-s^2}\,w$ with $-1<s<1$ and $w\in S_e$,
  \[
    \ip v{\xi_1}-\ip v{\xi_j}=(1-\rho)s-\sqrt{1-\rho^2}\sqrt{1-s^2}\,\ip w{\zeta_j},
  \]
  which is non-negative if and only if $\ip w{\zeta_j}\leq\sigma(s)$. So the
  slice of $V_1$ at $s$ is $\{w\in S_e:\ip w{\zeta_j}\leq\sigma(s)\text{ for
  }2\leq j\leq k\}$, whose measure is $F_{n-1}^{k-1}(\rho',\sigma(s))$,
  because $\zeta_2,\dots,\zeta_k$ are $k-1\leq n-1$ points of
  $S_e\cong S^{n-2}$ with pairwise inner products $\rho'$. The slice of
  $\{\ip v{\xi_1}>t\}$ at $s$ is $S_e$ for $s>t$ and empty otherwise. This
  gives the formula. As $c>0$, $\sigma$ is increasing, and
  $F_{n-1}^{k-1}(\rho',\cdot)$ is non-decreasing.

  \ref{it:sr-G} $G_{\mathcal S_p(\gamma)}(x)$ is the measure of
  $\{\max_i\ip u{\xi_i}\geq\cos x\}$, whose complement differs from
  $\{\max_i\ip u{\xi_i}\leq\cos x\}$ by a subset of the null set
  $\bigcup_i\{\ip u{\xi_i}=\cos x\}$. The step from $j$ to $j+1$ is
  \ref{it:sr-step} with $n=d-j$, $k=p-j$ and $\rho=\rho_j$, and
  $\rho_j/(1+\rho_j)=\rho_{j+1}$.

  \ref{it:sr-mono} By \cref{lem:Cprime}, applied to $E=\mathcal S_p(\gamma)$
  and $F=\mathcal S_p(\arccos\bar\rho)$, and \ref{it:sr-G},
  $G_{\mathcal S_p(\gamma)}(x)\geq1-F_d^p(\bar\rho,\cos x)$, and
  $F_d^p(\bar\rho,\cdot)$ is non-decreasing.

  \ref{it:sr-encl} The sets $[s_m,s_{m+1})$ cover $[t,1)$, and $\lambda_n$
  has no atoms. On $[s_m,s_{m+1})$ the integrand of \ref{it:sr-step} is
  at least $F_{n-1}^{k-1}(\rho',\sigma(s_m))\geq\alpha_m\geq0$ and at most
  $F_{n-1}^{k-1}(\rho',\sigma(s_{m+1}))\leq\beta_m$. So the integral over
  that set lies between $\alpha_m\lambda_m^-$ and $\beta_m\lambda_m^+$.
\end{proof}

\Cref{lem:simplex-rec} reduces a certified lower bound for
$G_{\mathcal S_p(\gamma)}(x)$, $2\leq p\leq d$, to finitely many
inequalities between tables of functions of one variable. Fix
$\bar\rho\in[\cos\gamma,1)$ and $\bar t\geq\cos x$, put
$\rho_j=\bar\rho/(1+j\bar\rho)$, and let $F^{(j)}=F_{d-j}^{p-j}(\rho_j,\cdot)$
for $0\leq j\leq p-1$. A \emph{table} for $F^{(j)}$, $j\geq1$, is a finite
set of points $\tau$ with a number at each: a lower bound for
$F^{(j)}(\tau)$ if $j$ is odd, and an upper bound if $j$ is even. Since
$F^{(j)}$ is non-decreasing, a lower bound at $\tau\leq\sigma(s_m)$ may serve
as $\alpha_m$, and an upper bound at $\tau\geq\sigma(s_{m+1})$ as $\beta_m$,
in \ref{it:sr-encl}.
\begin{itemize}
  \item The table of $F^{(p-1)}=F^1_{d-p+1}$ is computed from enclosures of
    $C_{d-p+1}$, or, if $p=d$, is the step function $F_1^1$.
  \item For $1\leq j\leq p-2$, the table of $F^{(j)}$ is computed from that
    of $F^{(j+1)}$ by \ref{it:sr-encl} with $n=d-j$, $k=p-j$ and
    $\rho=\rho_j$: for odd $j$ by its left inequality, which uses upper
    bounds $\beta_m$ for $F^{(j+1)}$; for even $j$ by its right
    inequality, which uses lower bounds $\alpha_m\geq0$ for $F^{(j+1)}$.
  \item The right inequality of \ref{it:sr-encl} at $j=0$, with $t=\bar t$
    (if $\bar t\geq1$ the bound is $G_{\mathcal S_p(\gamma)}(x)\geq0$) and lower bounds for $F^{(1)}$, gives an upper bound $\bar F$ for
    $F^{(0)}(\bar t)$, and \ref{it:sr-mono} gives
    $G_{\mathcal S_p(\gamma)}(x)\geq1-\bar F$.
\end{itemize}
The weights $\lambda_m^\pm$ come from enclosures of $C_{d-j}$ at the points
$\arccos s_m$. Carrying both bounds at every level gives a two-sided
enclosure of $G_{\mathcal S_p(\gamma)}(x)$. If $\bar\rho$ is rational, so is
every $\rho_j$. The case $p=1$ is immediate, since
$G_{\mathcal S_1}=C_d$.

\subsection{Unions of caps in dimension five}\label{rem:union-general}

Configurations other than the regular simplex are used only for $d=5$,
and there $G_F$ is bounded below by applying \cref{lem:slice} twice.
Let $F=(f_1,\dots,f_p)$, $p\leq7$, be distinct points of $S^4$ and
$0\leq x\leq\pi/2$. After a rotation, which does not change $G_F$, we may
assume that $f_i=(f_{i1},f_{i2},f_i'')$ with $f_i''\in\R^3\setminus\{0\}$
for every $i$. Apply \cref{lem:slice}\ref{it:slice-int} with $n=5$ and
$e=e_1$, writing $s=\cos t$, and then, on the slice
$S_{e_1}\cong S^3$, with $n=4$ and $e=e_2$, writing $s'=\cos t'$. As in the
proof of \ref{it:slice-cap}, the point
$\cos t\,e_1+\sin t\,(\cos t'\,e_2+\sin t'\,w)$, $w\in S^2$, lies in
$\operatorname{cap}(f_i,x)$ if and only if
$\ip w{f_i''/\abs{f_i''}}\geq\tau_i(t,t')$, where
\[
  \tau_i(t,t')=\frac{T_i(t)-f_{i2}\cos t'}{\abs{f_i''}\sin t'},\qquad
  T_i(t)=\frac{\cos x-f_{i1}\cos t}{\sin t}\qquad(0<t,t'<\pi).
\]
Hence
\[
  G_F(x)=\int_{(0,\pi)^2}A\bigl(\tau(t,t')\bigr)\dd\lambda_4(\cos t')\dd\lambda_5(\cos t),
\]
where $A(\tau)=\omega_3\bigl(\bigcup_i\{w\in S^2:\ip w{\hat w_i}\geq\tau_i\}\bigr)$,
$\hat w_i=f_i''/\abs{f_i''}$, a cap being empty if $\tau_i>1$ and all of
$S^2$ if $\tau_i<-1$. The function $A$ is non-increasing in each
$\tau_i$. So on a rectangle $R=[t_a,t_b]\times[t'_a,t'_b]$,
\[
  \int_RA\bigl(\tau(t,t')\bigr)\dd\lambda_4\dd\lambda_5\geq
  A(\bar\tau_R)\,\bigl(C_5(t_b)-C_5(t_a)\bigr)\bigl(C_4(t'_b)-C_4(t'_a)\bigr),
\]
where $\bar\tau_{R,i}=\sup_R\tau_i$, with $\bar\tau_{R,i}=+\infty$ allowed, which removes the cap. The suprema
are explicit. A function $g(t)=(\alpha-\beta\cos t)/\sin t$ on $(0,\pi)$
has $g'(t)=(\beta-\alpha\cos t)/\sin^2t$. If $\alpha=0$ it is monotone;
otherwise it has at most one critical point, at $\cos t^*=\beta/\alpha$,
which is a minimum if $\alpha>0$, and a maximum, of value
$-(\alpha^2-\beta^2)^{1/2}$, if $\alpha<0$. Hence the
supremum of $g$ over $[t_a,t_b]$ is its value at an endpoint, or at $t^*$
when $\alpha<0$ and $t^*\in[t_a,t_b]$ (at an endpoint $0$ or $\pi$, the
limit there; it may be $+\infty$, which removes the cap, while a limit
$-\infty$ is never the supremum). For $T_i$, $\alpha=\cos x\geq0$, so
$\bar T_i=\sup_{[t_a,t_b]}T_i$ is an endpoint value; and since
$\tau_i(t,t')$ is increasing in $T_i(t)$,
$\bar\tau_{R,i}=\sup_{[t'_a,t'_b]}(\bar T_i-f_{i2}\cos t')/(\abs{f_i''}\sin t')$,
which is $g$ with $\alpha=\bar T_i$ (possibly negative) and
$\beta=f_{i2}$, divided by $\abs{f_i''}$. Summing over a partition of
$[0,\pi]^2$ into rectangles gives a lower bound for $G_F(x)$. The partition
may be refined wherever the bound is loose; the inequality holds for every
partition.

\emph{The area of a union of caps on $S^2$.} Let
$D_i=\{w\in S^2:\ip w{w_i}\geq\cos\theta_i\}$, $0<\theta_i<\pi$, and
$U=\bigcup_iD_i$, and suppose that the boundary circles are distinct, that
any two of them are disjoint or cross transversally at two points, and
that no three pass through one point. Then $\partial U$ consists of
$b(U)$ disjoint closed curves made of arcs $a$ of the circles
$\partial D_{i(a)}$, with corners at the crossing points $v$ that lie on
$\partial U$. Every component of $U$ is a sphere with discs removed, so
$\chi(U)=2c(U)-b(U)$, where $c(U)$ is the number of components. Along
$\partial D_i$, with $U$ on the side of $D_i$, the geodesic curvature is
$\cot\theta_i$ \cite[Chapter~3, \S1, Example~3]{Shifrin} and the element of length is $\sin\theta_i\dd\varphi$ in
the azimuth $\varphi$ about $w_i$. At a corner where $\partial D_i$ and
$\partial D_j$ cross, the exterior angle of $U$ is $-\psi_v$, where
$\psi_v\in(0,\pi)$ is the angle between the outward conormals $n_i,n_j$
of $D_i,D_j$ at $v$: the interior angle of $U$ there is $\pi+\psi_v$. With
$n_i=(\cos\theta_i\,v-w_i)/\sin\theta_i$,
\[
  \cos\psi_v=\ip{n_i}{n_j}=\frac{\cos d_{ij}-\cos\theta_i\cos\theta_j}{\sin\theta_i\sin\theta_j},
  \qquad d_{ij}=\angle(w_i,w_j).
\]
The Gauss--Bonnet theorem for a compact surface with piecewise smooth
boundary \cite[Chapter~3, Theorems~1.6 and~1.8]{Shifrin}, with exterior angles
measured in $[-\pi,\pi]$ as there, applied to each
component of $U$, with Gaussian curvature $1$, gives
\[
  \omega_3(U)=\frac1{4\pi}\Bigl(2\pi\bigl(2c(U)-b(U)\bigr)-\sum_a\varphi_a\cos\theta_{i(a)}+\sum_v\psi_v\Bigr),
\]
where $\varphi_a$ is the azimuthal length of the arc $a$. The incidence
data are given by inequalities between these quantities: the circles $\partial D_i$ and
$\partial D_j$ cross if and only if
$\abs{\theta_i-\theta_j}<d_{ij}<\min\{\theta_i+\theta_j,\,2\pi-\theta_i-\theta_j\}$,
at the azimuths $\psi_{ij}\pm\phi_{ij}$ about $w_i$, where $\psi_{ij}$ is
the azimuth of $w_j$ and
$\cos\phi_{ij}=(\cos\theta_j-\cos\theta_i\cos d_{ij})/(\sin\theta_i\sin d_{ij})$;
$D_i\subseteq D_j$ if $d_{ij}+\theta_i\leq\theta_j$; and $D_i\cup D_j=S^2$
if $d_{ij}+\theta_i+\theta_j\geq2\pi$. Where the enclosures computed
do not decide such a comparison, or do not confirm the hypotheses above,
the smaller cap of the pair may be omitted, which can only decrease
the union and so keeps a lower bound. In the applications to
\cref{lem:contraction-bound} the configuration is given by rational
vectors $q_i$, $f_i=q_i/\abs{q_i}$, so that its hypothesis
$\ip{f_i}{f_j}\geq\cos g_{ij}$, with
$\cos g_{ij}=(\bar r_i^2+\bar r_j^2-4)/(2\bar r_i\bar r_j)$ as in
\cref{lem:ds}\ref{it:ds-norms} and $\bar r_i^2$ rational, is decided exactly
by comparing signs and squares.

\subsection{Six to eleven points in dimension five}\label{ssec:app-five}

\begin{lemma}\label{lem:ds}
  \begin{enumerate}
    \item\label{it:ds-ineq} Let $A_1,\dots,A_k$ be events with
      $S_1=\sum_j\Pr(A_j)$ and $S_2=\sum_{i<j}\Pr(A_i\cap A_j)$. Then
      \[
        \Pr\Bigl(\bigcup_jA_j\Bigr)\geq\mathrm{DS}(S_1,S_2)\eqdef\sup_{\kappa\geq1}\Bigl(\frac{2S_1}{\kappa+1}-\frac{2S_2}{\kappa(\kappa+1)}\Bigr),
      \]
      the supremum over integers $\kappa$. For $S_1>0$ it is a maximum, attained at $\kappa=1+\lfloor2S_2/S_1\rfloor$ and
      equals the bound of \cite[Theorem~1.1]{DawsonSankoff1967}.
      $\mathrm{DS}$ is non-decreasing in $S_1$ and non-increasing in $S_2$.
    \item\label{it:ds-code} Let $E=(\eta_1,\dots,\eta_k)$ be a code with
      $\angle(\eta_i,\eta_j)\geq g_{ij}$ for all $i<j$, and $0\leq x\leq\pi/2$.
      Then
      $G_E(x)\geq\mathrm{DS}\bigl(k\,C_d(x),\sum_{i<j}\ell_d(x,g_{ij})\bigr)$,
      and $G_E(x')$ is at least this bound for every $x'\geq x$.
    \item\label{it:ds-norms} If $y_i,y_j$ are points of an admissible list
      with $\norm{y_i}\leq\bar r_i\leq2\sqrt2$ and $\norm{y_j}\leq\bar r_j\leq2\sqrt2$,
      then $\angle(y_i,y_j)\geq\arccos\frac{\bar r_i^2+\bar r_j^2-4}{2\bar r_i\bar r_j}$.
  \end{enumerate}
\end{lemma}

\begin{proof}
  \ref{it:ds-ineq} For integers $N\geq1$ and $\kappa\geq1$,
  $\kappa(\kappa+1)\bigl(\mathbf 1[N\geq1]-\frac{2N}{\kappa+1}+\frac{N(N-1)}{\kappa(\kappa+1)}\bigr)=(N-\kappa)(N-\kappa-1)\geq0$,
  and at $N=0$ the bracket vanishes;
  take expectations with $N=\sum_j\mathbf 1_{A_j}$. Writing $f_\kappa$ for the
  bracket, $f_{\kappa+1}-f_\kappa=\frac2{(\kappa+1)(\kappa+2)}\bigl(\frac{2S_2}\kappa-S_1\bigr)$,
  which is non-negative exactly for $\kappa\leq2S_2/S_1$; so the maximum is at
  $\kappa=1+\lfloor q\rfloor$, $q=2S_2/S_1$. With $\vartheta=q-\lfloor q\rfloor$
  this value is $S_1\bigl(\frac\vartheta{\lfloor q\rfloor+2}+\frac{1-\vartheta}{\lfloor q\rfloor+1}\bigr)$,
  which is the right side of \cite[(1.1)]{DawsonSankoff1967} with
  $\mathcal B=S_1$ and $\alpha=S_2$. Each $f_\kappa$ is non-decreasing in $S_1$
  and non-increasing in $S_2$.
  \ref{it:ds-code} follows from \ref{it:ds-ineq} and \cref{lem:app-lens}, and
  $G_E$ is non-decreasing. \ref{it:ds-norms} is \cref{lem:near}\ref{it:near-sep}
  with the monotonicity of its proof.
\end{proof}

For a list whose norms are sorted into classes by thresholds, \ref{it:ds-norms}
gives a lower bound for each angle that depends only on the classes of its
two endpoints: the bound at the upper ends of the two classes. The lower
bound of \ref{it:ds-code} then depends only on the number of points in each
class.

The next proposition gives a kernel that distinguishes the near neighbors of
norm below a threshold from the others, at the price of a charge for the
measure of the region where the former are nearest.

\begin{proposition}\label{prop:norm-kernel}
  Let $Q$ be a list with norms at least $L_1\in[2,L_0)$, $E=\EQ$, $L_0\in(2,2\sqrt2]$,
  $c=L_0/2$, $x_{\mathrm{th}}=\arctan c$, $Q^<=\{y\in Q:\norm y<L_0\}$ with
  $k^<=\abs{Q^<}$, and $\alpha^<(u)$ the angle from $u$ to the nearest point of
  $E_{Q^<}$ ($\alpha^<\equiv\pi$ if $Q^<=\varnothing$). On $[0,\pi/2)$ let
  $\phi_L(x)=\min\{c\sec x,\csc x,\sqrt2\}$ and
  $\phi_2(x)=\min\{(L_1/2)\sec x,\csc x,\sqrt2\}$,
  and let both equal $1$ on $[\pi/2,\pi]$. Let $0=a_0<a_1<\dots<a_R=x_{\mathrm{th}}$,
  $D_r=\{a_{r-1}\leq\alpha^<<a_r\}$, $\Sigma_r=\{\alpha^<<a_r\}$, and
  $K_r(x)=\max\{\phi_2(x),\min\{\sec a_{r-1},\phi_L(x)\}\}$.
  \begin{enumerate}
    \item\label{it:nk-pt} $w_Q\geq\phi_2(\alpha_E)^d$ everywhere,
      $w_Q\geq K_r(\alpha_E)^d$ on $D_r$, and $w_Q\geq\phi_L(\alpha_E)^d$ off
      $\Sigma_R$.
    \item\label{it:nk-int} For $\mu_1\geq\mu_2\geq\dots\geq\mu_R\geq0$ and
      $\mu_{R+1}=0$,
      \begin{gather*}
        \int w_Q\dd\om\geq\int\mathrm{Kern}_\mu(\alpha_E)\dd\om-\sum_{r=1}^R(\mu_r-\mu_{r+1})\min\{1,k^<C_d(a_r)\},\\
        \mathrm{Kern}_\mu=\min\Bigl\{\phi_L^d,\ \min_r\bigl(K_r^d+\mu_r\bigr)\Bigr\}.
      \end{gather*}
    \item\label{it:nk-tau} More generally, for $\mu$ as in \ref{it:nk-int} and
      $\tau_1,\dots,\tau_R\in[0,1]$, with $\nu=\sum_{r=1}^R(1-\tau_r)(\mu_r-\mu_{r+1})$,
      \[
        \begin{split}
          \int w_Q\dd\om&\geq\int\bigl(\mathrm{Kern}_\mu-\nu\,\mathbf 1_{[0,\pi/4)}\bigr)(\alpha_E)\dd\om\\
          &\qquad-\sum_{r=1}^R\tau_r(\mu_r-\mu_{r+1})\min\{1,k^<C_d(a_r)\}.
        \end{split}
      \]
      Part \ref{it:nk-int} is the case $\tau_1=\dots=\tau_R=1$.
  \end{enumerate}
\end{proposition}

\begin{proof}
  \ref{it:nk-pt} On $\{\alpha_E\geq\pi/2\}$ all the functions equal $1$. Let
  $\alpha=\alpha_E(u)<\pi/2$. A point $y\in Q^<$ with $\ip u{\hat y}>0$ has
  $\ip u{\hat y}\leq\cos\alpha^<(u)$ and $\norm y\geq L_1$, so its wall term in
  the definition of $w_Q$ is at least $(L_1/2)\sec\alpha^<(u)\geq\sec\alpha^<(u)$;
  any other $y$ with
  $\ip u{\hat y}>0$ has a wall term at least $c\sec\alpha$. Hence
  $w_Q^{1/d}\geq\min\{(L_1/2)\sec\alpha^<,c\sec\alpha,\csc\alpha,\sqrt2\}$, with
  $\sec\alpha^<=\infty$ if $\alpha^<\geq\pi/2$. Since $\alpha^<\geq\alpha$ and
  $c>L_1/2$, this is at least $\phi_2(\alpha)$. On $D_r$,
  $(L_1/2)\sec\alpha^<\geq\sec\alpha^<\geq\sec a_{r-1}$, giving $\min\{\sec a_{r-1},\phi_L(\alpha)\}$.
  Off $\Sigma_R$, $(L_1/2)\sec\alpha^<\geq\sec x_{\mathrm{th}}=\sqrt{1+c^2}=\max_x\min\{c\sec x,\csc x\}$,
  giving $\phi_L(\alpha)$.

  \ref{it:nk-int} Since $\phi_2\leq\phi_L$, we have $K_r\leq\phi_L$; put
  $\delta_r=\phi_L^d-K_r^d\geq0$. By \ref{it:nk-pt},
  $w_Q\geq\phi_L^d(\alpha_E)-\sum_r\mathbf 1_{D_r}\delta_r(\alpha_E)$. The $D_r$
  are disjoint, so
  $\sum_r\mathbf 1_{D_r}\delta_r\leq\max_r(\delta_r-\mu_r)_++\sum_r\mu_r\mathbf 1_{D_r}$,
  and $\phi_L^d-\max_r(\delta_r-\mu_r)_+=\mathrm{Kern}_\mu$. Summation by parts
  over the nested sets $\Sigma_r$ gives
  $\sum_r\mu_r\mathbf 1_{D_r}=\sum_r(\mu_r-\mu_{r+1})\mathbf 1_{\Sigma_r}$, with
  non-negative coefficients, and $\Sigma_r$ lies in the union of the $k^<$ open
  caps of radius $a_r$ about the points of $E_{Q^<}$.

  \ref{it:nk-tau} On $[\pi/4,\pi/2)$ we have $\tan x\geq1$ and
  $\sin x\geq1/\sqrt2$, so $\csc x\leq\sec x\leq(L_1/2)\sec x<c\sec x$ and
  $\csc x\leq\sqrt2$, whence $\phi_2=\phi_L=\csc$ there; on $[\pi/2,\pi]$
  both equal $1$. Hence $K_r=\phi_L$ and $\delta_r=0$ on $[\pi/4,\pi]$. Put
  $B=\{\alpha_E<\pi/4\}$. Then \ref{it:nk-pt} gives
  $w_Q\geq\phi_L^d(\alpha_E)-\sum_r\mathbf 1_{D_r\cap B}\,\delta_r(\alpha_E)$, and
  the argument of \ref{it:nk-int}, applied to the disjoint sets $D_r\cap B$
  and the nested sets $\Sigma_r\cap B$, gives
  $w_Q\geq\mathrm{Kern}_\mu(\alpha_E)-\sum_r(\mu_r-\mu_{r+1})\mathbf 1_{\Sigma_r\cap B}$.
  Pointwise
  $\mathbf 1_{\Sigma_r\cap B}\leq\tau_r\mathbf 1_{\Sigma_r}+(1-\tau_r)\mathbf 1_B$;
  integrating, the first term is at most $\tau_r\min\{1,k^<C_d(a_r)\}$ as
  before, and the second is the integral of
  $(1-\tau_r)(\mu_r-\mu_{r+1})\mathbf 1_{[0,\pi/4)}(\alpha_E)$, which we keep
  in the integrand.
\end{proof}

The integral $\int\mathrm{Kern}_\mu(\alpha_E)\dd\om$, or in \ref{it:nk-tau}
the integral of $\mathrm{Kern}_\mu-\nu\mathbf 1_{[0,\pi/4)}$, is bounded from
below by \cref{lem:dp-sound}, which asks of $\varphi$ only that it be bounded
and Borel; every choice of $\mu$ and $\tau$ gives a valid bound. With $R=1$
and $\tau_1=1$ the kernel is $\min\{\phi_L^d,\phi_2^d+\mu_1\}$.
With $\mu=0$ the kernel is $w_{L_1}(\alpha_E)$, so the bound of the last
clause of \cref{lem:norm-classes} is the case $\mu=0$.

\begin{remark}\label{rem:kern-bands}
  The rule of \cref{rem:dp-remarks}(c) holds for $\varphi=\mathrm{Kern}_\mu$:
  its infimum over a band $[x_i,x_{i+1}]\subseteq[0,\pi]$ is the smaller of
  its two endpoint values. Indeed, on $[0,\pi/2)$ each of $\phi_2$, $\phi_L$
  and $\min\{\sec a_{r-1},\phi_L\}$ is the minimum of an increasing, a
  decreasing and a constant function; they are continuous on $[0,\pi/2]$, with
  value $1$ at $\pi/2$, and their superlevel sets are intervals. For
  $v\leq\sec a_{r-1}$ the set $\{K_r\geq v\}$ is $\{\phi_L\geq v\}$, because
  $\phi_L\geq\phi_2$, and for $v>\sec a_{r-1}$ it is $\{\phi_2\geq v\}$. So
  every superlevel set of $K_r$, of $K_r^d+\mu_r$, of $\phi_L^d$ and of their
  minimum $\mathrm{Kern}_\mu$ in $[0,\pi/2]$ is an interval. As
  $\mathrm{Kern}_\mu\geq1$ on $[0,\pi/2]$ and $\mathrm{Kern}_\mu=1$ on
  $[\pi/2,\pi]$, the same holds in $[0,\pi]$, and a function whose superlevel
  sets are intervals has its infimum over a closed interval at an endpoint.
  For $\mathrm{Kern}_\mu-\nu\mathbf 1_{[0,\pi/4)}$ a band with $\pi/4$ in its
  interior is split at $\pi/4$: the infimum over $[x_i,\pi/4)$ is
  $\min\{\mathrm{Kern}_\mu(x_i),\mathrm{Kern}_\mu(\pi/4)\}-\nu$, since
  $\mathrm{Kern}_\mu$ is continuous, and over $[\pi/4,x_{i+1}]$ it is the
  smaller endpoint value of $\mathrm{Kern}_\mu$. A band ending at $\pi/4$
  need not be split: $\mathrm{Kern}_\mu$ is non-decreasing on $[0,\pi/4]$, where
  $\csc x\geq\sqrt2$ and every ingredient is a minimum of multiples of
  $\sec x$ and constants.
\end{remark}

The following lower bound replaces a subset of the code by a configuration
whose points are pairwise closer, and bounds the contribution of the
remaining points by inclusion--exclusion.

\begin{lemma}\label{lem:contraction-bound}
  Let $E=(\eta_1,\dots,\eta_m)$ be a code with $\angle(\eta_i,\eta_j)\geq g_{ij}>0$
  for all $i<j$, let $A\subseteq\{1,\dots,m\}$ with $\abs A\leq d+2$, let
  $(f_i)_{i\in A}$ be pairwise distinct points of $\Sph$ with
  $\ip{f_i}{f_j}\geq\cos g_{ij}$ for $i,j\in A$, $i\neq j$, and let
  $B=\{1,\dots,m\}\setminus A$. For $0\leq x\leq\pi/2$ write $C=C_d(x)$ and
  $\ell_{ij}=\ell_d(x,g_{ij})$. Then
  \[
    G_E(x)\geq G_{\{f_i:i\in A\}}(x)+\lambda,
  \]
  where $\lambda$ is either of the following, and $G_E(x')$ is at least the
  right side for every $x'\geq x$:
  \begin{enumerate}
    \item\label{it:cf-seq} $\sum_{s}\bigl(C-\sum_{j\in A}\ell_{i_sj}-\sum_{r<s}\ell_{i_si_r}\bigr)_+$
      for any enumeration $i_1,i_2,\dots$ of $B$;
    \item\label{it:cf-ds} $\mathrm{DS}(S_1',S_2')$ with
      $S_1'=\sum_{i\in B}\bigl(C-\sum_{j\in A}\ell_{ij}\bigr)_+$ and
      $S_2'=\sum_{i<i'\in B}\ell_{ii'}$.
  \end{enumerate}
\end{lemma}

\begin{proof}
  Let $C_i=\operatorname{cap}(\eta_i,x)$, $U_A=\bigcup_{i\in A}C_i$ and
  $D_i=C_i\setminus U_A$ for $i\in B$, so that $G_E(x)=\om(U_A)+\om(\bigcup_{i\in B}D_i)$.
  The points of $E$ are distinct, and \cref{thm:csikos-union} (or
  \cref{lem:Cprime} if $\abs A\leq d$) gives $\om(U_A)\geq G_{\{f_i\}}(x)$;
  for $A=\varnothing$ both sides vanish. By
  \cref{lem:app-lens}, $\om(C_i\cap C_j)\leq\ell_{ij}$. For \ref{it:cf-seq},
  $\om(\bigcup_sD_{i_s})=\sum_s\om\bigl(D_{i_s}\setminus\bigcup_{r<s}D_{i_r}\bigr)$,
  and each term is non-negative and at least
  $\om(C_{i_s})-\sum_{j\in A}\om(C_{i_s}\cap C_j)-\sum_{r<s}\om(C_{i_s}\cap C_{i_r})$.
  For \ref{it:cf-ds}, apply \cref{lem:ds}\ref{it:ds-ineq} to the sets $D_i$,
  with $\om(D_i)\geq(C-\sum_{j\in A}\ell_{ij})_+$ and
  $\om(D_i\cap D_{i'})\leq\ell_{ii'}$, and use the monotonicity of
  $\mathrm{DS}$. The last assertion holds because $G_E$ is non-decreasing.
\end{proof}

In the applications, $g_{ij}$ is the lower bound of
\cref{lem:ds}\ref{it:ds-norms} for the classes of the two endpoints, and the
lower bound on $G_E(x_i)$ at a node of \cref{lem:dp-sound} is the largest of
the values over the subsets $A$ and the configurations $f$ considered.

\begin{lemma}\label{lem:norm-classes}
  Let $2\leq L_1<L_2<L_3<2\sqrt2$, and let $Q$ be an admissible list with
  $\abs Q=k$ and $\LQ\in[L_1,L_2)$. Let $k_1,k_2,k_3$ be the numbers of points
  of $Q$ with norm in $[L_1,L_2)$, $[L_2,L_3)$ and $[L_3,2\sqrt2)$. Then
  $k_1\geq1$ and $k_1+k_2+k_3=k$; there are $k(k+1)/2$ such triples; and every
  angle between points of $\EQ$ is at least the bound of
  \cref{lem:ds}\ref{it:ds-norms} with $\bar r=L_2$, $L_3$ or $2\sqrt2$ according
  to the class of each endpoint. Moreover $\zeta(\EQ)\leq t(\LQ)\leq t(L_1)$
  and $w_Q\geq w_{L_1}(\alpha_{\EQ})$.
\end{lemma}

\begin{proof}
  Every norm is at least $\LQ\geq L_1$ and less than $2\sqrt2$, and the point
  of least norm lies in the first class. The number of triples of
  non-negative integers with sum $k$ and $k_1\geq1$ is
  $\binom{k+1}2$. The angle bound is \cref{lem:ds}\ref{it:ds-norms}. The
  function $t$ is decreasing, and the last claim is
  \cref{lem:app-layer}\ref{it:layer-dom}.
\end{proof}

\begin{remark}\label{rem:class-count}
  Thus a family of bounds, one for each triple $(k_1,k_2,k_3)$ with $k_1\geq1$,
  covers every admissible list with $\abs Q=k$ and $\LQ\in[L_1,L_2)$; a list
  with $\LQ\geq L_2$ is not covered and must be treated with larger
  thresholds or by a bound valid for all lists with $\LQ\geq L_2$. For the
  three choices $(L_1,L_2,L_3)=(2,2.04,2.20)$ with $6\leq k\leq11$,
  $(2.04,2.10,2.20)$ with $6\leq k\leq9$, and $(2.10,2.20,2.40)$ with $k=6$, the
  number of triples is $\sum_{k=6}^{11}\binom{k+1}2+\sum_{k=6}^{9}\binom{k+1}2+\binom72=251+130+21=402$.
\end{remark}

%% file: app-five-from-four.tex
\section{Proof of \texorpdfstring{\cref{lem:small}}{the lemma for four and five vectors}}\label{app:five-from-four}

This appendix proves \cref{lem:small}. It reduces the lemma to inequalities
for codes of four points, which the computations S.11 and S.12 establish
(\cref{ssec:four-point}): \cref{ssec:app-rates} treats four vectors, for
$5\leq d\leq7$; \cref{ssec:app-layers} treats five vectors, for $d=5$; and
the proof at the end of the appendix combines the two.
A second proof, by the computations S.7 and S.8, is given in
\cref{app:second-small}. The notation of this appendix
is local to it: in particular $\psi$, $\Phi$, $\Gamma_j$, $\Delta$, $R^\Phi$, $\Xi$,
$\lambda$, $L$, $\rho$, $\tau_m$, $C$, $D$, $v_r$ and the angle $\theta$ below
are not the objects of the same names in the body.

\subsection{A rate for unions of caps}\label{ssec:app-rates}

In this subsection $d\geq3$. For at most $d$ points the inequality for
unions in \cref{lem:Cprime} has a quantitative form. It bounds how fast the union of the caps can grow as the
points move apart, and it rests on the first-variation formula of
\cref{cor:first-variation}.

\begin{lemma}\label{lem:profile-rate}
  Let $1\leq p\leq d$, and let $E=(\eta_1,\dots,\eta_p)$ and
  $F=(f_1,\dots,f_p)$ be $p$-tuples of pairwise distinct points of $\Sph$ with
  $\ip{f_i}{f_j}\geq\ip{\eta_i}{\eta_j}$ for all $i<j$. Write
  $\gamma^E_{ij}=\angle(\eta_i,\eta_j)$ and $\gamma^F_{ij}=\angle(f_i,f_j)$, so
  that $\gamma^F_{ij}\leq\gamma^E_{ij}$, and for $0\leq x\leq\pi/2$ and
  $0\leq\gamma\leq\pi$ put
  \[
    v_d(x,\gamma)=\frac1{2\pi}\Bigl(1-\frac{\cos^2x}{\cos^2(\gamma/2)}\Bigr)_+^{(d-2)/2}
    \quad(\gamma<\pi),\qquad v_d(x,\pi)=0 .
  \]
  Then for every $x\in[0,\pi/2]$,
  \[
    \om\Bigl(\bigcup_i\operatorname{cap}(\eta_i,x)\Bigr)-\om\Bigl(\bigcup_i\operatorname{cap}(f_i,x)\Bigr)
    \leq\sum_{i<j}\int_{\gamma^F_{ij}}^{\gamma^E_{ij}}v_d(x,\gamma)\dd\gamma .
  \]
\end{lemma}

The function $v_d(x,\cdot)$ is continuous on $[0,\pi)$, bounded by $1/(2\pi)$,
and zero on $[2x,\pi]$. By the formula for $\ell_d$ in the proof of \cref{lem:app-lens},
$\ell_d(x,\cdot)$ is Lipschitz on $[0,\pi]$ with derivative $-v_d(x,\gamma)$
for $\gamma\neq2x$. So the right side equals
$\sum_{i<j}\bigl(\ell_d(x,\gamma^F_{ij})-\ell_d(x,\gamma^E_{ij})\bigr)$, and for
$p=2$ the lemma is an equality.

\begin{proof}
  For $p=1$ both sides vanish; let $p\geq2$. Both sides are continuous in $x$.
  The left side changes by at most $2p\abs{C_d(x)-C_d(x')}$ between $x$ and
  $x'$, and $v_d$ is continuous in $x$ and bounded. Both sides vanish at $x=0$.
  So it suffices to fix $x\in(0,\pi/2)$.

  \emph{The path.} Let $H_0$ and $H_1$ be the Gram matrices of $E$ and $F$,
  $A(s)=(1-s)H_0+sH_1$, and $x_1(s),\dots,x_p(s)$ the curves of
  \cref{lem:gram-path} with $n=d$, which applies as $p\leq d$. The tuple
  $(x_i(0))$ is congruent to $E$ and $(x_i(1))$ to $F$, and both sides of the
  claim are invariant under congruence, so we may assume $x_i(0)=\eta_i$ and
  $x_i(1)=f_i$. The points $x_i(s)$ are pairwise distinct for $0\leq s\leq1$.
  Put $d_{ij}(s)=\arccos A(s)_{ij}$; it is non-increasing on
  $[0,1]$, from $\gamma^E_{ij}$ to $\gamma^F_{ij}$. If
  $(H_1)_{ij}>(H_0)_{ij}$, then $-1<A(s)_{ij}<1$ for $0<s\leq1$, so $d_{ij}$
  is differentiable on $(0,1)$ with $d_{ij}'\leq0$ and takes values in
  $(0,\pi)$ there; otherwise $d_{ij}$ is constant.

  \emph{The rate.} Let
  $\Theta(s)=\om\bigl(\bigcup_i\operatorname{cap}(x_i(s),x)\bigr)$. It is
  continuous on $[0,1]$ by~\eqref{eq:fv-lip}. Let $0<s<1$, write
  $\hat H_m=\{v\in\R^d:\ip v{x_m(s)}=\cos x\}$, and let $W^0_{ij}(s)$ be the set
  of points of $\hat H_i\cap\hat H_j\cap\Ball^d$ that lie in none of the
  half-spaces $\{v:\ip v{x_m(s)}\geq\cos x\}$, $m\neq i,j$. As $x\neq\pi/2$,
  \cref{cor:first-variation}, with $n=d$ and the union, gives, since
  $d_{ij}'=-A_{ij}'/\sin d_{ij}$,
  \[
    \Theta'(s)=\sum_{i<j}d_{ij}'(s)\,\nu_{ij}(s),\qquad
    \nu_{ij}(s)=\frac{V_{d-2}\bigl(W^0_{ij}(s)\bigr)}{d\kappa_d},
  \]
  the sum running over the pairs with $x_i(s)\neq-x_j(s)$. The term of a
  constant pair is $0$.

  \emph{The wall bound.} Let $0<s<1$ and let $d_{ij}$ be non-constant, so that
  $\gamma=d_{ij}(s)\in(0,\pi)$. The plane $\hat H_i\cap\hat H_j$ has
  codimension $2$, with direction space $\{x_i,x_j\}^\perp$, and its point
  nearest the origin is $\lambda(x_i+x_j)$ with $\lambda(1+\cos\gamma)=\cos x$,
  at distance $h=\cos x/\cos(\gamma/2)$. So
  $\hat H_i\cap\hat H_j\cap\Ball^d$ is a $(d-2)$-ball of radius
  $(1-h^2)^{1/2}$, or is empty or a point if $h\geq1$. As
  $W^0_{ij}(s)$ lies in this set and
  $d\kappa_d=2\pi\kappa_{d-2}$ (\cref{lem:constants}\ref{it:const-mono}),
  \[
    0\leq\nu_{ij}(s)\leq\frac{\kappa_{d-2}(1-h^2)_+^{(d-2)/2}}{d\kappa_d}=v_d\bigl(x,d_{ij}(s)\bigr).
  \]

  \emph{Conclusion.} Let
  $\Upsilon(s)=\Theta(s)-\sum_{i<j}\int_{\gamma^F_{ij}}^{d_{ij}(s)}v_d(x,\gamma)\dd\gamma$
  for $s\in[0,1]$. It is continuous, as $\Theta$ and each $d_{ij}$ are. For $0<s<1$ it is differentiable, because
  $v_d(x,\cdot)$ is continuous on $[0,\pi)$, and
  \[
    \Upsilon'(s)=\sum_{i<j}d_{ij}'(s)\bigl(\nu_{ij}(s)-v_d(x,d_{ij}(s))\bigr)\geq0 ,
  \]
  the sum running over the non-constant pairs. By the mean value theorem
  $\Upsilon(0)\leq\Upsilon(1)$, which
  is the claim, since $\Theta(0)$ and $\Theta(1)$ are the two measures in it,
  $d_{ij}(0)=\gamma^E_{ij}$ and $d_{ij}(1)=\gamma^F_{ij}$.
\end{proof}

The next lemma bounds the change of the functional $\Mfun(\cdot,2)$ of
\cref{ssec:functional} in terms of the angles alone. For a code $E$ we write $\Mfun(E,2)$ as
in~\eqref{eq:Mfun}, and for a tuple of pairwise distinct points we use the
code of its points.

\begin{lemma}\label{lem:box-ineq}
  Let $1\leq p\leq d$. For $0\leq\gamma\leq\pi$ put
  \[
    \hat q_d(\gamma)=
    \begin{cases}
      \dfrac1{2\pi}\Bigl(2-\Kd+\Kd\Bigl(\dfrac{2\cos\gamma}{1+\cos\gamma}\Bigr)^{d/2}\Bigr), & 0\leq\gamma\leq\pi/2,\\[10pt]
      \dfrac{2-\Kd}{2\pi}, & \pi/2\leq\gamma\leq\pi .
    \end{cases}
  \]
  \begin{enumerate}
    \item\label{it:box-tuple} Let $E$, $F$, $\gamma^E_{ij}$ and $\gamma^F_{ij}$
      be as in \cref{lem:profile-rate}. Then
      \[
        \Mfun(E,2)\geq\Mfun(F,2)-\sum_{i<j}\int_{\gamma^F_{ij}}^{\gamma^E_{ij}}\hat q_d(\gamma)\dd\gamma .
      \]
    \item\label{it:box-box} Let
      $0\leq\gamma^{\mathrm{lo}}_{ij}\leq\gamma^{\mathrm{hi}}_{ij}\leq\pi$ for
      $1\leq i<j\leq p$, and let $F=(f_1,\dots,f_p)$ be a $p$-tuple of pairwise
      distinct points of $\Sph$ with
      $\angle(f_i,f_j)\leq\gamma^{\mathrm{lo}}_{ij}$ for all $i<j$. Then every
      $p$-tuple $E=(\eta_1,\dots,\eta_p)$ of points of $\Sph$ with
      $\gamma^{\mathrm{lo}}_{ij}\leq\angle(\eta_i,\eta_j)\leq\gamma^{\mathrm{hi}}_{ij}$
      for all $i<j$ consists of pairwise distinct points and satisfies
      \[
        \Mfun(E,2)\geq\Mfun(F,2)-\sum_{i<j}\int_{\angle(f_i,f_j)}^{\gamma^{\mathrm{hi}}_{ij}}\hat q_d(\gamma)\dd\gamma .
      \]
  \end{enumerate}
\end{lemma}

\begin{proof}
  \ref{it:box-tuple} Put $D(x)=G_E(x)-G_F(x)$ for $0\leq x\leq\pi/2$. By
  \cref{lem:Cprime,lem:profile-rate},
  \[
    0\leq D(x)\leq\sum_{i<j}\int_{\gamma^F_{ij}}^{\gamma^E_{ij}}v_d(x,\gamma)\dd\gamma .
  \]
  For $1<r<\sqrt2$ let $a(r)=\arccos(1/r)\in(0,\pi/4)$. For
  $0\leq x<\pi/2$ we have $1\leq\min\{\sec x,\csc x\}\leq\sqrt2$, so
  $w_2(x)=\min\{\sec x,\csc x\}^d$ there, and $w_2(x)>r^d$ if and only if
  $a(r)<x<\pi/2-a(r)$; and $w_2=1$ on $[\pi/2,\pi]$. The
  sets $\{\alpha_E=y\}$ are null, being contained in finitely many cap
  boundaries. By the layer-cake formula with the substitution $t=r^d$,
  \[
    \int_{\Sph}w_2(\alpha_E)\dd\om
    =1+\int_1^{\sqrt2}d\,r^{d-1}\bigl(G_E(\tfrac\pi2-a(r))-G_E(a(r))\bigr)\dd r ,
  \]
  and $\theta(E)=1-G_E(\pi/2)$. The same holds for $F$. Subtracting,
  using $D\geq0$ at $\frac\pi2-a(r)$, $\Kd>0$, and $2-\Kd>0$
  (\cref{lem:constants}\ref{it:const-mono}, with $K_1=2$),
  \begin{align*}
    &\Mfun(E,2)-\Mfun(F,2)\\
    &\qquad=\Kd\int_1^{\sqrt2}d\,r^{d-1}\bigl(D(\tfrac\pi2-a(r))-D(a(r))\bigr)\dd r
      -(2-\Kd)D(\tfrac\pi2)\\
    &\qquad\geq-\Kd\int_1^{\sqrt2}d\,r^{d-1}D(a(r))\dd r-(2-\Kd)D(\tfrac\pi2)\\
    &\qquad\geq-\sum_{i<j}\int_{\gamma^F_{ij}}^{\gamma^E_{ij}}\chi(\gamma)\dd\gamma ,
  \end{align*}
  where the order of integration was exchanged by Tonelli's theorem and, for
  $0\leq\gamma<\pi$,
  \[
    \chi(\gamma)=\Kd\int_1^{\sqrt2}d\,r^{d-1}v_d(a(r),\gamma)\dd r+(2-\Kd)\,v_d(\tfrac\pi2,\gamma)
  \]
  (the point $\gamma=\pi$ does not matter). Fix $\gamma\in[0,\pi)$ and put
  $\sigma=\sec^2(\gamma/2)\geq1$. Then $v_d(\frac\pi2,\gamma)=1/(2\pi)$, and
  $d\,r^{d-1}v_d(a(r),\gamma)=\frac{d}{2\pi}\,r\,(r^2-\sigma)_+^{(d-2)/2}$, which
  is the derivative of the $C^1$ function $\frac1{2\pi}(r^2-\sigma)_+^{d/2}$ of
  $r$. As $1-\sigma\leq0$,
  \[
    \int_1^{\sqrt2}d\,r^{d-1}v_d(a(r),\gamma)\dd r=\frac1{2\pi}(2-\sigma)_+^{d/2},
    \qquad
    2-\sigma=\frac{2\cos\gamma}{1+\cos\gamma},
  \]
  and $2-\sigma\leq0$ exactly when $\gamma\geq\pi/2$. So
  $\chi(\gamma)=\hat q_d(\gamma)$, which proves~\ref{it:box-tuple}. The
  substitution $r=\sec x$ gives the equivalent form
  \[
    \chi(\gamma)=\frac{2-\Kd}{2\pi}+\Kd\int_0^{\pi/4}w_2'(x)\,v_d(x,\gamma)\dd x .
  \]

  \ref{it:box-box} As $\cos$ is decreasing on $[0,\pi]$, we have
  $\ip{f_i}{f_j}\geq\cos\gamma^{\mathrm{lo}}_{ij}\geq\ip{\eta_i}{\eta_j}$
  and $\angle(\eta_i,\eta_j)\geq\angle(f_i,f_j)>0$. So \ref{it:box-tuple}
  applies,
  and $\hat q_d\geq0$ allows the upper limit $\angle(\eta_i,\eta_j)$ to be
  raised to $\gamma^{\mathrm{hi}}_{ij}$.
\end{proof}

\begin{remark}\label{rem:box-ineq}
  \Cref{lem:box-ineq}\ref{it:box-box} proves \cref{lem:small} for $k=4$,
  that is, at the pairs $(5,4)$, $(6,4)$ and $(7,4)$, with the computation
  S.11 (\cref{ssec:four-point}). We have $\Mfun(Q)\geq\Mfun(\EQ,2)$
  by~\eqref{eq:M-compare}, and $\EQ$ is a $4$-code at separation $\gz$
  (\cref{lem:near}\ref{it:near-sep}). So it suffices to cover the angles
  $[\gz,\pi]^6$ by boxes on each of which either no code exists, or a lower bound for $\Mfun(F,2)$,
  at one $4$-tuple $F$ satisfying the hypothesis of
  \ref{it:box-box}, exceeds the sum of integrals there, which gives
  $\Mfun(Q)>0$, the conclusion of \cref{lem:small}. The
  tuple $F$ sits at, or beyond, the clustered corner of the box. Its
  angles must be at most the least angles $\gamma^{\mathrm{lo}}_{ij}$, so that
  its Gram matrix dominates that of every code in the box entrywise; a tuple
  whose angles are only at most $\gamma^{\mathrm{hi}}_{ij}$ does not have this
  property. The angles $\angle(f_i,f_j)$ in the lower limits and the value
  $\Mfun(F,2)$ must belong to the same tuple. As $\Mfun(\cdot,2)$ does
  not depend on the labeling of the points, S.11 also discards the boxes that
  miss a region containing a relabeling of the angles of every $4$-tuple
  (\cref{ssec:four-point}).
\end{remark}

\subsection{Layers of a code, and five points from four}\label{ssec:app-layers}

This subsection proves \cref{lem:small} at $(d,k)=(5,5)$ by an argument
whose only computation, S.12 (\cref{ssec:four-point}), involves fewer than
five points.
\Cref{thm:subcode-B} bounds $4\Mfun(E,2)$ for a code $E$ of five points by
the sum of a functional $\mathfrak N$ over its five subcodes of four points,
so that by \cref{cor:five-from-four} it suffices to bound $\mathfrak N$ below
on $4$-codes at separation $\gz$. \Cref{lem:region3} bounds $\mathfrak N$
below by quantities of codes of three and two points. \Cref{lem:layer-var,lem:layer-box}
are the analogue of \cref{lem:box-ineq} for $\mathfrak N$ and for the
three-point functional of \cref{lem:region3}; their rates are volumes of
pieces of a flat ball (\cref{cor:first-variation,lem:wall-parts,lem:parts-mono}),
and \cref{lem:tau-floor} bounds one parameter of these pieces.

In this subsection $d\geq2$ unless a statement says otherwise, and a code may
have any number $k\geq1$ of points.

\emph{The weight.} As $\min\{\sec x,\csc x\}\leq\sqrt2$,
\[
  w_2(x)=\min\{\sec x,\csc x\}^d\qquad(0\leq x<\pi/2),
\]
and $w_2(\pi/2)=1$. So $w_2$ is Lipschitz on $[0,\pi/2]$,
$w_2(\frac\pi2-x)=w_2(x)$, and $w_2'=d\sec^dx\tan x>0$ on $(0,\pi/4)$ and
$w_2'<0$ on $(\pi/4,\pi/2)$. For $0\leq x\leq\pi/2$ put
\[
  \psi(x)=2-\Kd w_2(x),\qquad \psi^+(x)=\max\{\psi(x),0\} .
\]
By \cref{lem:constants}\ref{it:const-mono}, $\Kd<K_1=2$, so
$\psi(0)=\psi(\pi/2)=2-\Kd>0$; and by \cref{lem:constants}\ref{it:const-K4},
$\Kd2^{d/2}>2^{d/2+2}/(d+2)\geq2$, so $\psi(\pi/4)<0$. Hence there is a unique
$x_-\in(0,\pi/4)$ with $\cos x_-=(\Kd/2)^{1/d}$, and $\psi>0$ on
$[0,x_-)\cup(\frac\pi2-x_-,\frac\pi2]$, $\psi<0$ on $(x_-,\frac\pi2-x_-)$.
Both $\psi$ and $\psi^+$ are Lipschitz on $[0,\pi/2]$, with derivative
$-\Kd w_2'$, except that $\psi^+$ has derivative $0$ on $(x_-,\frac\pi2-x_-)$.

\emph{Layers.} Let $E$ be a code of $k$ points and $u\in\Sph$. For $j\geq1$ let
$\beta_{E,j}(u)$ be the $j$-th smallest of the $k$ angles $\angle(u,\eta)$,
$\eta\in E$, counted with multiplicity, and $\beta_{E,j}(u)=\pi$ for $j>k$;
so $\beta_{E,1}=\alpha_E$, and for $j\leq k$, $N_{E,x}(u)\geq j$ holds if
and only if $\beta_{E,j}(u)\leq x$. The \emph{layers} of $E$ and their
functionals are, for $1\leq j\leq k$ and $x\in[0,\pi]$,
\begin{equation}\label{eq:layers}
  \begin{gathered}
    G_{E,j}(x)=\om\{u:N_{E,x}(u)\geq j\}=\om\{u:\beta_{E,j}(u)\leq x\},\\
    M_j(E)=\int_{[0,\pi/2]}\psi\dd G_{E,j}
      =\int_{\Sph}\psi(\beta_{E,j})\,\mathbf 1[\beta_{E,j}<\tfrac\pi2]\dd\om,\\
    P_j(E)=\int_{[0,\pi/2]}\psi^+\dd G_{E,j}
      =\int_{\Sph}\psi^+(\beta_{E,j})\,\mathbf 1[\beta_{E,j}<\tfrac\pi2]\dd\om .
  \end{gathered}
\end{equation}
The integrals against $\dd G_{E,j}$ are taken with respect to the
Lebesgue--Stieltjes measure of $G_{E,j}$ on $[0,\pi/2]$, which has no atoms
(\cref{lem:layer-id}). The second expressions hold because $G_{E,j}$ is the
distribution function of $\beta_{E,j}$ under $\om$, and $\{\beta_{E,j}=\pi/2\}$
is contained in the null set $\bigcup_{\eta\in E}\{u:\ip u\eta=0\}$. We have
$G_{E,1}=G_E$, and $G_{E,k}(x)=\om\bigl(\bigcap_{\eta\in E}\operatorname{cap}(\eta,x)\bigr)$
is the \emph{top layer} of $E$; for two points at angle $\gamma$,
$G_{E,2}=\ell_d(\cdot,\gamma)$. For $0\leq m\leq k$ we write
$S_{E,m}=\sum_TG_{T,m}$, the sum over the subsets $T\subseteq E$ with $m$
points (so $S_{E,0}=1$), and $n_{E,N}(x)=\om\{u:N_{E,x}(u)=N\}$.

\begin{lemma}\label{lem:layer-id}
  Let $E=\{e_1,\dots,e_k\}$ be a code of $k\geq1$ points.
  \begin{enumerate}
    \item\label{it:li-cont} For $1\leq j\leq k$, $G_{E,j}$ is continuous and
      non-decreasing on $[0,\pi]$, with $G_{E,j}(0)=0$; and
      $\sum_{j=1}^kG_{E,j}=k\,C_d$.
    \item\label{it:li-parts} For $1\leq j\leq k$,
      \begin{align*}
        M_j(E)&=(2-\Kd)\,G_{E,j}(\tfrac\pi2)+\Kd\int_0^{\pi/2}w_2'\,G_{E,j}\dd x,\\
        P_j(E)&=(2-\Kd)\,G_{E,j}(\tfrac\pi2)+\Kd\int_{[0,x_-]\cup[\frac\pi2-x_-,\frac\pi2]}w_2'\,G_{E,j}\dd x .
      \end{align*}
      Moreover $\Mfun(E,2)=-M_1(E)$ and $\sum_{j=1}^kM_j(E)=0$.
    \item\label{it:li-remove} If $k\geq2$ and $1\leq j\leq k-1$, then
      \[
        \sum_{p=1}^kG_{E\setminus\{e_p\},j}=(k-j)\,G_{E,j}+j\,G_{E,j+1} .
      \]
      Consequently
      $\sum_pM_j(E\setminus\{e_p\})=(k-j)M_j(E)+jM_{j+1}(E)$, the same
      identity holds with $P$ in place of $M$, and
      $(k-j)P_j(E)\leq\sum_pP_j(E\setminus\{e_p\})$.
    \item\label{it:li-count} For $0\leq m\leq k$,
      $S_{E,m}=\sum_{N=m}^k\binom Nm n_{E,N}$.
  \end{enumerate}
\end{lemma}

\begin{proof}
  \ref{it:li-cont} The sets $\{N_{E,x}\geq j\}$ grow with $x$, and at $x=0$
  they are finite. A jump of $G_{E,j}$ at $x$ would need
  $\om\{\beta_{E,j}=x\}>0$, but this set lies in
  $\bigcup_i\{u:\ip u{e_i}=\cos x\}$, which is null. Integrate the identity
  $\sum_{j=1}^k\mathbf 1[N\geq j]=N=\sum_i\mathbf 1[u\in\operatorname{cap}(e_i,x)]$,
  where $N=N_{E,x}(u)$.

  \ref{it:li-parts} Let $\mu$ be the measure of $G=G_{E,j}$ on $[0,\pi/2]$, so
  that $\mu([0,x])=G(x)$. For a Lipschitz function $\varphi$ on $[0,\pi/2]$,
  writing $\varphi(y)=\varphi(\frac\pi2)-\int_y^{\pi/2}\varphi'(x)\dd x$ and
  applying Fubini's theorem,
  $\int\varphi\dd\mu=\varphi(\frac\pi2)G(\frac\pi2)-\int_0^{\pi/2}\varphi'(x)G(x)\dd x$.
  Take $\varphi=\psi$ and $\varphi=\psi^+$. Next, $w_2=1$ on
  $\{\alpha_E\geq\pi/2\}$, a set of measure $\theta(E)$, so by~\eqref{eq:Mfun}
  \begin{align*}
    \Mfun(E,2)&=\Kd\int_{\{\alpha_E<\pi/2\}}w_2(\alpha_E)\dd\om+2\theta(E)-2\\
    &=-\int_{\Sph}\psi(\alpha_E)\,\mathbf 1[\alpha_E<\tfrac\pi2]\dd\om=-M_1(E).
  \end{align*}
  By \ref{it:li-cont}, the measures of the $G_{E,j}$ add up to $k$ times the
  measure of $C_d$, and $\int_{[0,\pi/2]}\psi\dd C_d=M_1(\{e\})=-\Mfun(\{e\},2)=0$
  by \cref{lem:k01}\ref{it:k01-cap}. So $\sum_jM_j(E)=0$.

  \ref{it:li-remove} Fix $x$ and $u$, let $N=N_{E,x}(u)$ and
  $\mathbf 1_p=\mathbf 1[u\in\operatorname{cap}(e_p,x)]$, so that
  $N_{E\setminus\{e_p\},x}(u)=N-\mathbf 1_p$. The $k-N$ indices with
  $\mathbf 1_p=0$ have $N-\mathbf 1_p\geq j$ if and only if $N\geq j$, and the
  $N$ others if and only if $N\geq j+1$. So the number of $p$ with
  $N-\mathbf 1_p\geq j$ is $k$ if $N\geq j+1$, $k-j$ if $N=j$, and $0$ if
  $N<j$, and so is $(k-j)\mathbf 1[N\geq j]+j\mathbf 1[N\geq j+1]$. Integrating
  gives the identity. Both sides are continuous, non-decreasing and zero at
  $0$, so they have the same Lebesgue--Stieltjes measures; integrate $\psi$ and
  $\psi^+$. The inequality follows from $P_{j+1}(E)\geq0$.

  \ref{it:li-count} A point $u$ lies in $\bigcap_{\eta\in T}\operatorname{cap}(\eta,x)$
  if and only if $T$ is contained in the set of the $N_{E,x}(u)$ points whose
  caps contain $u$; so $\sum_{\abs T=m}\mathbf 1[u\in\bigcap_T\operatorname{cap}]=\binom{N_{E,x}(u)}m$.
  Integrate.
\end{proof}

\begin{theorem}\label{thm:subcode-B}
  Let $E=\{e_1,\dots,e_k\}$ be a code of $k\geq2$ points.
  \begin{enumerate}
    \item\label{it:sb-remove}
      $(k-1)\,\Mfun(E,2)=\sum_{p=1}^k\Mfun(E\setminus\{e_p\},2)+M_2(E)$.
    \item\label{it:sb-four} Let $k=5$, and for a code $E'$ of four points
      put
      \[
        \mathfrak N(E')=\Mfun(E',2)+\tfrac13M_2(E')-\tfrac13P_3(E') .
      \]
      Then
      \[
        4\,\Mfun(E,2)\geq\sum_{p=1}^5\mathfrak N(E\setminus\{e_p\}) .
      \]
  \end{enumerate}
\end{theorem}

\begin{proof}
  \ref{it:sb-remove} By \cref{lem:layer-id}\ref{it:li-remove} with $j=1$,
  $\sum_pM_1(E\setminus\{e_p\})=(k-1)M_1(E)+M_2(E)$; and $\Mfun(\cdot,2)=-M_1$.

  \ref{it:sb-four} By \ref{it:sb-remove},
  $4\Mfun(E,2)=\sum_p\Mfun(E\setminus\{e_p\},2)+M_2(E)$. By
  \cref{lem:layer-id}\ref{it:li-remove} with $j=2$,
  $3M_2(E)=\sum_pM_2(E\setminus\{e_p\})-2M_3(E)$. As $\psi\leq\psi^+$,
  $M_3(E)\leq P_3(E)$, and by \cref{lem:layer-id}\ref{it:li-remove} with $j=3$,
  $2P_3(E)\leq\sum_pP_3(E\setminus\{e_p\})$. Hence
  $M_2(E)\geq\frac13\sum_p\bigl(M_2-P_3\bigr)(E\setminus\{e_p\})$, and adding
  $\sum_p\Mfun(E\setminus\{e_p\},2)$ gives the claim. The two inequalities
  used lose exactly
  $4\Mfun(E,2)-\sum_p\mathfrak N(E\setminus\{e_p\})=P_4(E)+\frac23\bigl(P_3(E)-M_3(E)\bigr)\geq0$.
\end{proof}

\begin{corollary}\label{cor:five-from-four}
  Let $\tau\in\R$, and suppose that $\mathfrak N(E')\geq\tau$ for every
  $4$-code $E'$ at separation $\gz$ in $\Sph$ (antipodal pairs allowed). Then $\Mfun(E,2)\geq\frac54\tau$ for every $5$-code $E$ at
  separation $\gz$ in $\Sph$. If moreover $d=5$ and $\tau>0$, then
  $\Mfun(Q)\geq\frac54\tau>0$ for every admissible list $Q$ in $\R^5$ with
  five vectors, which is \cref{lem:small} at $(d,k)=(5,5)$.
\end{corollary}

\begin{proof}
  Each $E\setminus\{e_p\}$ is a $4$-code at separation $\gz$, so
  \cref{thm:subcode-B}\ref{it:sb-four} gives $4\Mfun(E,2)\geq5\tau$. For an
  admissible list $Q$ we have $\LQ\geq2$, and the five points of $\EQ$ are
  pairwise at angle greater than $\gz$ (\cref{lem:near}\ref{it:near-sep}); so
  $\Mfun(Q)\geq\Mfun(\EQ,2)\geq\frac54\tau$ by~\eqref{eq:M-compare}.
\end{proof}

The next lemma replaces $\mathfrak N$ by quantities of the triples and pairs
of the code. For a code $T$ of three points put
\begin{gather*}
  \hat P(T)=(2-\Kd)\,G_{T,3}(\tfrac\pi2)+\Kd\int_0^{x_-}w_2'\,G_{T,3}\dd x,\\
  \hat C(T)=\Kd\int_{\pi/2-x_-}^{\pi/2}\abs{w_2'}\,G_{T,3}\dd x,\\
  \Xi(T)=\tfrac23M_2(T)+\tfrac13M_3(T)-P_3(T)+\tfrac32\hat P(T)-\tfrac34\hat C(T),
\end{gather*}
and for $0\leq\gamma\leq\pi$ put
\[
  \lambda(\gamma)=(2-\Kd)\,\ell_d(\tfrac\pi2,\gamma)+\Kd\int_0^{x_-}w_2'(x)\,\ell_d(x,\gamma)\dd x .
\]
For $d\geq3$, $\lambda$ is non-increasing, by \cref{lem:app-lens}, since
$2-\Kd>0$ and $w_2'\geq0$ on $[0,x_-]$.

\begin{lemma}\label{lem:region3}
  Let $E'$ be a code of four points, with angles $\gamma_{ij}$ between its
  points. Then
  \[
    \mathfrak N(E')\geq\sum_T\Xi(T)-\frac12\sum_{i<j}\lambda(\gamma_{ij}),
  \]
  the first sum over the four subsets $T\subset E'$ of three points.
\end{lemma}

\begin{proof}
  Write $G_j=G_{E',j}$, $S_m=S_{E',m}$ and $n_N=n_{E',N}$. By
  \cref{thm:subcode-B}\ref{it:sb-remove} with $k=4$,
  $3\Mfun(E',2)=\sum_T\Mfun(T,2)+M_2(E')$, so
  $\mathfrak N(E')=\frac13\sum_T\Mfun(T,2)+\frac23M_2(E')-\frac13P_3(E')$. By
  \cref{lem:layer-id}\ref{it:li-remove} with $k=4$ and $j=2$,
  $M_2(E')=\frac12\sum_TM_2(T)-M_3(E')\geq\frac12\sum_TM_2(T)-P_3(E')$. For a
  code $T$ of three points, $\Mfun(T,2)=-M_1(T)=M_2(T)+M_3(T)$ by
  \cref{lem:layer-id}\ref{it:li-parts}. Hence
  \[
    \mathfrak N(E')\geq\sum_T\bigl(\tfrac23M_2(T)+\tfrac13M_3(T)\bigr)-P_3(E') .
  \]
  By \cref{lem:layer-id}\ref{it:li-remove} with $j=3$, and as $G_{T,3}$ is the
  top layer of $T$,
  $P_3(E')=\sum_TP_3(T)-3P_4(E')$. It remains to show
  \[
    3P_4(E')\geq\sum_T\bigl(\tfrac32\hat P(T)-\tfrac34\hat C(T)\bigr)-\frac12\sum_{i<j}\lambda(\gamma_{ij}) .
  \]
  By \cref{lem:layer-id}\ref{it:li-count}, $S_3=n_3+4n_4$ and
  $S_2=n_2+3n_3+6n_4$, with $n_4=G_4$. From $n_3\geq0$ and $n_2\geq0$,
  \[
    \tfrac16(3S_3-S_2)\leq G_4\leq\tfrac14S_3
  \]
  at every $x$. By \cref{lem:layer-id}\ref{it:li-parts},
  $P_4(E')=(2-\Kd)G_4(\frac\pi2)+\Kd\int_0^{x_-}w_2'G_4\dd x-\Kd\int_{\pi/2-x_-}^{\pi/2}\abs{w_2'}G_4\dd x$,
  as $w_2'\geq0$ on $[0,x_-]$ and $w_2'\leq0$ on $[\frac\pi2-x_-,\frac\pi2]$.
  Use the lower bound for $G_4$ in the first two terms and the upper bound in
  the third, multiply by $3$, and insert $S_3=\sum_TG_{T,3}$ and
  $S_2=\sum_{i<j}\ell_d(\cdot,\gamma_{ij})$. This is the displayed inequality.
\end{proof}

The loss in \cref{lem:region3} is
$3\bigl(P_4(E')-P_4^{\flat}\bigr)+\frac23\bigl(P_3(E')-M_3(E')\bigr)\geq0$, where
$P_4^{\flat}$ is the lower bound for $P_4(E')$ used in the proof.

\emph{Rates.} The rest of this subsection extends \cref{lem:box-ineq} from
$\Mfun(\cdot,2)$ to $\mathfrak N$ and $\Xi$. From here on $d\geq3$. The cap of
radius $x$ about $y\in\Sph$ is $\operatorname{cap}(y,x)=\Sph\cap\tilde H$,
with the half-space $\tilde H=\{v\in\R^d:\ip vy\geq\cos x\}$ and its boundary
hyperplane $\hat H=\{v:\ip vy=\cos x\}$; for a point $y_m$ or $x_m(s)$ we
write $\tilde H_m$ and $\hat H_m$.

The wall of the next lemma is a ball in a $(d-2)$-plane, and the half-spaces
of further points cut it along hyperplanes of that plane.

\begin{lemma}\label{lem:wall-parts}
  Let $e_i,e_j\in\Sph$ with $g=\ip{e_i}{e_j}\in(-1,1)$, and $0<x\leq\pi/2$.
  Put $P=\{v\in\R^d:\ip v{e_i}=\ip v{e_j}=\cos x\}$, $L=\{e_i,e_j\}^\perp$,
  $o=\frac{\cos x}{1+g}(e_i+e_j)$ and
  $\rho=\bigl(1-\frac{2\cos^2x}{1+g}\bigr)_+^{1/2}$.
  \begin{enumerate}
    \item\label{it:wp-ball} $P=o+L$. If $2\cos^2x\leq1+g$, then
      $P\cap\Ball^d=o+B_\rho$ with $B_\rho=\{w\in L:\abs w\leq\rho\}$;
      otherwise $P\cap\Ball^d=\varnothing$.
    \item\label{it:wp-cut} Let $e_m\in\Sph$ be such that $e_i,e_j,e_m$ are
      linearly independent. Write $g_{am}=\ip{e_a}{e_m}$, let $c_m>0$ be the
      distance from $e_m$ to $\operatorname{span}\{e_i,e_j\}$, let $n_m\in L$
      be the unit vector with $e_m-c_mn_m\in\operatorname{span}\{e_i,e_j\}$,
      and put
      \[
        \tau_m=\frac1{c_m}\Bigl(1-\frac{g_{im}+g_{jm}}{1+g}\Bigr).
      \]
      Then for $w\in L$, $\ip{o+w}{e_m}\geq\cos x$ if and only if
      $\ip w{n_m}\geq\tau_m\cos x$. Moreover
      \[
        c_m^2=\frac{1-g^2-g_{im}^2-g_{jm}^2+2g\,g_{im}g_{jm}}{1-g^2},
      \]
      and if $e_{m'}$ is a second such point,
      $\ip{n_m}{n_{m'}}=(g_{mm'}-\pi_{mm'})/(c_mc_{m'})$ with
      $\pi_{mm'}=\bigl(g_{im}g_{im'}+g_{jm}g_{jm'}-g(g_{im}g_{jm'}+g_{jm}g_{im'})\bigr)/(1-g^2)$.
  \end{enumerate}
\end{lemma}

\begin{proof}
  \ref{it:wp-ball} As $\abs g<1$, $e_i$ and $e_j$ are independent, so $P$ is
  an affine plane with direction space $L$; and $\ip{o}{e_i}=\ip{o}{e_j}=\cos x$.
  Also $o\perp L$ and $\abs{o}^2=2\cos^2x/(1+g)$, so
  $\abs{o+w}^2=\abs{o}^2+\abs w^2$ for $w\in L$.

  \ref{it:wp-cut} Write $e_m=p_m+c_mn_m$ with $p_m\in\operatorname{span}\{e_i,e_j\}$.
  Then $\ip{o}{e_m}=\cos x\,(g_{im}+g_{jm})/(1+g)$ and
  $\ip w{e_m}=c_m\ip w{n_m}$, which gives the equivalence. With
  $p_m=\alpha e_i+\beta e_j$, $(\alpha,\beta)$ is the image of
  $(g_{im},g_{jm})$ under the inverse of $\bigl(\begin{smallmatrix}1&g\\g&1\end{smallmatrix}\bigr)$,
  so $\ip{p_m}{p_{m'}}=\pi_{mm'}$, $c_m^2=1-\pi_{mm}$ and
  $c_mc_{m'}\ip{n_m}{n_{m'}}=\ip{e_m-p_m}{e_{m'}-p_{m'}}=g_{mm'}-\pi_{mm'}$.
\end{proof}

For a $k$-tuple $X=(x_1,\dots,x_k)$ of points of $\Sph$, a pair $i<i'$ with
$x_i\neq\pm x_{i'}$, $0<x\leq\pi/2$ and $r\geq0$, let
$V^{(r)}_{ii'}(X,x)$ be the $(d-2)$-dimensional volume of the set of points
of $\Ball^d\cap\{v:\ip v{x_i}=\ip v{x_{i'}}=\cos x\}$ that lie in exactly $r$
of the half-spaces $\{v:\ip v{x_m}\geq\cos x\}$, $m\notin\{i,i'\}$, and put
$V^{(-1)}_{ii'}=0$. If the triples of $X$ are linearly independent, then by
\cref{lem:wall-parts}, with $e_i=x_i$ and $e_j=x_{i'}$,
$V^{(r)}_{ii'}(X,x)$ is the volume of the part of $B_\rho$ that lies in
exactly $r$ of the half-spaces $\{w\in L:\ip w{n_m}\geq\tau_m\cos x\}$ of
$L$; for $k=4$ it is therefore determined by $\rho$, by the two numbers
$\tau_m\cos x$ and by the angle between the two vectors $n_m$, and these
depend only on $x$ and the Gram matrix of $X$. At $x=\pi/2$ the ball is the
unit ball of $L$ and the half-spaces pass through its center.

Let $\Phi$ be $\mathfrak N$ with $k=4$, or $\Xi$ with $k=3$. For a $k$-tuple
$X$ of points of $\Sph$ whose triples are linearly independent (so that
$-1<\ip{x_i}{x_{i'}}<1$ for every pair), a pair
$i<i'$ and $0<x\leq\pi/2$, write $V^r=V^{(r)}_{ii'}(X,x)$ and let
\begin{align*}
  J^{\mathfrak N}_{ii'}(X,x)&=
  \begin{cases}
    -\frac43V^0+\frac23V^1-\frac13V^2, & x\in(0,x_-]\cup[\frac\pi2-x_-,\frac\pi2],\\[2pt]
    -\frac43V^0+\frac13V^1, & x\in(x_-,\frac\pi2-x_-),
  \end{cases}\\
  J^{\Xi}_{ii'}(X,x)&=
  \begin{cases}
    -\frac23V^0-\frac16V^1, & x\in(0,x_-]\cup\{\frac\pi2\},\\[2pt]
    -\frac23V^0+\frac13V^1, & x\in(x_-,\frac\pi2-x_-),\\[2pt]
    -\frac23V^0+\frac7{12}V^1, & x\in[\frac\pi2-x_-,\frac\pi2),
  \end{cases}
\end{align*}
and
\begin{equation}\label{eq:layer-rate}
  R^\Phi_{ii'}(X)=\frac1{d\kappa_d}\Bigl((2-\Kd)\,J^\Phi_{ii'}(X,\tfrac\pi2)+\Kd\int_0^{\pi/2}w_2'(x)\,J^\Phi_{ii'}(X,x)\dd x\Bigr).
\end{equation}
For $k=3$, $V^2=0$. In terms of the volume $b=V^0+V^1+V^2$ of the ball, the
sum $a=V^1+2V^2$ of the volumes of its parts in each half-space, and $V^2$,
the forms of $J^{\mathfrak N}$ are $-\frac43b+2a-3V^2$ and $-\frac43b+\frac53a-2V^2$,
and those of $J^\Xi$ are $-\frac23b+\frac12a$, $-\frac23b+a$ and $-\frac23b+\frac54a$.

\begin{lemma}\label{lem:layer-var}
  Let $2\leq k\leq d$, and let $E=(e_1,\dots,e_k)$ and $F=(f_1,\dots,f_k)$ be
  $k$-tuples of points of $\Sph$ with $\ip{f_i}{f_j}\geq\ip{e_i}{e_j}$ for all
  $i<j$, the points of $F$ pairwise distinct, and every three of the $f_i$
  linearly independent. Let $A(s)=(1-s)H_0+sH_1$ with
  $H_0$, $H_1$ the Gram matrices of $F$, $E$, and let
  $x_1(s),\dots,x_k(s)$ be the curves of \cref{lem:gram-path} with $n=d$,
  built from these $H_0$ and $H_1$. As $k\leq d$ they
  are continuous curves in $\Sph$ on $[0,1]$, smooth on $(0,1)$,
  with $\ip{x_i(s)}{x_j(s)}=A(s)_{ij}$, and we may assume
  $x_i(0)=f_i$, $x_i(1)=e_i$. Put $\gamma_{ij}(s)=\arccos A(s)_{ij}$, and let $X(s)$
  denote the tuple $(x_1(s),\dots,x_k(s))$. For
  $j\geq1$, a set $T\subseteq\{1,\dots,k\}$ with $\abs T\geq1$, $s\in[0,1]$ and
  $x\in[0,\pi/2]$ let $\Gamma_j(s,x)=G_{X(s),j}(x)$ and
  $\Gamma_T(s,x)=G_{X_T(s),\abs T}(x)$, where $X_T(s)=\{x_m(s):m\in T\}$.
  \begin{enumerate}
    \item\label{it:lv-path} For $0\leq s<1$ every three of the $x_i(s)$ are
      linearly independent. Each $\gamma_{ij}$ is
      non-decreasing and absolutely continuous on $[0,1]$, from
      $\gamma^F_{ij}=\angle(f_i,f_j)$ to $\gamma^E_{ij}=\angle(e_i,e_j)$, and
      is real-analytic or constant on $(0,1)$. The functions $\Gamma_j$ and
      $\Gamma_T$ are continuous on $[0,1]\times[0,\pi/2]$.
    \item\label{it:lv-bound} For $0<s<1$ and $0<x<\pi/2$, and also for
      $x=\pi/2$ if $k\geq3$, the partial
      derivatives $\partial_s\Gamma_j(s,x)$ and $\partial_s\Gamma_T(s,x)$
      exist, and both are at most $\frac1{2\pi}\sum_{i<i'}\gamma'_{ii'}(s)$
      in absolute value.
    \item\label{it:lv-formula} For $0<s<1$ and $0<x<\pi/2$, and also for
      $x=\pi/2$ if $k\geq3$,
      with $V^{(r)}_{ii'}=V^{(r)}_{ii'}(X(s),x)$,
      \begin{align*}
        \partial_s\Gamma_j(s,x)&=\frac1{d\kappa_d}\sum_{i<i'}\gamma'_{ii'}(s)\bigl(V^{(j-1)}_{ii'}-V^{(j-2)}_{ii'}\bigr),\\
        \partial_s\Gamma_T(s,x)&=-\frac1{d\kappa_d}\sum_{i<i'\in T}\gamma'_{ii'}(s)\,V_{d-2}\Bigl(\hat H_i\cap\hat H_{i'}\cap\Ball^d\cap\bigcap_{m\in T\setminus\{i,i'\}}\tilde H_m\Bigr),
      \end{align*}
      the hyperplanes and half-spaces being those of the caps of radius $x$
      about the points $x_m(s)$, and the term of a pair with
      $x_i(s)=-x_{i'}(s)$ being $0$.
    \item\label{it:lv-rate} Let $\Phi$ be $\mathfrak N$ with $k=4$, or $\Xi$
      with $k=3$. Then
      \[
        \Phi(E)-\Phi(F)=\sum_{i<i'}\int_0^1\gamma'_{ii'}(s)\,R^\Phi_{ii'}\bigl(X(s)\bigr)\dd s ,
      \]
      the integrand being defined for $0<s<1$.
  \end{enumerate}
\end{lemma}

Here $\Phi(E)$ is the value of $\Phi$ at the code $\{e_1,\dots,e_k\}$; its
points are pairwise distinct, as $\ip{e_i}{e_j}\leq\ip{f_i}{f_j}<1$.

\begin{proof}
  \ref{it:lv-path} The tuples $X(0)$ and $X(1)$ have the Gram matrices
  of $F$ and $E$, so they are congruent to $F$ and to $E$. Every quantity in
  the lemma depends on $F$ and on $E$ only up to congruence, each separately,
  so we may replace $F$ and $E$ by these tuples. Each $3\times3$ principal
  submatrix of $A(s)$ is $(1-s)B_F+sB_E$, where $B_F$, the Gram matrix of three
  of the $f_i$, is positive definite and $B_E$ is positive semidefinite; so it
  is positive definite for $0\leq s<1$, and the three $x_i(s)$ are linearly
  independent. On
  $[0,1]$, $A(s)_{ij}$ is non-increasing and lies between $\ip{e_i}{e_j}$ and
  $\ip{f_i}{f_j}<1$. If these are equal, $\gamma_{ij}$ is constant. Otherwise
  $-1<A(s)_{ij}<1$ for $0\leq s<1$, so $\gamma_{ij}$ is real-analytic on
  $[0,1)$, with $\gamma_{ij}'\geq0$; on each $[a,b]\subseteq[0,1)$,
  $\int_a^b\gamma_{ij}'=\gamma_{ij}(b)-\gamma_{ij}(a)$, and letting $b\to1$
  (monotone convergence, continuity of $\gamma_{ij}$) this holds on $[0,1]$.
  So $\gamma_{ij}$ is absolutely continuous. For fixed $x\in(0,\pi/2]$,
  $\abs{\Gamma_j(s,x)-\Gamma_j(s',x)}$ tends to $0$ as $s'\to s$,
  by~\eqref{eq:fv-lip}, and $\Gamma_j(\cdot,0)=0$; and
  $\abs{\Gamma_j(s,x)-\Gamma_j(s,x')}\leq k\abs{C_d(x)-C_d(x')}$ uniformly in
  $s$. So $\Gamma_j$ is jointly continuous, and so is $\Gamma_T$.

  \ref{it:lv-bound}, \ref{it:lv-formula} Let $0<s<1$, and let $0<x<\pi/2$, or
  $x=\pi/2$ and $k\geq3$. The points $x_i(s)$ are pairwise distinct
  (\cref{lem:gram-path}), as those of $F$ and of $E$ are. If $x=\pi/2$ and
  $k\geq3$, every three of them are linearly independent by \ref{it:lv-path},
  so no two are antipodal. For $j\leq k$, $\Gamma_j(s,x)$ is the measure of
  the set of points lying in at least $j$ of the caps
  $\operatorname{cap}(x_m(s),x)$, and $\Gamma_T(s,x)$ that of the intersection
  of the caps with $m\in T$; if $\abs T=1$, $\Gamma_T(s,x)=C_d(x)$. For
  $j>k$, $\Gamma_j=0$, and the first formula of \ref{it:lv-formula} reads
  $0=0$, as $V^{(r)}_{ii'}=0$ for $r>k-2$. So
  \cref{cor:first-variation}, with $n=d$ and the tuples $X(s)$ and $X_T(s)$,
  shows that the partial derivatives exist, and its part~\ref{it:fvc-table},
  with $\gamma'_{ii'}=-A'_{ii'}/\sin\gamma_{ii'}$ and
  $\mathbf 1[r=j-2]-\mathbf 1[r=j-1]$ integrating to
  $V^{(j-2)}_{ii'}-V^{(j-1)}_{ii'}$, gives the two formulas of
  \ref{it:lv-formula}. The sets whose volumes appear there are disjoint parts
  of $\hat H_i\cap\hat H_{i'}\cap\Ball^d$, a $(d-2)$-ball of radius at most $1$
  or empty (\cref{lem:wall-parts}\ref{it:wp-ball}). As
  $d\kappa_d=2\pi\kappa_{d-2}$ (\cref{lem:constants}\ref{it:const-mono}) and
  $\gamma'_{ii'}\geq0$, both partial derivatives are at most
  $\frac1{2\pi}\sum_{i<i'}\gamma'_{ii'}(s)$ in absolute value.

  \ref{it:lv-rate} By \cref{lem:layer-id}\ref{it:li-parts}, $\Phi$ is a finite
  sum of terms $a\,(2-\Kd)G_{\cdot,j}(\frac\pi2)$ and
  $b\,\Kd\int_Iw_2'\,G_{\cdot,j}\dd x$, with $I$ one of $[0,x_-]$,
  $[x_-,\frac\pi2-x_-]$ and $[\frac\pi2-x_-,\frac\pi2]$ (for $\Xi$, $k=3$ and
  $G_{T,3}$ is the third layer). The coefficients are, for $j=1,2,3$:
  for $\mathfrak N=-M_1+\frac13M_2-\frac13P_3$, $(-1,\frac13,-\frac13)$ at
  $\frac\pi2$ and on the two outer intervals, and $(-1,\frac13,0)$ on the
  middle one; for $\Xi$, $(0,\frac23,\frac56)$ at $\frac\pi2$ and on
  $[0,x_-]$, $(0,\frac23,\frac13)$ on the middle interval, and
  $(0,\frac23,\frac1{12})$ on $[\frac\pi2-x_-,\frac\pi2]$. By
  \ref{it:lv-formula} the kernel of $G_{\cdot,j}$ is $V^{(j-1)}-V^{(j-2)}$,
  that is, $V^0$, $V^1-V^0$ and $V^2-V^1$ for $j=1,2,3$, with $V^2=0$ for
  $k=3$; collecting gives $J^\Phi_{ii'}$.

  Fix $x\in(0,\pi/2]$ and $j$. Let $\sigma(s)=\frac1{2\pi}\sum_{i<i'}\gamma_{ii'}(s)$.
  As $k\geq3$, by \ref{it:lv-bound} the functions $\sigma\pm\Gamma_j(\cdot,x)$
  have non-negative derivatives on $(0,1)$, so they are non-decreasing on
  $[0,1]$ by the mean value theorem and continuity. Hence
  $\abs{\Gamma_j(b,x)-\Gamma_j(a,x)}\leq\sigma(b)-\sigma(a)$, and
  $\Gamma_j(\cdot,x)$ is absolutely continuous, as $\sigma$ is by
  \ref{it:lv-path}. So
  $\Gamma_j(1,x)-\Gamma_j(0,x)=\int_0^1\partial_s\Gamma_j(s,x)\dd s$. The
  function $\partial_s\Gamma_j$ is Borel on $(0,1)\times(0,\pi/2)$, as a limit
  of continuous difference quotients, and it is bounded by
  $\sigma'(s)\in L^1$; as $w_2'$ is bounded, Fubini's theorem gives
  $\int_Iw_2'(x)\bigl(\Gamma_j(1,x)-\Gamma_j(0,x)\bigr)\dd x=\int_0^1\int_Iw_2'\,\partial_s\Gamma_j\dd x\dd s$.
  Summing the terms of $\Phi$, at $x=\pi/2$ and on the intervals $I$,
  with~\ref{it:lv-formula} gives the claim, with $\Phi(F)$ and $\Phi(E)$ the
  values at $s=0$ and $s=1$.
\end{proof}

\begin{lemma}\label{lem:layer-box}
  Let $\Phi$ and $k\leq d$ be as in \cref{lem:layer-var}\ref{it:lv-rate}, and
  let $E$ and $F$ be as in \cref{lem:layer-var}, with angles
  $\gamma^E_{ij}$ and $\gamma^F_{ij}$.
  \begin{enumerate}
    \item\label{it:lb-table} Let $0\leq\gamma_{\min}\leq\pi$ and let
      $c:[\gamma_{\min},\pi]\to\R$ be a Borel measurable function that is
      bounded below.
      Suppose that $c\bigl(\angle(x_i,x_{i'})\bigr)\leq R^\Phi_{ii'}(X)$ for
      every $k$-tuple $X=(x_1,\dots,x_k)$ of points of $\Sph$ whose triples
      are linearly independent and whose angles are all at least
      $\gamma_{\min}$, and for every $i<i'$. If every angle of $F$ is at least
      $\gamma_{\min}$, then
      \[
        \Phi(E)\geq\Phi(F)-\sum_{i<i'}\int_{\gamma^F_{ii'}}^{\gamma^E_{ii'}}\max\{0,-c(\gamma)\}\dd\gamma .
      \]
    \item\label{it:lb-box} Let $r_{ii'}$, $i<i'$, be numbers with
      $r_{ii'}\leq R^\Phi_{ii'}(X)$ for every $k$-tuple $X$ of points of
      $\Sph$ whose triples are linearly independent and which satisfies
      $\ip{e_i}{e_j}\leq\ip{x_i}{x_j}\leq\ip{f_i}{f_j}$ for all $i<j$. Then
      \[
        \Phi(E)\geq\Phi(F)-\sum_{i<i'}\bigl(\gamma^E_{ii'}-\gamma^F_{ii'}\bigr)\max\{0,-r_{ii'}\} .
      \]
      In particular, let
      $0\leq\gamma^{\mathrm{lo}}_{ij}\leq\gamma^{\mathrm{hi}}_{ij}\leq\pi$,
      let $F$ have angles $\gamma^F_{ij}\leq\gamma^{\mathrm{lo}}_{ij}$, every
      three of its points linearly independent, and let
      $r_{ii'}\leq R^\Phi_{ii'}(X)$ for every $k$-tuple $X$ with linearly
      independent triples and
      $\gamma^F_{ij}\leq\angle(x_i,x_j)\leq\gamma^{\mathrm{hi}}_{ij}$ for all
      $i<j$. Then every $k$-tuple $E$ of points of $\Sph$ with
      $\gamma^{\mathrm{lo}}_{ij}\leq\angle(e_i,e_j)\leq\gamma^{\mathrm{hi}}_{ij}$
      satisfies
      $\Phi(E)\geq\Phi(F)-\sum_{i<i'}(\gamma^{\mathrm{hi}}_{ii'}-\gamma^F_{ii'})\max\{0,-r_{ii'}\}$.
  \end{enumerate}
\end{lemma}

In \ref{it:lb-table} the upper limits may likewise be raised to
$\gamma^{\mathrm{hi}}_{ii'}$ for every $E$ in such a box, as the integrand is
non-negative.

\begin{proof}
  Let $X(s)$ and $\gamma_{ij}(s)$ be as in \cref{lem:layer-var}. For
  $s\in[0,1]$, $A(s)_{ij}$ lies between $\ip{e_i}{e_j}$ and $\ip{f_i}{f_j}$;
  for $0\leq s<1$ the triples of $X(s)$ are linearly independent
  (\cref{lem:layer-var}\ref{it:lv-path}).

  \ref{it:lb-table} For $s\in[0,1]$,
  $\cos\gamma_{ij}(s)\leq\ip{f_i}{f_j}\leq\cos\gamma_{\min}$, so every angle of
  $X(s)$ is at least $\gamma_{\min}$, and for $0<s<1$,
  $R^\Phi_{ii'}(X(s))\geq c(\gamma_{ii'}(s))\geq-h(\gamma_{ii'}(s))$ with
  $h=\max\{0,-c\}$, a bounded non-negative Borel function. As
  $\gamma'_{ii'}\geq0$, \cref{lem:layer-var}\ref{it:lv-rate} gives
  $\Phi(E)-\Phi(F)\geq-\sum_{i<i'}\int_0^1h(\gamma_{ii'}(s))\gamma'_{ii'}(s)\dd s$.
  For an absolutely continuous non-decreasing $\gamma$ on $[0,1]$,
  \[
    \int_0^1h(\gamma(s))\,\gamma'(s)\dd s=\int_{\gamma(0)}^{\gamma(1)}h(g)\dd g
  \]
  for every non-negative Borel $h$: for the indicator of $[0,y]$ with
  $\gamma(0)\leq y$, both sides equal $\min\{y,\gamma(1)\}-\gamma(0)$, since
  $\{s:\gamma(s)\leq y\}$ is an interval $[0,s_y]$ and
  $\int_0^{s_y}\gamma'=\gamma(s_y)-\gamma(0)$; both sides are measures in
  $h$, so they agree on Borel sets, and then on non-negative Borel functions
  by monotone convergence.

  \ref{it:lb-box} For $0<s<1$, $X(s)$ is one of the tuples of the
  hypothesis, so $R^\Phi_{ii'}(X(s))\geq r_{ii'}\geq-\max\{0,-r_{ii'}\}$, and
  $\int_0^1\gamma'_{ii'}=\gamma^E_{ii'}-\gamma^F_{ii'}$. For the box form,
  $\ip{f_i}{f_j}\geq\cos\gamma^{\mathrm{lo}}_{ij}\geq\ip{e_i}{e_j}$, every
  tuple $X$ with Gram matrix between those of $E$ and $F$ has angles in
  $[\gamma^F_{ij},\gamma^E_{ij}]\subseteq[\gamma^F_{ij},\gamma^{\mathrm{hi}}_{ij}]$,
  and $\gamma^E_{ii'}\leq\gamma^{\mathrm{hi}}_{ii'}$.
\end{proof}

At $d=5$ the wall is a ball in a $3$-space, and the parts in
\eqref{eq:layer-rate} are volumes of a ball cut by two planes. For unit
vectors $n,n'$ of $\R^3$ at angle $\theta\in[0,\pi]$, $\rho\geq0$ and
$t,t'\in\R$, let $B_\rho=\{w:\abs w\leq\rho\}$, $H=\{w:\ip wn\geq t\}$,
$H'=\{w:\ip w{n'}\geq t'\}$, and
\begin{gather*}
  b=\tfrac{4\pi}3\rho^3,\qquad a(\rho,t)=\vol(B_\rho\cap H),\qquad
  v_2=\vol(B_\rho\cap H\cap H'),\\
  v_1=a(\rho,t)+a(\rho,t')-2v_2,\qquad v_0=b-a(\rho,t)-a(\rho,t')+v_2 ,
\end{gather*}
so that $v_r$ is the volume of the part of $B_\rho$ lying in exactly $r$ of
$H$ and $H'$. By \cref{lem:wall-parts}, for a $4$-tuple $X$ of points of $S^4$
with linearly independent triples and its pair $i<i'$ with other indices
$m,m'$, $V^{(r)}_{ii'}(X,x)=v_r$ with $\rho$ as there, $t=\tau_m\cos x$,
$t'=\tau_{m'}\cos x$ and $\theta=\angle(n_m,n_{m'})$; for a $3$-tuple, with one
further point $m$, $V^{(0)}=b-a(\rho,t)$ and $V^{(1)}=a(\rho,t)$.

\begin{lemma}\label{lem:parts-mono}
  \begin{enumerate}
    \item\label{it:pm-cap} $a(\rho,t)=\frac\pi3(\rho-t)^2(2\rho+t)$ if
      $\abs t\leq\rho$, $a(\rho,t)=0$ if $t\geq\rho$, and $a(\rho,t)=b$ if
      $t\leq-\rho$.
    \item\label{it:pm-div} If $H\neq H'$ and $B_\rho\cap H\cap H'$ has interior points, then
      $v_2=\frac13\bigl(\rho A_0-tA-t'A'\bigr)$, where $A_0$ is the area of
      $\{w:\abs w=\rho\}\cap H\cap H'$, $A$ that of
      $B_\rho\cap H'\cap\{w:\ip wn=t\}$ and $A'$ that of
      $B_\rho\cap H\cap\{w:\ip w{n'}=t'\}$. If $H=H'$, then $v_2=a(\rho,t)$.
    \item\label{it:pm-mono} The volumes $b$, $a$, $v_0$, $v_1$, $v_2$ are
      non-decreasing in $\rho$; $a(\rho,t)$ is non-increasing in $t$; $v_2$ is
      non-increasing and $v_0$ non-decreasing in each of $t$ and $t'$. For all
      $\rho,t,t'$, $v_2$ and $v_0$ are non-increasing and $v_1$ is
      non-decreasing in $\theta\in[0,\pi]$.
    \item\label{it:pm-cell} Let $0\leq x_a\leq x_b\leq\pi/2$, $-1\leq g_-\leq g_+<1$,
      $\tau_-\leq\tau_+$, $\tau'_-\leq\tau'_+$ and
      $0\leq\theta_-\leq\theta_+\leq\pi$. For $x$ in
      $[x_a,x_b]\cap(0,\pi/2]$, $g\in[g_-,g_+]\setminus\{-1\}$, $\tau\in[\tau_-,\tau_+]$,
      $\tau'\in[\tau'_-,\tau'_+]$ and $\theta\in[\theta_-,\theta_+]$ put
      $\rho=\bigl(1-\frac{2\cos^2x}{1+g}\bigr)_+^{1/2}$, $t=\tau\cos x$ and
      $t'=\tau'\cos x$. Then $\rho_-\leq\rho\leq\rho_+$, where $\rho_+$ is
      the value of $\rho$ at $(x_b,g_+)$ and $\rho_-$ is the limit of its
      value at $(x_a,g)$ as $g$ decreases to $g_-$, which is the value at
      $(x_a,g_-)$ if $g_->-1$. Also $t_-\leq t\leq t_+$, where
      $t_-=\min\{\tau_-\cos x_a,\tau_-\cos x_b\}$ and
      $t_+=\max\{\tau_+\cos x_a,\tau_+\cos x_b\}$, likewise
      $t'_-\leq t'\leq t'_+$, and
      \begin{align*}
        b(\rho_-)&\leq b\leq b(\rho_+),\qquad a(\rho_-,t_+)\leq a(\rho,t)\leq a(\rho_+,t_-),\\
        v_2(\rho_-,t_+,t'_+,\theta_+)&\leq v_2\leq v_2(\rho_+,t_-,t'_-,\theta_-),\\
        v_0(\rho_-,t_-,t'_-,\theta_+)&\leq v_0\leq v_0(\rho_+,t_+,t'_+,\theta_-).
      \end{align*}
  \end{enumerate}
\end{lemma}

Every form $J^\Phi_{ii'}$ is a linear combination of these volumes, and may
be written in several ways, for instance in $(b,a,v_2)$ or in
$(v_0,v_1,v_2)$ or in $(b,v_0,v_2)$. In any of them, replacing each volume by
its lower bound in \ref{it:pm-cell} where its coefficient is positive, and by
its upper bound where it is negative, bounds the form below on the box of
\ref{it:pm-cell}; here
$a=a(\rho,t)+a(\rho,t')$ is bracketed by adding the two brackets of
\ref{it:pm-cell}, and $v_1$, which \ref{it:pm-cell} does not bracket, by
$v_1=a-2v_2=b-v_0-v_2$ and $v_1\geq0$. The best of the representations may be
taken. In \ref{it:pm-cell} the cosine $g$ of the pair never equals $-1$:
a tuple with linearly independent triples has $g>-1$, and only the limit of
$\rho$ as $g$ decreases to $-1$ is used, never a value at $g=-1$, where
\cref{lem:wall-parts} does not apply. Every volume is unchanged if $t$ or $t'$ is replaced by its clamp to
$[-1,1]$, as $\rho\leq1$; so \ref{it:pm-cell} also holds with
$\tau_-=-\infty$ (put $t_-=-1$) or $\tau_+=+\infty$ (put $t_+=1$), and
likewise for $\tau'$. If the intervals
$[x_a,x_b]$ partition $[0,\pi/2]$ and none contains $x_-$, $\pi/4$ or
$\frac\pi2-x_-$ in its interior, then with $J^-_c\leq J^\Phi_{ii'}\leq J^+_c$
on the interval $c$, \eqref{eq:layer-rate} gives
\[
  R^\Phi_{ii'}(X)\geq\frac1{5\kappa_5}\Bigl((2-K_5)J^-_{\pi/2}+K_5\sum_c\bigl(\delta_c^+J^-_c-\delta_c^-J^+_c\bigr)\Bigr),
\]
where $\delta_c=w_2(x_b)-w_2(x_a)$, $\delta^\pm_c=\max\{\pm\delta_c,0\}$, and
$J^-_{\pi/2}$ is a lower bound at $x=\pi/2$ (where $\rho=1$ and $t=t'=0$), for
every $X$ whose parameters lie in the given intervals. The bound does not use
the value of $x$ inside an interval, and so it is valid although $v_0$ is not
monotone in $x$.

\begin{proof}
  \ref{it:pm-cap} is the volume of a cap of height $\rho-t$ of a ball of
  radius $\rho$.

  \ref{it:pm-div} The set $K=B_\rho\cap H\cap H'$ is a convex body, so the
  divergence theorem applies to the field $w\mapsto w$, of divergence $3$:
  $3\vol(K)=\int_{\partial K}\ip w\nu\dd A$. Up to a set of zero area,
  $\partial K$ consists of the three pieces named, which lie in distinct
  surfaces: the two planes could coincide only if $n'=n$ and $t'=t$, that is
  $H=H'$, or $n'=-n$ and $t'=-t$, when $K$ has no interior points. On the sphere
  $\ip w\nu=\rho$, on the piece in $\{\ip wn=t\}$ the outer normal is $-n$ and
  $\ip w\nu=-t$, and likewise $-t'$ on the third piece.

  \ref{it:pm-mono} The monotonicity in $\rho$, $t$ and $t'$ is that of the
  sets: $B_\rho$ grows with $\rho$, $H$ shrinks as $t$ grows, and $v_0$, $v_1$
  are the volumes of $B_\rho\setminus(H\cup H')$ and of
  $B_\rho\cap(H\triangle H')$. As $a(\rho,t)$, $a(\rho,t')$ and $b$ do not
  depend on $\theta$, it suffices to show that $v_2$ is non-increasing in
  $\theta$. Suppose first $t,t'\geq0$. Choose coordinates $(w_1,w_2,z)$ in
  which $n$ and $n'$ lie in the plane $z=0$, at polar angles $0$ and $\theta$.
  In the slice at height $z$, the circle of radius $r'>0$ about the axis
  meets $H$ in an arc of half-width $\alpha=\arccos(t/r')\in[0,\pi/2]$ about
  the direction $0$ if $r'\geq t$, and not at all otherwise; likewise for
  $H'$, with half-width $\alpha'$ about $\theta$. Two arcs of half-widths
  $\alpha,\alpha'\leq\pi/2$ whose centers are at angle $\theta\in[0,\pi]$
  meet in an arc of length $\max\{0,\min\{2\alpha,2\alpha',\alpha+\alpha'-\theta\}\}$,
  up to a null set, and this is non-increasing in $\theta$. Integrating over
  $r'$ and $z$ shows that $v_2$ is non-increasing in $\theta$. In the other
  cases, the closure of the complement of $H$ is
  $\{w:\ip w{-n}\geq-t\}$, with $-t>0$ if $t<0$. If $t<0\leq t'$, then
  $v_2=a(\rho,t')-\vol\bigl(B_\rho\cap H'\cap\{\ip w{-n}\geq-t\}\bigr)$, and
  the last volume has non-negative offsets and normals at angle $\pi-\theta$,
  so it is non-decreasing in $\theta$ by the first case; the case
  $t'<0\leq t$ is the same with the two half-spaces exchanged. If $t,t'<0$, then
  $v_2=a(\rho,t)+a(\rho,t')-b+\vol\bigl(B_\rho\cap\{\ip w{-n}\geq-t\}\cap\{\ip w{-n'}\geq-t'\}\bigr)$,
  by inclusion--exclusion for the complements, and the last volume is
  non-increasing in $\theta$ by the first case.

  \ref{it:pm-cell} $\rho$ is non-decreasing in $x$ on $[0,\pi/2]$ and in
  $g\in(-1,1)$, so $\rho(x,g)\geq\rho(x_a,g)\geq\rho_-$ and
  $\rho(x,g)\leq\rho_+$; and $\cos x\in[\cos x_b,\cos x_a]$, so $t$ lies in the
  stated interval.
  Apply \ref{it:pm-mono}.
\end{proof}

The parameters $\tau_m$ are bounded below, uniformly over the tuples whose
angles are at least a given $\gamma_{\min}$, as long as the pair's angle is
below $2\gamma_{\min}$.

\begin{lemma}\label{lem:tau-floor}
  Let $0<\gamma_{\min}\leq\pi/2$, so that $C=\cos\gamma_{\min}$ satisfies
  $0\leq C<1$, and let $-1<g_1\leq g_2<1$. Let $e_i,e_j,e_m\in\Sph$ be linearly independent with
  $\ip{e_i}{e_j}\in[g_1,g_2]$, $\ip{e_i}{e_m}\leq C$ and $\ip{e_j}{e_m}\leq C$,
  and let $\tau_m$ be as in \cref{lem:wall-parts}\ref{it:wp-cut}. Put
  $\nu=1-2C/(1+g_1)$.
  \begin{enumerate}
    \item\label{it:tf-pos} If $\nu\geq0$, then $\tau_m\geq\nu$.
    \item\label{it:tf-neg} If $\nu<0$, let $D$ be the least value of
      $D(a,b,g)=1-g^2-a^2-b^2+2gab$ over the six points with
      $(a,b)\in\{(C,C),(C,1+g_1-C),(1+g_1-C,C)\}$ and $g\in\{g_1,g_2\}$, and let
      $\Delta=\max_{g_1\leq g\leq g_2}(1-g^2)$. If $D>0$, then
      $\tau_m\geq\nu\,(\Delta/D)^{1/2}$.
  \end{enumerate}
\end{lemma}

\begin{proof}
  Write $g=\ip{e_i}{e_j}$, $a=\ip{e_i}{e_m}$, $b=\ip{e_j}{e_m}$ and
  $\nu_m=1-(a+b)/(1+g)$, so that $\tau_m=\nu_m/c_m$ with $0<c_m\leq1$. As
  $C\geq0$ and $g\geq g_1>-1$, $(a+b)/(1+g)\leq2C/(1+g)\leq2C/(1+g_1)$, so
  $\nu_m\geq\nu$.

  \ref{it:tf-pos} $\tau_m=\nu_m/c_m\geq\nu_m\geq\nu$.

  \ref{it:tf-neg} If $\nu_m\geq0$, then $\tau_m\geq0>\nu(\Delta/D)^{1/2}$.
  Otherwise $a+b>1+g\geq1+g_1$, so $(a,b)$ lies in the triangle
  $\{a\leq C,\ b\leq C,\ a+b\geq1+g_1\}$, whose vertices are the three points
  listed (it is a triangle since $2C>1+g_1$). For fixed $g\in(-1,1)$,
  $D(a,b,g)$ is concave in $(a,b)$, since $a^2+b^2-2gab$ is positive
  definite, so its least value on the triangle is attained at a vertex. The
  vertices do not depend on $g$, and at a fixed vertex $D$ is concave in $g$,
  so its least value over $[g_1,g_2]$ is attained at $g_1$ or $g_2$. Hence the
  least value of $D(a,b,g)$ over the product of the triangle and $[g_1,g_2]$
  is $D$. By \cref{lem:wall-parts}\ref{it:wp-cut},
  $c_m^2=D(a,b,g)/(1-g^2)\geq D/\Delta$, so
  $\tau_m=\nu_m/c_m\geq\nu/c_m\geq\nu(\Delta/D)^{1/2}$, as $\nu<0$.
\end{proof}

If the cosine range of a pair's angle is covered by intervals $[g_1,g_2]$,
the least of the bounds of \cref{lem:tau-floor} over the intervals bounds
$\tau_m$ and $\tau_{m'}$ for every tuple whose other angles are at least
$\gamma_{\min}$. If $D\leq0$ for some interval, the lemma does not give a bound
there; this happens when the pair's angle can reach $2\gamma_{\min}$, where a
third point between the two may lie in their plane.

\begin{proof}[Proof of \cref{lem:small}]
  Let $Q$ be an admissible list in $\R^d$ with $k$ vectors. Then
  $\Mfun(Q)\geq\Mfun(\EQ,2)$ by~\eqref{eq:M-compare}, and $\EQ$ is a $k$-code at separation $\gz$
  (\cref{lem:near}\ref{it:near-sep}). Let $k=4$ and $5\leq d\leq7$. The
  computation S.11 shows, by \cref{lem:box-ineq}\ref{it:box-box} as in
  \cref{rem:box-ineq}, that $\Mfun(E,2)\geq2^{-48}$ for every $4$-code $E$ at
  separation $\gz$ in $\Sph$ (\cref{ssec:four-point}); so $\Mfun(Q)\geq2^{-48}$.
  Let $(d,k)=(5,5)$. The computation S.12 shows, by
  \cref{lem:region3,lem:layer-box}, that $\mathfrak N(E')\geq2^{-48}$ for every
  $4$-code $E'$ at separation $\gz$ in $S^4$ (\cref{ssec:four-point}), and
  \cref{cor:five-from-four} with $\tau=2^{-48}$ gives
  $\Mfun(Q)\geq\frac54\cdot2^{-48}$.
\end{proof}

%% file: app-second-small.tex
\section{A second proof of \texorpdfstring{\cref{lem:small}}{the lemma for four and five vectors}}\label{app:second-small}

This appendix gives a second proof of \cref{lem:small}, independent of the
proof in \cref{app:five-from-four}. Its two computations, S.7 and S.8, have
records in the Supplement: the programs and their output, as for the items
S.1--S.6, S.9 and S.10.

Let $(d,k)$ and $Q$ be as in \cref{lem:small}. Call a code $E$
\emph{pointed} if $\theta(E)>0$, and call $Q$ pointed if $\EQ$ is. If $E$
has at most $d$ points and is not pointed, then $0\in\conv E$ and
$\zeta(E)=0$. The second proof treats two cases separately.
\begin{enumerate}[label=\textup{(\alph*)},ref=(\alph*)]
  \item\label{it:small-flat} If $\EQ$ is not pointed, then $\Mfun(Q)>0$.
  \item\label{it:small-pointed} If $\EQ$ is pointed, then $\Mfun(Q)>0$.
\end{enumerate}
The formal proof also states \cref{lem:small} as these two cases, and proves
both by the proof in \cref{app:five-from-four}.
Case~\ref{it:small-flat} uses that a non-pointed code with four or five
points is far from the most clustered codes (\cref{ssec:app-R1}), and
case~\ref{it:small-pointed} treats pointed lists by a subdivision of the
angles and norms of the list (\cref{ssec:app-tree}).
\Cref{ssec:second-computations} describes the computations.

\subsection{Non-pointed codes with four or five points}\label{ssec:app-R1}

\begin{lemma}\label{lem:R1}
  Let $E$ be an $m$-code at separation $\gz$ in $\Sph$ with $0\in\conv E$.
  Then
  \[
    G_E(x)\geq G_{\mathcal S_{m-1}}(x)+C_d(x)
  \]
  in each of the following cases: \textup{(a)} $m=4$, $d\geq3$ and
  $0\leq x\leq55^\circ$; \textup{(b)} $m=5$, $d=5$ and $0\leq x\leq45.97^\circ$.
\end{lemma}

Equality holds for $E=\mathcal S_{m-1}\cup\{p\}$ whenever $p$ is at angle at least
$2x$ from every point of $\mathcal S_{m-1}$; for $x\leq(\pi-\gz)/2$ this includes
$p=-q$ for a point $q$ of $\mathcal S_{m-1}$, which gives a code with $0\in\conv E$.
The proof uses the bound $x\leq55^\circ$ only through
\cref{lem:R1-verified}.

Since $W_E=mC_d-G_E$ and $W_{\mathcal S_{m-1}}=(m-1)C_d-G_{\mathcal S_{m-1}}$, the inequality
is equivalent to
\begin{equation}\label{eq:R1-W}
  W_E(x)\leq W_{\mathcal S_{m-1}}(x).
\end{equation}
Call two points of $E$ \emph{adjacent at $x$} if their angle is less than $2x$,
that is, if their caps of radius $x$ meet in a set of positive measure, and let
$\Gamma_x(E)$ be the resulting graph on $E$.

\begin{lemma}\label{lem:R1-hand}
  Let $m\in\{4,5\}$, $d\geq m-1$, and let $E$ be an $m$-code at separation
  $\gz$. If $\Gamma_x(E)$ is disconnected, then $G_E(x)\geq G_{\mathcal S_{m-1}}(x)+C_d(x)$.
\end{lemma}

\begin{proof}
  Caps of radius $x$ about points in different components of $\Gamma_x(E)$
  meet in null sets, so $G_E$ is the sum of $G$ over the components. Write
  $C=C_d(x)$, $\ell=\ell_d(x,\gz)$, and let $T_3$ be the measure of the common
  part of the three caps of $\mathcal S_3$. If some point $\eta$ is isolated, then
  $G_E=G_{E\setminus\eta}+C\geq G_{\mathcal S_{m-1}}+C$ by \cref{lem:sub}, as
  $m-1\leq d$. Otherwise every component has at least two points. For $m=4$
  the components have two points each, and by \cref{lem:sub}
  $G_E\geq2G_{\mathcal S_2}=2(2C-\ell)$, while inclusion--exclusion gives
  $G_{\mathcal S_3}=3C-3\ell+T_3$, so
  $G_E-G_{\mathcal S_3}-C\geq\ell-T_3\geq0$. For $m=5$ the components have two and
  three points, and $G_E\geq G_{\mathcal S_2}+G_{\mathcal S_3}$. Writing $D_1,\dots,D_4$ for the
  caps of $\mathcal S_4$, $G_{\mathcal S_4}=G_{\mathcal S_3}+C-\om\bigl(D_4\cap(D_1\cup D_2\cup D_3)\bigr)$, so
  $G_{\mathcal S_2}+G_{\mathcal S_3}-G_{\mathcal S_4}-C=\om\bigl(D_4\cap(D_1\cup D_2\cup D_3)\bigr)-\ell\geq\om(D_4\cap D_1)-\ell=0$.
\end{proof}

\begin{lemma}\label{lem:R1-path}
  Let $E$ be a $5$-code at separation $\gz$ in $\Sph$ with $0\in\conv E$, and
  let $x\leq30^\circ$. If $\Gamma_x(E)$ is connected, then it is a path, and
  $W_E(x)\leq4\,\ell_d(x,\gz)$.
\end{lemma}

\begin{proof}
  A set of points contained in an open hemisphere does not have $0$ in its
  convex hull. Suppose a vertex $v$ has three neighbors $a,b,c$, and let $e$ be
  the fifth point. If $e$ is adjacent to $v$, every point lies within
  $2x\leq60^\circ$ of $v$. Otherwise $e$ is adjacent to one of $a,b,c$, say
  $a$; with $o$ the midpoint of the arc from $v$ to $a$, every point lies at
  distance less than $\frac12\cdot2x+2x=3x\leq90^\circ$ from $o$. Both are
  impossible, so every vertex has degree at most $2$. A cycle through all five
  points would be a closed polygon of length less than $10x\leq300^\circ<360^\circ$,
  and a closed curve on the sphere of length less than $2\pi$ lies in an open
  hemisphere. Indeed, take points $P,Q$ dividing it into two arcs of length
  less than $\pi$ each, and let $o$ be the midpoint of the shortest arc from
  $P$ to $Q$ (if $P=Q$, let $o=P$). If some point $X$ of the curve had $\angle(o,X)\geq\pi/2$, then by
  continuity some point $X$ of the curve would have $\angle(o,X)=\pi/2$. The
  rotation by $\pi$ about the axis through $o$ maps $Q$ to $P$ and $X$ to
  $-X$, so $\angle(X,P)+\angle(X,Q)=\angle(X,P)+\angle(-X,P)=\pi$, and the
  arc of the curve from $P$ to $Q$ through $X$ would have length at least
  $\pi$. So $\Gamma_x(E)$ is
  a path. In a tree any three vertices contain a non-adjacent pair, whose caps
  meet in a null set, so in $W_E=\sum_{j\geq2}(-1)^jS_j$, with $S_j$ the sum of
  the measures of the $j$-fold intersections of caps, only $S_2$ survives:
  $W_E(x)$ is the sum of the four lens measures of the edges, each at most
  $\ell_d(x,\gz)$ by \cref{lem:app-lens}.
\end{proof}

Let $\hat x_{24}$, $\hat x_{30}$ and $\hat x_{46}$ be the products, in binary64
arithmetic, of the binary64 value of $\pi/180$ and $24$, $30$ and $46$. Then
$\hat x_{24}$ exceeds $24^\circ$ by less than $3\cdot10^{-17}$, and $\hat x_{30}$
and $\hat x_{46}$ are below $30^\circ$ and $46^\circ$ by less than
$6\cdot10^{-17}$.

\begin{lemma}[certified by computer; Supplement, item S.7]\label{lem:R1-verified}
  \leavevmode
  \begin{enumerate}
    \item\label{it:R1v-4} For every $4$-code $F$ at separation $\gz$ in $S^2$
      with $0\in\conv F$ and every $y\in[\gz/2,55^\circ]$ at which $\Gamma_y(F)$
      is connected, $W_F(y)\leq W_{\mathcal S_3}(y)$, both computed in $S^2$.
    \item\label{it:R1v-5} For every $5$-code $E$ at separation $\gz$ in $S^4$
      with $0\in\conv E$ and every $x\in[\hat x_{30},\hat x_{46}]$ at which
      $\Gamma_x(E)$ is connected, $W_E(x)\leq W_{\mathcal S_4}(x)$, both computed in
      $S^4$.
    \item\label{it:R1v-1d} For $y\in[\hat x_{24},\hat x_{30}]$, computed in $S^3$,
      $2\ell_4(y,\gz)-4T_3(y)>0$, where $T_3(y)$ is the measure of the
      intersection of the caps of radius $y$ about the three points of $\mathcal S_3$.
  \end{enumerate}
\end{lemma}

The families are compact once the connectedness condition is dropped, and
the computation covers them by finitely many boxes of configurations and
radii; for four points, the range of radii is divided into slabs, and on
each slab only the configurations whose closest pair is at angle at most
twice the largest radius of the slab are covered, since for the others
$\Gamma_y$ is disconnected at every radius of the slab. Each box is
discharged by one of the following statements, each of which holds for
every configuration and radius in the box. A configuration is described by
its pairwise angles (for five points) or by coordinates after a rotation
(for four points), and in both cases it is first relabeled into a
normalized form. For four points, $(1,2)$ is a closest pair, $(1,3)$ is a
closest pair among $(1,3)$, $(1,4)$, $(2,3)$ and $(2,4)$, and a reflection
fixing $\eta_1$ and $\eta_2$ puts $\eta_3$ in a fixed closed hemisphere
bounded by the great circle through them. For five points, $(1,2)$ is a
closest pair and $\gamma_{13}\leq\gamma_{23}$,
$\gamma_{13}\leq\gamma_{14}\leq\gamma_{15}$, where $\gamma_{ij}$ is the angle
between $\eta_i$ and $\eta_j$. Every configuration can be relabeled
so: label a closest pair $1,2$, then let $(1,3)$ be a closest pair joining
$\{1,2\}$ to the other points, exchanging $1$ and $2$ if necessary, and for
five points order the remaining two by their angle to the first point.
\begin{enumerate}[label=\textup{(B\arabic*)},ref=(B\arabic*)]
  \item\label{it:B-gauge} The labeling is not the normalized one, or some
    pair is closer than $\gz$ throughout the box.
  \item\label{it:B-disc} The graph of pairs whose least angle in the box is
    below $2\times$ the largest radius of the box is disconnected; then
    $\Gamma_x$ is disconnected at every point of the box, and
    \cref{lem:R1-hand} applies.
  \item\label{it:B-conv} No point of the box has $0$ in the convex hull: either
    all points of the box lie in a common open hemisphere, or, with $A$ the
    matrix of the cosines of the largest angles of the box,
    $\min\{\lambda^{\mathsf T}A\lambda:\lambda\geq0,\ \sum\lambda_i=1\}>0$.
    The latter suffices because $\abs{\sum\lambda_i\eta_i}^2$ is non-decreasing in
    every off-diagonal Gram entry for $\lambda\geq0$. The minimum of the
    quadratic form over the simplex is attained at a point interior to some
    face, where it is stationary for the restriction to the affine hull of
    that face; if the stationarity system of that face is singular, the form
    is constant along a line of stationary points, which leaves the face, so
    the minimum is also attained on a smaller face. Hence it suffices to
    evaluate the form at the vertices and at the solutions of the
    non-singular stationarity systems of the faces.
  \item\label{it:B-psd} There is a vector $w$ with
    $\max_Gw^{\mathsf T}Gw<0$ over the matrices $G$ with unit diagonal and
    off-diagonal entries in the box; then no configuration lies in the box.
  \item\label{it:B-bonf} $\sum_{i<j}\ell_d(x_1,\gamma^{\mathrm{lo}}_{ij})<W_{\mathrm{ref}}(x_0)$,
    where $[x_0,x_1]$ is the range of radii, $\gamma^{\mathrm{lo}}$ the least
    angles of the box and $W_{\mathrm{ref}}=W_{\mathcal S_{m-1}}$. This suffices because
    $W_E\leq S_2$, $\ell_d$ is non-increasing in the angle
    (\cref{lem:app-lens}) and non-decreasing in the radius, and $W_E$ and
    $W_{\mathrm{ref}}$ are non-decreasing in the radius.
  \item\label{it:B-dom} (For five points.) There is a positive definite matrix $D$ with unit
    diagonal whose off-diagonal entries are at least the cosines of the least
    angles of the box, and $S_2(D,x_1)-S_3(D,x_1)+S_4(D,x_1)<W_{\mathrm{ref}}(x_0)$,
    where $S_j(D,x)$ is the sum of the measures of the $j$-fold
    intersections of caps of radius $x$ about a configuration with Gram
    matrix $D$. This suffices: by \cref{lem:Cprime}, $W_E(x)\leq W_D(x)$ for
    every $E$ in the box, since $W=mC_d-G$; $W_D(x)\leq W_D(x_1)$; and
    $W_D=S_2-S_3+S_4-S_5\leq S_2-S_3+S_4$.
  \item\label{it:B-mixed} (For five points.) An upper bound for $S_2$ at
    the least angles and the radius $x_1$, a lower bound for $S_3$ at the
    radius $x_0$ and an upper bound for $S_4$ at the radius $x_1$, with
    $S_2-S_3+S_4<W_{\mathrm{ref}}(x_0)$. The lower bound for $S_3$ uses triple
    intersections at positive definite Gram matrices with the cosines of the
    largest angles of the box; the upper bound for $S_4$ bounds each
    quadruple intersection by a triple intersection at a positive definite
    Gram matrix with the cosines of the least angles, or by a lens. This
    suffices because $W_E(x)\leq S_2(x)-S_3(x)+S_4(x)$, each $S_j$ is
    non-decreasing in the radius, and triple intersections are monotone in
    the Gram entries by \cref{lem:Cprime} applied to intersections.
  \item\label{it:B-margin} (For four points.) With $\eta_i^\circ$ the
    centers of the box, and $\delta_i$ a bound for the angle between $\eta_i$
    and $\eta_i^\circ$ over the box, either
    $A(\eta^\circ;y_0-\delta)>A(\mathcal S_3;y_1)+(1-\cos y_1)/2$, where
    $A(\cdot\,;y-\delta)$ is the area of the union of the caps of radii $y-\delta_i$,
    which lie inside the true caps, or
    $W_{\mathcal S_3}(y_0)>W(\eta^\circ;y_1+\delta)$, where the caps of radii
    $y_1+\delta_i$ contain the true ones and $W$ does not decrease under
    containment.
\end{enumerate}
In \ref{it:B-dom} and \ref{it:B-mixed}, a matrix $D$ of order at most $5$
with unit diagonal was certified positive definite by the argument
of~\cite[Corollary~2.4]{Rump2006}. A floating-point Cholesky factorization
ran to completion on a symmetric binary64 matrix $A$ whose diagonal entries
are $1-c$ rounded to nearest, with $c=5\cdot10^{-7}$, and whose off-diagonal
entries differ from those of $D$ by at most $601\cdot2^{-53}$. By
\cite[Theorem~2.3]{Rump2006}, $\lambda_{\min}(A)>-\norm{\Delta(A)}_2$, where
$\norm{\Delta(A)}_2<4\cdot10^{-15}$. The diagonal entries of $D-A$ are at
least $c-10^{-16}$, and its off-diagonal part has norm at most
$\sqrt{20}\cdot601\cdot2^{-53}<3\cdot10^{-13}$, so by Weyl's inequality
$\lambda_{\min}(D)>c-4\cdot10^{-15}-10^{-16}-3\cdot10^{-13}>0$.

\begin{proof}[Proof of \cref{lem:R1}]
  By \eqref{eq:R1-W} and \cref{lem:R1-hand} it suffices to treat $x$ with
  $\Gamma_x(E)$ connected; then $x>\gz/2$.

  (a) Since $0\in\conv E$, the four points are linearly dependent, so they lie
  in a subspace $V$ of dimension $3$. Let $R$ be the norm of the projection
  onto $V$ of an $\om$-distributed point, and let
  $M_V(y)=W_{\mathcal S_3}(y)-W_E(y)$, computed in the unit sphere
  $S_V\cong S^2$ of $V$. By \cref{lem:R1-lift}, applied to $E$, to a copy of
  $\mathcal S_3$ in $V$ and to a single cap,
  $W_{\mathcal S_3}(x)-W_E(x)=\mathbb E[M_V(\arccos(\cos x/R));\,R\geq\cos x]$,
  and every radius that occurs is at most $x\leq55^\circ$ (if $d=3$, then
  $V=\R^3$ and the identity holds with $R=1$). At each such $y$,
  $M_V(y)\geq0$:
  for $y\leq\gz/2$ both terms vanish, if $\Gamma_y(E)$ is disconnected this
  is \cref{lem:R1-hand} in $S^2$ (with $d=3\geq m-1$), and otherwise it is
  \cref{lem:R1-verified}\ref{it:R1v-4}.

  (b) If $x\geq\hat x_{30}$, this is \cref{lem:R1-verified}\ref{it:R1v-5}, as
  $45.97^\circ<\hat x_{46}$. Let
  $x<\hat x_{30}$, so $x<30^\circ$. By \cref{lem:R1-path}, $W_E(x)\leq4\ell_5(x,\gz)$, and
  inclusion--exclusion for $\mathcal S_4$ gives
  $W_{\mathcal S_4}=6\ell_5-4T_3+T_4$, where, in $S^4$, $T_3$ is the measure of the
  common part of three of the caps and $T_4\geq0$ that of all four. It remains to show $2\ell_5(x,\gz)-4T_3(x)+T_4(x)\geq0$. All
  three terms are measures of sets built from caps about the points of a copy
  of $\mathcal S_4$ in a subspace of dimension $4$, so by \cref{lem:R1-lift} it
  suffices to show $2\ell_4(y,\gz)-4T_3(y)\geq0$ in $S^3$ for $y\leq x$. A
  point within $y$ of the three points $q_1,q_2,q_3$ of $\mathcal S_3$ has
  $\ip{\cdot}{q_1+q_2+q_3}\geq3\cos y$, and $\abs{q_1+q_2+q_3}=\sqrt{15/2}$, so
  $T_3(y)=0$ for $\cos y>\sqrt{5/6}$, that is for $y<24.09^\circ$. For
  $y\in[\hat x_{24},\hat x_{30}]$, which contains the remaining $y\leq x$, the
  inequality is \cref{lem:R1-verified}\ref{it:R1v-1d}.
\end{proof}

\subsection{Pointed lists with few points}\label{ssec:app-tree}

For a list $Q$ with $\abs Q=k$ we index its points $y_1,\dots,y_k$, write
$r_i=\norm{y_i}$, $\eta_i=\hat y_i$, $\gamma_{ij}=\angle(\eta_i,\eta_j)$, and
regard $(\gamma_{ij})_{i<j}$ as a point of $[0,\pi]^{k(k-1)/2}$. A \emph{box} is
a product $B=\prod_{i<j}[\gamma^{\mathrm{lo}}_{ij},\gamma^{\mathrm{hi}}_{ij}]$.

\begin{lemma}\label{lem:app-theta}
  For a positive semidefinite $k\times k$ matrix $G$ with unit diagonal let
  $\theta(G)=\Pr(\mathbf X\leq0)$, the inequality taken coordinatewise, for $\mathbf X$ a
  centered Gaussian vector with covariance $G$.
  \begin{enumerate}
    \item\label{it:th-gauss} If $G$ is the Gram matrix of a code $E$, then
      $\theta(G)=\theta(E)$.
    \item\label{it:th-mono} If $G\leq G'$ entrywise off the diagonal, then
      $\theta(G)\leq\theta(G')$.
    \item\label{it:th-lip} Let $k\geq3$, $G^*$ positive definite and $G$
      positive semidefinite, and write $\gamma_{ij}=\arccos G_{ij}$,
      $\gamma^*_{ij}=\arccos G^*_{ij}$. Then
      $\theta(G)\geq\theta(G^*)-\frac1{4\pi}\sum_{i<j}(\gamma_{ij}-\gamma^*_{ij})_+$.
    \item\label{it:th-lipg} Let $k\geq2$, $G^*$ positive definite and $G$
      positive semidefinite, and let $\bar c_{ij}<1$ bound $\abs{G_{ij}}$ and
      $\abs{G^*_{ij}}$. Then
      $\theta(G)\geq\theta(G^*)-\sum_{i<j}(G^*_{ij}-G_{ij})_+\big/\bigl(2\pi\sqrt{1-\bar c_{ij}^2}\bigr)$.
  \end{enumerate}
\end{lemma}

\begin{proof}
  \ref{it:th-gauss} With $g$ a standard Gaussian vector in $\R^d$, $g/\abs g$
  is $\om$-distributed and $\{\ip u{\eta_i}\leq0\ \forall i\}$ is the event
  $\{\ip g{\eta_i}\leq0\ \forall i\}$; the vector $(\ip g{\eta_i})_i$ is
  centered Gaussian with covariance $G$.

  Let $G$ be positive definite, with Gaussian density $\phi_G$. Its Fourier
  transform is $\exp(-\frac12\xi^{\mathsf T}G\xi)$, which shows that
  \[
    \frac{\partial\phi_G}{\partial g_{ij}}=\frac{\partial^2\phi_G}{\partial z_i\partial z_j}\qquad(i\neq j),
  \]
  the pair $g_{ij}=g_{ji}$ being one variable. Integrating over
  the orthant $(-\infty,0]^k$ and integrating out $z_i$ and $z_j$,
  \begin{align*}
    \frac{\partial\theta}{\partial g_{ij}}(G)&=\int_{(-\infty,0]^{k-2}}\phi_G(z)\big|_{z_i=z_j=0}\dd z'\\
    &=\frac{\Pr\bigl(\mathbf X'\leq0\mid\mathbf X_i=\mathbf X_j=0\bigr)}{2\pi\sqrt{1-g_{ij}^2}}\in\Bigl[0,\frac{c_k}{2\pi\sqrt{1-g_{ij}^2}}\Bigr],
  \end{align*}
  with $\mathbf X'$ the remaining coordinates (the factor is $1$ if $k=2$), and
  $c_k=\frac12$ for $k\geq3$, since the conditional law of $\mathbf X'$ is centered
  Gaussian with positive definite covariance and any one of its coordinates is
  non-positive with probability $\frac12$. This identity is due to Plackett
  \cite[(3)--(4)]{Plackett1954}. The function $\theta$ is continuous on the positive
  semidefinite matrices with unit diagonal, since the boundary of the orthant
  has probability zero for every such $G$.

  \ref{it:th-mono} This is Slepian's inequality \cite[Lemma~1]{Slepian1962}. Let
  $G(t)=(1-t)G+tG'$ and $G_\varepsilon(t)=(G(t)+\varepsilon I)/(1+\varepsilon)$, positive
  definite with unit diagonal and off-diagonal entries non-decreasing in $t$.
  By the identity, $t\mapsto\theta(G_\varepsilon(t))$ is non-decreasing; let
  $\varepsilon\to0$.

  \ref{it:th-lip} Let $G(t)=(1-t)G^*+tG$, positive definite for $t<1$. In the
  angle coordinates $\gamma_{ij}(t)=\arccos G(t)_{ij}$, each monotone in $t$,
  the identity gives
  $\partial\theta/\partial\gamma_{ij}=-\sin\gamma_{ij}\,\partial\theta/\partial g_{ij}\in[-\frac1{4\pi},0]$.
  Hence
  \[
    \frac{\dd}{\dd t}\theta(G(t))\geq-\frac1{4\pi}\sum_{i<j}\bigl(\gamma_{ij}'(t)\bigr)_+ ;
  \]
  integrate over $[0,1)$ and use continuity at $t=1$.

  \ref{it:th-lipg} Along the same segment each entry $G(t)_{ij}$ is monotone,
  lies between $G^*_{ij}$ and $G_{ij}$, and so has absolute value at most
  $\bar c_{ij}$; by the identity
  $0\leq\partial\theta/\partial g_{ij}\leq1/(2\pi\sqrt{1-\bar c_{ij}^2})$ there,
  and only the decreasing entries can lower $\theta$.
\end{proof}

Consequently, for a box $B$, each of the following is a lower bound for
$\theta(\EQ)$ over all lists whose angles lie in $B$: $\theta(C)$ if the matrix
$C$ with off-diagonal entries $\cos\gamma^{\mathrm{hi}}_{ij}$ is positive
semidefinite; $\theta(J_c)$, $J_c$ the matrix with all off-diagonal entries
$c=\min_{i<j}\cos\gamma^{\mathrm{hi}}_{ij}$, if $J_c$ is positive semidefinite;
and, for any positive definite $G^*$ with unit diagonal and $k\geq3$,
$\theta(G^*)-\frac1{4\pi}\sum_{i<j}(\gamma^{\mathrm{hi}}_{ij}-\arccos G^*_{ij})_+$,
together with the bound of \ref{it:th-lipg} with $G_{ij}$ replaced by
$\cos\gamma^{\mathrm{hi}}_{ij}$ and $\bar c_{ij}$ by the largest absolute value
of $\cos\gamma$ over $\gamma\in[\gamma^{\mathrm{lo}}_{ij},\gamma^{\mathrm{hi}}_{ij}]$
and of $G^*_{ij}$. The largest of these lower bounds, or $0$, is a lower
bound.

\begin{lemma}\label{lem:app-box-norms}
  Let $y_i,y_j$ be points of a list with $\norm{y_i-y_j}\geq2$,
  $r_i,r_j\in[2,2\sqrt2]$ and $\gamma_{ij}\leq\gamma^{\mathrm{hi}}_{ij}$. Then
  \begin{enumerate}
    \item\label{it:bn-q} $r_i^2+r_j^2-2r_ir_j\cos\gamma^{\mathrm{hi}}_{ij}\geq4$;
    \item\label{it:bn-g} $\gamma_{ij}\geq g(r_i,r_j)\eqdef\arccos\frac{r_i^2+r_j^2-4}{2r_ir_j}$,
      and $g$ is non-increasing in each argument;
    \item\label{it:bn-lift} $\max\{r_i,r_j\}\geq1/\sin(\gamma^{\mathrm{hi}}_{ij}/2)$.
  \end{enumerate}
\end{lemma}

\begin{proof}
  \ref{it:bn-q} The left side is non-decreasing in the angle and equals
  $\norm{y_i-y_j}^2\geq4$ at $\gamma_{ij}$. \ref{it:bn-g} is the same
  inequality solved for the angle, with the monotonicity from the proof of
  \cref{lem:near}\ref{it:near-sep}. \ref{it:bn-lift} With $\rho=\max\{r_i,r_j\}$,
  \ref{it:bn-g} gives $\gamma^{\mathrm{hi}}_{ij}\geq g(\rho,\rho)=2\arcsin(1/\rho)$.
\end{proof}

Fix a partition $1=v_0<v_1<\dots<v_N=\sqrt2$ into bands, and for the band
$\beta=[v_{\beta-1},v_\beta]$ put, with $b(v)$ and $a_r(v)=\arccos\min\{1,r/(2v)\}$
as in \cref{lem:app-layer},
\begin{gather*}
  \mathrm{Cb}_\beta=\int_\beta d\,v^{d-1}C_d(b(v))\dd v,\qquad
  \Lambda_\beta(\gamma)=\int_\beta d\,v^{d-1}\ell_d(b(v),\gamma)\dd v,\\
  \sigma_\beta(r)=\int_\beta d\,v^{d-1}C_d(a_r(v))\dd v,
\end{gather*}
and, for $\xi,\upsilon\geq0$,
\[
  F_\beta(\xi,\upsilon)=\max\Bigl\{0,\ \mathrm{Cb}_\beta,\ \max_{1\leq\kappa\leq k}\Bigl(\frac{2k\,\mathrm{Cb}_\beta}{\kappa+1}-\frac{2\xi}{\kappa(\kappa+1)}\Bigr)\Bigr\}-\upsilon .
\]

\begin{proposition}\label{prop:tree}
  Let $k\geq2$ and $L_0\in[2,2\sqrt2)$, and let $Q$ range over the lists with
  $\abs Q=k$, $\LQ\geq L_0$, all norms less than $2\sqrt2$, and angles in a
  box $B$.
  \begin{enumerate}
    \item\label{it:tree-pt} $I(Q)\geq\sum_\beta F_\beta\bigl(\sum_{i<j}\Lambda_\beta(\gamma_{ij}),\sum_i\sigma_\beta(r_i)\bigr)$.
    \item\label{it:tree-box} $\Lambda_\beta$ and $\sigma_\beta$ are non-increasing,
      and $F_\beta$ is non-increasing in both arguments. Hence, if
      $\Sigma^*_\beta\geq\sum_i\sigma_\beta(r_i)$ for every $Q$ in question,
      \[
        I(Q)\geq I_{\mathrm{lo}}(B)\eqdef\sum_\beta F_\beta\Bigl(\sum_{i<j}\Lambda_\beta(\gamma^{\mathrm{lo}}_{ij}),\ \Sigma^*_\beta\Bigr).
      \]
    \item\label{it:tree-leaf} Let $\theta_{\mathrm{lo}}\geq0$ be a lower bound for
      $\theta(\EQ)$ over the lists in question. Then $\Mfun(Q)\geq0$ for all of
      them if $I_{\mathrm{lo}}(B)\geq(1-\theta_{\mathrm{lo}})(\Td-1)$, in
      particular if $I_{\mathrm{lo}}(B)\geq\Td-1$; and also if
      $\theta_{\mathrm{lo}}\geq(\Td-\mathcal Z)/(\Td-1)$, where $\mathcal Z\leq\int w_{L_0}(\alpha_E)\dd\om$
      for every $k$-code $E$ whose angles lie in $B$.
    \item\label{it:tree-empty} A box contains no list if some
      $\gamma^{\mathrm{hi}}_{ij}<\gz$, if some three angles violate the triangle
      inequality $\gamma_{ij}\leq\gamma_{il}+\gamma_{jl}$ or the bound
      $\gamma_{ij}+\gamma_{il}+\gamma_{jl}\leq2\pi$ throughout the box, or if
      \ref{it:B-psd} holds for it.
  \end{enumerate}
\end{proposition}

\begin{proof}
  \ref{it:tree-pt} By \cref{lem:app-layer}\ref{it:layer-id}, $I(Q)$ is the sum
  over the bands of
  \[
    \int_\beta d\,v^{d-1}\bigl(\om(U^{\mathrm b}(v))-\om(U^{\mathrm s}(v))\bigr)\dd v .
  \]
  The caps of $U^{\mathrm b}(v)$ have $S_1=k\,C_d(b(v))$ and
  $S_2=\sum_{i<j}\ell_d(b(v),\gamma_{ij})$, and $b(v)\leq\pi/2$. For each fixed
  $\kappa$, \cref{lem:ds}\ref{it:ds-ineq} gives
  \[
    \om(U^{\mathrm b}(v))\geq\frac{2S_1}{\kappa+1}-\frac{2S_2}{\kappa(\kappa+1)}
  \]
  at every $v$, and also $\om(U^{\mathrm b}(v))\geq\max\{0,C_d(b(v))\}$; integrating
  each of these over the band and taking the largest gives the first term of
  $F_\beta$. Boole's inequality gives
  $\om(U^{\mathrm s}(v))\leq\sum_iC_d(a_{r_i}(v))$.

  \ref{it:tree-box} $\Lambda_\beta$ is non-increasing by \cref{lem:app-lens};
  $a_r(v)$ is non-increasing in $r$; and every term of $F_\beta$ is
  non-increasing in each argument.

  \ref{it:tree-leaf} By \cref{lem:app-layer}\ref{it:layer-M},
  $\Mfun(Q)/\Kd=I(Q)-(\Td-1)(1-\theta(\EQ))\geq I_{\mathrm{lo}}(B)-(\Td-1)(1-\theta_{\mathrm{lo}})$.
  For the last criterion, \cref{lem:app-layer}\ref{it:layer-dom},\ref{it:layer-id}
  give $1+I(Q)=\int w_Q\dd\om\geq\int w_{L_0}(\alpha_{\EQ})\dd\om\geq\mathcal Z$, so
  $\Mfun(Q)/\Kd\geq\mathcal Z-1-(\Td-1)(1-\theta)=(\Td-1)\theta-(\Td-\mathcal Z)$.

  \ref{it:tree-empty} By \cref{lem:near}\ref{it:near-sep}, the angles of a
  list exceed $\gz$; the other conditions hold for the angles of any three
  points of a sphere, and \ref{it:B-psd} excludes every Gram matrix.
\end{proof}

A valid $\Sigma^*_\beta$ is $\sum_i\sigma_\beta(\underline r_i)$ for any norms $\underline r_i$ that
the box forces from below, for instance $\underline r_i=L_0$, improved by
\cref{lem:app-box-norms}\ref{it:bn-lift} (for each pair, at least one of the
two norms is at least $1/\sin(\gamma^{\mathrm{hi}}_{ij}/2)$), or the largest
value of $\sum_i\sigma_\beta(r_i)$ over norm vectors $r$ satisfying
\cref{lem:app-box-norms}\ref{it:bn-q} for every pair; the componentwise minimum
of several valid choices is valid. The next lemma couples the norms with the
angles.

\begin{lemma}\label{lem:coupled}
  Let $L_0=e_0<e_1<\dots<e_K=2\sqrt2$. For $\mathbf u\in\{1,\dots,K\}^k$ call
  $\mathbf u$ \emph{feasible} for $B$ if for every pair $(i,j)$ the largest
  value of $\rho^2+\rho'^2-2\rho\rho'\cos\gamma^{\mathrm{hi}}_{ij}$ over the
  four corners $(\rho,\rho')$ of $[e_{u_i-1},e_{u_i}]\times[e_{u_j-1},e_{u_j}]$
  is at least $4$, and put
  \begin{gather*}
    \phi_{ij}(\mathbf u)=\max\{\gamma^{\mathrm{lo}}_{ij},\ g(e_{u_i},e_{u_j})\},\\
    V(\mathbf u)=\sum_\beta F_\beta\Bigl(\sum_{i<j}\Lambda_\beta(\phi_{ij}(\mathbf u)),\ \sum_i\sigma_\beta(e_{u_i-1})\Bigr).
  \end{gather*}
  Then every list $Q$ as in \cref{prop:tree} has
  $I(Q)\geq\min\{V(\mathbf u):\mathbf u\text{ feasible}\}$, and the larger of
  this bound and $I_{\mathrm{lo}}(B)$ may replace $I_{\mathrm{lo}}(B)$ in
  \cref{prop:tree}\ref{it:tree-leaf}.
\end{lemma}

\begin{proof}
  Choose $\mathbf u$ with $r_i\in[e_{u_i-1},e_{u_i}]$ for every $i$. The function
  $(\rho,\rho')\mapsto\rho^2+\rho'^2-2\rho\rho'\cos\gamma$ is convex, so its
  maximum over a rectangle is attained at a corner, and by
  \cref{lem:app-box-norms}\ref{it:bn-q} it is at least $4$ at $(r_i,r_j)$; so
  $\mathbf u$ is feasible. By \cref{lem:app-box-norms}\ref{it:bn-g},
  $\gamma_{ij}\geq g(r_i,r_j)\geq g(e_{u_i},e_{u_j})$, and
  $\gamma_{ij}\geq\gamma^{\mathrm{lo}}_{ij}$, so $\gamma_{ij}\geq\phi_{ij}(\mathbf u)$;
  and $r_i\geq e_{u_i-1}$. \Cref{prop:tree}\ref{it:tree-pt},\ref{it:tree-box}
  then give $I(Q)\geq V(\mathbf u)$.
\end{proof}

The bound of \cref{prop:tree} uses only the first two binomial moments of the
cover by big caps. A third moment can be added.

\begin{lemma}\label{lem:cubic}
  \begin{enumerate}
    \item\label{it:cub-ineq} Let $A_1,\dots,A_k$ be events, $k\geq3$, with
      binomial moments $S_1,S_2,S_3$. For every integer $1\leq i\leq k-1$,
      \[
        \Pr\Bigl(\bigcup_jA_j\Bigr)\geq\frac{i+2k-1}{(i+1)k}S_1-\frac{2(2i+k-2)}{i(i+1)k}S_2+\frac6{i(i+1)k}S_3 .
      \]
    \item\label{it:cub-mono} For $d\geq3$ and $x\in[0,\pi]$, the measure of the
      intersection of three caps of radius $x$ is non-increasing in each of
      the three angles between their centers, among configurations of three
      points of $\Sph$.
    \item\label{it:cub-dec} For $k\geq3$ and any numbers $y_2,y_3$,
      $y_2S_2+y_3S_3=\sum_{t}\bigl(y_3\,\Lambda^{(3)}_t+\frac{y_2}{k-2}\sum_{p\subset t}\Lambda^{(2)}_p\bigr)$,
      the outer sum over the triples $t$ of indices and the inner over the
      three pairs in $t$, where $\Lambda^{(2)}_p$ and $\Lambda^{(3)}_t$ are the
      pairwise and threefold intersection measures.
  \end{enumerate}
\end{lemma}

\begin{proof}
  \ref{it:cub-ineq} The cubic $f(z)=1+(z-i)(z-i-1)(z-k)/(i(i+1)k)$ has
  $f(0)=0$ and $f(z)\leq1$ at the integers $1\leq z\leq k$, since
  $(z-i)(z-i-1)\geq0$ and $z-k\leq0$ there. So $\mathbf 1[N\geq1]\geq f(N)$ for
  $N=\sum_j\mathbf 1_{A_j}$, and expanding $f$ in the basis $z$,
  $\binom z2$, $\binom z3$ gives the coefficients displayed.
  \ref{it:cub-mono} is the second inequality of \cref{lem:Cprime} with $p=3$
  for pairwise distinct points, and follows by continuity when two of the
  points coincide.
  \ref{it:cub-dec} Each pair lies in exactly $k-2$ triples.
\end{proof}

By \ref{it:cub-ineq}, applied to the big caps at each $v$ and integrated over
a band as in the proof of \cref{prop:tree}, the term
$\frac{i+2k-1}{(i+1)k}k\,\mathrm{Cb}_\beta+y_2\Xi_2+y_3\Xi_3$ may be added inside
the maximum defining $F_\beta$, where $y_2<0<y_3$ are the coefficients of
\ref{it:cub-ineq}, $\Xi_2$ is an upper bound for the band integral of $S_2$
and $\Xi_3$ a lower bound for that of $S_3$. Over a box, the threefold intersection
of a triple may be bounded below by its value at a configuration of three
points whose angles are at least those of every configuration of the box, by
\ref{it:cub-mono}; and by \ref{it:cub-dec} the two moments may be bounded
together, one triple at a time, by subdividing the box of the three angles of
each triple. Lower bounds of this kind from three binomial moments are
studied by Boros and Pr\'ekopa \cite[(5.5)]{BorosPrekopa1989}.

\begin{lemma}\label{lem:angle-reduction}
  Let $k\geq2$ and $\gamma_1\in(\gz,\pi)$. Every admissible list $Q$ with
  $\abs Q=k$ satisfies one of the following.
  \begin{enumerate}
    \item\label{it:ar-wide} All angles between points of $\EQ$ are at
      least $\gamma_1$. Then $\EQ$ is a $k$-code at separation $\gamma_1$, and
      for $L_0\leq\LQ$ any lower bound for $\int w_{L_0}(\alpha_E)\dd\om$
      valid for all such codes $E$ is a lower bound for $\int w_Q\dd\om$, by
      \cref{lem:app-layer}\ref{it:layer-dom}, whether or not $Q$ is pointed.
    \item\label{it:ar-narrow} Some angle lies in $(\gz,\gamma_1)$. After a
      relabeling, the angles of $\EQ$ then lie in the box with
      $\gamma_{12}\in[\gz,\gamma_1]$ and all other angles in $[\gz,\pi]$.
  \end{enumerate}
\end{lemma}

\begin{proof}
  By \cref{lem:near}\ref{it:near-sep} all angles exceed $\gz$.
\end{proof}

\subsection{The computations S.7 and S.8}\label{ssec:second-computations}

S.7 establishes case~\ref{it:small-flat}, and S.8
case~\ref{it:small-pointed}. Each applies \cref{lem:dp-sound} with the
implementations described in \cref{ssec:dp}: S.7 with both, and S.8 with the
first for the bounds at separation $\gamma_1$ below and the second for
the bound $\mathcal Z$. \Cref{rem:lower-face}, at the end of this
subsection, uses the bound of S.7.

\emph{S.7} (case~\ref{it:small-flat}). For the non-pointed codes, \cref{lem:R1}
gives a lower bound for $G_E$ on $[0^\circ,55^\circ]$ (on
$[0^\circ,45.97^\circ]$ for $(5,5)$); it is used as $f_i$ in
\cref{lem:dp-sound} at the nodes in that range, with $L_0=2$ and no condition on $\zeta$, computed by
both implementations with $\gamma=41.4096^\circ$. Since
$41.4096^\circ<\gz$, this is valid for the reason given in \cref{ssec:dp} for
the bounds of \cref{lem:sub}: the bound of \cref{lem:R1} holds for the class
of codes at separation $\gz$ itself. In these computations
$\varphi$ is $w_2$ on $[0,\pi/2)$ and $2^{d/2}$ on $[\pi/2,\pi]$. For these
codes $0\in\conv E$, so $\max_i\ip u{\eta_i}\geq0$ for every $u$, and
$\alpha_E\leq\pi/2$, with equality only where $\ip u{\eta_i}\leq0$ for all
$i$, a set contained in a hyperplane. Hence $\varphi(\alpha_E)=w_2(\alpha_E)$
almost everywhere. The resulting
bounds are $\int w_2(\alpha_E)\dd\om\geq(1+\delta_{d,k})\Td$ with
$\delta_{5,4}=0.0399$, $\delta_{5,5}=0.00113$, $\delta_{6,4}=0.0665$ and
$\delta_{7,4}=0.0883$. For $E=\EQ$, as $\theta(E)=0$ and $\Kd\Td=2$,
\eqref{eq:M-compare} then gives $\Mfun(Q)\geq\Mfun(E,2)\geq2\delta_{d,k}>0$.

The bound of \cref{lem:R1} used in this computation rests on
\cref{lem:R1-verified}, which S.7 also establishes, by a branch-and-bound
over the configurations of the code and the radius, with the criteria
listed after \cref{lem:R1-verified}. For five
points the subdivision, made in binary64 arithmetic, has $6.5\cdot10^7$
final boxes, and on each of them a criterion is checked again in interval
arithmetic, on the box itself or, for a few, on the boxes of a further
subdivision; positive
definiteness is certified by the test of~\cite[Corollary~2.4]{Rump2006},
as described after those criteria. For four points the branch-and-bound was carried out by two
independently written programs, one in binary64 arithmetic with explicit
error margins and one in interval arithmetic throughout, with $1.73\cdot10^6$ and
$1.72\cdot10^6$ boxes. The initial box of angles of the binary64 subdivision
for five points runs from the least binary64 number above $\gz$ to the
largest below $\pi$. On each final box, the interval pass moves every lower
end at the first of these numbers to a number at most $\gz$, and every
upper end at the second to a number above $\pi$, before checking the
criterion. In the interval program for
four points the initial box is rounded outward, and in the binary64 one
every bound for an angle is widened by at least $10^{-7}$. So the codes with an angle
equal to $\gz$ or to $\pi$, among them the equality case
$\mathcal S_{m-1}\cup\{-q\}$, lie in boxes on which a criterion was
certified. This is sound: each criterion is a statement about every
configuration in its box, and the test that a pair is closer than $\gz$
compares a binary64 upper bound for its angle with a number at most $\gz$
or, in the binary64 program, with the least binary64 number above $\gz$; a
binary64 number below the latter is below $\gz$.

\emph{S.8} (case~\ref{it:small-pointed}). The angles $\gamma_{ij}$ of $\EQ$ are subdivided into boxes. Let
$\hat\gamma_0$ be the least binary64 number above $\gz$, so that
$\hat\gamma_0-\gz<6\cdot10^{-17}$, and $\hat\pi$ the largest binary64 number
below $\pi$; the lists with an angle in $(\gz,\hat\gamma_0)$ or in
$(\hat\pi,\pi)$ are treated in \cref{rem:lower-face}. Let $\gamma_1$ be the
product, in binary64 arithmetic, of the binary64 value of $\pi/180$ and $59$,
$60$, $58$ or $54$ at $(5,5)$, $(5,4)$, $(6,4)$ or $(7,4)$; it differs from that many
degrees by less than $1.2\cdot10^{-16}$. A pointed list has no angle $\pi$,
which would put $0$ in $\conv\EQ$. So by \cref{lem:angle-reduction} the
angles of every pointed list not treated in \cref{rem:lower-face}, after a
relabeling, lie in the box $B_1$ with
$\gamma_{12}\in[\hat\gamma_0,\gamma_1]$ and all other angles in
$[\hat\gamma_0,\hat\pi]$, or are all at least $\gamma_1$. At $(5,5)$,
$(6,4)$ and $(7,4)$ the lists of the second kind are treated by
\cref{lem:angle-reduction}\ref{it:ar-wide}, with a bound of the form of
\cref{lem:dp-bounds} at separation $\gamma_1$ and without the condition on
$\zeta$; its margins are $0.0051$, $0.0046$ and $0.0024$. At $(5,4)$ such a
bound is below $T_5$. So the subdivision starts from $B_1$ and, at $(5,4)$,
also from $B_2=[\gamma_1,\hat\pi]^6$. Boxes that are images of one another under the
permutations of the coordinates induced by relabeling the $k$ vectors are
treated once: such a permutation maps the angles of the lists in one box
onto those of the relabeled lists, and admissibility, pointedness and
$\Mfun(Q)$ do not depend on the order of the vectors. The subdivision is
produced by bisection, keeping at each level one box of each such orbit, so
every point of $B_1$ and of $B_2$ is carried by a relabeling into a box that
was treated. Below, a box of the
subdivision means one of the boxes treated or such an image of one. On each
box one of the criteria of \cref{prop:tree}\ref{it:tree-leaf} or
\ref{it:tree-empty}, with $L_0=2$, is certified, with the bound of
\cref{lem:coupled} and, at $(5,5)$, that of \cref{lem:cubic}. The quantity $\mathcal Z$ in
\cref{prop:tree}\ref{it:tree-leaf} is a bound of the form of
\cref{lem:dp-bounds} without the condition on $\zeta$, computed by the second
implementation of \cref{ssec:dp} with $\gamma=41.4096^\circ$, so that it
bounds the integral for every $k$-code at separation $41.4096^\circ$; the
comparisons used a value below it.

On each box, $\theta_{\mathrm{lo}}$ is the largest of the lower bounds listed
after \cref{lem:app-theta} that the program evaluates: $\theta(C)$ when $C$
is certified positive definite by a Cholesky factorization in interval
arithmetic; otherwise $\theta(J_c)$ when $1+(k-1)c\geq0$; otherwise the
bounds of \cref{lem:app-theta}\ref{it:th-lip},\ref{it:th-lipg} at a matrix
$G^*$, certified positive definite in the same way, obtained from $C$ by
moving it toward $I$ or by shrinking its negative entries; and $0$ if none
of these applies. A value $\theta(G)$ at a positive definite $G$ is enclosed
by integrating the identity in the proof of \cref{lem:app-theta} along
$G(t)=(1-t)I+tG$ from $\theta(I)=2^{-k}$. The conditional probability in the
identity is $\theta$ of a $2\times2$ or $3\times3$ correlation matrix, given
in closed form by $(\pi-\gamma)/(2\pi)$ and by \cref{lem:gamma3-exact}, with
$\gamma$ and the $\gamma_{ij}$ the arc cosines of its entries; it is
enclosed in interval arithmetic, and the integral over $t$ is enclosed by
Riemann sums over subintervals on each of which the integrand is enclosed.

On each box discharged by the first criterion of
\cref{prop:tree}\ref{it:tree-leaf}, the certified lower bound exceeds the
quantity it is compared with by at least $8.6\cdot10^{-9}\,T_5$ at $(5,5)$,
$1.7\cdot10^{-6}\,T_5$ at $(5,4)$, $1.9\cdot10^{-6}\,T_6$ at $(6,4)$ and
$2.0\cdot10^{-5}\,T_7$ at $(7,4)$. On each box discharged by the second
criterion, the excess of $\theta_{\mathrm{lo}}$ over $(\Td-\mathcal Z)/(\Td-1)$
is at least $1.4\cdot10^{-3}$ at $(5,5)$, $6.6\cdot10^{-5}$ at $(5,4)$,
$1.9\cdot10^{-4}$ at $(6,4)$ and $3.7\cdot10^{-3}$ at $(7,4)$. As these
excesses are positive, and the boxes on which \cref{prop:tree}\ref{it:tree-empty}
holds contain no list, the proof of \cref{prop:tree}\ref{it:tree-leaf} gives
$\Mfun(Q)>0$ for every list whose angles lie in a box of the subdivision.
With the lists of the second kind treated above and those of
\cref{rem:lower-face}, this proves case~\ref{it:small-pointed}.

S.8 uses the arithmetic of \cref{ssec:arithmetic} and, in addition,
functions of the C library and of SciPy, as follows. The
lower bounds for the integrals over a box are computed in binary64 from the
trigonometric functions of the C library and the regularized incomplete beta
function of SciPy~\cite{SciPy2020}, under the hypothesis that their relative
errors are below $10^{-13}$ and $10^{-12}$ (checked against
multiple-precision values), and every quantity they enter is widened by that
margin ($10^{-10}$ in the bound of \cref{lem:cubic}). The cosines of the end
points of a box and the arc cosines in the bound of
\cref{lem:app-theta}\ref{it:th-lip} are also computed by the C library,
without a margin; an error of up to $10^{-12}$ in each would change
$\theta_{\mathrm{lo}}$ by less than $10^{-11}$, far below the margins stated
above.

\begin{remark}\label{rem:lower-face}
  Let $(d,k)$ be one of the four pairs of S.8, and let $Q$ be an admissible
  list with $\abs Q=k$, with $\EQ=\{\eta_1,\dots,\eta_k\}$ pointed and with
  an angle in $(\gz,\hat\gamma_0)$ or in $(\hat\pi,\pi)$. We show $\Mfun(Q)>0$. By
  \cref{lem:near}\ref{it:near-sep}, $\ip{\eta_i}{\eta_j}<\frac34$ for
  $i\neq j$. As $\EQ$ is pointed, $0\notin\conv\EQ$ (if
  $0=\sum\lambda_i\eta_i$ with $\lambda_i\geq0$ not all zero, the set of $u$
  with all $\ip u{\eta_i}\leq0$ lies in a hyperplane). Let
  $p=\sum\lambda_i\eta_i$, with $\lambda_i\geq0$ and $\sum\lambda_i=1$, be the
  point of $\conv\EQ$ nearest to $0$, let $\nu=\norm p>0$ and $c=p/\nu$. Then
  $\ip{x-p}p\geq0$ for $x\in\conv\EQ$, so $\ip{\eta_i}c\geq\nu$ for every $i$.
  For $0<s\leq\min\{\nu,\frac1{20}\}$ let $E_s$ consist of the unit vectors
  $\eta^s_i$ along $\eta_i-sc$.

  \emph{Each point moves by at most $\arctan(s/(1-s))$}: writing
  $c=a\eta_i+c'$ with $c'\perp\eta_i$, the tangent of the angle between
  $\eta_i$ and $\eta^s_i$ is $s\norm{c'}/(1-sa)\leq s/(1-s)$.

  \emph{No angle decreases.} For $i\neq j$ let $g=\ip{\eta_i}{\eta_j}$,
  $a=\ip{\eta_i}c$ and $b=\ip{\eta_j}c$, both in $[s,1]$, and
  $m=s(a+b)-s^2\in[s^2,2s]$. Then $\ip{\eta_i-sc}{\eta_j-sc}=g-m$, and
  $P=\norm{\eta_i-sc}\,\norm{\eta_j-sc}$ has $0<P\leq1$ and
  $P^2=(1-m)^2-s^2(a-b)^2\geq(1-m)^2-m^2$, as $s\abs{a-b}\leq s(a+b-s)=m$.
  We need $g-m\leq gP$, which is clear if $g\leq m$, as $P\leq1$. If $g>m$, then
  \[
    g^2P^2-(g-m)^2\geq m\bigl(2g(1-g)-m\bigr)>0 ,
  \]
  because $2g(1-g)\geq g>m$ if $g\leq\frac12$, and
  $2g(1-g)>\frac38>2s\geq m$ if $\frac12<g<\frac34$.

  \emph{If $\nu\geq7\cdot10^{-5}$ and $s=10^{-11}$, an angle below
  $\hat\gamma_0$ increases by more than $\hat\gamma_0-\gz$.} Here $g>0.7499$,
  $m\geq2s\nu-s^2>1.39\cdot10^{-15}$ and the bracket above exceeds $0.37$, so
  the cosine of the angle decreases by
  $(gP-g+m)/P\geq\bigl(g^2P^2-(g-m)^2\bigr)/(2g)>3\cdot10^{-16}$, and the angle
  increases at least as much.

  \emph{Case $\nu<7\cdot10^{-5}$.} Take $s=\nu$. Then
  $\sum\lambda_i(\eta_i-\nu c)=0$, so $0\in\conv E_\nu$, and $E_\nu$ is a
  $k$-code at separation $\gz$. By S.7,
  $\int w_2(\alpha_{E_\nu})\dd\om\geq(1+\delta_{d,k})\Td$. Each point moves by
  at most $\rho=\arctan(\nu/(1-\nu))$, so
  $\abs{\alpha_{\EQ}-\alpha_{E_\nu}}\leq\rho$, and $w_2$ is
  $d\,2^{d/2}$-Lipschitz: it is $\sec^dx$ on $[0,\pi/4]$, $\csc^dx$ on
  $[\pi/4,\pi/2]$ and $1$ beyond. By \eqref{eq:M-compare} with $L=2$,
  $\theta(\EQ)\geq0$, $2-\Kd>0$ and $\Kd\Td=2$,
  \[
    \Mfun(Q)\geq\Mfun(\EQ,2)\geq2\delta_{d,k}-\Kd\,d\,2^{d/2}\rho ,
  \]
  which exceeds $1.4\cdot10^{-4}$ at $(5,5)$ and $0.07$ at the other pairs.

  \emph{Case $\nu\geq7\cdot10^{-5}$.} Take $s=10^{-11}$. The vectors $a$ and
  $a^*$ of the angles of $\EQ$ and of $E_s$ satisfy
  $a\leq a^*\leq a+2.1\cdot10^{-11}$ coordinatewise, by the triangle
  inequality on the sphere, and every coordinate of
  $a^*$ is at least $\hat\gamma_0$. The angle between each $\eta_i$ and $c$ is at
  most $\arccos\nu$, so every coordinate of $a$ is at most
  $2\arccos\nu=\pi-2\arcsin\nu<\pi-10^{-4}$, and every coordinate of $a^*$ is
  below $\pi-10^{-4}+2.1\cdot10^{-11}<\hat\pi$. Hence $\EQ$ has an angle in
  $(\gz,\hat\gamma_0)$, and that pair is at angle below $42^\circ$ in $E_s$;
  after the relabeling that makes it the pair $(1,2)$, $a^*$ lies in $B_1$.
  As $a^*$ is the vector of angles of $k$ points of $\Sph$ at mutual
  angles above $\gz$, no test of \cref{prop:tree}\ref{it:tree-empty} holds on
  a box containing it. So, after a further relabeling, which changes neither
  $\Mfun(Q)$ nor the argument below, $a^*$ lies in a treated box $B$ on which
  a criterion of \cref{prop:tree}\ref{it:tree-leaf} was certified, and $a$ lies in the box
  $B'$ obtained from $B$ by lowering each lower end by $2.1\cdot10^{-11}$.

  The bounds certified on $B$ hold on $B'$ up to small changes. Decreasing by
  $t$ the angle between the centers of two caps of radius $x$, by moving one
  center, enlarges their intersection by at most
  $C_d(x+t)-C_d(x)\leq t/Z_d$, since the moved cap lies in
  the cap of radius $x+t$ about the old center. In $I_{\mathrm{lo}}(B)$ and in
  the bounds of \cref{lem:coupled,lem:cubic}, the lower ends enter only
  through the terms $\Lambda_\beta(\gamma^{\mathrm{lo}}_{ij})$ (in
  \cref{lem:coupled} through $\phi_{ij}$, which decreases by at most as much),
  and every term of the maximum defining $F_\beta$, the term of
  \cref{lem:cubic} included, has slope in $[-1,0]$ in $\xi$; the forced
  norms and the feasibility in \cref{lem:coupled} use only the upper ends,
  and the threefold intersections are bounded at a configuration that
  dominates every point of the sub-box, which is all that is used of them
  below. For the subdivision of the box of
  each triple in \cref{lem:cubic}, take the sub-box containing the
  corresponding three angles of $E_s$; its threefold term is valid at $a$ by
  \cref{lem:cubic}\ref{it:cub-mono}, since $a\leq a^*$. Summing over the pairs
  and bands, with $\sum_\beta\int_\beta d\,v^{d-1}\dd v=2^{d/2}-1$, the bound
  for $I(Q)$ is at least the one certified on $B$ minus
  $\binom k2(2^{d/2}-1)\cdot2.1\cdot10^{-11}/Z_d$. Of the
  bounds for $\theta(\EQ)$ listed after \cref{lem:app-theta}, only that of
  \cref{lem:app-theta}\ref{it:th-lipg} uses the lower ends, through
  $\bar c_{ij}$, which rises, if at all, by at most $2.1\cdot10^{-11}$ to at
  most $\cos(\gz-2.1\cdot10^{-11})<0.7501$. There the derivative of
  $1/(2\pi\sqrt{1-\bar c^2})$ is below $0.42$, and
  $(G^*_{ij}-\cos\gamma^{\mathrm{hi}}_{ij})_+\leq2$, so $\theta_{\mathrm{lo}}$
  decreases by less than $\binom k2\cdot0.84\cdot2.1\cdot10^{-11}<2\cdot10^{-10}$.
  The bound $\mathcal Z$ holds for $\EQ$, a code at separation above
  $41.4096^\circ$. So the excess in the first criterion of
  \cref{prop:tree}\ref{it:tree-leaf} decreases by less than $10^{-9}$
  at $(5,5)$ and $1.5\cdot10^{-9}$ at the other pairs, and that in the second
  by less than $2\cdot10^{-10}$. Both are far below the margins stated above,
  which hold on every box of the subdivision, so $\Mfun(Q)>0$ by the proof of
  \cref{prop:tree}\ref{it:tree-leaf}.
\end{remark}

%% file: app-statement.tex

\section{The statements in Lean}\label{app:statement}

This appendix reproduces the file \texttt{Statement/Standalone.lean} of the
formal development (\cref{ssec:formal}). It depends only on Mathlib and
contains the four formal statements of \cref{thm:main,thm:local} (the second
of \cref{thm:local} with the hypothesis that $c_i$ is a vertex of
$\conv\Cset$), with all the definitions they use and with their proofs left
open (\texttt{sorry}). Its comments cite this paper by the labels in the
paper's LaTeX source; \cref{tab:lean-labels} gives the corresponding numbers.

\begin{table}[h]
  \centering
  \caption{The labels cited in the file.}\label{tab:lean-labels}
  \begin{tabular}{ll@{\qquad}ll}
    \toprule
    Label & In this paper & Label & In this paper \\
    \midrule
    \texttt{ssec:conjecture}    & \cref{ssec:conjecture}
      & \texttt{def:cell}          & \cref{def:cell} \\
    \texttt{ssec:definitions}   & \cref{ssec:definitions}
      & \texttt{thm:main}          & \cref{thm:main} \\
    \texttt{eq:sausage-volume}  & \cref{eq:sausage-volume}
      & \texttt{thm:local}         & \cref{thm:local} \\
    \texttt{eq:SC}              & \cref{eq:SC} & & \\
    \bottomrule
  \end{tabular}
\end{table}

{\fontsize{6.8}{8.2}\selectfont
\begin{Verbatim}
import Mathlib

/-!
# The sausage conjecture for `d ≥ 5`: the four top statements, self-contained

This file imports Mathlib and nothing else. It defines every object the four top theorems of
the formalization mention, in the words of the paper, and states the four theorems with `sorry`
proofs. It is the file to read in order to know WHAT is proved; nothing in it proves anything.

* `Standalone` (§1): the definitions, in dependency order. Each docstring quotes the paper
  definition it renders and cites its label (`ssec:conjecture`, `ssec:definitions`, `def:cell`).
* `Standalone.Challenge` (§2): the four statements. Each is a `sorry`: THE CHALLENGE.

A companion file, `Statement/Identity.lean`, imports this file AND the formalization's own
definitions modules, and proves that each definition here equals the formalization's, and that
each statement here is the same proposition as the type of the corresponding proved theorem
(`Sausage.sausage_inequality`, `Sausage.sausage_equality_iff`, `Sausage.mu_nonneg`,
`Sausage.local_inequality`).

Mathlib vocabulary used: `EuclideanSpace ℝ (Fin d)` is `ℝ^d` with the Euclidean norm, `dist`
and inner product `⟪·,·⟫`; `volume` is Lebesgue measure on it, and `volume.real s` is its value
as a real number; `convexHull ℝ S` is the convex hull; `s + t` of two sets is the Minkowski sum
`{x + y : x ∈ s, y ∈ t}`; `closedBall x r` is the closed ball; `sphere 0 1` is the unit sphere;
`Measure.toSphere` is the surface (cone) measure on it; `vectorSpan ℝ S` is the linear space
spanned by the differences of points of `S`, so its dimension is that of the affine hull of `S`.
-/

open MeasureTheory Metric Set
open scoped Pointwise RealInnerProductSpace

noncomputable section

namespace Standalone

/-! ## §1. Definitions -/

/-- Euclidean `d`-space `ℝ^d`. -/
abbrev E (d : ℕ) := EuclideanSpace ℝ (Fin d)

/-- `κ_m`, the volume of the unit ball in `ℝ^m` (`ssec:conjecture`), by the Gamma-function
formula `κ_m = π^{m/2} / Γ(m/2 + 1)`. -/
def kappa (m : ℕ) : ℝ := Real.sqrt Real.pi ^ m / Real.Gamma (m / 2 + 1)

/-- `K_d = κ_d / κ_{d−1}` (`ssec:definitions`). -/
def K (d : ℕ) : ℝ := kappa d / kappa (d - 1)

/-- A packing of unit balls with centre set `C`: `‖c_i − c_j‖ ≥ 2` for `i ≠ j`
(`ssec:conjecture`). A `Finset`, so the `n = |C|` centres are distinct. -/
def IsPacking {d : ℕ} (C : Finset (E d)) : Prop :=
  ∀ x ∈ C, ∀ y ∈ C, x ≠ y → 2 ≤ dist x y

/-- The body `conv C + B^d`, `B^d` the closed unit ball (`thm:main`, `eq:SC`). -/
def hullBody {d : ℕ} (C : Finset (E d)) : Set (E d) :=
  convexHull ℝ (C : Set (E d)) + closedBall (0 : E d) 1

/-- The sausage volume `2(n − 1)κ_{d−1} + κ_d` (`eq:sausage-volume`), with `n − 1` in `ℝ`. -/
def sausageBound (d n : ℕ) : ℝ := 2 * ((n : ℝ) - 1) * kappa (d - 1) + kappa d

/-- `C` is a sausage: its centres lie on a line with consecutive centres at distance 2; a single
ball is a sausage (`ssec:conjecture`). Written as `C = {a + 2i·v : 0 ≤ i < |C|}` for a point `a`
and a unit vector `v`. -/
def IsSausage {d : ℕ} (C : Finset (E d)) : Prop :=
  ∃ a v : E d, ‖v‖ = 1 ∧
    C = (Finset.range C.card).image (fun i : ℕ => a + (2 * (i : ℝ)) • v)

/-- `ω`, the rotation-invariant probability measure on the unit sphere `S^{d−1}`
(`ssec:definitions`): the surface measure, divided by its total mass. -/
def omega (d : ℕ) : Measure (sphere (0 : E d) 1) :=
  ((volume : Measure (E d)).toSphere univ)⁻¹ • (volume : Measure (E d)).toSphere

/-- The Voronoi cell `H_i = {x : ‖x − c_i‖ ≤ ‖x − c_j‖ for all j}` of `c = c_i`
(`def:cell` (a)). -/
def voronoiCell {d : ℕ} (C : Finset (E d)) (c : E d) : Set (E d) :=
  {x | ∀ b ∈ C, dist x c ≤ dist x b}

/-- The cell `D_i = H_i ∩ (conv C + B^d)` of `c = c_i` (`def:cell` (a)). -/
def cellPiece {d : ℕ} (C : Finset (E d)) (c : E d) : Set (E d) :=
  voronoiCell C c ∩ hullBody C

/-- The bisector `∂P_j = {x : ‖x − c_i‖ = ‖x − c_j‖}` of `c = c_i` and `b = c_j`
(`def:cell` (b)). -/
def bisector {d : ℕ} (c b : E d) : Set (E d) := {x | dist x c = dist x b}

/-- `b = c_j` is a facet neighbour of `c = c_i`: `j ≠ i` and `H_i ∩ ∂P_j` has dimension `d − 1`
(`def:cell` (b)). "Dimension `d − 1`" means nonempty with a `(d − 1)`-dimensional affine
hull. -/
def IsFacetNeighbour {d : ℕ} (C : Finset (E d)) (c b : E d) : Prop :=
  b ∈ C ∧ b ≠ c ∧ (voronoiCell C c ∩ bisector c b).Nonempty ∧
    Module.finrank ℝ (vectorSpan ℝ (voronoiCell C c ∩ bisector c b)) = d - 1

open Classical in
/-- `m_i`, the number of facet neighbours of `c = c_i` (`def:cell` (b)). -/
def numFacetNeighbours {d : ℕ} (C : Finset (E d)) (c : E d) : ℕ :=
  (C.filter (fun b => IsFacetNeighbour C c b)).card

/-- The normal cone `N_i = {u : ⟪u, c_j − c_i⟫ ≤ 0 for all j}` of `conv C` at `c = c_i`
(`def:cell` (c)). -/
def normalCone {d : ℕ} (C : Finset (E d)) (c : E d) : Set (E d) :=
  {u | ∀ b ∈ C, ⟪u, b - c⟫ ≤ 0}

/-- `θ_i = ω(N_i ∩ S^{d−1})` (`def:cell` (c), `ssec:definitions`). -/
def theta {d : ℕ} (C : Finset (E d)) (c : E d) : ℝ :=
  (omega d).real {u | (u : E d) ∈ normalCone C c}

/-- The margin `μ_i = (2 − K_d) θ_i + v_i − 2`, where `v_i = vol(D_i)/κ_{d−1}`
(`def:cell` (d)). -/
def mu {d : ℕ} (C : Finset (E d)) (c : E d) : ℝ :=
  (2 - K d) * theta C c + volume.real (cellPiece C c) / kappa (d - 1) - 2

/-- `c` is a vertex of `conv C` (`thm:local`): it is not a convex combination of the other
centres. -/
def IsVertex {d : ℕ} (C : Finset (E d)) (c : E d) : Prop :=
  c ∉ convexHull ℝ ((C : Set (E d)) \ {c})

/-! ## §2. The four statements -/

namespace Challenge

/-- **`thm:main`, inequality.** Let `d ≥ 5`, and let `C` be the centre set of a packing of
`n ≥ 1` unit balls in `ℝ^d`. Then `vol(conv C + B^d) ≥ 2(n − 1)κ_{d−1} + κ_d`. -/
theorem sausage_inequality {d : ℕ} (hd : 5 ≤ d) (C : Finset (E d)) (hC : IsPacking C)
    (hn : C.Nonempty) :
    sausageBound d C.card ≤ volume.real (hullBody C) :=
  sorry -- THE CHALLENGE

/-- **`thm:main`, equality case.** Under the same hypotheses, equality holds if and only if `C`
is a sausage. -/
theorem sausage_equality_iff {d : ℕ} (hd : 5 ≤ d) (C : Finset (E d)) (hC : IsPacking C)
    (hn : C.Nonempty) :
    volume.real (hullBody C) = sausageBound d C.card ↔ IsSausage C :=
  sorry -- THE CHALLENGE

/-- **`thm:local`, first sentence.** Let `d ≥ 5` and `C` the centre set of a packing of unit
balls in `ℝ^d`. Then `μ_i ≥ 0` for every `i`. -/
theorem mu_nonneg {d : ℕ} (hd : 5 ≤ d) {C : Finset (E d)} (hC : IsPacking C) {c : E d}
    (hc : c ∈ C) : 0 ≤ mu C c :=
  sorry -- THE CHALLENGE

/-- **`thm:local`.** Under the same hypotheses `μ_i ≥ 0`; if moreover `c_i` is a vertex of
`conv C` and its Voronoi cell has at least two facets, then `μ_i > 0`. -/
theorem local_inequality {d : ℕ} (hd : 5 ≤ d) {C : Finset (E d)} (hC : IsPacking C) {c : E d}
    (hc : c ∈ C) :
    0 ≤ mu C c ∧ (IsVertex C c → 2 ≤ numFacetNeighbours C c → 0 < mu C c) :=
  sorry -- THE CHALLENGE

end Challenge

end Standalone
\end{Verbatim}
}